\documentclass[11pt,a4paper]{article}
\usepackage[margin=27mm]{geometry}
\usepackage{amsmath,amsthm}
\usepackage{enumitem}
\setlist[enumerate,1]{label=\textup{(\arabic*)},ref=\arabic*,leftmargin=*,itemsep=3pt}
\setlist[itemize]{leftmargin=2em,itemsep=2pt}
\allowdisplaybreaks[1]

\usepackage{amssymb}
\usepackage[T1]{fontenc}
\usepackage{lmodern}
\usepackage{microtype}
\usepackage{booktabs}
\usepackage{array}
\usepackage{upquote}
\usepackage{tikz}
\definecolor{linkink}{RGB}{0,0,140}
\usepackage[colorlinks=true,linkcolor=linkink,citecolor=linkink,urlcolor=linkink]{hyperref}
\hypersetup{pdfauthor={Daniil Shapko, Egor Yurov, Dmitrii Iarochkin, Aleksandr Mamleev, Artem Solganik},pdftitle={Regular Graphs without Internal Partitions or External Bisections},bookmarksnumbered=true,bookmarksdepth=2}

\newtheorem{mainthm}{Theorem}
\newtheorem{theorem}{Theorem}[section]
\newtheorem{lemma}[theorem]{Lemma}
\newtheorem{proposition}[theorem]{Proposition}
\newtheorem{corollary}[theorem]{Corollary}
\newtheorem{conjecture}[theorem]{Conjecture}
\theoremstyle{definition}
\newtheorem{definition}[theorem]{Definition}
\newtheorem{remark}[theorem]{Remark}
\newtheorem{problem}[theorem]{Problem}
\newtheorem{question}[theorem]{Question}

\newcommand{\eps}{\varepsilon}
\newcommand{\Z}{\mathbb{Z}}
\newcommand{\co}[1]{\overline{#1}}
\newcommand{\SB}{S_B}
\newcommand{\Des}{\mathrm{Des}}

\newcounter{appitem}

\begin{document}

\title{Regular Graphs without Internal Partitions\\or External Bisections}
\author{Daniil Shapko$^{1}$, Egor Yurov$^{2}$, Dmitrii Iarochkin$^{3}$,\\
Aleksandr Mamleev$^{2}$ and Artem Solganik$^{4}$\\[4pt]
\normalsize $^{1}$MIREA -- Russian Technological University, Moscow, Russia\\
\normalsize $^{2}$National Research Nuclear University MEPhI\\
\normalsize (Moscow Engineering Physics Institute), Moscow, Russia\\
\normalsize $^{3}$Central University, Moscow, Russia\\
\normalsize $^{4}$Technical University of Munich, Munich, Germany}
\date{\vspace{-1em}}
\maketitle

\begin{abstract}
An internal partition divides the vertices of a graph into two nonempty classes so that each vertex has at least as many neighbours in its own class as in the other.
Ban and Linial conjectured that every $d$-regular graph of even degree on at least $2d$ vertices has an internal partition.
For every even $d\ge10$ we construct a connected counterexample on $2d$ vertices with connected complement.
For $d=10$ and every even $d\ge14$ we attain every order from $2d$ to the order of Bryan's examples.
We prove that every $8$-regular graph on $16$ vertices has an internal partition.

We count, up to isomorphism, connected counterexamples with connected complement in which a nonempty set of at most $d$ vertices induces a subgraph of minimum degree at least $d/2$.
For $d=2c$ the count at Bryan's order is $2^{(\kappa+o(1))c^3}$, where $\kappa\simeq1.575616$.
An entropy integral gives the leading term of the logarithm throughout the superlinear range up to this order.

We disprove the regular case of the Bollob\'as--Scott bisection conjecture for both odd and even orders. We also refute two further conjectures of Ban and Linial concerning $(n-4)$-regular graphs and prescribed internal degree bounds.
\end{abstract}

\section{Introduction}\label{sec:intro}

All graphs are finite and simple. For a partition $(A,B)$ of $V(G)$, the neighbours of a vertex in its own class are its \emph{internal} neighbours, and the others its \emph{external} neighbours. Following Ban and Linial~\cite{ban-2016-internal-partitions}, the partition is \emph{internal} if $A,B\ne\emptyset$ and every vertex has at least as many internal as external neighbours, and \emph{external} if every vertex has at least as many external as internal neighbours. A \emph{bisection} is a partition with $\bigl||A|-|B|\bigr|\le1$.

\subsection{Internal partitions}
For even $d$, the complete graph $K_{d+1}$ has no internal partition. Ban and Linial asked how far this can go~\cite[p.~12]{ban-2016-internal-partitions}.

\begin{conjecture}[{Ban--Linial~\cite[Conjecture~4]{ban-2016-internal-partitions}}]\label{conj:BL4}
``If the integer $d$ is even, then every $d$-regular graph with at least $2d$ vertices has an internal partition.''
\end{conjecture}

The conjecture holds for $d\in\{2,4,6\}$. For $d=8$, Lin and Zeng~\cite[Theorem~1.2]{lin-2026-internal-partitions-5-8} proved it for $n\ge10^7$. In a subsequent preprint, Ferudun~\cite[Theorem~1]{ferudun-2026-peeling} lowered the threshold to $500\,000$. Proposition~\ref{prop:d8n16} settles $n=16$.

Bryan~\cite[Theorem~1.1]{bryan-2026-quadratically} was the first to disprove Conjecture~\ref{conj:BL4}. For every odd $k\ge5$ and every even $k\ge8$ he constructs a $2k$-regular graph with connected complement and without an internal partition, on $\binom{k+2}{2}$ vertices for odd $k$ and on $\binom{k+1}{2}+2$ vertices for even $k$. This disproves the conjecture for every even $d=2k\ge10$ except $d=12$, with graphs of order $\Theta(d^2)$: about $d^2/8$ vertices, which is $21=2d+1$ for $d=10$ and more than $2d+3$ for every $d\ge14$. As Bryan notes, his graphs have connected complements, which answers another question raised by Ban and Linial. He also notes that a family whose degree grows does not address the conjecture that, for each fixed degree, all but finitely many regular graphs have an internal partition (Section~\ref{sec:open}).

We show that Conjecture~\ref{conj:BL4} fails already at its threshold $n=2d$, for every even $d\ge10$, and we settle the degree $d=12$. For $d=10$ and every even $d\ge14$ we show that every order from $2d$ up to the order of Bryan's graphs is attained. We write
\[
\beta(d)=\begin{cases}(d+2)(d+4)/8&\text{if } d\equiv2\pmod4,\\ d(d+2)/8+2&\text{if } d\equiv0\pmod4\end{cases}
\]
for this order, that is, $\binom{k+2}{2}$ or $\binom{k+1}{2}+2$ with $k=d/2$. Let $N(d)$ denote the set of integers $n\ge 2d$ for which a connected $d$-regular graph of order $n$ has no internal partition. Connectedness of the complement is an extra property of our witnesses.

\begin{mainthm}\label{thm:main1}
Conjecture~\ref{conj:BL4} fails at its threshold for every even $d\ge10$. More precisely:
\begin{enumerate}
\item for every even $d\ge10$ there is a connected $d$-regular graph on exactly $2d$ vertices, with connected complement, without an internal partition;
\item for $d=10$ and for every even $d\ge14$ there is a connected $d$-regular graph on $2d+1$ vertices, with connected complement, without an internal partition;
\item for every even $d\ge12$ there is a connected $d$-regular graph on $2d+3$ vertices, with connected complement, without an internal partition; namely, $J(d,R)$ for any connected $(d-8)/2$-regular graph $R$ on $(d+2)/2$ vertices;
\item for $d=10$ and every even $d\ge14$, and every integer $n$ with $2d\le n\le\beta(d)$, there is a connected $d$-regular graph on $n$ vertices with connected complement and no internal partition;
\item let $\mathcal D$ be the smallest set of integers that contains
\begin{itemize}
\item[(a)] every $d=(4qr-1)(2u+1)-(2q-1)$ with integers $q\ge2$, $r\ge1$, $u\ge1$ and $q\nmid u$, in particular every $d\equiv18\pmod{28}$;
\item[(b)] every $d\ge16$ with $d\equiv4\pmod6$, every $d\ge22$ with $d\equiv6\pmod8$, and every $d\ge30$ with $d\equiv0\pmod{30}$;
\item[(c)] every $d\ge18$ with $d\equiv2\pmod{16}$, every $d\ge20$ with $d\equiv2\pmod{18}$, every $d\ge24$ with $d\equiv2\pmod{22}$, and every $d\ge52$ with $d\equiv2\pmod{50}$;
\item[(d)] every $d\ge36$ with $d\equiv0\pmod{12}$;
\item[(e)] the four degrees $26$, $32$, $44$ and $80$;
\end{itemize}
and that contains $s(d+1)-1$ whenever it contains $d$ and $s\ge3$ is odd; then every even $d\ge16$ lies in $\mathcal D$, and for every $d\in\mathcal D$ there is a connected $d$-regular graph on at least $2d+3$ vertices, with connected complement, without an internal partition, which is one of the graphs of Theorems~\ref{thm:Gqru}, \ref{thm:W}, \ref{thm:D30}, \ref{thm:D12}, \ref{thm:F} and~\ref{thm:C5} or a clique blow-up of one of them.
\end{enumerate}
\end{mainthm}

The constructions for parts~(1) and~(2) have three layers (Theorem~\ref{thm:boundary}). An independent set $S$ of size $d/2+1$ is completely joined to a union $M$ of cliques on $d$ vertices. If $S$ met both classes of an internal partition, each class would contain exactly half of $M$. The clique sizes rule this out. Once $S$ is monochromatic, its colour propagates through $M$ to the remaining layer. Degree $12$ requires a different construction. A search produced ten examples on $24$ vertices (Proposition~\ref{prop:d12n24}). One of them, $Z$, is a blow-up of a graph on twelve vertices and admits a direct proof (Proposition~\ref{prop:Z}).

The construction $J(d,R)$ in part~(3) uses the connectivity of $R$ to force its vertices into a single class (Theorem~\ref{thm:J}). In particular, $J(12,C_7)$ has order $27$. Together with the examples of orders $24$, $25$ and $26$ in Proposition~\ref{prop:d12n24}, it gives $[24,27]\subseteq N(12)$.

For part~(4), adjacent pairs of twins force the colour of an independent set or a path. A degeneracy condition then determines the remaining colours. Inserting a vertex along a matching increases the order by one while preserving the original degrees (Theorem~\ref{thm:allorders}). Sections~\ref{subsec:interval} and~\ref{subsec:intervaleven} treat the additional requirement that the first layer be independent.

In the families of part~(5), $n-2d$ can grow linearly with $d$. For example, $W(3,3)$ has $n/d=36/16=9/4$. The arithmetic families cover every even degree $d\ge16$ except $26$, $32$, $44$ and $80$ (Theorem~\ref{thm:cover} and Remark~\ref{rem:exceptions}). Blow-ups of the $5$-cycle supply these four degrees (Theorem~\ref{thm:C5}).

\subsection{Counting counterexamples}
Let $F(c,n)$ count, up to isomorphism, connected $2c$-regular graphs of order $n$ with connected complement and no internal partition that contain a subgraph of minimum degree at least $c$ on at most $2c$ vertices. In Section~\ref{sec:enumeration} we prove
\[
 \log_2 F(c,\beta(2c))=(\kappa+o(1))c^3,\qquad
 \kappa\simeq1.575616.
\]
The same leading constant is attained by graphs containing $K_{c,c}$.
Theorem~\ref{thm:entropy} gives the rate for all superlinear orders up
to $\beta(2c)$, and Corollary~\ref{cor:uniform} gives uniform bounds
down to $(4+\delta)c$ for each fixed $\delta>0$. The small subgraph
is essential to our upper-bound argument. Whether Bryan's order can be exceeded in the unrestricted problem remains open.

\subsection{External bisections}
Bollob\'as and Scott~\cite[Conjecture~8]{bollobas-2002-judicious-partitions} conjectured that every graph has a bisection in which every vertex $v$ has at least $(d(v)-1)/2$ external neighbours, a \emph{weakly external} bisection. Ji, Ma, Yan and Yu disproved this with complete $3$-partite graphs~\cite[Proposition~1.2]{ji-2019-judicious-bipartitions}, and wrote: ``This conjecture for regular graphs was made by H\"aggkvist [8] in 1978'', their~[8] being~\cite{haeggkvist-1978-problems}. For $2k$-regular graphs it asks for an external bisection; Ban and Linial note that the conjecture ``entails that every $2d$-regular graph has an external bisection''~\cite[p.~3]{ban-2016-internal-partitions}, with $|A|=|B|$.

\begin{mainthm}\label{thm:main2}
\begin{enumerate}
\item For every odd $a\ge3$ there is a connected $(5a+1)$-regular graph $G_A(a)$ on $9a+2$ vertices without a weakly external bisection. For this family the absolute class-size differences of external partitions form the set $\{a\}$ if $a\equiv3\pmod4$ and $\{a,(a+1)/2\}$ if $a\equiv1\pmod4$.
\item For every odd $j\ge1$ and every $f$ with $1\le f\le j$ there is a connected $(8j+6)$-regular graph $G_C(j,f)$ on $17j+13$ vertices, an even number, without an external bisection.
\end{enumerate}
\end{mainthm}

The two families give counterexamples for $d\equiv6\pmod{10}$ with $d\ge16$ and for $d\equiv14\pmod{16}$, respectively. In part~(2) the order is even, so the two classes must have equal size. Remark~\ref{rem:d12} gives examples of degrees $10$ and $12$.

\subsection{\texorpdfstring{$(n-4)$}{(n-4)}-regular graphs}
These are the complements of the cubic graphs.

\begin{conjecture}[{Ban--Linial~\cite[Conjecture~2]{ban-2016-internal-partitions}}]\label{conj:BL2}
``If $G$ is $(n-4)$-regular and has no internal partition, then $\co{G}$ is a disconnected cubic graph that has an odd number of components each of which has no external bisection. All other components of $\co{G}$ have the property that all their external partitions are bisections.''
\end{conjecture}

Write (A1) for ``$\co G$ is disconnected'', (A2) for the odd number of components without an external bisection, and (A3) for the last sentence. This is the corrected form of a conjecture in~\cite{ban-2013-internal-partitions} that Esperet, Mazzuoccolo and Tarsi had disproved~\cite[Propositions~21 and~22]{esperet-2015-flows-bisections}.

\begin{mainthm}\label{thm:main3}
\begin{enumerate}
\item For every even $n\ge28$ there is an $(n-4)$-regular graph on $n$ vertices without an internal partition whose complement is connected; it violates \textup{(A1)}.
\item For every $k\ge1$, the complement of $P\sqcup kD$, where $P$ is the Petersen graph and $D$ the dodecahedron, is $(n-4)$-regular on $n=10+20k$ vertices, has no internal partition, satisfies \textup{(A1)} and \textup{(A2)}, and violates \textup{(A3)}.
\end{enumerate}
\end{mainthm}

In part~(1) we construct graphs whose complements have exactly three bridges. Frijio's result on cubic graphs with a perfect matching~\cite[Corollary~1.2]{frijio-2026-external} implies that three is the minimum possible number (Corollary~\ref{cor:bridges}).

Part~(2) rests on the black spectrum $\{8,10,12\}$ of the dodecahedron (Proposition~\ref{prop:spectra}). The same fact shows that the first sentence of a recent conjecture of Hao, Luo and M\'a\v{c}ajov\'a, that the black spectrum of a connected cubic graph is an interval possibly with $n/2$ deleted~\cite[Conjecture~4.1]{hao-2026-quasi-bisections-subcubic}, does not hold; the Desargues graph is a second example (Remark~\ref{rem:HLM}).

\subsection{\texorpdfstring{$q$}{q}-internal partitions}
Ban and Linial call a partition $(A,B)$ with $A,B\ne\emptyset$ \emph{$q$-internal}, for $0<q<1$, if $d_A(x)\ge q\,d(x)$ for every $x\in A$ and $d_B(x)\ge(1-q)\,d(x)$ for every $x\in B$, where $d_A(x)$ is the number of neighbours of $x$ in $A$~\cite[p.~4]{ban-2016-internal-partitions}. For $q=1/2$ this is an internal partition.

\begin{conjecture}[{Ban--Linial~\cite[Conjecture~5]{ban-2016-internal-partitions}}]\label{conj:BL5}
``For every integer $d$ and $1>q>0$ such that either (i) $q=1/2$ or (ii) $qd$ is an integer, there is an integer $\mu$ such that every $d$-regular graph of order $\ge\mu$ has a $q$-internal partition.''
\end{conjecture}

Part~(i) is the question of DeVos discussed in Section~\ref{sec:open}; it is open, and known for $d\in\{3,4,5,6,8\}$~\cite{shafique-2002-satisfactory-partitioning,ban-2016-internal-partitions,lin-2026-internal-partitions-5-8}.

\begin{mainthm}\label{thm:main4}
\begin{enumerate}
\item For every $d\ge4$ and each $q\in\{1/d,(d-1)/d\}$ there are infinitely many connected $d$-regular graphs without a $q$-internal partition; for $d=4$, the squares $C_n^2$ of the cycles, $n\ge5$, are such graphs. So part~(ii) of Conjecture~\ref{conj:BL5} is false.
\item The same holds for $q\in\{s/d,(d-s)/d\}$ whenever $1\le s\le2\lfloor(d+1)/5\rfloor-1+[d\equiv3\pmod5]$, and whenever $d\ge6$ is even and $s=2$.
\end{enumerate}
\end{mainthm}

The graphs are powers of cycles and their blow-ups by cliques (Section~\ref{sec:BL5}). Part~(2) reaches $q$ up to about $2/5$. For odd $d$ and $q=(d\pm1)/(2d)$, part~(ii) of the conjecture follows from part~(i), and for even $d$ and $q=1/2$ it is part~(i); for the remaining $q$ with $qd\in\Z$, for instance $d=7$ and $q=2/7$, it is still open. Ban and Linial also remark, after their Algorithm~1, that for $n\gg d$ the partition $(A_1,B_1)$ it produces is $1/d$-internal; the graphs $C_n^2$ show that this is not so (Remark~\ref{rem:alg1}).

Ban and Linial wrote that ``numerical experiments suggest that for $q=1/2$ and $d=5,7$ there holds $\mu=18,26$ respectively''~\cite[Section~6]{ban-2013-internal-partitions}. This is not the case: there are connected $5$-regular graphs on $18$, $20$ and $22$ vertices and connected $7$-regular graphs on $24$, $26$, $28$ and $30$ vertices, all with connected complement, without an internal partition (Proposition~\ref{prop:oddmu}, computed).

\subsection{The conjectures of Ban and Linial}
Table~\ref{tab:BLstatus} summarises the status of the conjectures and of the other claims of Ban and Linial that we discuss.

\begin{table}[ht]
\centering\small
\caption{Conjectures and claims of Ban and Linial~\cite{ban-2016-internal-partitions,ban-2013-internal-partitions}.}\label{tab:BLstatus}
\renewcommand{\arraystretch}{1.15}
\begin{tabular}{@{}>{\raggedright\arraybackslash}p{0.40\textwidth}>{\raggedright\arraybackslash}p{0.27\textwidth}>{\raggedright\arraybackslash}p{0.27\textwidth}@{}}
\toprule
statement & status & reference\\
\midrule
Conj.~1: every connected bridgeless cubic graph other than the Petersen graph has an external bisection & proved & Liu~\cite[Theorem~1.1]{liu-2026-exact-bisections}, Frijio~\cite[Corollary~1.2]{frijio-2026-external}\\
Conj.~2: $(n-4)$-regular graphs without an internal partition & false & Theorem~\ref{thm:main3}\\
Conj.~3: every cubic graph has a $2$-quasi-bisection & proved & Mamleev--Shapko~\cite{mamleev-2026-cubic-quasi-bisection}, Hao et al.~\cite{hao-2026-quasi-bisections-subcubic}\\
Conj.~4: even $d$, $n\ge2d$ & false for $d\ge10$, true for $d\le6$. For $d=8$ only $17\le n<500\,000$ remains open & Bryan~\cite{bryan-2026-quadratically}, Theorem~\ref{thm:main1}, Proposition~\ref{prop:d8n16}, Lin--Zeng~\cite{lin-2026-internal-partitions-5-8}, Ferudun~\cite{ferudun-2026-peeling}\\
Conj.~5(i): $q=1/2$ & open in general, proved for $d\in\{3,4,5,6,8\}$ & Shafique--Dutton~\cite{shafique-2002-satisfactory-partitioning}, Ban--Linial~\cite{ban-2016-internal-partitions}, Lin--Zeng~\cite{lin-2026-internal-partitions-5-8}\\
Conj.~5(ii): $qd\in\Z$ & false & Theorem~\ref{thm:main4}\\
the connected cubic graph on $28$ vertices all of whose external partitions are bisections ``may be the largest such graph'' (arXiv version only) & false & Iarochkin et al.~\cite[Remark~9.3]{iarochkin-2026-cubic-bridges}\\
$\mu=18$ for $d=5$ and $\mu=26$ for $d=7$, $q=1/2$ & false & Proposition~\ref{prop:oddmu}\\
After Algorithm~1 in~\cite{ban-2013-internal-partitions}, $(A_1,B_1)$ is $1/d$-internal for $n\gg d$ & false in general & Remark~\ref{rem:alg1}\\
\bottomrule
\end{tabular}
\end{table}

Conjecture~3 was proved by Mamleev and Shapko~\cite[Theorem~1]{mamleev-2026-cubic-quasi-bisection} and, later and independently, by Hao, Luo and M\'a\v{c}ajov\'a~\cite[Corollary~2.2]{hao-2026-quasi-bisections-subcubic}. The remark on the graph with $28$ vertices~\cite[after Conjecture~3]{ban-2013-internal-partitions} is absent from the published version; our earlier preprint~\cite{iarochkin-2026-cubic-bridges} shows that there is no largest such graph.

\subsection{Constructions and verification}
In a blow-up, each vertex of a small graph becomes a set of twins, and each edge becomes a complete bipartite graph. A colouring is determined up to permutations of twins by the number of red vertices in each set. The local degree conditions become linear inequalities in these counts. In Theorem~\ref{thm:Gqru}, for example, the colour counts would force an integer solution of $qw=u$ with $q\nmid u$. In Theorem~\ref{thm:main3} the gadgets of Esperet, Mazzuoccolo and Tarsi similarly restrict the possible colour counts.

Appendix~\ref{app:comp} describes the computations. The supplementary files contain the graph certificates and verification programs in Python and C++. The authors will publish a complete Lean~4 formalisation of the paper, together with the sources and instructions for reproducing the verification.

\section{Blow-ups and their local conditions}\label{sec:method}

\begin{definition}\label{def:blowup}
Let $H$ be a graph with vertex set $\{0,\dots,k-1\}$, let $p=(p_0,\dots,p_{k-1})$ be positive integers and let $C\subseteq V(H)$. The \emph{blow-up} $H[p;C]$ is obtained from $H$ by replacing each vertex $i$ by a set $B_i$ of $p_i$ vertices, which induces a complete graph if $i\in C$ and is independent otherwise, and by joining every vertex of $B_i$ to every vertex of $B_j$ for each edge $ij$ of $H$. We call the sets $B_i$ \emph{blobs}, and write $N(i)$ for the neighbourhood of $i$ in $H$.
\end{definition}

A vertex of $B_i$ has degree $\sum_{j\in N(i)}p_j$, plus $p_i-1$ if $i\in C$. If $H$ is connected and has at least two vertices, then $H[p;C]$ is connected, since every vertex of $B_i$ is adjacent to every vertex of $B_j$ for $j\in N(i)$. The vertices of a blob are twins: any permutation of a blob is an automorphism.

Colour the vertices red and blue. Let $r_i$ be the number of red vertices of $B_i$, and put
\[
F_i=\sum_{j\in N(i)}r_j ,
\]
the number of red neighbours outside $B_i$ of a vertex of $B_i$. We say that $B_i$ is \emph{empty} if $r_i=0$, \emph{full} if $r_i=p_i$, and \emph{mixed} otherwise; a mixed blob has vertices of both colours. Whether a colouring is internal, or external, depends only on the vector $(r_0,\dots,r_{k-1})$.

\begin{lemma}[blob conditions]\label{lem:blob}
Let $G=H[p;C]$ be $d$-regular with $d=2c$ even, and fix a colouring with counts $r_i$.
\begin{enumerate}
\item The colouring is an internal partition if and only if both colours occur and, for every $i$:
\begin{itemize}
\item[\textup{(I)}] if $i\notin C$: $r_i\ge1$ implies $F_i\ge c$, and $r_i\le p_i-1$ implies $F_i\le c$; so a mixed independent blob has $F_i=c$;
\item[\textup{(C)}] if $i\in C$: $r_i\ge1$ implies $F_i+r_i\ge c+1$, and $r_i\le p_i-1$ implies $F_i+r_i\le c$.
\end{itemize}
\item Every vertex has at most $c$ like neighbours if and only if, for every $i$:
\begin{itemize}
\item[\textup{(I$'$)}] if $i\notin C$: $r_i\ge1$ implies $F_i\le c$, and $r_i\le p_i-1$ implies $F_i\ge c$; so a mixed independent blob has $F_i=c$;
\item[\textup{(C$'$)}] if $i\in C$: $r_i\ge1$ implies $F_i+r_i\le c+1$, and $r_i\le p_i-1$ implies $F_i+r_i\ge c$.
\end{itemize}
\end{enumerate}
\end{lemma}

\begin{proof}
A red vertex of $B_i$ has $F_i$ red neighbours outside $B_i$, and $r_i-1$ more inside $B_i$ if $i\in C$. A blue vertex of $B_i$ has $d-(p_i-1)[i\in C]-F_i$ blue neighbours outside $B_i$, and $p_i-r_i-1$ more inside if $i\in C$; in total $d-F_i$ if $i\notin C$ and $d-F_i-r_i$ if $i\in C$. A partition is internal if and only if every vertex has at least $c$ like neighbours, and a vertex has at most $c$ like neighbours if and only if it has at least $c$ unlike ones. Writing these conditions for a red vertex (which exists if and only if $r_i\ge1$) and a blue vertex (which exists if and only if $r_i\le p_i-1$) gives (I), (C), (I$'$) and (C$'$).
\end{proof}

Since $d$ is even, a colouring is weakly external if and only if every vertex has at most $c$ like neighbours, so part~(2) describes the weakly external colourings; a weakly external bisection of a graph of even order has $|A|=|B|$ and is an external bisection. The two conditions in~(C) are incompatible, which gives the first structural fact used below.

\begin{corollary}\label{cor:clique}
In an internal partition of a $d$-regular blow-up with $d$ even, every complete blob is monochromatic.
\end{corollary}

Exchanging the two colours maps internal partitions to internal partitions, and weakly external colourings to weakly external colourings, and it replaces $r_i$ by $p_i-r_i$. Automorphisms of $H$ that preserve $p$ and $C$ act in the same way. We use both to normalise.

\begin{remark}[the method]\label{rem:method}
Fix $H$ and $C$ and let $p=p(t)$ be affine in an integer parameter $t$, with $H[p(t);C]$ regular of an even degree $d(t)$ that is affine in $t$. For each assignment of the statuses empty, full and mixed to the blobs, Lemma~\ref{lem:blob} turns the existence of an internal partition, or of a weakly external bisection, into a system of linear equations and inequalities with integer coefficients in $t$ and the $r_i$. So whether some member of the family has such a partition is a question in linear integer arithmetic, which a decision procedure can settle for all $t$ at once; we used Pugh's Omega test~\cite{Pugh1992Omega} and the SMT solver Z3~\cite{deMoura2008Z3} to find and to confirm the families below. The contradictions are arithmetic: a mixed blob pins a linear form to $c=d/2$, two such equalities force an equation $2m=u$ with $u$ odd, or force some $r_i$ outside $[0,p_i]$. In the family $G(q,r,u)$ of Theorem~\ref{thm:Gqru}, the hypothesis $q\nmid u$ is used only through such steps, and it cannot be dropped (Remark~\ref{rem:evenu}).
\end{remark}

\begin{remark}[coverage of even degrees; computer-assisted]\label{rem:coverage}
Running the procedure of Remark~\ref{rem:method} on the families found by a search over blow-ups of connected graphs with $6$ to $9$ vertices gives the following computer-assisted statement. There is an explicit set $S$ of positive multiples of $5040$, defined by congruences modulo $11$, $13$, $17$, $19$ and $23$, such that for every even $d\ge12$ with $d\notin S$ there is a connected $d$-regular graph without a weakly external bisection. The set $S$ is periodic with period $5{,}354{,}228{,}880$, infinite, of density about $1.4\cdot10^{-5}$ among the even integers, and its least element is $241{,}920$.
If we require the graph to have \emph{even order}, then for every even $d\ge12$ outside a set $S_{\rm e}$ there is a connected $d$-regular graph of even order without an external bisection. In particular, this holds for every even $d$ with $12\le d\le 7{,}918$.

For precision, the table below defines both sets. A positive integer belongs to the indicated set if its residue lies in the displayed set in \emph{every} row of that column. A bar denotes the complement in the corresponding residue class ring.
\begin{center}
\begin{tabular}{@{}rll@{}}
\toprule
Modulus & $S$ & $S_{\rm e}$\\
\midrule
$5040$ & $\{0\}$ & $\{0,1200,2880,3360\}$\\
$11$ & $\{0,6,8\}$ & $\{0,6,8,9\}$\\
$13$ & $\{0,1,3,6,7\}$ & $\{0,1,3,4,6,7,9,11\}$\\
$17$ & $\{0,1,3,4,5,10,11,14\}$ & $\overline{\{2,7,16\}}$\\
$19$ & $\overline{\{2,16\}}$ & $\overline{\{2\}}$\\
$23$ & $\overline{\{3,10,11,16,17\}}$ & $\overline{\{17\}}$\\
\bottomrule
\end{tabular}
\end{center}
Both sets have period $M=5040\cdot11\cdot13\cdot17\cdot19\cdot23=5{,}354{,}228{,}880$. By the Chinese remainder theorem they contain $36{,}720$ and $709{,}632$ residues modulo $M$, respectively. The least member of $S_{\rm e}$ is $7{,}920$. The exceptions describe the coverage of the families in the certificate. They do not rule out other constructions at the missing degrees. See Appendix~\ref{app:comp}, item~\ref{it:coverage}, for the verification.
\end{remark}

\section{Ban--Linial Conjecture 4}\label{sec:BL4}

Conjecture~\ref{conj:BL4} holds for $d=2$ (a cycle with $n\ge4$ splits into two paths with at least two vertices each, and a disjoint union of cycles splits into its components), for $d=4$ by Shafique and Dutton~\cite{shafique-2002-satisfactory-partitioning} (the only exception is $K_5$; see~\cite[p.~3]{ban-2016-internal-partitions}), and for $d=6$ by Ban and Linial~\cite[Theorem~1]{ban-2016-internal-partitions}, with $n\ge12$, which is tight. For $d=8$ it holds for $n=16$ by Proposition~\ref{prop:d8n16} and for $n\ge500\,000$ by Ferudun~\cite[Theorem~1]{ferudun-2026-peeling}. Linial and Louis~\cite{linial-2020-asymptotically} proved that asymptotically almost every $2r$-regular graph has an internal partition, and that every counterexample with $d\ge4$ contains $K_4$ or $K_4$ minus an edge~\cite[Corollary~2.3]{linial-2020-asymptotically}. The recent paper of Zuo and Chen~\cite{zuo-2026-internal-partitions-regular} concerns odd degree and internal bisections (a $5$-regular graph on $12$ vertices without an internal bisection, and internal partitions of $k$-regular graphs with $k$ odd and an edge cut of fewer than $k$ edges), so it does not overlap with our results. Apart from the graphs of Bryan~\cite{bryan-2026-quadratically} described in Section~\ref{sec:intro}, which have about $d^2/8$ vertices, the even-degree regular graphs without internal partitions that we found in the literature, $K_{d+1}$, $K_{3,3,3}$ and the $2m$-regular graphs $Q_m$ on $3m+2$ vertices of~\cite[Proposition~9]{ban-2016-internal-partitions} and the further examples of~\cite[Section~5]{ban-2016-internal-partitions}, all have $n<2d$, and Ban and Linial motivate the conjecture by the observation that all of them have a disconnected complement. We first give counterexamples with the least number of vertices allowed by the conjecture (Section~\ref{subsec:boundary}), then counterexamples of every order from $2d$ up to Bryan's order $\beta(d)$, for $d\equiv2\pmod4$ (Section~\ref{subsec:interval}) and for $d\equiv4,8\pmod{12}$ with $d\ge20$ (Section~\ref{subsec:intervaleven}), then an interpolation proof for all even $d\ge14$ (Section~\ref{subsec:fullinterval}), then a uniform construction with a very short proof (Section~\ref{subsec:J}), then the computed graphs for $d=12$, and finally further constructions.

\subsection{Counterexamples on \texorpdfstring{$2d$}{2d} and \texorpdfstring{$2d+1$}{2d+1} vertices}\label{subsec:boundary}

\begin{theorem}\label{thm:boundary}
For $d=10$ and for every even $d\ge14$, each of the orders $2d$ and $2d+1$ admits a connected $d$-regular graph with connected complement and without an internal partition.
\end{theorem}

The graphs have three layers. Throughout this subsection $d=2c$ and $h\in\{0,1\}$, and we put $m=c-1+h$.

\begin{definition}\label{def:Bc}
Let $c\ge5$ and $h\in\{0,1\}$, and let $a=(a_1,\dots,a_\ell)$ be positive integers with $a_1+\dots+a_\ell=2c$ such that
\begin{equation}\label{eq:A}
a_i<c\ \text{ for every } i,\qquad\text{and}\qquad \sum_{i\in I}a_i\ne c\ \text{ for every } I\subseteq\{1,\dots,\ell\}.
\end{equation}
Let $R=\{\rho_j:j\in\Z_m\}$ be a set of $m$ vertices, and put $s_i=\sum_{i'<i}(a_{i'}-1+h)$ and
\[
O_i=\{\rho_j:\ s_i\le j<s_i+a_i-1+h\},
\]
with indices modulo $m$; so the sets $O_1,O_2,\dots$ are consecutive blocks of $R$, of sizes $a_i-1+h$, laid around the cycle $\rho_0,\rho_1,\dots,\rho_{m-1}$ one after the other, wrapping around as needed. Since $a_i-1+h\le c-2+h<m$, each $O_i$ has exactly $a_i-1+h$ elements. For $v\in R$ put
\[
w_v=\sum_{i:\,v\in O_i}a_i ,
\]
and let $\Gamma$ be a graph on $R$ in which every $v$ has degree $w_v$, if there is one. The graph $B_h(a,\Gamma)$ has the vertex set $S\cup M\cup R$, a disjoint union with $|S|=c+1$ and $M=Q_1\cup\dots\cup Q_\ell$, $|Q_i|=a_i$. The set $S$ is independent, each $Q_i$ induces a complete graph, and $R$ induces $\Gamma$; every vertex of $S$ is adjacent to every vertex of $M$, every vertex of $Q_i$ is adjacent to every vertex of $R\setminus O_i$, and there are no other edges.
\end{definition}

In the notation of Definition~\ref{def:blowup}, $B_h(a,\Gamma)$ is a blow-up whose blobs are $S$ (independent, of size $c+1$), the cliques $Q_i$ (complete, of sizes $a_i$) and the single vertices of $R$; so Lemma~\ref{lem:blob} and Corollary~\ref{cor:clique} apply.

\begin{lemma}\label{lem:Bc}
Let $c$, $h$, $a$ and $\Gamma$ be as in Definition~\ref{def:Bc}, and suppose that $w_v<c$ for every $v\in R$. Then $B_h(a,\Gamma)$ is a connected $2c$-regular graph on $4c+h$ vertices, its complement is connected, and it has no internal partition.
\end{lemma}

\begin{proof}
Put $G=B_h(a,\Gamma)$ and $d=2c$. A vertex of $S$ has the $2c$ neighbours $M$. A vertex of $Q_i$ has $c+1$ neighbours in $S$, $a_i-1$ in $Q_i$ and $|R\setminus O_i|=m-(a_i-1+h)=c-a_i$ in $R$, in total $2c$. A vertex $v\in R$ has $w_v$ neighbours in $R$, and its neighbours in $M$ are the vertices of the cliques $Q_i$ with $v\notin O_i$, so there are $2c-w_v$ of them; in total $2c$. So $G$ is $d$-regular, with $(c+1)+2c+(c-1+h)=4c+h=2d+h$ vertices. It is connected: $S\cup M$ induces a connected graph, since $S$ is complete to $M$, and every vertex of $R$ has $2c-w_v>c$ neighbours in $M$. If $h=1$, the complement is connected because $n>2d$, as in the proof of Theorem~\ref{thm:Gqru}. If $h=0$, the complement is $(d-1)$-regular on $2d$ vertices; if it were disconnected, each component would have at least $d$ vertices, so it would be $2K_d$, and $G$ would be $K_{d,d}$. But $G$ contains a triangle: not all $a_i$ are $1$, since otherwise any $c$ of them would sum to $c$, contrary to~\eqref{eq:A}, and a vertex of $S$ together with an edge of a clique $Q_i$ with $a_i\ge2$ is a triangle. So the complement is connected.

Suppose that $G$ has an internal partition, and call the vertices of one class red and the others blue. A vertex needs at least $c$ neighbours of its own colour. By Corollary~\ref{cor:clique} every clique $Q_i$ is monochromatic, so the number of red vertices of $M$ is $\sum_{i\in I}a_i$, where $I$ is the set of red cliques. Every vertex of $S$ has exactly the neighbours $M$, and $|M|=2c$; a red vertex of $S$ needs at least $c$ red vertices in $M$ and a blue one at least $c$ blue vertices in $M$. If $S$ had vertices of both colours, $M$ would have exactly $c$ red vertices, so $\sum_{i\in I}a_i=c$, contrary to~\eqref{eq:A}. So $S$ is monochromatic, and exchanging the colours if necessary we may assume that $S$ is blue. A red vertex of $M$ then has $c+1$ blue neighbours in $S$, so at most $c-1$ red neighbours; hence $M$ is blue. A red vertex $v$ of $R$ then has red neighbours only in $R$, so at most $w_v<c$ of them; hence $R$ is blue. So every vertex is blue, and the red class is empty, a contradiction.
\end{proof}

It remains to choose the sizes $a_i$ so that the numbers $w_v$ are the degrees of a graph, all less than $c$. We use the Erd\H{o}s--Gallai theorem~\cite{erdos-1960-graphs-prescribed-degrees}: integers $w_1\ge\dots\ge w_m\ge0$ with an even sum are the degrees of a simple graph if and only if
\begin{equation}\label{eq:EG}
\sum_{i=1}^{k}w_i\le k(k-1)+\sum_{i=k+1}^{m}\min(k,w_i)\qquad\text{for } 1\le k\le m,
\end{equation}
and by Tripathi and Vijay~\cite{tripathi-2003-erdos-gallai} it suffices to check~\eqref{eq:EG} for the $k<m$ with $w_k>w_{k+1}$ and for $k=m$. For $k=m$ the inequality reads $\sum_iw_i\le m(m-1)$, which holds whenever $\max_iw_i\le m-1$. The sum of the $w_v$ is always even:
\begin{equation}\label{eq:wsum}
\sum_{v\in R}w_v=\sum_{i=1}^{\ell}a_i|O_i|=\sum_{i=1}^{\ell}a_i(a_i-1)+2ch .
\end{equation}

\begin{lemma}\label{lem:Bsizes}
Let $c\ge5$ with $c\ne6$, and $h\in\{0,1\}$, with $(c,h)\ne(5,0)$. Then there are positive integers $a_1,\dots,a_\ell$ with sum $2c$ satisfying~\eqref{eq:A}, for which the numbers $w_v$ of Definition~\ref{def:Bc} are the degrees of a simple graph $\Gamma$ on $R$ and satisfy $w_v<c$ for every $v\in R$.
\end{lemma}

\begin{proof}
\emph{The case $c\ge13$.} Put $b=\lfloor c/4\rfloor+1$. Then $c<4b\le c+4$, so $3b\le3c/4+3<c$; thus $3b<c<4b$, and $6b<2c<8b$. Write $2c=qb+r$ with $0\le r<b$; then $q\in\{6,7\}$. Take $q$ cliques of size $b$, followed by one of size $r$ if $r>0$; so $\ell\in\{6,7,8\}$. Every size is less than $c$. A set $I$ with $\sum_{i\in I}a_i=c$ either consists of cliques of size $b$, or its complement does, and its complement also has sum $2c-c=c$; in both cases $b\mid c$, which is impossible since $3b<c<4b$. So~\eqref{eq:A} holds.

The blocks $O_i$ have $\sum_i(a_i-1+h)=2c-(1-h)\ell$ positions in total, and this is at most $2m=2c-2+2h$: for $h=1$ with equality, and for $h=0$ because $\ell\ge2$. Since the blocks are consecutive around the cycle, every vertex of $R$ lies in at most two of them. The blocks of the cliques of size $b$ come first and have at least $6(b-1)=6\lfloor c/4\rfloor\ge6(c-3)/4\ge c\ge m$ positions in total, as $c\ge9$; so every vertex of $R$ lies in some $O_i$ with $a_i=b$. Since $r<b$, it follows that $b\le w_v\le2b<c$ for every $v$. By~\eqref{eq:wsum} the sum of the $w_v$ is even.

Order the $w_v$ as $w_1\ge\dots\ge w_m$; note that $m\ge c-1\ge3b$. We check~\eqref{eq:EG} for every $k$. If $k\le b$, then $\min(k,w_i)=k$ for every $i$, so the right side is $k(k-1)+(m-k)k=k(m-1)\ge2bk$, while the left side is at most $2bk$. If $k>b$, then $\min(k,w_i)\ge b$, so the right side minus the left side is at least
\begin{align*}
k(k-1)+(m-k)b-2bk&=k^2-(3b+1)k+mb\ge k^2-(3b+1)k+3b^2\\
&\ge3b^2-\frac{(3b+1)^2}{4}=\frac{3b^2-6b-1}{4}>0,
\end{align*}
since $b\ge4$. So the $w_v$ are the degrees of a simple graph $\Gamma$.

\emph{The cases $c\in\{5,7,9,11\}$.} Take $\ell=c$ cliques of size $2$. Every union of cliques has an even number of vertices, and $c$ is odd, so~\eqref{eq:A} holds. If $h=0$, then $m=c-1$ and each block has one position; the $c$ blocks cover $\rho_0$ twice and every other vertex once, so the degrees are $(4,2^{c-2})$, where exponents denote multiplicities. For $c\ge7$ they are realised by two cycles, of lengths $3$ and $c-3$, with exactly one common vertex. If $h=1$, then $m=c$ and each block has two positions; the $2c$ positions cover every vertex twice, so all degrees are $4$, and the square of the cycle $\rho_0\rho_1\cdots\rho_{c-1}$ realises them. In both cases $\max w_v=4<c$.

\emph{The cases $c\in\{8,10,12\}$.} Take the clique sizes in Table~\ref{tab:Bsmall}, in the order shown. For $c=8$ a union of cliques has $3i$ or $3i+1$ vertices, and $8\equiv2\pmod3$; for $c=10$ it has $3i$ or $3i+2$ vertices, and $10\equiv1\pmod3$. For $c=12$, the equation $5i+3j=12$ has no solution with $0\le i,j\le3$. So~\eqref{eq:A} holds. The resulting degrees are listed in the table, together with the right side minus the left side of~\eqref{eq:EG} at the values $k<m$ with $w_k>w_{k+1}$, in increasing order of $k$. These are non-negative, each sum is even by~\eqref{eq:wsum}, and $\max w_v\le m-1$ and $\max w_v<c$ hold in every row. By the theorem of Tripathi and Vijay the degrees are realised by a simple graph $\Gamma$.
\end{proof}

\begin{table}[ht]
\centering\small
\begin{tabular}{@{}cccccc@{}}
\toprule
$c$ & clique sizes & $w$ for $h=0$ & slack & $w$ for $h=1$ & slack\\
\midrule
$8$ & $3^5,1$ & $6^3,3^4$ & $0$ & $6^7,4$ & $4$\\
$10$ & $3^6,2$ & $6^3,5,3^5$ & $6,4$ & $6^8,5^2$ & $18$\\
$12$ & $5^3,3^3$ & $10,8^6,5^4$ & $0,4$ & $10^3,8^9$ & $3$\\
\bottomrule
\end{tabular}
\caption{Clique sizes and degrees on $R$ for $c\in\{8,10,12\}$. Exponents denote multiplicities; ``slack'' is the right side minus the left side of~\eqref{eq:EG} at the strict drops $w_k>w_{k+1}$.}\label{tab:Bsmall}
\end{table}

For $c$ odd and $h=1$, the choice of $c$ cliques of size $2$ in the proof of Lemma~\ref{lem:Bsizes} gives an $(S,M,R)$-graph in the sense of Definition~\ref{def:SMR} below; so the parity argument of Theorem~\ref{thm:Tc} is the special case of Lemma~\ref{lem:Bc} in which all cliques have size $2$.

It remains to treat $(c,h)=(5,0)$, that is, $d=10$ and $n=20$, where five cliques of size $2$ would give the degrees $(4,2^3)$ on $m=4$ vertices, which are not graphic. We use a variant with $|R|=5$.

\begin{lemma}\label{lem:B50}
Let $G_{20}$ be the graph with the vertex set $S\cup M\cup R$, where $S$ is an independent set of $5$ vertices, $M$ is the union of five disjoint pairs $P_1,\dots,P_5$, each inducing an edge, and $R=\{v_1,\dots,v_5\}$ induces the cycle $v_1v_2v_3v_4v_5$. Every vertex of $S$ is adjacent to every vertex of $M$, every vertex of $P_i$ is adjacent to every vertex of $R\setminus\{v_i\}$, and there are no other edges. Then $G_{20}$ is a connected $10$-regular graph on $20$ vertices, its complement is connected, and it has no internal partition.
\end{lemma}

\begin{proof}
A vertex of $S$ has the $10$ neighbours $M$; a vertex of $P_i$ has $5$ neighbours in $S$, its partner and $4$ neighbours in $R$; and $v_j$ has $2$ neighbours on the cycle and the $8$ vertices of the pairs $P_i$ with $i\ne j$. So $G_{20}$ is $10$-regular on $20$ vertices. It is connected, since $S$ is complete to $M$ and every vertex of $R$ has a neighbour in $M$, and its complement is connected as in the proof of Lemma~\ref{lem:Bc}, since a vertex of $S$ and a pair form a triangle.

Suppose that $G_{20}$ has an internal partition, with classes red and blue; a vertex needs at least $5$ neighbours of its own colour. By Corollary~\ref{cor:clique} each pair is monochromatic, so $M$ has an even number of red vertices. As in the proof of Lemma~\ref{lem:Bc}, a mixed $S$ would need exactly $5$ red vertices in $M$; so $S$ is monochromatic, and we may assume that it is blue. A blue vertex of $S$ needs at least $5$ blue neighbours among the $10$ vertices of $M$, so at most $5$ vertices of $M$ are red, and at most two pairs are red. A red vertex of $P_i$ has $5$ blue neighbours in $S$, so all its other $5$ neighbours must be red: its partner and the four vertices of $R\setminus\{v_i\}$. If exactly one pair $P_i$ is red, then $R\setminus\{v_i\}$ is red, and a red vertex $v_j$ with $j\ne i$ has at most $2$ red neighbours in $M$, those of $P_i$, and at most $2$ on the cycle, so at most $4$ red neighbours, a contradiction. If two pairs $P_i$ and $P_{i'}$ are red, then $(R\setminus\{v_i\})\cup(R\setminus\{v_{i'}\})=R$ is red, and $v_i$ has $2$ red neighbours in $M$, those of $P_{i'}$, and $2$ on the cycle, so only $4$, a contradiction. If no pair is red, then $M$ is blue, a red vertex of $R$ has at most $2$ red neighbours, and so $R$ is blue too; then the red class is empty, a contradiction.
\end{proof}

\begin{proof}[Proof of Theorem~\ref{thm:boundary}]
Let $d=2c$, so $c=5$ or $c\ge7$, and let $h\in\{0,1\}$. If $(c,h)=(5,0)$, the graph $G_{20}$ of Lemma~\ref{lem:B50} has order $2d$. Otherwise Lemma~\ref{lem:Bsizes} gives sizes $a$ and a graph $\Gamma$, and by Lemma~\ref{lem:Bc} the graph $B_h(a,\Gamma)$ is a connected $d$-regular graph on $2d+h$ vertices, with connected complement and without an internal partition.
\end{proof}

All these graphs contain $K_4$, as they must~\cite[Corollary~2.3]{linial-2020-asymptotically}: if some clique $Q_i$ has at least $3$ vertices, a vertex of $S$ and three vertices of $Q_i$; if all cliques have size $2$, and in $G_{20}$, the two vertices of a pair and two adjacent vertices of $R$ that are both adjacent to the pair, which exist for the graphs $\Gamma$ chosen above. The graphs of Theorem~\ref{thm:boundary} reach the least order $2d$ allowed by Conjecture~\ref{conj:BL4} for $d=10$ and every even $d\ge14$; for $d=12$ this order is reached by the graph $Z$ of Proposition~\ref{prop:Z}, with a proof by hand, and by the computed graphs of Proposition~\ref{prop:d12n24}, and the theorem does not cover $d=12$ or $d=8$.

\subsection{Every order up to \texorpdfstring{$(d+2)(d+4)/8$}{(d+2)(d+4)/8} for \texorpdfstring{$d\equiv2\pmod4$}{d = 2 mod 4}}\label{subsec:interval}

For even $d$, let $N(d)$ be the set of integers $n\ge2d$ for which there is a connected $d$-regular graph on $n$ vertices without an internal partition. Theorem~\ref{thm:boundary} gives $2d,2d+1\in N(d)$ for $d=10$ and every even $d\ge14$. In this subsection we let the third layer grow. The decisive point is that the condition $w_v<c$ of Lemma~\ref{lem:Bc} can be replaced by a weaker condition, which is also necessary (Lemma~\ref{lem:cascade}). With it, the three-layer graphs reach every order from $2d$ up to $(d+2)(d+4)/8$ when $d\equiv2\pmod4$ (Theorem~\ref{thm:interval}), and no three-layer graph has more vertices (Proposition~\ref{prop:ceiling}). Bryan~\cite[Theorem~1.1]{bryan-2026-quadratically} was the first to give counterexamples of quadratic order, and $(d+2)(d+4)/8$ is the order of his graphs for $d\equiv2\pmod4$; Theorem~\ref{thm:interval} attains every order from $2d$ up to his.

\begin{definition}\label{def:Lh}
Let $c\ge3$ and $h\ge0$ be integers, put $m=c-1+h$, and let $a=(a_1,\dots,a_\ell)$ be positive integers with sum $2c$ that satisfy~\eqref{eq:A}. Let $R$ be a set of $m$ vertices, and let $O_1,\dots,O_\ell\subseteq R$ be sets with $|O_i|=a_i-1+h$; this is possible since $a_i-1+h\le c-2+h<m$. Define $w_v=\sum_{i:\,v\in O_i}a_i$ for $v\in R$, and let $\Gamma$ be a graph on $R$ in which every $v$ has degree $w_v$. The graph $L_h(a,O,\Gamma)$ is defined as $B_h(a,\Gamma)$ in Definition~\ref{def:Bc}, with these sets $O_i$: the set $S$ of $c+1$ vertices is independent and complete to $M=Q_1\cup\dots\cup Q_\ell$, each $Q_i$ is a clique of $a_i$ vertices, $R$ induces $\Gamma$, every vertex of $Q_i$ is adjacent to every vertex of $R\setminus O_i$, and there are no other edges.
\end{definition}

So $B_h(a,\Gamma)$ is the case $h\le1$ with consecutive blocks $O_i$, and an $(S,M,R)$-graph with parameter $c$ (Definition~\ref{def:SMR}) is the case $h=1$, $a=(2,\dots,2)$, $O_i=R\setminus W_i$. We call the graphs $L_h(a,O,\Gamma)$ \emph{three-layer graphs}.

\begin{lemma}\label{lem:Lbasic}
Let $G=L_h(a,O,\Gamma)$. Then $G$ is $2c$-regular on $4c+h$ vertices, and its complement is connected. If every component of $\Gamma$ has a vertex $v$ with $w_v<2c$, then $G$ is connected.
\end{lemma}

\begin{proof}
A vertex of $S$ has the $2c$ neighbours $M$. A vertex of $Q_i$ has $c+1$ neighbours in $S$, $a_i-1$ in $Q_i$ and $m-(a_i-1+h)=c-a_i$ in $R$. A vertex $v\in R$ has $w_v$ neighbours in $R$ and is adjacent to the cliques $Q_i$ with $v\notin O_i$, which have $2c-w_v$ vertices in total. So $G$ is $2c$-regular, on $(c+1)+2c+(c-1+h)=4c+h$ vertices. The set $S\cup M$ induces a connected graph; a vertex $v$ of $R$ with $w_v<2c$ has a neighbour in $M$, and under the hypothesis every vertex of $R$ is joined by a path in $\Gamma$ to such a vertex. If $h\ge1$, the complement is connected because $n>2d$, as in the proof of Theorem~\ref{thm:Gqru}; if $h=0$, the argument in the proof of Lemma~\ref{lem:Bc} applies verbatim, since it uses only the regularity, the order $2d$ and a triangle formed by a vertex of $S$ and an edge of some $Q_i$.
\end{proof}

A graph is \emph{$k$-degenerate} if each of its non-empty subgraphs has a vertex of degree at most $k$; equivalently, it has no non-empty induced subgraph of minimum degree at least $k+1$.

\begin{lemma}[cascade]\label{lem:cascade}
Let $G=L_h(a,O,\Gamma)$. Then $G$ has an internal partition if and only if $\Gamma$ has a non-empty induced subgraph of minimum degree at least $c$. Equivalently, $G$ has no internal partition if and only if $\Gamma$ is $(c-1)$-degenerate.
\end{lemma}

\begin{proof}
Suppose that $G$ has an internal partition, with classes red and blue. As in the proof of Lemma~\ref{lem:Bc}, every clique $Q_i$ is monochromatic, so by~\eqref{eq:A} the set $S$ is monochromatic, say blue, and then $M$ is blue. Let $X$ be the set of red vertices; then $X\subseteq R$ and $X\ne\emptyset$. A red vertex has all its red neighbours in $X$, so it has at least $c$ neighbours in $X$, and $\Gamma[X]$ has minimum degree at least $c$.

Conversely, let $X\subseteq R$ be non-empty with $\Gamma[X]$ of minimum degree at least $c$. As long as some $v\in R\setminus X$ has more than $c$ neighbours in $X$, add $v$ to $X$; this keeps the minimum degree of $\Gamma[X]$ at least $c$. Colour the final set $X$ red and all other vertices blue. Every red vertex has at least $c$ red neighbours. A vertex of $S$ has all its neighbours in $M$, which is blue. A vertex of $M$ has $c+1$ blue neighbours in $S$. A blue vertex of $R$ has at most $c$ red neighbours, all in $X$, so at least $c$ blue ones. Both classes are non-empty, since $X\ne\emptyset$ and $S$ is blue. So the partition is internal.
\end{proof}

\begin{remark}[a strengthening of the condition $w_v<c$]\label{rem:cascade}
A graph of maximum degree less than $c$ is $(c-1)$-degenerate. So the hypothesis $w_v<c$ of Lemma~\ref{lem:Bc}, and the bound $4<c$ in Step~4 of the proof of Theorem~\ref{thm:Tc}, are special cases of the condition of Lemma~\ref{lem:cascade}, and Theorem~\ref{thm:boundary} also follows from Lemmas~\ref{lem:Bsizes}, \ref{lem:B50}, \ref{lem:Lbasic} and~\ref{lem:cascade}. The cascade lemma says more: once the clique sizes satisfy~\eqref{eq:A}, the colour of $S$ propagates to $M$, and the only freedom left is a non-empty red set $X\subseteq R$. In $\Gamma$, each vertex of $X$ must have at least $c$ neighbours in $X$, and each vertex of $R\setminus X$ at most $c$. The first condition leads to the following order bound.
\end{remark}

\begin{proposition}[the ceiling]\label{prop:ceiling}
Let $a$ satisfy~\eqref{eq:A} and put $\sigma(a)=\sum_ia_i(a_i-1)$, twice the number of edges of $G[M]$. If $L_h(a,O,\Gamma)$ has no internal partition, then
\[
h\le\frac{(c-1)(c-2)}{2}-\frac{\sigma(a)}{2},\qquad\text{that is,}\qquad n=4c+h\le\binom{c+2}{2}+c-\frac{\sigma(a)}{2}.
\]
Moreover $\sigma(a)\ge2c$ for every $a$ that satisfies~\eqref{eq:A}. Hence no three-layer graph without an internal partition has more than $\binom{c+2}{2}=(d+2)(d+4)/8$ vertices.
\end{proposition}

\begin{proof}
Removing repeatedly a vertex of least degree from a $(c-1)$-degenerate graph on $m\ge c-1$ vertices removes at most $\min(c-1,j)$ edges with the vertex removed when $j$ vertices remain after it, so the graph has at most $(c-1)(m-c+1)+\binom{c-1}{2}=(c-1)m-\binom{c}{2}$ edges. By Lemma~\ref{lem:cascade}, $\Gamma$ is $(c-1)$-degenerate, and by~\eqref{eq:wsum}, which holds for any sets $O_i$ of the given sizes, $e(\Gamma)=\sigma(a)/2+ch$. So $\sigma(a)/2+ch\le(c-1)(c-1+h)-\binom c2$, which is the first inequality; the second follows from $4c+(c-1)(c-2)/2=\binom{c+2}{2}+c$.

For the bound on $\sigma(a)$, sort the sizes as $b_1\le\dots\le b_\ell$ and put $B_j=b_1+\dots+b_j$. If $b_j\le B_{j-1}+1$ for every $j$, then by induction the subset sums of $b_1,\dots,b_j$ cover $[0,B_j]$, so some subset sums to $c$, contrary to~\eqref{eq:A}. So there is a first $j_0$ with $x:=b_{j_0}\ge B_{j_0-1}+2$; then $2\le x\le c-1$, and
\[
\sum_ib_i^2\ge x\sum_{i\ge j_0}b_i=x(2c-B_{j_0-1})\ge x(2c-x+2).
\]
The right side is concave in $x$, equals $4c$ at $x=2$ and $(c-1)(c+3)\ge4c$ at $x=c-1$, so it is at least $4c$ on $[2,c-1]$. Hence $\sigma(a)=\sum_ib_i^2-2c\ge2c$.
\end{proof}

\begin{remark}[the ceiling and Bryan's orders]\label{rem:ceiling}
For odd $c$, the sizes $a=(2,\dots,2)$ ($c$ cliques of size $2$) satisfy~\eqref{eq:A} and have $\sigma(a)=2c$, so the bound of Proposition~\ref{prop:ceiling} is $\binom{c+2}{2}$, which is the order of Bryan's graphs for odd $k=c$~\cite[Theorem~1.1]{bryan-2026-quadratically}. Theorem~\ref{thm:interval} below shows that this bound is attained, and that every order between $2d$ and it is attained too; so the interval meets Bryan's construction exactly. For even $c$ with $3\nmid c$, the sizes $(3,\dots,3,\rho)$ with $\rho\in\{1,2\}$ and $\rho\equiv2c\pmod3$ satisfy~\eqref{eq:A}, since their subset sums are $\equiv0$ or $\rho\pmod3$ while $c\equiv-\rho\pmod3$; they have $\sigma(a)=4c-2$, so the bound becomes $\binom{c+1}{2}+2=d(d+2)/8+2$, the order of Bryan's graphs for even $k=c$. An exhaustive minimisation of $\sigma$ over all partitions of $2c$ satisfying~\eqref{eq:A}, for $c\le22$, finds the minimum $2c$ for odd $c$ and $4c-2$ for even $c$ with $3\nmid c$ (computed); so for these $c$ the ceiling of the scheme is exactly Bryan's order. For $6\mid c$ the minimum is larger: an exhaustive search gives $30$, $78$, $102$, $174$ and $174$ for $c=6$, $12$, $18$, $24$ and $30$, so that the scheme reaches at most $n\le19$, $64$, $157$, $262$ and $439$, respectively (computed). For $c=6$ this is less than $2d$, so the scheme gives nothing for $d=12$; for $c\ge12$ it is less than $\binom{c+1}{2}+2$, which is $80$, $173$, $302$ and $467$.
\end{remark}

\begin{theorem}\label{thm:interval}
Let $d\equiv2\pmod4$ with $d\ge10$. For every $n$ with $2d\le n\le(d+2)(d+4)/8$ there is a connected $d$-regular graph on $n$ vertices, with connected complement and without an internal partition. For $d\in\{14,18\}$ and $n\ge2d+2$ the graphs were found and checked by computer (Remark~\ref{rem:intervalsmall}); all other cases are proved by hand.
\end{theorem}

Throughout the proof, $c=d/2$, which is odd and at least $5$, and
\[
k=c-1,\quad h=n-4c,\quad m=k+h,\quad h_{\max}=\tfrac{(c-1)(c-2)}{2}-c=\tfrac{k^2-3k-2}{2},
\]
so that $n=4c+h$ and the range of the theorem is $0\le h\le h_{\max}$, since $4c+h_{\max}=\binom{c+2}{2}$. We take $a=(2,\dots,2)$, $c$ cliques of size $2$, which satisfies~\eqref{eq:A} because $c$ is odd. Then $|O_i|=h+1$ for every $i$, and $w_v=2t_v$, where $t_v$ is the number of sets $O_i$ that contain $v$. By Lemmas~\ref{lem:Lbasic} and~\ref{lem:cascade} it suffices to find a graph $\Gamma$ on $m$ vertices such that
\begin{itemize}
\item[(H1)] every degree of $\Gamma$ is even and at most $2c$;
\item[(H2)] $\Gamma$ is $k$-degenerate;
\item[(H3)] $e(\Gamma)=c(h+1)$;
\end{itemize}
and sets $O_1,\dots,O_c$ of size $h+1$ such that each vertex $v$ lies in exactly $t_v=\deg_\Gamma(v)/2$ of them. Indeed, then $L_h(a,O,\Gamma)$ is $d$-regular on $n$ vertices with connected complement; it has no internal partition by Lemma~\ref{lem:cascade}; and it is connected by Lemma~\ref{lem:Lbasic}, because every component of the $k$-degenerate graph $\Gamma$ has a vertex of degree at most $k<2c$. By Proposition~\ref{prop:ceiling}, (H2) and~(H3) force $h\le h_{\max}$, so the theorem is the largest range that this choice of $a$ allows. The sets $O_i$ come from the following lemma with $Q=c$ and $N=h+1$, since $\sum_vt_v=e(\Gamma)=c(h+1)$ by~(H3) and $t_v\le c$ by~(H1).

\begin{lemma}[filling]\label{lem:fill}
Let $Q,N\ge1$, and let $t_v$, $v\in R$, be integers with $0\le t_v\le Q$ and $\sum_vt_v=QN$. Write a list of length $QN$ in which each $v$ occurs $t_v$ times in consecutive positions, and let $O_i$, $1\le i\le Q$, be the set of entries at the positions $\equiv i\pmod Q$. Then each $O_i$ has exactly $N$ elements, and each $v$ lies in exactly $t_v$ of the sets $O_i$.
\end{lemma}

\begin{proof}
Each residue class modulo $Q$ has $N$ positions. The $t_v\le Q$ consecutive positions of $v$ have distinct residues, so the entries of each $O_i$ are distinct, and $v$ lies in exactly $t_v$ sets.
\end{proof}

The graphs $\Gamma$ are built from the following pieces.

\begin{definition}\label{def:slot}
Let $k'\ge2$ be even, $s\ge0$, $w_1,\dots,w_s\in[0,k']$ and $r'\in[0,k'/2]$ with $3r'\le k'+1+2s$. The \emph{slot graph} $\Lambda(k';w_1,\dots,w_s;r')$ has its vertices in a linear order:
\begin{itemize}
\item first $u_0,\dots,u_{k'}$, which form a clique $K_{k'+1}$;
\item then, for $j=1,\dots,s$, a pair $x_j,x'_j$; both are adjacent to the $w_j$ vertices that immediately precede $x_j$, and $x_jx'_j$ is an edge if and only if $w_j$ is odd;
\item finally, if $r'\ge1$, a triple $z_1,z_2,z_3$: if $A$, $B$ and $C$ are the consecutive blocks of $r'$ vertices that form the last $3r'$ vertices before $z_1$, then $z_1$ is adjacent to $A\cup B$, $z_2$ to $B\cup C$ and $z_3$ to $C\cup A$.
\end{itemize}
The set of $w_j$ vertices preceding the pair $j$ is its \emph{window}. Put $f(w)=2w+[w\text{ odd}]$.
\end{definition}

\begin{lemma}\label{lem:slot}
The slot graph $\Lambda=\Lambda(k';w_1,\dots,w_s;r')$ has $k'+1+2s+3[r'\ge1]$ vertices and $\binom{k'+1}{2}+\sum_jf(w_j)+6r'$ edges. It is $k'$-degenerate, all its degrees are even, and its maximum degree is at most $2k'+2[r'\ge1]$.
\end{lemma}

\begin{proof}
The counts are clear. Each vertex has at most $k'$ neighbours that precede it: $u_i$ has $i\le k'$; $x_j$ has $w_j$ and $x'_j$ has $w_j+[w_j\text{ odd}]\le k'$, as $k'$ is even; and $z_i$ has $2r'\le k'$. So the last vertex, in this order, of any non-empty subgraph has degree at most $k'$ in it, and $\Lambda$ is $k'$-degenerate.

Every pair whose window contains a vertex $y$ adds $2$ to the degree of $y$, and the triple adds $2$ to each vertex of $A\cup B\cup C$, which lies in exactly two of the sets $A\cup B$, $B\cup C$, $C\cup A$. Apart from these contributions, $u_i$ has degree $k'$, $x_j$ and $x'_j$ have degree $w_j+[w_j\text{ odd}]$, and $z_i$ has degree $2r'$; all are even. A window of the pair starting at position $p$ contains the position $q$ only if $q<p\le q+k'$; the pairs start at every second position, so at most $k'/2$ windows contain a given vertex, which adds at most $k'$ to its degree. The degree of a vertex is therefore at most $k'+k'$, plus $2$ from the triple.
\end{proof}

\begin{lemma}[window sums]\label{lem:pairsum}
Let $k'\ge2$ be even and $s\ge3$. Every integer $N\in[0,2k's]\setminus\{1,2,5\}$ is of the form $\sum_{j=1}^sf(w_j)$ with $w_j\in[0,k']$.
\end{lemma}

\begin{proof}
If $o$ of the $w_j$ are odd, then $\sum_jf(w_j)=2T+o$ with $T=\sum_jw_j\equiv o\pmod2$, so $\sum_jf(w_j)\equiv3o\pmod4$. Given $N$, let $o\in\{0,1,2,3\}$ be such that $3o\equiv N\pmod4$, and $T=(N-o)/2$, so that $T\equiv o\pmod 2$. With $o\le s$ odd values in $[1,k'-1]$ and $s-o$ even values in $[0,k']$, the sums $\sum_jw_j$ take every value $\equiv o\pmod2$ in $[o,sk'-o]$. The condition $o\le T\le sk'-o$ reads $3o\le N\le2sk'-o$. The upper bound holds since $N\le2sk'$, $N\equiv-o\pmod4$ and $4\mid 2sk'$. The lower bound fails only for $N\in\{1,2,5\}$.
\end{proof}

For $\mu$ and $k'$ put $U(k',\mu)=k'\mu-\binom{k'+1}{2}$; this is the largest number of edges of a $k'$-degenerate graph on $\mu$ vertices, and also the number of edges of $\Lambda(k';k',\dots,k';0)$ on $\mu$ vertices.

\begin{lemma}[odd order]\label{lem:oddorder}
Let $\mu\ge9$ be odd and $E\ge9$, and let $k^*$ be the largest even integer with $k^*\le\min(k,\mu-7)$. If $E\le U(k^*,\mu)$, then there is a slot graph $\Lambda(k';w_1,\dots,w_s;0)$ on $\mu$ vertices with $E$ edges and $2\le k'\le k^*$.
\end{lemma}

\begin{proof}
Note that $k^*\ge2$. Let $k'$ be the largest even integer with $k'\le k^*$ and $\binom{k'+1}{2}+6\le E$; it exists since $\binom32+6=9\le E$. Put $s=(\mu-k'-1)/2$, so $s\ge3$, and $N=E-\binom{k'+1}{2}\ge6$. Since $\binom{k'+1}{2}+2k's=U(k',\mu)$, we need $E\le U(k',\mu)$. If $k'=k^*$ this is the hypothesis. If $k'<k^*$, then $\mu\ge k'+9$, and by the choice of $k'$, $E<\binom{k'+3}{2}+6$; now $\binom{k'+3}{2}+6\le U(k',\mu)+1$ is equivalent to $\mu\ge k'+3+8/k'$, which holds. So $N\in[6,2k's]$, and Lemma~\ref{lem:pairsum} gives the $w_j$.
\end{proof}

\begin{proof}[Proof of Theorem~\ref{thm:interval} for $d\ge22$]
Here $c\ge11$ and $k\ge10$. Put $E=c(h+1)=(k+1)(h+1)$, so $E\ge11$. We find $\Gamma$ satisfying (H1)--(H3). A slot graph with $k'\le k$ and no triple is $k$-degenerate, has even degrees and maximum degree at most $2k<2c$ by Lemma~\ref{lem:slot}, so it satisfies (H1) and (H2), and it remains to get $m$ vertices and $E$ edges. A direct computation gives
\[
U(k,m)-E=h_{\max}-h.
\]

\emph{$h$ odd.} Then $m$ is odd and $m\ge k+1\ge11$; we apply Lemma~\ref{lem:oddorder} with $\mu=m$. If $h\ge7$, then $k^*=k$ and the condition $E\le U(k,m)$ is $h\le h_{\max}$. If $h\in\{1,3,5\}$, then $k^*=m-7$ and $U(m-7,m)=(m-7)(m+6)/2$; the condition $(k+1)(h+1)\le(m-7)(m+6)/2$ reads $k^2-3k-46\ge0$, $k^2-3k-44\ge0$ and $k^2-3k-34\ge0$ for $h=1,3,5$, which hold for $k\ge10$.

\emph{$h$ even and $h\le h_{\max}-k$.} Then $m$ is even, and we take $\Gamma$ to be a slot graph on $m-1$ vertices from Lemma~\ref{lem:oddorder} with $\mu=m-1\ge9$, together with an isolated vertex. If $h\ge8$, then $k^*=k$, and since $U(k,m-1)=U(k,m)-k$ the condition is $h\le h_{\max}-k$. If $h\in\{0,2,4,6\}$, then $k^*=m-8$ and $U(m-8,m-1)=(m-8)(m+5)/2$; the condition reads $k^2-5k-42\ge0$, $k^2-5k-48\ge0$, $k^2-5k-46\ge0$ and $k^2-5k-36\ge0$, which hold for $k\ge10$; and $h\le6<h_{\max}-k$.

\emph{$h$ even and $h>h_{\max}-k$.} Since $k^2-5k$ is even, $h\ge(k^2-5k)/2$. We take $\Gamma=\Lambda(k;w_1,\dots,w_s;r')$ with a triple, where $s=(h-4)/2$, so that $\Gamma$ has $k+1+2s+3=m$ vertices. By Lemma~\ref{lem:slot} it is $k$-degenerate with even degrees at most $2k+2=2c$, so (H1) and~(H2) hold, and we need $\sum_jf(w_j)+6r'=N$, where $N=E-\binom{k+1}{2}$. The largest possible value of the left side is $2ks+3k$, and $N\le2ks+3k$ is equivalent to $h\le h_{\max}$. Put $r'=\max(1,\lceil(N-2ks)/6\rceil)$; then $r'\le k/2$ and $N-6r'\le2ks$. If $r'>1$, then $N-6r'>2ks-6\ge6$. If $r'=1$, then $N-6\ge6$, because $N\ge k(h-2)+1\ge12$ by $h\ge(k^2-5k)/2$. Moreover $s\ge3$ and $3r'\le3k/2\le k+1+2s$, since $h\ge(k^2-5k)/2\ge3k/2+4$. So Lemma~\ref{lem:pairsum} applied to $N-6r'$ gives the $w_j$.

In each case $\Gamma$ satisfies (H1)--(H3), and the theorem follows as explained before Lemma~\ref{lem:fill}.
\end{proof}

\begin{remark}[the degrees $10$, $14$ and $18$; computed]\label{rem:intervalsmall}
For $d=10$ the range is $\{20,21\}$, which is covered by Theorem~\ref{thm:boundary}; the order $20$ is the graph $G_{20}$ of Lemma~\ref{lem:B50}, a variant with $|R|=5$. For $d=14$ and $d=18$ the orders $2d$ and $2d+1$ are covered by Theorem~\ref{thm:boundary}, and the remaining ones, $30\le n\le36$ for $d=14$ ($2\le h\le8$) and $38\le n\le55$ for $d=18$ ($2\le h\le19$), rest on explicit graphs $\Gamma$ satisfying (H1)--(H3). For $c=7$ with $h\le6$ and $c=9$ with $h\le4$ they were found by a local search; for $c=7$ with $h\in\{7,8\}$ and $c=9$ with $5\le h\le19$ they are the slot graphs of the proof above, built by a program that follows it. For each of them a program builds $L_h(a,O,\Gamma)$ with the sets $O_i$ of Lemma~\ref{lem:fill} and checks that it is $d$-regular, that it and its complement are connected, and that $\Gamma$ is $(c-1)$-degenerate, so that Lemma~\ref{lem:cascade} applies. Independently, an exhaustive branching search over single vertices finds no internal partition for $c=7$ and every $h\le8$, and for $c=9$ and every $h\le6$. The graphs and programs are in the supplementary directory \texttt{experiments/order-interval} (the graphs $\Gamma$ in \texttt{smallH}, the construction in \texttt{slots.py}); see Appendix~\ref{app:comp}.
\end{remark}

\subsection{Every order up to Bryan's order for \texorpdfstring{$d\equiv4,8\pmod{12}$}{d = 4, 8 mod 12}}\label{subsec:intervaleven}

For even $c$ the sizes $(2,\dots,2)$ violate~\eqref{eq:A}. Throughout this subsection $c\ge10$ is even with $3\nmid c$, that is, $d=2c\equiv4$ or $8\pmod{12}$, and
\[
\rho\in\{1,2\},\quad \rho\equiv2c\pmod3,\qquad q=\frac{2c-\rho}{3},
\]
and $a=(3,\dots,3,\rho)$ consists of $q$ entries $3$ and one entry $\rho$.
So $\rho=1$ if $c\equiv2\pmod6$ and $\rho=2$ if $c\equiv4\pmod6$. By Remark~\ref{rem:ceiling}, $a$ satisfies~\eqref{eq:A} and $\sigma(a)=4c-2$, and by Proposition~\ref{prop:ceiling} no three-layer graph $L_h(a,O,\Gamma)$ without an internal partition has more than $\binom{c+1}{2}+2=\beta(d)$ vertices. We show that every order from $2d$ up to this bound is attained.

\begin{theorem}\label{thm:intervaleven}
Let $c\ge10$ be even with $3\nmid c$, and $d=2c$. For every $n$ with $2d\le n\le\binom{c+1}{2}+2=d(d+2)/8+2$ there is a connected $d$-regular graph on $n$ vertices, with connected complement and without an internal partition. For $c\le52$ and for $c\in\{58,64,70\}$ the graphs were constructed and checked by computer (Remark~\ref{rem:evenc}); all other cases are proved by hand.
\end{theorem}

Put $k=c-1$, $h=n-4c$ and $m=k+h$, and
\[
h_{\max}=\binom{c+1}{2}+2-4c=\frac{k^2-5k-2}{2},
\]
so that the range of the theorem is $0\le h\le h_{\max}$. For $a$ as above the sets $O_i$ of the cliques of size $3$ have $h+2$ elements and that of the clique of size $\rho$ has $h+\rho-1$; a vertex $v\in R$ has $w_v=3t_v+\rho u_v$, where $t_v$ is the number of cliques of size $3$ whose set contains $v$ and $u_v\in\{0,1\}$ records whether the last set contains $v$. So the degrees of $\Gamma$ are prescribed modulo $3$. Conversely, a graph with the right residues can be realised.

\begin{lemma}[reduction]\label{lem:redeven}
Let $h\ge0$, and let $H$ be a graph on $m=c-1+h$ vertices such that
\begin{itemize}
\item[(R1)] $H$ is $(c-1)$-degenerate;
\item[(R2)] every degree of $H$ is at most $2c$;
\item[(R3)] every degree of $H$ is $\equiv0$ or $\equiv\rho\pmod3$, and exactly $c-\rho$ degrees are $\equiv0\pmod3$;
\item[(R4)] $e(H)=c(h+2)-1$.
\end{itemize}
Then there are sets $O_i$ such that $L_h(a,O,H)$ is a connected $2c$-regular graph on $4c+h$ vertices, with connected complement and without an internal partition.
\end{lemma}

\begin{proof}
Let $U$ be the set of vertices whose degree is $\equiv\rho\pmod3$; by~(R3), $|U|=m-(c-\rho)=h+\rho-1$. For $v\in V(H)$ put $u_v=[v\in U]$ and $t_v=(\deg_Hv-\rho u_v)/3$, an integer by~(R3). Since $\deg_Hv-\rho u_v$ is a multiple of $3$ and at most $2c=3q+\rho$, we have $0\le t_v\le q$. By~(R4) and $2c=3q+\rho$,
\begin{align*}
3\sum_vt_v&=2e(H)-\rho(h+\rho-1)=(3q+\rho)(h+2)-2-\rho h-\rho^2+\rho\\
&=3q(h+2)+(3\rho-2-\rho^2),
\end{align*}
and $3\rho-2-\rho^2=0$ for $\rho\in\{1,2\}$; so $\sum_vt_v=q(h+2)$. Lemma~\ref{lem:fill} with $Q=q$ and $N=h+2$ gives sets $O_1,\dots,O_q$ of size $h+2$ such that each $v$ lies in exactly $t_v$ of them; put $O_{q+1}=U$. These are sets of the sizes required in Definition~\ref{def:Lh}, and every $v$ has $\sum_{i:\,v\in O_i}a_i=3t_v+\rho u_v=\deg_Hv$, so $H$ can play the role of $\Gamma$. By Lemma~\ref{lem:Lbasic}, $L_h(a,O,H)$ is $2c$-regular on $4c+h$ vertices with connected complement, and it is connected, because by~(R1) every component of $H$ has a vertex of degree at most $c-1<2c$. By~(R1) and Lemma~\ref{lem:cascade} it has no internal partition.
\end{proof}

By Proposition~\ref{prop:ceiling}, (R1) and~(R4) force $h\le h_{\max}$. The graphs $H$ come from the following proposition, which is proved in Appendix~\ref{app:even}. For small $h$ they are built from blocks of three twins, and for large $h$ from the $k$-th power of a path, modified near its ends and with a few edges moved by one or two positions; the unmodified path power fails~(R3). Indeed, for $h\ge2$ the second vertex from either end has degree $k+1=c$, and $c\equiv-\rho\pmod3$ is neither $0$ nor $\rho$ modulo~$3$.

\begin{proposition}\label{prop:Hexists}
Let $c\ge56$ with $c\equiv2\pmod6$, or $c\ge76$ with $c\equiv4\pmod6$. Then for every $h$ with $0\le h\le h_{\max}$ there is a graph $H$ on $c-1+h$ vertices satisfying~\textup{(R1)}--\textup{(R4)}.
\end{proposition}

\begin{remark}[the remaining $c$; computed]\label{rem:evenc}
For every even $c$ with $3\nmid c$ and $10\le c\le52$, and for $c\in\{58,64,70\}$, a program constructs, for every $h$ with $0\le h\le h_{\max}$, a graph $H$ satisfying~(R1)--(R4). For most $h$ it runs the two constructions of Appendix~\ref{app:even}, or for $c\le44$ earlier variants of them, outside the range where the inequalities of the hand proof hold; for $c=10$ and $c=14$, for some $h$ with $c=16$ and for $c=22$ with $h\in\{32,35,37,38\}$, the graph comes from a random search over ordered $(c-1)$-degenerate graphs. A separate program, which shares no code with the constructions, checks~(R1)--(R4) for each $H$, degeneracy by repeatedly deleting a vertex of least degree. For $c\in\{10,14,16,22\}$ the full graphs $L_h(a,O,H)$ of the searched cases were also rebuilt and checked for regularity, condition~\eqref{eq:A}, degeneracy and the connectivity of the graph and its complement. The degrees with $c\le70$ that this covers are $d\le104$ and $d\in\{116,128,140\}$. Lemma~\ref{lem:redeven} turns each $H$ into the required graph. The programs and logs are in the supplementary directory \texttt{experiments/order-interval-even} (Appendix~\ref{app:comp}).

For $c=8$ ($d=16$) the scheme gives the orders $32$, $33$, $35$, $36$ and $38$, the last being Bryan's order $\binom92+2$, but it cannot give $34$ or $37$. Indeed, an enumeration of all sizes satisfying~\eqref{eq:A}, using that $w_v\le m-1$ is a subset sum of $a$ and $\sum_vw_v=\sigma(a)+2ch$, together with Proposition~\ref{prop:ceiling}, leaves only $a=(3^5,1)$ for $h\in\{2,5\}$ (computed). For this $a$, let $t_v$ be the number of cliques of size $3$ whose set $O_i$ contains $v$; then $\sum_vt_v=5(h+2)$ and $3t_v\le w_v\le m-1$. For $h=2$ this gives $t_v\le2$ on $9$ vertices, so $\sum_vt_v\le18<20$. For $h=5$ it gives $t_v\le3$ on $12$ vertices with $\sum_vt_v=35$, so eleven vertices have $w_v\ge9$ and one has $w_v\ge6$; deleting the latter leaves a subgraph of minimum degree at least $8$, so $\Gamma$ is not $7$-degenerate and, by Lemma~\ref{lem:cascade}, the graph has an internal partition. Both orders are realised by the path construction in Theorem~\ref{thm:allorders}.
\end{remark}

\begin{proof}[Proof of Theorem~\ref{thm:intervaleven}]
Let $2d\le n\le\binom{c+1}{2}+2$, so $0\le h\le h_{\max}$. For the values of $c$ of Proposition~\ref{prop:Hexists} it gives a graph $H$ satisfying~(R1)--(R4), and for the other values of $c$ such a graph was found by computer (Remark~\ref{rem:evenc}). Lemma~\ref{lem:redeven} turns $H$ into the required graph. Since $c\equiv2\pmod6$ with $c\ge56$ or $c\equiv4\pmod6$ with $c\ge76$ covers every even $c\ge71$ with $3\nmid c$ and also $c\in\{56,62,68\}$, the computed cases are exactly those listed.
\end{proof}

\subsection{A uniform interval by matching insertion}\label{subsec:fullinterval}
\begin{theorem}\label{thm:allorders}
If $c\ge7$, every integer $n$ between $4c$ and $\beta(2c)$ is the order of a connected $2c$-regular graph with connected complement and no internal partition.
\end{theorem}

We adapt the paired layers and path endpoints of Bryan~\cite[Sections~3--4]{bryan-2026-quadratically}. The graph on the first $c+1$ vertices may now be a path. This changes the restrictions on the sizes of the middle cliques in Definition~\ref{def:Bc}. In particular the ceiling for that definition alone does not apply to the new construction. We use the same degeneracy argument as in Lemma~\ref{lem:cascade}, followed by an insertion that adjusts the order one vertex at a time.

\subsubsection{Reducing the problem to an ordered graph}
Let $k=c-1$. Set $\eps=0$ for odd $c$ and $\eps=1$ for even $c$, and $q=c-\eps$, which is odd. Take an independent set $S$ of size $c+1$ if $\eps=0$, or a path on $c+1$ vertices if $\eps=1$. Take $q$ disjoint edges, called pairs, with no edges between pairs. Join every endpoint of every pair to all of $S$. The remaining $m$ vertices induce a graph $R$. In the path case add one edge from each end of $S$ to $R$. Call these the two \emph{end edges}. For $v\in R$ write $D_v$ for its degree in $R$ plus the number of incident end edges.
\begin{lemma}\label{force}
Suppose $m>c-2$, every vertex of $R$ has at most $k$ earlier neighbours in some ordering of $R$, and
\[
 D_v\in\{2\eps,2\eps+2,\ldots,2k\},\qquad
 |E(R)|+\eps=cm-q(c-2).
\]
Then the graph can be completed using only pair-to-$R$ edges to give the required witness of order $c+1+2q+m$.
\end{lemma}
\begin{proof}
Put $b_v=c-D_v/2$. Then $1\le b_v\le q$ and $\sum b_v=q(c-2)$. In the repeated list $1,\ldots,q,1,\ldots,q,\ldots$, allocate successive segments of lengths $b_v$ to the vertices $v$. Each segment has distinct labels. Join $v$ to both ends of each pair it receives. Every pair occurs $c-2$ times. The three degrees are $2q+2\eps$, $1+(c+1)+(c-2)$ and $D_v+2b_v$, all equal to $2c$. Every residual vertex meets a pair. In the complement each pair endpoint meets $R$, and $S$ and $R$ induce a connected subgraph there since at most two edges of the complete join are missing, with both sides of size at least three.

In any stable colouring (at least $c$ neighbours of one's own colour), adjacent twins agree. Otherwise their $2c-1$ common external neighbours would include at least $c$ of each colour. Take a majority of pairs red. A blue vertex of $S$ would see at most $q-1$ blue pair endpoints. For odd $c$ this is impossible. For even $c$ it needs both remaining neighbours blue, propagating blue along the entire path. This leaves a red pair endpoint at most $1+(c-2)$ red neighbours. Thus $S$ is red, and every pair endpoint sees $c+1$ red neighbours, forcing all pairs red. A last blue vertex of $R$ would have at most $k$ blue neighbours.
\end{proof}

The order bound in this particular scheme is sharp. If $R$ had a nonempty induced subgraph of minimum degree at least $c$, take an inclusion-maximal such set blue and everything else red. No residual vertex outside it has $c$ blue neighbours, and $S$ and the pairs are supported. Thus a counterexample must admit the ordering of Lemma~\ref{force}, by successive deletion and reversal. Counting earlier neighbours gives $|E(R)|\le km-\binom c2$ for $m\ge k$. Regularity forces the edge equation of the lemma, so $m\le q(c-2)-\binom c2+\eps$. Substitution gives $n\le\beta(2c)$.

\subsubsection{Interpolation}
For $4c\le n\le\beta(2c)$ write
\[
 m=c+x,\qquad
 \begin{array}{c|c|c|c}
 &n&\text{range of }x& E\\ \hline
 c\text{ odd}&4c+1+x&-1\le x\le c(c-5)/2&2c+x\\
 c\text{ even}&4c-1+x&1\le x\le (c-1)(c-6)/2&3k+x
 \end{array}
\]
When $x=-1$ take two cycles of lengths $3$ and $c-3$ sharing precisely one vertex. This uses $c-1$ vertices and $c$ edges and satisfies the lemma. Otherwise begin $R$ with a set $A$ of $c$ vertices inducing a graph $H$ with $E$ edges. Each further vertex will have exactly $k$ earlier neighbours. Hence $|E(R)|=E+kx$, precisely the required budget. In the even case put one end edge at $a\in A$ and one at the last vertex outside $A$.

\begin{lemma}[Inserting vertices]\label{insert}
Suppose $T$ is a set of $k$ vertices after $A$. If the edges between $A$ and $T$ contain $r$ edge-disjoint matchings each saturating $T$, one can insert $r$ vertices immediately after $A$, preserving all old degrees and earlier-neighbour counts. Each inserted vertex has degree $2k$ and $k$ earlier neighbours.
\end{lemma}
\begin{proof}
For each matching delete its $k$ edges and join one new vertex to all $2k$ distinct endpoints. The new vertices are independent. For a useful sufficient condition, suppose the selected edges have degree $d'$ on $T$ and at most $d'$ on $A$. Add one dummy vertex to $T$ with as many edges to each vertex of $A$ as its deficit from $d'$, allowing multiplicities. This gives a regular bipartite multigraph. Every set on one side has at least as many neighbours as vertices by counting incident edges. Hall's theorem and iteration split the edges into $d'$ perfect matchings. Discarding the dummy gives the claim for $r\le d'$.
\end{proof}

\subsubsection{Long tails} Suppose $x\ge k$.
Write $x=Lk+r$, $L\ge1$, $0\le r<k$. Choose any $H$ with $E$ edges containing a spanning cycle, possible since $c\le E\le\binom c2$. Lay down $L$ consecutive blocks of $k$ vertices after $A$. Write $T$ for the first. We insert $r$ vertices by Lemma~\ref{insert} after designing the edges.

For odd $c$ all blocks are independent, with complete joins between consecutive blocks. For even $c$ the last block is a path in its given order and the other blocks are independent. If $L\ge2$, join consecutive blocks completely, except that in the last join one distinguished penultimate vertex meets only the first vertex of the path. Thus each ordinary block vertex has $k$ earlier neighbours and $k$ later neighbours, except the distinguished one with just one later neighbour. In the even case the first path vertex gets $k$ neighbours from the preceding block and the rest get $k-1$ each, plus their predecessor. Including the final end edge each has $D_v=k+1$. For odd $c$ the terminal degree is $k$. All these values are even and in range. It remains to construct the first join, including the case of a single block.

\smallskip\noindent\textit{First block independent.}
Each row $v\in T$ omits one vertex of $A$. Let $s_i$ be the indicator of the end edge at $i\in A$ (zero throughout for odd $c$). The number $p_i$ of rows omitting $i$ must satisfy
\begin{equation}\label{parity}
 p_i\equiv \deg_H(i)+k+s_i\pmod2 .
\end{equation}
The number of odd requirements has parity $k$, since $ck+\eps\equiv k\pmod2$, and is at most $k$ as $c=k+1$. Start with the residues and add pairs to reach sum $k$. Allocate these omissions one per row. The first join has row degree $k$ and column degrees at most $k$, so Lemma~\ref{insert} applies.

\smallskip\noindent\textit{First block a path ($c$ even, $L=1$).}
The first row omits one vertex and the other $k-1$ rows omit two each. Again use~\eqref{parity}. Let $t$ be the number of odd requirements, necessarily odd. Give them one omission each and the others two, totalling $2c-t$. We need $2k-1=2c-3$. If $t=1$ reduce one two to zero. Otherwise raise $(t-3)/2$ ones to threes. There is at most one zero. Group identical labels consecutively, give the first label to row one, then pair positions at distance $k-1$ in the remaining list of length $2(k-1)$. The paired labels differ since multiplicities are at most three. For the matching argument alone, set aside one edge of the first row, choosing the unique full column if there is one. Now each row has degree $k-1$ and each column has at most $k-1$, enough for all $r$ insertions. The edge set aside stays in the graph.

In both cases $D_i=\deg_H(i)+k-p_i+s_i$ is even, at least two by the cycle in $H$, and at most $2k+1$, hence at most $2k$. Insertions preserve these values. The new ordering satisfies Lemma~\ref{force}.

\subsubsection{Short tails} Suppose $0\le x<k$.
Use $x$ independent vertices for odd $c$, or a path of $x$ vertices for even $c$. Each independent vertex and the first path vertex omit one member of $A$. Later path vertices omit two. The degrees outside $A$ are again $k$ for odd $c$ and $k+1$ for even $c$, counting the end edge.

First suppose $c\ge9$. We need all degrees of $H$ congruent to $x$ modulo two, with one exception of the opposite parity when $c$ and $x$ are both odd. Take the largest integer $\ell\le 2E/c$ of parity $x$. Write $2E-c\ell=2u+v$, $v\in\{0,1\}$. Prescribe $u$ degrees $\ell+2$, $v$ degrees $\ell+1$ and the rest $\ell$. Here $u+v\le c$ and $v=1$ exactly in the exceptional parity case. Also $3\le\ell\le c-4$. Indeed for odd $c$ the average is in $[4,6)$, for even $c\ge12$ it is in $[5,8)$, and for $c=10$ it is at most $7$ with equality only at $x=8$.

For completeness the Erd\H{o}s--Gallai inequalities~\cite{erdos-1960-graphs-prescribed-degrees} hold. For $j\le\ell$ the right side is $j(c-1)$. For $j>\ell$ its excess over the left side is at least
\[
 j(j-1)+(c-j)\ell-j(\ell+2)\ge c\ell-(2\ell+3)^2/4
 \ge \ell-9/4>0.
\]
For odd $c$ let all rows omit the exceptional vertex if it exists and the same arbitrary vertex otherwise. For even $c$ fix distinct $a_0,a_1$ in $A$. Omit $a_0$ in the first row and both in every later row. Put the end edge at $a_0$ for odd $x$ and $a_1$ for even $x$. Each $D_i$ is now even. The bounds follow from $\deg_H(i)\ge3$ and $x\le k-1$.

\smallskip\noindent\textit{The small cases.}
For $(c,x)=(7,1),(7,3),(8,2)$ the same degree prescription works since $\ell=3,3,4$ respectively. In the last case the degrees are $6,6,6,6,6,6,6,4$. For $(7,0),(7,2),(7,4),(8,1),(8,3)$ delete from $K_c$ a cycle of length $\binom c2-E$, respectively $7,5,3,6,4$. The preceding omissions work unchanged. The remaining cases $(7,5),(8,4),(8,5),(8,6)$ use $K_c$ minus a path of $\binom c2-E$ edges. Label its endpoints $0,1$. For $(7,5)$ omit each of the five other vertices once. For $c=8$, six degrees are odd and those at $0,1$ are even. The following table specifies the end edge and omission multiplicities, with entries ordered from vertex $0$ to $7$.
\[
\begin{array}{c|c|c}
 x&a&(p_0,\dots,p_7)\\\hline
4&2&(2,0,0,1,1,1,1,1)\\
5&0&(2,1,2,2,2,0,0,0)\\
6&2&(2,2,2,1,1,1,1,1)
\end{array}
\]
The sums are $2x-1$ and $\deg_H(i)+x-p_i+s_i$ is even. Give the first label of the sorted list to the first row and pair the others at distance $x-1$ as before. This completes the proof for $c\ge7$.

This proves Theorem~\ref{thm:allorders}. In particular $34,37\in N(16)$ and $[48,80]\cap\mathbb Z\subseteq N(24)$. The upper bound within this scheme does not impose a universal upper bound on $N(d)$.

\begin{remark}[A sharp example below the threshold]\label{rem:cycle22}
For $d=12$ one can instead take a cycle $S=C_7$, five adjacent twin pairs and a residual $K_5$. Join $S$ completely to the pairs. Both members of pair $i$ meet all residual vertices except vertex $i$. The degrees are $2+10$, $1+7+4$ and $4+8$, respectively. Both graphs are connected by the incidence and omission rules. A majority of pairs is red after swapping colours. A blue cycle vertex needs both cycle neighbours blue, which forces the entire cycle blue and leaves each red pair endpoint at most five red neighbours. Thus the cycle, then the pairs and finally $K_5$ are red.

This attains the largest order in the variant with $S=C_7$, five pairs and no end edges. Indeed if the residual graph on $m\ge5$ vertices has no nonempty induced subgraph of minimum degree six, its edge count is at most $5m-15$ by deletion. Regularity requires $6m-20$ edges, so $m\le5$. A nonempty such subgraph would give an internal partition by the maximal-set argument above. Hence $n\le22$. This bound applies only to this variant.
\end{remark}

\subsection{A uniform construction for every even \texorpdfstring{$d\ge12$}{d >= 12}}\label{subsec:J}

\begin{definition}\label{def:J}
Let $d\ge12$ be even, and put
\[
a=\frac{d-2}{2},\qquad k=\frac{d-8}{2}=a-3,\qquad m=\frac{d+2}{2}=a+2.
\]
Let $R$ be a connected $k$-regular graph on $m$ vertices. The graph $J(d,R)$ has the vertex set $Q\cup P\cup T\cup U\cup V(R)$, a disjoint union with $|Q|=|P|=a$, $|T|=3$ and $|U|=m$. The set $Q$ induces a complete graph, $P$, $T$ and $U$ are independent, and $V(R)$ induces $R$. The pairs
\[
Q\text{--}P,\quad Q\text{--}T,\quad P\text{--}U,\quad V(R)\text{--}T,\quad V(R)\text{--}U
\]
are completely joined, and there are no other edges.
\end{definition}

In the notation of Definition~\ref{def:blowup}, $J(d,R)=H[p;C]$, where $H$ is obtained from $R$ by adding four vertices $Q,P,T,U$, the edges $QP$, $QT$ and $PU$, and an edge from each of $T$ and $U$ to every vertex of $R$; the blobs $Q,P,T,U$ have sizes $a,a,3,m$, every vertex of $R$ is a blob of size $1$, and $C=\{Q\}$. So Lemma~\ref{lem:blob} and Corollary~\ref{cor:clique} apply.

\begin{lemma}\label{lem:Rexists}
For every even $d\ge12$ there is a connected $k$-regular graph on $m$ vertices, with $k=(d-8)/2$ and $m=(d+2)/2$. For $d\in\{8,10\}$ there is none.
\end{lemma}

\begin{proof}
Let $d\ge12$, so $k\ge2$ and $m=k+5$. Write $C_m(S)$ for the circulant graph on $\Z_m$ in which $i$ and $j$ are adjacent when $i-j\in\pm S$. If $k$ is even, take $C_m(1,\dots,k/2)$: since $k/2<m/2$, the $k$ elements $\pm1,\dots,\pm k/2$ of $\Z_m$ are distinct, so the graph is $k$-regular. If $k$ is odd, then $m=k+5$ is even, and we take $C_m(1,\dots,(k-1)/2,m/2)$: the $k-1$ elements $\pm1,\dots,\pm(k-1)/2$ are distinct and different from $m/2=-m/2$, so the graph is $k$-regular. In both cases $1$ is in the connection set (for odd $k$ because $k\ge3$), so the graph contains the Hamiltonian cycle $0,1,\dots,m-1$ and is connected. For $d=8$ and $d=10$ we have $(k,m)=(0,5)$ and $(1,6)$, and a connected $0$-regular or $1$-regular graph has $1$ or $2$ vertices.
\end{proof}

\begin{theorem}\label{thm:J}
Let $d\ge12$ be even, and let $R$ be a connected $(d-8)/2$-regular graph on $(d+2)/2$ vertices. Then $J(d,R)$ is a connected $d$-regular graph on $2d+3$ vertices, its complement is connected, and it has no internal partition.
\end{theorem}

\begin{proof}
With $a$, $k$, $m$ as in Definition~\ref{def:J}, a vertex of $Q$ has $(a-1)+a+3=2a+2$ neighbours, a vertex of $P$ has $a+m=2a+2$, a vertex of $T$ or of $U$ has $a+m=2a+2$, and a vertex of $R$ has $k+3+m=2a+2$. As $2a+2=d$, the graph is $d$-regular, and it has $2a+3+2m=4a+7=2d+3$ vertices. It is connected, since $Q$ is joined to $P$ and $T$, $P$ to $U$, and every vertex of $R$ to $T$ and $U$. Its complement is connected because $n>2d$, as in the proof of Theorem~\ref{thm:Gqru}.

The absence of an internal partition follows from Proposition~\ref{prop:Jcriterion} below since $R$ is connected.
\end{proof}

By Lemma~\ref{lem:Rexists}, Theorem~\ref{thm:J} gives a counterexample to Conjecture~\ref{conj:BL4} for every even $d\ge12$; the smallest is $J(12,C_7)$, a $12$-regular graph on $27$ vertices. The graph $J(d,R)$ contains the clique $Q=K_a$ with $a\ge5$, so it contains $K_4$, as it must~\cite[Corollary~2.3]{linial-2020-asymptotically}.

\begin{proposition}\label{prop:Jcriterion}
Let $c\ge6$ and allow the $(c-4)$-regular graph $R$ of order $c+1$ in Definition~\ref{def:J} to be disconnected. Then $J(2c,R)$ admits an internal partition exactly when $R$ is disconnected. With the colour of $Q$ fixed red, the red set in $R$ is a nonempty proper union of components of total size $t$. All of $T$, one vertex of $U$, and $c-t$ vertices of $P$ are red.
\end{proposition}
\begin{proof}
The clique $Q$ is monochromatic. Write $p,u,t,z$ for red counts in $P,U,R,T$. The red neighbour counts in $P,U,T$ are $c-1+u,p+t,c-1+t$. If $t=0$ these force $T,U,P$ blue, violating stability in $Q$. If $t=c+1$ they force all red. A sole red vertex of $R$ needs $u+z\ge c$, contradicting stability at a blue neighbour in $R$. Otherwise $2\le t\le c$, so $z=3$. Red in $R$ requires $u\ge1$. If $u>1$ then $P$ and $U$ are red, impossible for a blue vertex of $R$. Thus $u=1$, whence $p+t=c$ and every red vertex in $R$ needs all its neighbours in $R$ red. Conversely each component has size at least $c-3\ge3$, so $3\le t\le c-2$ for a proper nonempty union. With the stated counts, $P,U$ see exactly $c$ red neighbours, red and blue vertices of $R$ see $c$ and four respectively, and $Q,T$ are supported.
\end{proof}

\begin{corollary}
If $\mathcal C$ is the set of components of $R$, the number of unordered internal partitions is
\[
(c+1)\sum_{\varnothing\ne X\subsetneq\mathcal C}
 \binom{c-1}{c-\sum_{C\in X}|C|}.
\]
\end{corollary}
\begin{proof}
Fixing $Q$ red removes colour symmetry. Choose $X$, the red vertex of $U$, and the red subset of $P$ as in Proposition~\ref{prop:Jcriterion}. This gives $140$ partitions for $C_3+C_4$ and $320$ for $2K_4$.
\end{proof}

\begin{remark}[the hypotheses]\label{rem:Jhyp}
In the notation of Proposition~\ref{prop:Jcriterion}, a disconnected $R$ must have $2(c-3)\le c+1$, so $c\le7$. At $c=6$ its only possible form is $C_3+C_4$, and at $c=7$ it must be $2K_4$.
\end{remark}

The computer confirms these facts (Appendix~\ref{app:comp}). For $12\le d\le20$, $J(d,R)$ has no internal partition for every connected $R$ ($1$, $5$, $16$, $60$ and $266$ graphs for $d=12,\dots,20$), and for $d\in\{12,14\}$ the only disconnected choices, $C_3+C_4$ and $2K_4$, give internal partitions. The graph $J(12,C_7)$ was first found by a computer search, as a blow-up of a graph on $11$ vertices; Theorem~\ref{thm:J} is its generalisation.
\begin{corollary}\label{cor:manyJ}
For even $d$ tending to infinity and $m=(d+2)/2$, there are at least $\exp(m\log m-O(m))$ pairwise non-isomorphic witnesses of order $2d+3$.
\end{corollary}
\begin{proof}
The graph $J(d,R)$ determines $R$. In fact $U$ is the unique class of $m$ vertices with equal open neighbourhoods. Vertices of different blocks have different sets of neighbouring blocks by the five-cycle pattern. Inside $Q$ the vertices are adjacent, $P$ and $T$ are smaller than $m$, and the $m$ vertices in $R$ cannot all be open twins since $R$ contains an edge. In the subgraph induced by the common neighbourhood of $U$, deleting the isolated vertices $P$ recovers $R$.

Write $m=8b+s$ with $5\le s\le12$ and $b\ge1$. Split $8b$ labelled vertices into eight fixed groups of $b$, four on each side. For each of the sixteen pairs of groups on opposite sides choose a perfect matching independently. On the other $s$ vertices take the square of a cycle, with no edges to the first $8b$. This gives $(b!)^{16}$ distinct labelled $4$-regular graphs. Their complements $R$ are connected and $(m-5)$-regular, so Theorem~\ref{thm:J} applies. Each isomorphism class accounts for at most $m!$ labellings. Stirling's formula gives $\log((b!)^{16}/m!)=m\log m+O(m)$.
\end{proof}
\subsection{Degree 12 on 24, 25 and 26 vertices}\label{subsec:d12n24}
Theorem~\ref{thm:boundary} does not cover $d=12$, and the graphs $J(12,R)$ have $2d+3=27$ vertices. For $d=12$, computer searches found counterexamples with $2d$, $2d+1$ and $2d+2$ vertices. We give direct proofs for $Z$ at order $24$ and $G_{26}$ at order $26$.

\begin{proposition}[computed]\label{prop:d12n24}
\begin{enumerate}
\item There are at least ten pairwise non-isomorphic connected $12$-regular graphs on $24$ vertices, each with connected complement and without an internal partition. One of them is $Z=H_{12}[p;C]$, where $H_{12}$ has the vertex set $\{0,\dots,11\}$ and the edges
\[
\begin{gathered}
04,\ 05,\ 06,\ 08,\ 09,\ 0\text{-}10,\ 0\text{-}11,\ 12,\ 13,\ 16,\ 17,\ 18,\ 19,\ 1\text{-}10,\ 1\text{-}11,\ 24,\\ 25,\ 27,\ 2\text{-}10,\ 34,\ 35,\ 38,\ 39,\ 47,\ 4\text{-}11,\ 56,\ 57,\ 67,\ 68,\ 6\text{-}11,\ 9\text{-}10,
\end{gathered}
\]
$p=(4,4,3,3,3,1,1,1,1,1,1,1)$ and $C=\{0,2,3\}$.
\item There are at least $17$ pairwise non-isomorphic connected $12$-regular graphs on $25$ vertices, each with connected complement and without an internal partition.
\item Let $G_{26}$ be obtained from $J(12,C_7)$ (Definition~\ref{def:J}) by deleting one vertex of $P$ and adding a perfect matching of $Q\cup U$ with no edge inside $Q$, that is, five edges between $Q$ and $U$ and one edge inside $U$. Then $G_{26}$ is a connected $12$-regular graph on $26$ vertices, with connected complement and without an internal partition.
\end{enumerate}
So $[24,27]\subseteq N(12)$, in the notation of Section~\ref{subsec:interval}.
\end{proposition}

\begin{proposition}\label{prop:Z}
The graph $Z$ of Proposition~\ref{prop:d12n24}\textup{(1)} is a connected $12$-regular graph on $24$ vertices with connected complement, and it has no internal partition.
\end{proposition}

\begin{proof}
The neighbourhoods in $H_{12}$ are
\[
\begin{array}{@{}l@{\qquad}l@{}}
N(0)=\{4,5,6,8,9,10,11\}, & N(1)=\{2,3,6,7,8,9,10,11\},\\
N(2)=\{1,4,5,7,10\}, & N(3)=\{1,4,5,8,9\},\\
N(4)=\{0,2,3,7,11\}, & N(5)=\{0,2,3,6,7\},\\
N(6)=\{0,1,5,7,8,11\}, & N(7)=\{1,2,4,5,6\},\\
N(8)=\{0,1,3,6\}, & N(9)=\{0,1,3,10\},\\
N(10)=\{0,1,2,9\}, & N(11)=\{0,1,4,6\}.
\end{array}
\]
A vertex of $B_i$ has $\sum_{j\in N(i)}p_j$ neighbours outside $B_i$, and $p_i-1$ more if $i\in C$. This gives $3+9$ for $B_0$, $2+10$ for $B_2$ and $B_3$, and $12$ for every other blob, so $Z$ is $12$-regular; it has $\sum_ip_i=24$ vertices. The graph $H_{12}$ is connected: $0$ is adjacent to $4,5,6,8,9,10,11$, the vertex $1$ to $6$, and $2$, $3$ and $7$ to $4$. So $Z$ is connected. Its complement is $11$-regular on $24$ vertices; if it were disconnected, each component would have at least $12$ vertices, so it would be $2K_{12}$ and $Z$ would be $K_{12,12}$, which has no triangle. But $B_0$ is a clique of size $4$. So the complement is connected.

Suppose that $Z$ has an internal partition, and use the notation of Lemma~\ref{lem:blob} with $c=6$. By Corollary~\ref{cor:clique} the blobs $B_0$, $B_2$ and $B_3$ are monochromatic; exchanging the colours, we may assume that $B_0$ is red, so $r_0=4$. By~(C), a full complete blob $B_i$ has $F_i+p_i\ge7$ and an empty one has $F_i\le6$. By~(I), an independent blob $B_i$ is full if $F_i>6$ and empty if $F_i<6$. Put $u=r_1\in[0,4]$, $b=r_2/3$, $g=r_3/3$, $v=r_4\in[0,3]$ and $s_i=r_i$ for $5\le i\le11$, so that $b,g,s_i\in\{0,1\}$. Then
\[
\begin{aligned}
F_0&=v+s_5+s_6+s_8+\dots+s_{11}, & F_1&=3b+3g+s_6+s_7+\dots+s_{11},\\
F_2&=u+v+s_5+s_7+s_{10}, & F_3&=u+v+s_5+s_8+s_9,\\
F_4&=4+3b+3g+s_7+s_{11}, & F_5&=4+3b+3g+s_6+s_7,\\
F_6&=4+u+s_5+s_7+s_8+s_{11}, & F_7&=u+3b+v+s_5+s_6,\\
F_8&=4+u+3g+s_6, & F_9&=4+u+3g+s_{10},\\
F_{10}&=4+u+3b+s_9, & F_{11}&=4+u+v+s_6.
\end{aligned}
\]

\emph{Case $b+g\ge1$.} Then $F_4,F_5\ge7$, so $B_4$ and $B_5$ are full: $v=3$ and $s_5=1$. Then $F_{11}\ge4+v=7$, so $s_{11}=1$. If $g=1$, then $F_8,F_9\ge7$ and $s_8=s_9=1$. If $b=1$, then $F_7\ge3+v+s_5=7$ and $F_{10}\ge7$, so $s_7=s_{10}=1$. In either case $s_7+s_8\ge1$, so $F_6\ge4+s_5+s_{11}+1=7$ and $s_6=1$; and $F_1\ge3+s_6+s_{11}+2=7$, where the $2$ is $s_8+s_9$ if $g=1$ and $s_7+s_{10}$ if $b=1$, so $B_1$ is full and $u=4$. Now $F_2,F_3\ge u+v+s_5=8>6$, so neither $B_2$ nor $B_3$ is empty: $b=g=1$. The argument above, run with $b=g=1$, makes every blob full, and the blue class is empty, a contradiction.

\emph{Case $b=g=0$.} Suppose that $u\ge1$. A red vertex of $B_1$ needs $F_1=s_6+\dots+s_{11}\ge6$, so $s_6=\dots=s_{11}=1$. Then $B_7$ is full, so $F_7=u+v+s_5+1\ge6$; and $B_2$ is empty, so $F_2=u+v+s_5+2\le6$. These give $u+v+s_5\ge5$ and $u+v+s_5\le4$, a contradiction. Hence $u=0$. Then $F_7=v+s_5+s_6\le5$, so $s_7=0$. Now $F_4=4+s_{11}$, $F_5=4+s_6$, $F_8=4+s_6$, $F_9=4+s_{10}$ and $F_{10}=4+s_9$ are at most $5$, so $v=s_5=s_8=s_9=s_{10}=0$. Then $F_{11}=4+s_6\le5$ gives $s_{11}=0$, and $F_6=4$ gives $s_6=0$. So $F_0=0$, and $F_0+r_0=4<7$ contradicts~(C) for the full blob $B_0$.
\end{proof}

In Proposition~\ref{prop:d12n24}, a hyphen separates two-digit vertex labels. Each of the ten graphs contains $K_4$, so it is not $K_{12,12}$, and its complement is connected by the argument in the proof of Theorem~\ref{prop:d14}: an $11$-regular graph on $24$ vertices with two or more components would be $2K_{12}$. The graph $Z$ has vertex-connectivity $9$. In each of the ten graphs the classes of twins form a blow-up $H[p;C]$ of a graph $H$ with $12$ to $16$ vertices, and at least one blob is a complete blob of size $4$; their automorphism groups have orders between $1{,}152$ and $124{,}416$. The graph $Z$ is given by its graph6 code in Appendix~\ref{app:comp}, and all ten are in the supplementary material. For each of the ten graphs, two independently written programs enumerate all $2^{23}$ partitions with a fixed vertex in one class and find no internal partition; two branching searches over single vertices, Z3 and a mixed-integer program with one variable per vertex, and an enumeration of all count vectors of the twin quotient agree (Appendix~\ref{app:comp}). The graphs were found by local search, by double-edge switches from $12$-regular blow-ups with few internal partitions.

In $J(12,C_7)$ the deleted vertex of $P$ is adjacent exactly to $Q\cup U$, and $Q$ and $U$ are classes of twins; so, up to isomorphism, $G_{26}$ is the only graph obtained by deleting a vertex of $P$ and adding a perfect matching of its $12$ former neighbours. A vertex of $Q$ has $4$ neighbours in $Q$, $4$ in $P$, $3$ in $T$ and one in $U$; a vertex of $P$ has the $12$ neighbours $Q\cup U$; a vertex of $T$ has the neighbours $Q\cup V(C_7)$; a vertex of $U$ has $4$ neighbours in $P$, $7$ in $V(C_7)$ and one more; and a vertex of $C_7$ has $2+3+7$ neighbours. So $G_{26}$ is $12$-regular. Its automorphism group has order $483{,}840$, its vertex-connectivity is $10$, and its twin classes form a blow-up of a graph with $20$ vertices, beyond the reach of our scans of blow-ups. Among all graphs obtained from $J(12,C_7)$ by deleting one vertex and adding a re-regularising perfect matching, exactly those in which a vertex of $P$ is deleted have no internal partition. The graphs on $25$ vertices were found by inserting a vertex into the graphs on $24$ vertices, by replacing a matching of six edges by a new vertex joined to their twelve ends, followed by a beam search over double-edge switches; their twin classes form blow-ups of graphs with $18$ to $21$ vertices. For each of the $18$ graphs on $25$ and $26$ vertices, a branching search, two independently written enumerations of all $2^{n-1}$ partitions with a fixed vertex in one class, Z3 with one variable per vertex, a second pseudo-Boolean encoding and a mixed-integer program find no internal partition (Appendix~\ref{app:comp}). The same construction $J(d,R)$ minus a vertex of $P$ plus a perfect matching gives graphs on $2d+2$ vertices without an internal partition for every connected $R$ with $d\in\{12,14,18\}$, and for $14$ of the $16$ connected $R$ with $d=16$ (computed).

\par\smallskip\noindent\textit{Order 25.}
The first graph in the list \texttt{anc/graphs/d12n25.g6} has graph6 code
\begin{center}
\verb!Xtm|}B?oUAOC_HN~b~p}{V}@`}B@{IB{o]eFFh`rA{TnoCfWU]p!
\end{center}
Group vertices with identical neighbourhoods outside the pair being compared. This gives clique blocks $\{3,4,5,6\}$ and $\{11,12\}$, independent blocks $\{9,10\}$ and $\{20,21\}$, and fifteen singleton blocks, numbering the graph6 vertices from zero. Fix the large clique red. For a block of size $p$ write $r$ for its red count and $F$ for the red count in adjacent blocks. For an independent block impose
\[
 (r=0\ \text{or}\ F\ge6)\quad\text{and}\quad
 (r=p\ \text{or}\ F\le6).
\]
For a clique impose $(r=0,\ F\le6)$ or $(r=p,\ F+p\ge7)$. Require $0\le r\le p$ and total red count less than 25. Enumerate the red counts of the second clique,
the two independent blocks and the fifteen singletons in
$\{0,2\}\times\{0,1,2\}^2\times\{0,1\}^{15}$.
Discard the all-red vector. Test the blocks in the order displayed
above, followed by the singletons in increasing order of their labels.
For each block compute $F$ by summing the counts in its neighbouring
blocks, and discard vectors violating its inequalities. After the first
four tests the successive numbers of survivors are
$531455,387743,193451,85753$. The singleton tests leave, successively,
\[
 50082,30648,16889,9354,5285,2880,1588,954,610,369,207,110,38,17,0.
\]
The same vertex inequalities exclude internal partitions in the other sixteen graphs (Appendix~\ref{app:comp}).

For a direct proof of Proposition~\ref{prop:d12n24}(3), relabel the edge added within the old $U$ as $Q$, its five remaining vertices as $M$, the old clique as $B$, the old $T$ as $U$ and the old cycle as $A$. The four remaining vertices of the old $P$ keep their name.

\begin{proposition}\label{prop:direct26}There is a connected $12$-regular graph of order $26$ with connected complement and no internal partition.\end{proposition}
\begin{proof}
Take an edge $Q$, independent sets $P,U,M$ of sizes $4,3,5$, a cycle $A=C_7$ and a clique $B=K_5$. Join completely the pairs
\[
 QP,\ QA,\ PB,\ PM,\ UA,\ UB,\ AM
\]
and add a perfect matching between $B$ and $M$. There are no other edges. The six degrees in the order $Q,P,U,M,A,B$ are $1+4+7$, $2+5+5$, $7+5$, $4+7+1$, $2+2+3+5$ and $4+4+3+1$. The graph is connected, and its complement is connected since its minimum degree is $13$.

Suppose there is an internal partition. The two adjacent twins in $Q$ have the same colour, say red. Write $p,u,m,a,b$ for the red counts in the other five sets. Then $p+a\ge5$. If $p+a\ge7$, all of $M$ is red, then all of $A$ and $U$, then $P$ and $B$, a contradiction. Thus $p+a=5$ or $6$. The cycle is mixed. At a red--blue edge on the cycle, the red endpoint needs at least five red neighbours outside the cycle, and the blue endpoint allows at most five. Thus $u+m=3$, and each colour occurs on at least two cycle vertices. In particular $2\le a\le5$.

If $b=0$, then $u=0$ since $a<6$. Hence $m=3$, so $P$ is blue, $a=5$ and every vertex of $M$ sees only five red neighbours, impossible. If $b=5$, then $p=4$, so $a=2$ and $u=3$. This gives $m=0$ even though every vertex of $M$ sees seven red neighbours.

Finally suppose $0<b<5$. A red vertex of $B$ sees at most $p+u+b$ red neighbours, and a blue one sees at least that many. Hence $p+u+b=6$, and every vertex of $B$ agrees with its matched partner. Thus $m=b$ and $p=3$. Mixing in $P$ gives $b+m=4$, so $b=m=2$ and $u=1$. But $a\le3$, giving $a+b<6$, impossible for a red vertex of $U$.
\end{proof}

\subsection{Constructions with other features}\label{subsec:other}
The rest of this section gives further constructions: the $(S,M,R)$-graphs, on $2d+1$ vertices for every $d\ge10$ with $d\equiv2\pmod4$, which are the first instance of the three-layer construction of Section~\ref{subsec:boundary} and have a parity proof (Theorem~\ref{thm:Tc}); a $14$-regular graph on $28=2d$ vertices with a proof of a different kind (Theorem~\ref{prop:d14}); and families of blow-ups of small graphs in which $n-2d$ grows with $d$, defined by arithmetic conditions on $d$, which together with their clique blow-ups and the $5$-cycle constructions reach every even $d\ge16$ (Theorem~\ref{thm:cover}).

\subsection{The family \texorpdfstring{$G(q,r,u)$}{G(q,r,u)}}\label{subsec:Gqru}
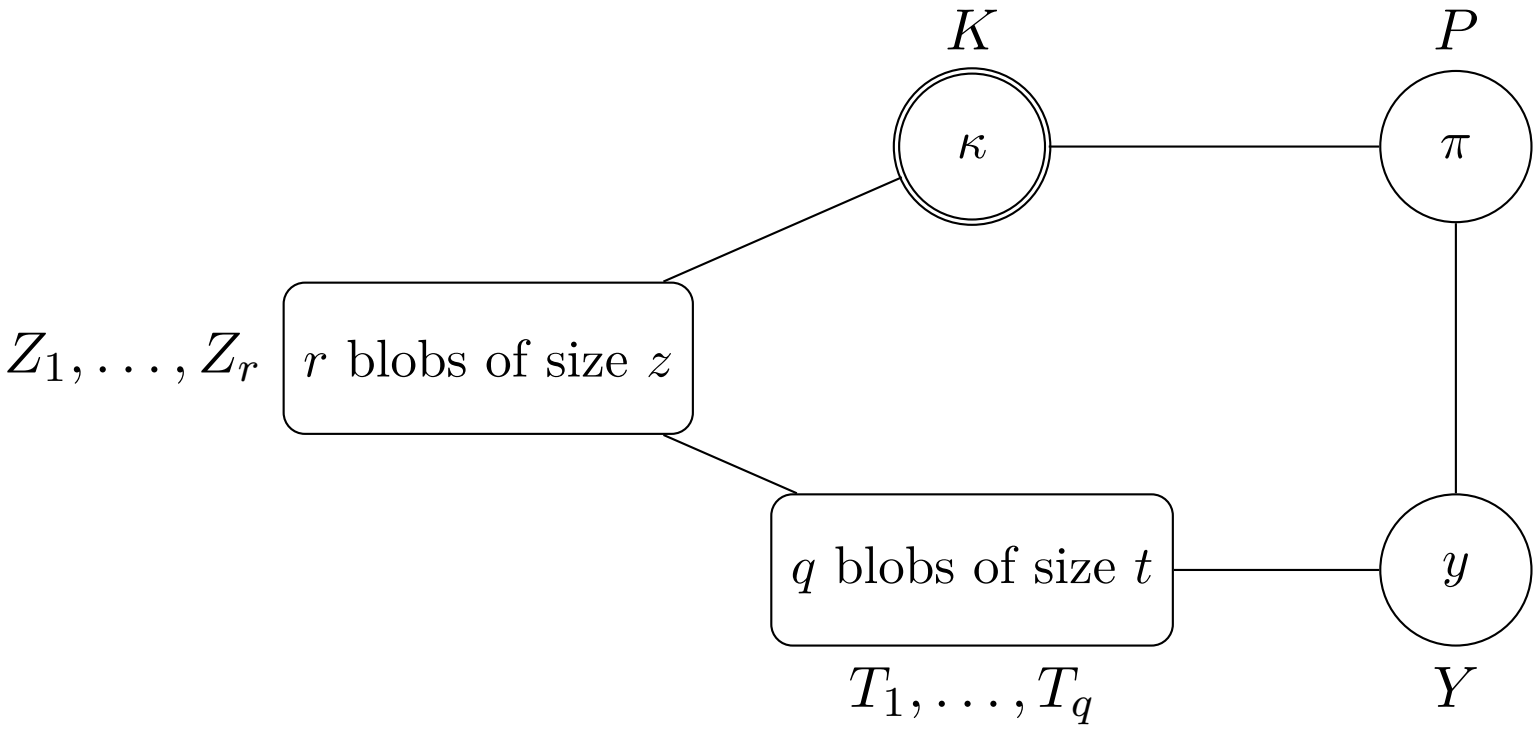
\begin{figure}[ht]
\centering
\begin{tikzpicture}[blob/.style={circle,draw,minimum size=10mm,inner sep=0pt,font=\small},cls/.style={rectangle,rounded corners,draw,minimum width=22mm,minimum height=10mm,align=center,font=\small}]
\node[cls,label=left:{$Z_1,\dots,Z_r$}] (Z) at (0,0) {$r$ blobs of size $z$};
\node[blob,double,label=above:{$K$}] (K) at (3.2,1.4) {$\kappa$};
\node[blob,label=above:{$P$}] (P) at (6.4,1.4) {$\pi$};
\node[blob,label=below:{$Y$}] (Y) at (6.4,-1.4) {$y$};
\node[cls,label=below:{$T_1,\dots,T_q$}] (T) at (3.2,-1.4) {$q$ blobs of size $t$};
\draw (Z)--(K); \draw (K)--(P); \draw (P)--(Y); \draw (Y)--(T); \draw (T)--(Z);
\end{tikzpicture}
\caption{The base graph $H(q,r)$ of $G(q,r,u)$. The doubled node $K$ is a complete blob; all other blobs are independent. The blobs $Z_1,\dots,Z_r$ are pairwise joined, and so are $T_1,\dots,T_q$; an edge between two groups joins every blob of one to every blob of the other.}\label{fig:Hqr}
\end{figure}

Fix integers $q\ge2$, $r\ge1$ and $u\ge1$, and put
\[
z=2u+1,\quad t=2rz-1,\quad \kappa=rz+(q-1)t,\quad \pi=\kappa+(r-1)z,
\]
and $y=(r-1)z+qt$.
Let $H(q,r)$ be the graph with the $r+q+3$ vertices $Z_1,\dots,Z_r$, $Y$, $K$, $P$, $T_1,\dots,T_q$ and the edges
\[
Z_iZ_{i'}\ (i<i'),\quad Z_iK,\quad Z_iT_j,\quad YP,\quad KP,\quad YT_j,\quad T_jT_{j'}\ (j<j')
\]
for all admissible $i,i',j,j'$. Contracting $\{Z_1,\dots,Z_r\}$ and $\{T_1,\dots,T_q\}$ gives the $5$-cycle $Z\,K\,P\,Y\,T$ (Figure~\ref{fig:Hqr}). Let $G(q,r,u)=H(q,r)[p;\{K\}]$, where the blobs $Z_i$, $Y$, $K$, $P$ and $T_j$ have $z$, $y$, $\kappa$, $\pi$ and $t$ vertices; we use the names of the vertices of $H(q,r)$ for the blobs. So $K$ is the only complete blob.

For $q=2$ and $r=1$ the sizes are $z=2u+1$, $y=8u+2$, $\kappa=\pi=6u+2$ and $t=4u+1$. Numbering the blobs $Z_1,Y,K,T_1,P,T_2$ as $0,\dots,5$, we get $G(2,1,u)=H_1[p(u);\{2\}]$, where $H_1$ has the edges $02$, $03$, $05$, $13$, $14$, $15$, $24$, $35$ and $p(u)=(2u+1,8u+2,6u+2,4u+1,6u+2,4u+1)$. We write $G(u)=G(2,1,u)$; it is $(14u+4)$-regular on $30u+9$ vertices.

The proof uses a simple fact about pairwise joined independent blobs of equal size.

\begin{lemma}[classes of twins]\label{lem:class}
Let $m\ge1$ and $\ell\ge1$, let $\beta$ be an integer, and let $0\le x_1,\dots,x_m\le\ell$ be integers such that, for every $i$, $x_i\ge1$ implies $\sum_{l\ne i}x_l\ge\beta$, and $x_i\le\ell-1$ implies $\sum_{l\ne i}x_l\le\beta$. Then either all $x_i$ are $0$, or all are $\ell$, or there is an $x$ with $1\le x\le\ell-1$ such that $x_i=x$ for all $i$ and $(m-1)x=\beta$.
\end{lemma}

\begin{proof}
Put $R=\sum_lx_l$. Suppose that some $x_l=0$. Then $R=\sum_{l'\ne l}x_{l'}\le\beta$. If some $x_i\ge1$, then $R-x_i\ge\beta\ge R$, so $x_i\le0$, a contradiction; so all $x_i$ are $0$. Suppose now that no $x_l$ is $0$, and that some $x_i$ satisfies $1\le x_i\le\ell-1$. Then $R-x_i=\beta$. If some $x_l=\ell$, then $R-\ell\ge\beta=R-x_i$, so $x_i\ge\ell$, a contradiction. So every $x_l$ satisfies $1\le x_l\le\ell-1$ and $x_l=R-\beta$; with $x=R-\beta$ we get $R=mx$, that is, $(m-1)x=\beta$. Otherwise all $x_i$ are $\ell$.
\end{proof}

\begin{theorem}\label{thm:Gqru}
Let $q\ge2$, $r\ge1$ and $u\ge1$ be integers. Then $G(q,r,u)$ is a connected $d$-regular graph on $n=2d+r(2u+1)$ vertices, where
\[
d=(4qr-1)(2u+1)-(2q-1)
\]
is even, and its complement is connected. The graph $G(q,r,u)$ has an internal partition if and only if $q\mid u$.
\end{theorem}

\begin{proof}
Since $(4qr-1)z$ and $2q-1$ are odd, $d$ is even, and $d=(2r-1)z+(2q-1)t$ because $t=2rz-1$. A vertex of $Z_i$ is adjacent to the other $Z_{i'}$, to $K$ and to the $T_j$; a vertex of $Y$ to $P$ and the $T_j$; a vertex of $K$ to the $Z_i$, to $P$ and to the other vertices of $K$; a vertex of $P$ to $Y$ and $K$; and a vertex of $T_j$ to the $Z_i$, to $Y$ and to the other $T_{j'}$. Their degrees are
\begin{align*}
Z_i&:\ (r-1)z+\kappa+qt=(2r-1)z+(2q-1)t,\\
Y&:\ \pi+qt=(2r-1)z+(2q-1)t,\\
K&:\ rz+\pi+(\kappa-1)=(2r-1)z+2\kappa-1\\
&\phantom{:\ }=(2r-1)z+(2q-2)t+(2rz-1)=(2r-1)z+(2q-1)t,\\
P&:\ y+\kappa=(2r-1)z+(2q-1)t,\\
T_j&:\ rz+y+(q-1)t=(2r-1)z+(2q-1)t;
\end{align*}
each of these is $d$. There are $rz+y+\kappa+\pi+qt=(5r-2)z+(4q-2)t=2d+rz$ vertices. The graph $H(q,r)$ is connected, since $K\,Z_1\,T_1\,Y\,P$ is a path and every $Z_i$ is adjacent to $K$ and every $T_j$ to $Z_1$; so $G(q,r,u)$ is connected. As Ban and Linial observe~\cite[p.~12]{ban-2016-internal-partitions}, the complement of a $d$-regular graph on $n$ vertices is $(n-1-d)$-regular, so each of its components has at least $n-d$ vertices, and if it is disconnected then $n\ge2(n-d)$, that is, $n\le2d$. Here $n=2d+rz>2d$, so the complement is connected.

Now let $q\nmid u$. Put $c=d/2$ and $\mu=c-\kappa$. Substituting $t=2rz-1$ gives $\mu=(t-z)/2=((2r-1)z-1)/2=(2r-1)u+r-1\ge1$ and the identities
\begin{align*}
&\text{(I1)}\quad c-\pi=u, &&\text{(I2)}\quad qt-c=u,\\
&\text{(I3)}\quad (r-1)z<\mu<t, &&\text{(I4)}\quad y-c=\mu;
\end{align*}
indeed $c-\pi=\mu-(r-1)z=(z-1)/2$, $qt-c=t-rz-\mu=(z-1)/2$, and $y-c=(r-1)z+(qt-c)=(r-1)z+u=\mu$.

Suppose that $q\nmid u$ and $G(q,r,u)$ has an internal partition; call the vertices of one class red, and let $r_Y,r_K,r_P$, $x_i=r_{Z_i}$ and $w_j=r_{T_j}$ be the numbers of red vertices in the blobs. Put $X=\sum_ix_i$ and $S=\sum_jw_j$. By Corollary~\ref{cor:clique} the blob $K$ is monochromatic, and exchanging the colours if necessary we may assume that $K$ is red, $r_K=\kappa$. Lemma~\ref{lem:blob}(1) gives:
\begin{itemize}
\item[$(K)$] $X+r_P\ge\mu+1$;
\item[$(Z_i)$] if $x_i\ge1$ then $X-x_i\ge\mu-S$; if $x_i\le z-1$ then $X-x_i\le\mu-S$ \quad(since $F_{Z_i}=\kappa+S+X-x_i$);
\item[$(Y)$] if $r_Y\ge1$ then $S+r_P\ge c$; if $r_Y\le y-1$ then $S+r_P\le c$;
\item[$(P)$] if $r_P\ge1$ then $r_Y\ge\mu$; if $r_P\le\pi-1$ then $r_Y\le\mu$ \quad(since $F_P=r_Y+\kappa$);
\item[$(T_j)$] if $w_j\ge1$ then $S-w_j\ge c-X-r_Y$; if $w_j\le t-1$ then $S-w_j\le c-X-r_Y$.
\end{itemize}
By $(Z_i)$, Lemma~\ref{lem:class} applies to $x_1,\dots,x_r$ with $\ell=z$ and $\beta=\mu-S$, and by $(T_j)$ it applies to $w_1,\dots,w_q$ with $\ell=t$ and $\beta=c-X-r_Y$. So the $Z_i$ are all empty, all full, or all mixed with a common count, and the same holds for the $T_j$.

\emph{Step 1: $r_Y\ge1$.} Suppose that $r_Y=0$. Since $\mu\ge1$, $(P)$ gives $r_P=0$, and $(K)$ gives $X\ge\mu+1$. A blob $T_j$ with a red vertex would need $X+S-w_j\ge c$, but $X+S-w_j\le rz+(q-1)t=\kappa<c$; so $S=0$. A blob $Z_i$ with a red vertex would then need $X-x_i\ge\mu$, but $X-x_i\le(r-1)z<\mu$ by (I3); so $X=0$, contrary to $X\ge\mu+1$. Hence $r_Y\ge1$, and $(Y)$ gives
\begin{equation}\label{eq:Yplus}
S+r_P\ge c.
\end{equation}

\emph{Case E: all $Z_i$ are empty,} $X=0$. Then $(K)$ gives $r_P\ge\mu+1\ge1$, and the second part of $(Z_i)$ gives $S\le\mu<t$ by (I3), so the $T_j$ are not all full. If all $T_j$ are empty, then~\eqref{eq:Yplus} gives $r_P\ge c>\pi$ by (I1), which is impossible. So the $T_j$ are all mixed with a common count $w$, $1\le w\le t-1$; then $S=qw$ and $(q-1)w=c-r_Y$.
\begin{itemize}
\item If $P$ is not full, then $P$ has vertices of both colours, so $r_Y=\mu$ by $(P)$, and $(q-1)w=c-\mu=\kappa=rz+(q-1)t>(q-1)t$. As $q\ge2$, this gives $w>t$, a contradiction.
\item If $P$ is full, then~\eqref{eq:Yplus} gives $qw+\pi\ge c$. If $Y$ has a blue vertex, then $(Y)$ gives $qw+\pi\le c$, so $qw=c-\pi=u$ by (I1), contrary to $q\nmid u$. If $Y$ is full, then $(q-1)w=c-y=-\mu<0$ by (I4), while $(q-1)w>0$ since $q\ge2$; a contradiction.
\end{itemize}

\emph{Case F: all $Z_i$ are full,} $X=rz$. The first part of $(Z_i)$ gives $(r-1)z\ge\mu-S$, so $S\ge\mu-(r-1)z=u\ge1$, and the $T_j$ are not all empty.
\begin{itemize}
\item If all $T_j$ are full, then $S=qt$ and $F_Y=S+r_P\ge qt>c$ by (I2), so $Y$ has no blue vertex and $r_Y=y>c>\mu$ by (I4). By $(P)$, $P$ has no blue vertex. Now every blob is full, so the blue class is empty, a contradiction.
\item Otherwise the $T_j$ are all mixed with a common count $w$, $1\le w\le t-1$, and $(q-1)w=c-rz-r_Y$. Since $c-rz=\kappa+\mu-rz=(q-1)t+\mu$, this gives $r_Y=(q-1)(t-w)+\mu\ge\mu+1$, using $q\ge2$. By $(P)$, $P$ has no blue vertex, so $r_P=\pi$. If $Y$ has a blue vertex, then $(Y)$ and~\eqref{eq:Yplus} give $qw+\pi=c$, so $qw=u$ by (I1), contrary to $q\nmid u$. If $Y$ is full, then $(q-1)w=(q-1)t+\mu-y=\mu-t-(r-1)z<0$ by (I3), a contradiction.
\end{itemize}

\emph{Case M: all $Z_i$ are mixed} with a common count $x$, $1\le x\le z-1$. By Lemma~\ref{lem:class}, $(r-1)x=\mu-S$, so
\[
S=\mu-(r-1)x\ge\mu-(r-1)(z-1)=\tfrac{z+2r-3}{2}\ge1,
\]
and $S\le\mu<t$. So the $T_j$ are neither all empty nor all full; they are all mixed with a common count $w$, $S=qw$ and $r_Y=c-rx-(q-1)w$. By~\eqref{eq:Yplus}, $r_P\ge c-S=\kappa+(r-1)x\ge1$, so $P$ has a red vertex and $(P)$ gives $r_Y\ge\mu$.
\begin{itemize}
\item If $P$ is not full, then $r_Y=\mu$ by $(P)$, so $(q-1)w=c-rx-\mu=\kappa-rx=r(z-x)+(q-1)t>(q-1)t$, and $w>t$ as $q\ge2$; a contradiction.
\item If $P$ is full, then $F_Y=S+\pi=\mu-(r-1)x+\kappa+(r-1)z=c+(r-1)(z-x)$. If $r\ge2$, then $F_Y>c$, so $Y$ is full by $(Y)$, and $(q-1)w=c-rx-y=-\mu-rx<0$ by (I4), a contradiction. If $r=1$, then $S=\mu=u$ and $S=qw$, so $qw=u$, contrary to $q\nmid u$.
\end{itemize}
By Lemma~\ref{lem:class} the cases E, F and M are exhaustive, and each leads to a contradiction when $q\nmid u$.

Conversely, if $q\mid u$, put $w=u/q$. Fill $K,P$ and all $Z_i$ with red vertices and set
\[
 w_j=w,\qquad r_Y=c-rz-(q-1)w=\mu+(q-1)(t-w).
\]
Here $0<w<t$ by (I3) and $u\le\mu$, and $\mu<r_Y<c<y$. The red neighbour counts at $T_j$ and $Y$ are $rz+r_Y+(q-1)w=c$ and $\pi+qw=c$. Each $Z_i$ sees $\kappa+(r-1)z+u=c$ red neighbours, $P$ sees $\kappa+r_Y>c$, and $(K)$ holds since $rz>\mu$. Thus both colours occur and all conditions hold.
\end{proof}

\begin{remark}[the hypotheses]\label{rem:evenu}
The hypothesis $q\nmid u$ is used only in the three equations $qw=u$, one in each of the Cases E, F and M; $q\ge2$ is used in all three cases, through $q-1\ge1$; and $u\ge1$ through $\mu\ge1$ and (I3). The hypothesis $q\nmid u$ is needed. For $q=2$, $r=1$ and $u=2$ the graph $G(2)=H_1[p(2);\{2\}]$ is $32$-regular on $69$ vertices, and the counts $(r_0,\dots,r_5)=(0,8,0,8,0,8)$ define an internal partition. Indeed $c=16$; the mixed blobs $B_1=Y$, $B_3=T_1$, $B_5=T_2$ have $F_1=F_3=F_5=16=c$; the empty blobs $B_0=Z_1$ and $B_4=P$ have $F_0=16\le c$ and $F_4=8\le c$; and the empty complete blob $B_2=K$ has $F_2+r_2=0\le c$. More generally, the decision procedures of Remark~\ref{rem:method} report an internal partition of $G(q,r,u)$ for every $u\equiv0\pmod q$ and none for $u\not\equiv0\pmod q$, for all $q\le8$ and $r\le6$ (Appendix~\ref{app:comp}).
\end{remark}

For $q=2$ and $r=1$ the condition $q\nmid u$ says that $u$ is odd, so the graphs $G(u)$ with $u$ odd have no internal partition, and $d=14u+4$ runs over all $d\equiv18\pmod{28}$. The graph $G(1)$ is $18$-regular on $39$ vertices; its graph6 code is in Appendix~\ref{app:comp}. With $r=1$ the degrees of Theorem~\ref{thm:Gqru} satisfy $2d-1=(4q-1)(4u+1)$, and in general $2r(d-1)+1=(2rz-1)(4qr-1)$; this divisor structure is what Remark~\ref{rem:density} uses.

\subsection{Degree 14}\label{subsec:d14}

\begin{theorem}\label{prop:d14}
Let $H_0$ be the graph with vertex set $\{0,\dots,7\}$ and edges
\[
03,\ 04,\ 06,\ 07,\ 14,\ 15,\ 17,\ 25,\ 26,\ 27,\ 36,\ 37,\ 47,\ 56,
\]
and let $G_{28}=H_0[(2,4,6,1,1,2,4,8);\{1,6\}]$. Then $G_{28}$ is a connected $14$-regular graph on $28$ vertices, its complement is connected, and it has no internal partition.
\end{theorem}

\begin{proof}
With $p=(2,4,6,1,1,2,4,8)$, the vertices of $B_0,\dots,B_7$ have degrees $p_3+p_4+p_6+p_7$, $p_4+p_5+p_7+(p_1-1)$, $p_5+p_6+p_7$, $p_0+p_6+p_7$, $p_0+p_1+p_7$, $p_1+p_2+p_6$, $p_0+p_2+p_3+p_5+(p_6-1)$ and $p_0+p_1+p_2+p_3+p_4$, and each of these equals $14$; there are $28$ vertices, and $G_{28}$ is connected since $H_0$ is. The complement is $13$-regular on $28$ vertices; if it were disconnected, each of its components would have at least $14$ vertices, so it would consist of two copies of $K_{14}$, and $G_{28}$ would be $K_{14,14}$. But $G_{28}$ contains triangles, for instance in the complete blob $B_1$. So the complement is connected.

Suppose that $G_{28}$ has an internal partition, call one class red, and let $r_i$ be the number of red vertices in $B_i$; so $0\le r_i\le p_i$, and $c=7$. The neighbourhoods in $H_0$ are $N(0)=\{3,4,6,7\}$, $N(1)=\{4,5,7\}$, $N(2)=\{5,6,7\}$, $N(3)=\{0,6,7\}$, $N(4)=\{0,1,7\}$, $N(5)=\{1,2,6\}$, $N(6)=\{0,2,3,5\}$ and $N(7)=\{0,1,2,3,4\}$. By Corollary~\ref{cor:clique}, $r_1,r_6\in\{0,4\}$, and exchanging the colours if necessary we may assume $r_6=4$. Then Lemma~\ref{lem:blob}(1) gives:
\begin{itemize}
\item[$(B_0)$] if $r_0\ge1$ then $r_3+r_4+r_7\ge3$; if $r_0\le1$ then $r_3+r_4+r_7\le3$;
\item[$(B_1)$] if $r_1=4$ then $r_4+r_5+r_7\ge4$; if $r_1=0$ then $r_4+r_5+r_7\le7$;
\item[$(B_2)$] if $r_2\ge1$ then $r_5+r_7\ge3$; if $r_2\le5$ then $r_5+r_7\le3$;
\item[$(B_3)$] if $r_3=1$ then $r_0+r_7\ge3$; if $r_3=0$ then $r_0+r_7\le3$;
\item[$(B_4)$] if $r_4=1$ then $r_0+r_1+r_7\ge7$; if $r_4=0$ then $r_0+r_1+r_7\le7$;
\item[$(B_5)$] if $r_5\ge1$ then $r_1+r_2\ge3$; if $r_5\le1$ then $r_1+r_2\le3$;
\item[$(B_6)$] $r_0+r_2+r_3+r_5\ge4$ \quad(the condition $F_6+r_6\ge c+1$);
\item[$(B_7)$] if $r_7\ge1$ then $r_0+r_1+r_2+r_3+r_4\ge7$; if $r_7\le7$ then $r_0+r_1+r_2+r_3+r_4\le7$.
\end{itemize}

\emph{Case 1: $r_7=0$.} If $r_2\ge1$, then $(B_2)$ gives $r_5\ge3>p_5$; so $r_2=0$. If $r_3=1$, then $(B_3)$ gives $r_0\ge3>p_0$; so $r_3=0$. Now $(B_6)$ gives $r_0+r_5\ge4$, so $r_0=r_5=2$, and $(B_0)$ requires $r_3+r_4\ge3$, while $r_3+r_4\le1$. A contradiction.

\emph{Case 2: $r_7=8$.} Since $r_5+8>3$, $(B_2)$ gives $r_2=6$; since $r_0+8>3$, $(B_3)$ gives $r_3=1$; since $r_3+r_4+8>3$, $(B_0)$ gives $r_0=2$; since $r_0+r_1+8>7$, $(B_4)$ gives $r_4=1$; since $r_4+r_5+8>7$, $(B_1)$ gives $r_1=4$; and since $r_1+r_2=10>3$, $(B_5)$ gives $r_5=2$. Now every blob is full, so the blue class is empty, a contradiction.

\emph{Case 3: $1\le r_7\le7$.} Then $(B_7)$ gives $r_0+r_1+r_2+r_3+r_4=7$.
\begin{itemize}
\item \emph{$r_1=4$.} Then $r_0+r_2+r_3+r_4=3$. By $(B_5)$, $r_1+r_2\ge4>3$ gives $r_5=2$. Since $r_2\le3$, $(B_2)$ gives $r_5+r_7\le3$, so $r_7=1$. By $(B_1)$, $r_4+2+1\ge4$, so $r_4=1$; by $(B_4)$, $r_0+4+1\ge7$, so $r_0=2$; and by $(B_0)$, $r_3+1+1\ge3$, so $r_3=1$. Then $r_0+r_2+r_3+r_4\ge4>3$, a contradiction.
\item \emph{$r_1=0$.} Then $r_0+r_2+r_3+r_4=7$, so $r_2\ge7-(2+1+1)=3$.
\begin{itemize}
\item If $r_2=6$, then $r_0+r_3+r_4=1$. If $r_4=1$, then $(B_4)$ gives $r_7\ge7$, while $(B_0)$ with $r_0=0$ gives $r_3+r_4+r_7\le3$. If $r_3=1$, then $(B_3)$ gives $r_7\ge3$, while $(B_0)$ with $r_0=0$ gives $1+r_7\le3$. If $r_0=1$, then both parts of $(B_0)$ apply and give $r_7=3$, while $(B_3)$ with $r_3=0$ requires $r_0+r_7=4\le3$. Each is a contradiction.
\item If $3\le r_2\le5$, then both parts of $(B_2)$ apply and give $r_5+r_7=3$, so $r_7\le3$. If $r_4=1$, then $(B_4)$ requires $r_0+r_7\ge7$, but $r_0+r_7\le5$; so $r_4=0$ and $r_0+r_3=7-r_2\ge2$. If $r_3=0$, then $r_0=2$ and $r_2=5$; $(B_5)$ gives $r_5=2$, so $r_7=1$, and $(B_0)$ requires $r_3+r_4+r_7=1\ge3$. If $r_3=1$, then $r_0=6-r_2$; as $r_0\le2$, this gives $r_2\ge4$, and as $r_2\le5$, it gives $r_0\ge1$. Now $(B_5)$ gives $r_5=2$, so $r_7=1$, and $(B_0)$ requires $r_3+r_4+r_7=2\ge3$. Each is a contradiction.
\end{itemize}
\end{itemize}
Every case leads to a contradiction, so $G_{28}$ has no internal partition.
\end{proof}

The computer confirms Theorem~\ref{prop:d14} in five independent ways, and gives the vertex-connectivity of $G_{28}$, which is $11$ (Appendix~\ref{app:comp}). The graph $G_{28}$ contains $K_4$ (in $B_1$ and in $B_6$), as every counterexample to Conjecture~\ref{conj:BL4} with $d\ge4$ must contain $K_4$ or $K_4$ minus an edge~\cite[Corollary~2.3]{linial-2020-asymptotically}; so does every graph constructed below: in the graphs of Theorem~\ref{thm:Tc} the two ends of an edge of $M$ and two adjacent vertices of their common neighbourhood in $R$ form a $K_4$, and every other graph has a complete blob with at least $7$ vertices.

\subsection{Degrees \texorpdfstring{$d\equiv2\pmod4$}{d = 2 mod 4} on \texorpdfstring{$2d+1$}{2d+1} vertices}\label{subsec:Tc}
The next construction covers $d=10$ and every larger $d\equiv2\pmod4$, on $2d+1$ vertices. Its graphs have three layers, as in Section~\ref{subsec:boundary}, with cliques of size $2$ in the middle layer; the obstruction is then a parity argument, and the third layer need not be built by a cyclic pattern.

\begin{definition}\label{def:SMR}
Let $c\ge5$ be odd. A graph $G$ is an \emph{$(S,M,R)$-graph with parameter $c$} if $V(G)$ is the disjoint union of sets $S$, $M$ and $R$ with $|S|=c+1$, $|M|=2c$ and $|R|=c$, such that
\begin{enumerate}
\item[(i)] $S$ is independent, and every vertex of $S$ is adjacent to every vertex of $M$ and to no vertex of $R$;
\item[(ii)] $M$ induces $c$ disjoint edges $P_1,\dots,P_c$, and the two ends of each $P_i$ have the same set $W_i$ of neighbours in $R$, with $|W_i|=c-2$;
\item[(iii)] $R$ induces a $4$-regular graph, and every vertex of $R$ lies in exactly $c-2$ of the sets $W_1,\dots,W_c$.
\end{enumerate}
\end{definition}

For $c\ge5$ odd, let $T(c)$ be the graph with vertices $s_0,\dots,s_c$, $m_i$, $m'_i$ and $\rho_i$ for $i\in\Z_c$, whose edges are: $s_km_i$ and $s_km'_i$ for all $k$ and $i$; $m_im'_i$ for all $i$; $\rho_i\rho_{i+1}$ and $\rho_i\rho_{i+2}$ for all $i$; and $m_i\rho_j$, $m'_i\rho_j$ for $j\in\{i,i+1,\dots,i+c-3\}$. All indices of $m$, $m'$ and $\rho$ are taken modulo $c$. With $S=\{s_0,\dots,s_c\}$, $P_i=m_im'_i$, $R=\{\rho_i\}$ and $W_i=\{\rho_i,\dots,\rho_{i+c-3}\}$, the conditions of Definition~\ref{def:SMR} hold: $W_i$ consists of $c-2<c$ consecutive vertices of $R$, so $|W_i|=c-2$; the vertex $\rho_j$ lies in $W_i$ exactly for $i\in\{j-c+3,\dots,j\}$, that is, for $c-2$ values of $i$; and $R$ induces the circulant graph with connection set $\{\pm1,\pm2\}$, which is $4$-regular because $c\ge5$.

Let $G_{10}=H_{10}[p;C]$, where $H_{10}$ has the vertex set $\{0,\dots,9\}$ and the edges
\[
\begin{gathered}
05,\ 06,\ 08,\ 15,\ 17,\ 18,\ 19,\ 25,\ 27,\ 28,\ 29,\ 36,\\ 37,\ 38,\ 46,\ 48,\ 49,\ 56,\ 57,\ 59,\ 67,\ 69,\ 79,
\end{gathered}
\]
$p=(2,2,2,2,2,1,2,1,6,1)$ and $C=\{0,1,2,3,4,6\}$. It is an $(S,M,R)$-graph with $c=5$: take $S=B_8$, let $P_1,\dots,P_5$ be the complete blobs $B_0,\dots,B_4$, and let $R=B_5\cup B_6\cup B_7\cup B_9$. Indeed $N(8)=\{0,1,2,3,4\}$ and $8\notin C$, which gives~(i); there are no edges among $0,\dots,4$, and the sets $W_i$ are $B_5\cup B_6$, $B_5\cup B_7\cup B_9$, $B_5\cup B_7\cup B_9$, $B_6\cup B_7$ and $B_6\cup B_9$, each with $3$ vertices, which gives~(ii); and $R$ induces $K_5$, since $5,6,7,9$ are pairwise adjacent in $H_{10}$ and $B_6$ is complete, while the vertices of $B_5$, $B_6$, $B_7$ and $B_9$ lie in the sets $W_i$ for $i$ in $\{1,2,3\}$, $\{1,4,5\}$, $\{2,3,4\}$ and $\{2,3,5\}$ respectively, which gives~(iii). Two of the pairs of $G_{10}$ have the same neighbourhood in $R$, while the sets $W_i$ of $T(5)$ are distinct; the graphs $G_{10}$ and $T(5)$ are not isomorphic (computed).

\begin{theorem}\label{thm:Tc}
Let $c\ge5$ be odd and $d=2c$. Every $(S,M,R)$-graph with parameter $c$ is a connected $d$-regular graph on $2d+1$ vertices, its complement is connected, and it has no internal partition. In particular $G_{10}$ is a connected $10$-regular graph on $21$ vertices without an internal partition, and for every $d\equiv2\pmod4$ with $d\ge10$ the graph $T(d/2)$ is a connected $d$-regular graph on $2d+1$ vertices without an internal partition.
\end{theorem}

\begin{proof}
A vertex of $S$ has the $2c$ neighbours $M$. A vertex of $P_i$ has its partner, the $c+1$ vertices of $S$ and the $c-2$ vertices of $W_i$, in total $2c$. A vertex of $R$ has $4$ neighbours in $R$ and, by~(iii), $2(c-2)$ in $M$, in total $2c$. So $G$ is $d$-regular, and it has $(c+1)+2c+c=4c+1=2d+1$ vertices. It is connected: $S\cup M$ induces a connected graph, since $S$ is complete to $M$, and every vertex of $R$ has a neighbour in $M$. As in the proof of Theorem~\ref{thm:Gqru}, the complement is connected because $n>2d$.

Suppose that $G$ has an internal partition, and call the vertices of one class red and the others blue. A vertex needs at least $c$ neighbours of its own colour.

\emph{Step 1: each $P_i$ is monochromatic.} Let $P_i=vv'$. The two vertices have the same $2c-1$ neighbours other than each other. If $v$ were red and $v'$ blue, then $v$ would need at least $c$ red neighbours and $v'$ at least $c$ blue neighbours among these $2c-1$ vertices, which is impossible. So $|M\cap\text{red}|$ is even.

\emph{Step 2: $S$ is monochromatic.} Every vertex of $S$ has exactly the neighbours $M$, and $|M|=2c$. A red vertex of $S$ needs $|M\cap\text{red}|\ge c$, and a blue one needs $|M\cap\text{red}|\le c$. If $S$ had vertices of both colours, then $|M\cap\text{red}|=c$, which is odd, contrary to Step~1. Exchanging the colours if necessary, we may assume that $S$ is blue.

\emph{Step 3: $M$ is blue.} A red vertex of $P_i$ has no red neighbour in $S$, so at most $1+|W_i|=c-1<c$ red neighbours.

\emph{Step 4: $R$ is blue.} A red vertex of $R$ has no red neighbour in $S\cup M$, so at most $4<c$ red neighbours, since $c\ge5$.

So every vertex is blue, and the red class is empty, a contradiction. The statements about $G_{10}$ and $T(c)$ follow, since both are $(S,M,R)$-graphs, with $c=5$ and with $c=d/2$, which is odd and at least $5$ when $d\equiv2\pmod4$ and $d\ge10$.
\end{proof}

The hypothesis that $c$ is odd is used only in Step~2, and $c\ge5$ only in Step~4 and in the definition of $T(c)$. For $c=4$ and $c=6$, that is, for $d=8$ and $d=12$, Step~2 fails, so this argument says nothing about these degrees; $d=12$ is settled by Theorem~\ref{thm:J}, and $d=8$ remains open. Since $n=2d+1<2d+2$, the graphs of Theorem~\ref{thm:Tc} are not seeds in the sense of Section~\ref{subsec:cover}: their clique blow-ups $G[K_s]$ with $s\ge3$ have fewer than $2d'$ vertices.

\subsection{Families without divisibility conditions}\label{subsec:parityfree}
The next four families need no hypothesis on their parameter. Each has several complete blobs, which are monochromatic by Corollary~\ref{cor:clique}; for a complete blob $B_i$ we write ``$B_i$ is full'' or ``$B_i$ is empty'', and Lemma~\ref{lem:blob}(1)(C) says that a full complete blob needs $F_i+p_i\ge c+1$ and an empty one needs $F_i\le c$.

\subsubsection*{The family $W(q,T)$}
Let $q\in\{2,3\}$ and $T\ge3$, and put $c=(6-q)T-1$, $d=2c$ and $s=(4-q)T$; so $qs=c+1$ and $s=c+1-2T$ for both values of $q$. Let $W(q,T)$ be the blow-up with independent blobs $X$, $I_6$, $I_7$ and complete blobs $K_3$, $K_4$, $K_5$, $Q_1,\dots,Q_q$, with edges
\[
\begin{gathered}
XK_3,\quad XK_5,\quad XI_7,\quad K_3I_6,\quad K_4I_7,\\ Q_iK_4,\quad Q_iK_5,\quad Q_iI_6,\quad Q_iI_7\qquad(1\le i\le q),
\end{gathered}
\]
no edges between distinct $Q_i$, and sizes
\[
\begin{gathered}
|X|=c+1-T,\quad |K_3|=c-1,\quad |K_4|=T-2,\quad |K_5|=T-1,\\
|I_6|=T+1,\quad |I_7|=c+2-T,\quad |Q_i|=s.
\end{gathered}
\]
For $q=3$ the degree is $d=6T-2$, and $W(3,T)$ runs over all $d\equiv4\pmod6$ with $d\ge16$; for $q=2$ it is $d=8T-2$, and $W(2,T)$ runs over all $d\equiv6\pmod8$ with $d\ge22$.

\begin{theorem}\label{thm:W}
For $q\in\{2,3\}$ and $T\ge3$, the graph $W(q,T)$ is a connected $d$-regular graph on $2d+T+1$ vertices, with $d=2c=2(6-q)T-2$, and it has no internal partition. In particular $W(3,3)$ is a connected $16$-regular graph on $36$ vertices without an internal partition.
\end{theorem}

\begin{proof}
All sizes are positive since $T\ge3$. The degrees are
\begin{align*}
X&:\ (c-1)+(T-1)+(c+2-T), \\
K_3&:\ (c+1-T)+(T+1)+(c-2),\\
K_4&:\ (c+2-T)+qs+(T-3), \\
K_5&:\ (c+1-T)+qs+(T-2),\\
I_6&:\ (c-1)+qs, \\
I_7&:\ (c+1-T)+(T-2)+qs,
\end{align*}
and $Q_i$: $(T-2)+(T-1)+(T+1)+(c+2-T)+(s-1)$,
and by $qs=c+1$ and $s=c+1-2T$ each of them equals $2c$.
The number of vertices is $(c+1-T)+(c-1)+(T-2)+(T-1)+(T+1)+(c+2-T)+(c+1)=4c+T+1=2d+T+1$. The base graph is connected, since $X\,K_3\,I_6\,Q_1\,K_4\,I_7\,X$ is a cycle, $K_5$ is adjacent to $X$, and every $Q_i$ is adjacent to $K_4$.

Suppose that $W(q,T)$ has an internal partition, and call one class red. Exchanging the colours if necessary, we may assume that $K_3$ is full. Write $x=r_X$, $y_6=r_{I_6}$, $y_7=r_{I_7}$, $R_4=r_{K_4}\in\{0,T-2\}$, $R_5=r_{K_5}\in\{0,T-1\}$, and $S=fs$, where $f$ is the number of full blobs $Q_i$. Lemma~\ref{lem:blob}(1) gives:
\begin{itemize}
\item[$(K_3)$] $x+y_6\ge2$ \quad(since $F_{K_3}+|K_3|=x+y_6+c-1\ge c+1$);
\item[$(X)$] $F_X=(c-1)+R_5+y_7$: if $x\ge1$ then $R_5+y_7\ge1$; if $x\le|X|-1$ then $R_5+y_7\le1$;
\item[$(I_6)$] $F_{I_6}=(c-1)+S$: if $y_6\ge1$ then $S\ge1$; if $y_6\le T$ then $S\le1$;
\item[$(I_7)$] $F_{I_7}=x+R_4+S$, compared with $c$;
\item[$(K_4)$] if $K_4$ is full then $y_7+S\ge c+3-T$; if it is empty then $y_7+S\le c$;
\item[$(K_5)$] if $K_5$ is full then $x+S\ge c+2-T$; if it is empty then $x+S\le c$;
\item[$(Q)$] if some $Q_i$ is full then $R_4+R_5+y_6+y_7\ge c+1-s$; if some $Q_i$ is empty then $R_4+R_5+y_6+y_7\le c$.
\end{itemize}
Note that $s\ge T\ge3$ and $c-T-s=T-1$. Since $S$ is $0$ or at least $s\ge2$, $(I_6)$ shows that $I_6$ is empty if $S=0$ and full if $S>0$.

\emph{Case A: $S=0$.} Then $y_6=0$, and $(K_3)$ gives $x\ge2$. If $K_5$ were full, $(K_5)$ would give $x\ge c+2-T>|X|$; so $R_5=0$. As $x\ge1$, $(X)$ gives $y_7\ge1$, so $I_7$ has a red vertex and needs $x+R_4\ge c$. But $x+R_4\le(c+1-T)+(T-2)=c-1$, a contradiction.

\emph{Case B: $S\ge s$.} Then $I_6$ is full, $y_6=T+1$.
\begin{itemize}
\item \emph{$K_5$ is full,} $R_5=T-1\ge2$. By $(X)$, $X$ has no blue vertex, so $x=c+1-T$. Then $F_{I_7}\ge c+1-T+s\ge c+1$, so $I_7$ is full; $y_7+S\ge c+2-T+s>c$, so $K_4$ is full by $(K_4)$; and $R_4+R_5+y_6+y_7=(T-2)+(T-1)+(T+1)+(c+2-T)=c+2T>c$, so every $Q_i$ is full by $(Q)$. Now every blob is full, so the blue class is empty, a contradiction.
\item \emph{$K_5$ is empty.} Then $x+S\le c$, so $x\le c-s\le c-T$. Some $Q_i$ is full, so $(Q)$ gives $R_4+y_7\ge c+1-s-(T+1)=T-1$. If $y_7\ge2$, then $(X)$ shows that $X$ has no blue vertex, so $x=c+1-T>c-T$, a contradiction. So $y_7\le1$, hence $R_4\ge T-2\ge1$, so $K_4$ is full, and $(K_4)$ gives $S\ge c+3-T-y_7\ge c+2-T$. Since $y_7\le1<|I_7|$, the blob $I_7$ has a blue vertex, so $x+(T-2)+S\le c$, that is, $x+S\le c+2-T$. Hence $x=0$ and $S=c+2-T$. For $q=3$ this reads $fT=2T+1$, and for $q=2$ it reads $2fT=3T+1$; in both cases $T$ divides $1$, contrary to $T\ge3$.
\end{itemize}
Every case leads to a contradiction.
\end{proof}

\subsubsection*{The family $D_{30}(t)$}
Let $H_3$ be the graph with vertex set $\{0,\dots,7\}$ and edges
\[
03,\ 04,\ 06,\ 07,\ 14,\ 15,\ 17,\ 25,\ 26,\ 36,\ 37,\ 46,\ 47,\ 57,
\]
and for $t\ge1$ let
\[
D_{30}(t)=H_3\bigl[(4t+1,\,4t-1,\,14t,\,8t-1,\,4t,\,10t+1,\,6t,\,12t+1);\{1,2,3,4\}\bigr].
\]

\begin{theorem}\label{thm:D30}
For every $t\ge1$, $D_{30}(t)$ is a connected $30t$-regular graph on $62t+1=2d+2t+1$ vertices without an internal partition.
\end{theorem}

\begin{proof}
The neighbourhoods are $N(0)=\{3,4,6,7\}$, $N(1)=\{4,5,7\}$, $N(2)=\{5,6\}$, $N(3)=\{0,6,7\}$, $N(4)=\{0,1,6,7\}$, $N(5)=\{1,2,7\}$, $N(6)=\{0,2,3,4\}$ and $N(7)=\{0,1,3,4,5\}$, and the blobs $B_1,\dots,B_4$ are complete. The degrees are
\begin{align*}
B_0&:\ (8t-1)+4t+6t+(12t+1), & B_2&:\ (10t+1)+6t+(14t-1),\\
B_1&:\ \rlap{$4t+(10t+1)+(12t+1)+(4t-2),$} &&\\
B_3&:\ \rlap{$(4t+1)+6t+(12t+1)+(8t-2),$} &&\\
B_5&:\ (4t-1)+14t+(12t+1), & B_6&:\ (4t+1)+14t+(8t-1)+4t,\\
B_4&:\ \rlap{$(4t+1)+(4t-1)+6t+(12t+1)+(4t-1),$} &&\\
B_7&:\ \rlap{$(4t+1)+(4t-1)+(8t-1)+4t+(10t+1),$} &&
\end{align*}
each equal to $30t$, and the sizes add up to $62t+1$. The base graph is connected: $0$ is adjacent to $3,4,6,7$, and $1\sim4$, $2\sim6$, $5\sim2$.

Suppose that $D_{30}(t)$ has an internal partition, call one class red, and let $r_i$ be the number of red vertices in $B_i$; $c=15t$. For $i\in\{1,2,3,4\}$, $r_i\in\{0,p_i\}$, and exchanging the colours if necessary we may assume that $B_2$ is full, $r_2=14t$. Put $Y=r_0+r_3+r_4$. Lemma~\ref{lem:blob}(1) gives:
\begin{itemize}
\item[$(B_2)$] $r_5+r_6\ge t+1$;
\item[$(B_5)$] $F_5=r_1+14t+r_7$: if $r_5\ge1$ then $r_1+r_7\ge t$; if $r_5\le10t$ then $r_1+r_7\le t$;
\item[$(B_6)$] $F_6=14t+Y$: if $r_6\ge1$ then $Y\ge t$; if $r_6\le6t-1$ then $Y\le t$;
\item[$(B_0)$, $(B_7)$] $F_0=r_3+r_4+r_6+r_7$ and $F_7=r_0+r_1+r_3+r_4+r_5$, compared with $c$;
\item[$(B_1)$] if $B_1$ is full then $r_4+r_5+r_7\ge11t+2$; if it is empty then $r_4+r_5+r_7\le15t$;
\item[$(B_3)$] if $B_3$ is full then $r_0+r_6+r_7\ge7t+2$; if it is empty then $r_0+r_6+r_7\le15t$;
\item[$(B_4)$] if $B_4$ is full then $r_0+r_1+r_6+r_7\ge11t+1$; if it is empty then $r_0+r_1+r_6+r_7\le15t$.
\end{itemize}

\emph{Case 1: $B_1$ is full,} $r_1=4t-1>t$. By $(B_5)$, $B_5$ has no blue vertex, so $r_5=10t+1$, and then $F_7=Y+14t$; so $B_6$ and $B_7$ obey the same rule: a red vertex needs $Y\ge t$, and a blue vertex needs $Y\le t$.
\begin{itemize}
\item \emph{$B_3$ full.} Then $Y\ge8t-1>t$, so $B_6$ and $B_7$ are full. Then $F_0\ge(8t-1)+6t+(12t+1)=26t>c$, so $B_0$ is full; and $r_0+r_1+r_6+r_7=26t+1>15t$, so $B_4$ is full by $(B_4)$. Every blob is full, a contradiction.
\item \emph{$B_3$ empty, $B_4$ full.} Then $Y\ge4t>t$, so $B_6$ and $B_7$ are full, and $r_6+r_7=18t+1>15t$ contradicts $(B_3)$.
\item \emph{$B_3$ and $B_4$ empty.} By $(B_4)$, $r_0+r_6+r_7\le15t-(4t-1)=11t+1$. If $r_0\ge1$, then $(B_0)$ requires $r_6+r_7=F_0\ge15t>11t+1$, a contradiction. So $r_0=0$ and $Y=0<t$, and $B_6$ and $B_7$ are empty. Then $r_4+r_5+r_7=10t+1<11t+2$, contrary to $(B_1)$.
\end{itemize}

\emph{Case 2: $B_1$ is empty,} $r_1=0$. Then $(B_1)$ gives $r_4+r_5+r_7\le15t$, and $(B_5)$ reads: a red vertex of $B_5$ needs $r_7\ge t$, and a blue one needs $r_7\le t$.
\begin{itemize}
\item \emph{$B_3$ full.} Then $Y>t$, so $B_6$ is full, $r_6=6t$, and $(B_3)$ gives $r_0+r_7\ge t+2$.
\begin{itemize}
\item If $B_4$ is full, then $F_0=18t-1+r_7>c$, so $B_0$ is full, and $F_7=16t+r_5>c$, so $B_7$ is full; then $r_4+r_5+r_7\ge4t+12t+1>15t$, contrary to $(B_1)$.
\item If $B_4$ is empty, then $F_0=14t-1+r_7$, so a red vertex of $B_0$ needs $r_7\ge t+1$ and a blue one needs $r_7\le t+1$. If $r_7\le t$, then $r_0=0$ and $r_0+r_7\le t<t+2$. If $r_7=t+1$, then $B_5$ has no blue vertex, $r_5=10t+1$, and $F_7=r_0+18t>c$, so $B_7$ is full and $r_7=12t+1\ne t+1$. If $r_7\ge t+2$, then $B_0$ and $B_5$ are full, so $F_7>c$ and $B_7$ is full, and $r_4+r_5+r_7=22t+2>15t$, contrary to $(B_1)$.
\end{itemize}
\item \emph{$B_3$ empty, $B_4$ full.} Then $Y\ge4t>t$, so $B_6$ is full, and $(B_4)$ gives $r_0+r_7\ge5t+1$; as $r_0\le4t+1$, $r_7\ge t$. If $r_7>t$, then $B_5$ is full, and $(B_1)$ gives $4t+(10t+1)+r_7\le15t$, so $r_7\le t-1$, a contradiction. If $r_7=t$, then $r_0\ge4t+1$, so $B_0$ is full, and $(B_0)$ requires $F_0=4t+6t+t\ge15t$, a contradiction.
\item \emph{$B_3$ and $B_4$ empty.} Suppose that $r_7\ge1$. Then $(B_7)$ requires $r_0+r_5\ge15t$, so $r_0\ge5t-1>t$, hence $Y>t$ and $B_6$ is full; as $B_0$ has a red vertex, $(B_0)$ gives $6t+r_7\ge15t$, so $r_7\ge9t$, and $r_0+r_6+r_7\ge20t-1>15t$, contrary to $(B_3)$. So $r_7=0$; by $(B_5)$, $r_5=0$, and $(B_2)$ gives $r_6\ge t+1$. By $(B_6)$, $Y=r_0\ge t\ge1$, and then $(B_0)$ requires $r_6+r_7\ge15t$, so $r_6\ge15t>6t$, a contradiction.
\end{itemize}
Every case leads to a contradiction.
\end{proof}

\subsubsection*{The family $D_{12}(t)$}
Let $H_4$ be the graph with vertex set $\{0,\dots,8\}$ and edges
\[
03,\ 05,\ 06,\ 07,\ 14,\ 16,\ 17,\ 27,\ 28,\ 35,\ 36,\ 38,\ 47,\ 48,\ 58,\ 68,
\]
and for $t\ge0$ let
\[
\begin{gathered}
D_{12}(t)=H_4\bigl[p(t);\{1,2,5,6,7\}\bigr],\quad\text{where}\\
p(t)=(t+4,\,t+1,\,t+2,\,2t+7,\,4t+14,\,3t+7,\,2t+6,\,5t+16,\,6t+19).
\end{gathered}
\]

\begin{theorem}\label{thm:D12}
For every $t\ge0$, $D_{12}(t)$ is a connected $(12t+36)$-regular graph on $25t+76=2d+t+4$ vertices without an internal partition. So Conjecture~\ref{conj:BL4} fails for every $d\equiv0\pmod{12}$ with $d\ge36$.
\end{theorem}

\begin{proof}
The neighbourhoods are $N(0)=\{3,5,6,7\}$, $N(1)=\{4,6,7\}$, $N(2)=\{7,8\}$, $N(3)=\{0,5,6,8\}$, $N(4)=\{1,7,8\}$, $N(5)=\{0,3,8\}$, $N(6)=\{0,1,3,8\}$, $N(7)=\{0,1,2,4\}$ and $N(8)=\{2,3,4,5,6\}$, and the blobs $B_1$, $B_2$, $B_5$, $B_6$, $B_7$ are complete. The degrees are
\begin{align*}
B_0&:\ (2t+7)+(3t+7)+(2t+6)+(5t+16),\\
B_1&:\ (4t+14)+(2t+6)+(5t+16)+t,\\
B_2&:\ (5t+16)+(6t+19)+(t+1),\\
B_3&:\ (t+4)+(3t+7)+(2t+6)+(6t+19),\\
B_4&:\ (t+1)+(5t+16)+(6t+19),\\
B_5&:\ (t+4)+(2t+7)+(6t+19)+(3t+6),\\
B_6&:\ (t+4)+(t+1)+(2t+7)+(6t+19)+(2t+5),\\
B_7&:\ (t+4)+(t+1)+(t+2)+(4t+14)+(5t+15),\\
B_8&:\ (t+2)+(2t+7)+(4t+14)+(3t+7)+(2t+6),
\end{align*}
where the last term for a complete blob counts the other vertices of the blob; each equals $12t+36$, and the sizes add up to $25t+76$. The base graph is connected, since $2\,7\,0\,3\,8\,4\,1\,6$ is a path and $5\sim0$. For $t=0$ the blob $B_1$ is a single vertex, and Lemma~\ref{lem:blob} and Corollary~\ref{cor:clique} hold for it trivially.

Suppose that $D_{12}(t)$ has an internal partition, call one class red, and let $r_i$ be the number of red vertices in $B_i$; $c=6t+18$. For $i\in\{1,2,5,6,7\}$, $r_i\in\{0,p_i\}$, and exchanging the colours if necessary we may assume that $B_7$ is full, $r_7=5t+16$; then $c-r_7=t+2$. A full complete blob $B_i$ needs $F_i\ge c+1-p_i$, and Lemma~\ref{lem:blob}(1) gives:
\begin{itemize}
\item[$(B_0)$] $F_0=r_3+r_5+r_6+r_7$: if $r_0\ge1$ then $r_3+r_5+r_6\ge t+2$; if $r_0\le t+3$ then $r_3+r_5+r_6\le t+2$;
\item[$(B_1)$] $F_1=r_4+r_6+r_7$: if $B_1$ is full then $r_4+r_6\ge2$; if it is empty then $r_4+r_6\le t+2$;
\item[$(B_2)$] $F_2=r_7+r_8$: if $B_2$ is full then $r_8\ge1$; if it is empty then $r_8\le t+2$;
\item[$(B_3)$, $(B_8)$] $F_3=r_0+r_5+r_6+r_8$ and $F_8=r_2+r_3+r_4+r_5+r_6$, compared with $c$;
\item[$(B_4)$] $F_4=r_1+r_7+r_8$: if $r_4\ge1$ then $r_1+r_8\ge t+2$; if $r_4\le4t+13$ then $r_1+r_8\le t+2$;
\item[$(B_5)$] $F_5=r_0+r_3+r_8$: if $B_5$ is full then $F_5\ge3t+12$; if it is empty then $F_5\le c$;
\item[$(B_6)$] $F_6=r_0+r_1+r_3+r_8$: if $B_6$ is full then $F_6\ge4t+13$; if it is empty then $F_6\le c$;
\item[$(B_7)$] $r_0+r_1+r_2+r_4\ge t+3$.
\end{itemize}
Since $3t+7$ and $2t+6$ exceed $t+2$, $(B_0)$ shows that \emph{if $B_5$ or $B_6$ is full, then $B_0$ is full}, $r_0=t+4$.

\emph{Case I: $B_1$ is empty,} $r_1=0$. By $(B_1)$, $r_4+r_6\le t+2<2t+6$, so $B_6$ is empty and $r_4\le t+2$. As $r_4\le t+2<4t+14$, the blob $B_4$ has a blue vertex, so $r_8\le t+2$ by $(B_4)$. Then $F_3\le(t+4)+(3t+7)+(t+2)=5t+13<c$, so $r_3=0$; $F_5\le(t+4)+(t+2)=2t+6<3t+12$, so $B_5$ is empty; $F_0=r_7=5t+16<c$, so $r_0=0$; and $F_8=r_2+r_4\le(t+2)+(t+2)<c$, so $r_8=0$. By $(B_2)$, $B_2$ is empty. Now $(B_7)$ reads $r_4\ge t+3$, contrary to $r_4\le t+2$.

\emph{Case II: $B_1$ is full,} $r_1=t+1$. Then $(B_1)$ gives $r_4+r_6\ge2$, and $(B_4)$ reads: a red vertex of $B_4$ needs $r_8\ge1$, and a blue one needs $r_8\le1$. In particular, \emph{if $r_8\ge2$ then $B_4$ is full}, $r_4=4t+14$.
\begin{itemize}
\item \emph{$B_6$ is full,} $r_6=2t+6$. Then $B_0$ is full, and $(B_6)$ gives $(t+4)+(t+1)+r_3+r_8\ge4t+13$, that is, $r_3+r_8\ge2t+8$.
\begin{itemize}
\item \emph{$B_5$ is full,} $r_5=3t+7$. Then $F_3=(t+4)+(3t+7)+(2t+6)+r_8=6t+17+r_8$. If $r_8\ge2$, then $F_3>c$, so $B_3$ is full; $B_4$ is full; $F_8\ge r_3+r_4=6t+21>c$, so $B_8$ is full; and $F_2=r_7+r_8=11t+35>c$, so $B_2$ is not empty, and it is full. Now every blob is full, so the blue class is empty, a contradiction. If $r_8=0$, then $F_3=6t+17<c$, so $r_3=0$ and $r_3+r_8=0<2t+8$. If $r_8=1$, then $r_3\ge2t+7$, so $r_3=2t+7$; $B_8$ is mixed, so $F_8=c$, but $F_8\ge r_3+r_5+r_6=7t+20>c$. Each is a contradiction.
\item \emph{$B_5$ is empty,} $r_5=0$. By $(B_5)$, $r_0+r_3+r_8\le c$, so $r_3+r_8\le5t+14$; and $F_3=3t+10+r_8$. If $r_8\ge2$, then $B_4$ is full, so $F_8\ge r_4+r_6=6t+20>c$ and $B_8$ is full, $r_8=6t+19>5t+14$. If $r_8\le1$, then $r_3\ge2t+8-r_8\ge2t+7$, so $r_3=2t+7\ge1$, and $(B_3)$ requires $F_3\ge c$, that is, $r_8\ge3t+8>1$. Each is a contradiction.
\end{itemize}
\item \emph{$B_6$ is empty,} $r_6=0$. Then $(B_1)$ gives $r_4\ge2$, so $B_4$ has a red vertex and $r_8\ge1$; and $(B_6)$ gives $r_0+(t+1)+r_3+r_8\le c$, that is, $r_0+r_3+r_8\le5t+17$.
\begin{itemize}
\item \emph{$B_5$ is full,} $r_5=3t+7$. Then $B_0$ is full, $r_0=t+4$, and $(B_5)$ and $(B_6)$ give $2t+8\le r_3+r_8\le4t+13$. If $r_8\ge2$, then $B_4$ is full, so $F_8\ge r_4+r_5=7t+21>c$ and $B_8$ is full, $r_8=6t+19>4t+13$. If $r_8=1$, then $F_3=(t+4)+(3t+7)+1=4t+12<c$, so $r_3=0$ and $r_3+r_8=1<2t+8$. Each is a contradiction.
\item \emph{$B_5$ is empty,} $r_5=0$. Now $F_0=r_3+r_7$, $F_3=r_0+r_8$ and $F_8=r_2+r_3+r_4$. If $r_8\ge2$ and $r_3\ge1$, then $(B_3)$ gives $r_0+r_8\ge c=6t+18$, and with $r_0+r_3+r_8\le5t+17$ this gives $r_3\le-t-1<0$. If $r_8\ge2$ and $r_3=0$, then $F_0=5t+16<c$, so $r_0=0$, and $F_8=r_2+r_4\le(t+2)+(4t+14)=5t+16<c$, so $r_8=0$. If $r_8=1$, then $B_8$ is mixed, so $F_8=c$; but $F_3=r_0+1\le t+5<c$, so $r_3=0$, and $F_8=r_2+r_4\le5t+16<c$. Each is a contradiction.
\end{itemize}
\end{itemize}
Every case leads to a contradiction.
\end{proof}

Every strict inequality in the proof holds for all $t\ge0$; the tightest is $F_3=6t+17<6t+18=c$ in the case $r_8=0$ with $B_5$ and $B_6$ full, which has margin $1$. The graph $D_{12}(0)$ is $36$-regular on $76$ vertices.

\subsubsection*{The family $F(q,s)$}
Let $q\in\{2,3,4,5\}$, and let $s\ge1$ be an integer with $s\equiv0\pmod4$ if $q\in\{2,4\}$ and $s$ even if $q=3$. Put $\eps=(q-1)s/4$, a positive integer, and note that $qs=4\eps+s$. Let $F(q,s)$ be the blow-up with complete blobs $K$, $Q_1,\dots,Q_q$ and independent blobs $U$, $V$, $X$, $Y$, with edges
\[
KU,\quad KV,\quad UX,\quad VY,\quad XY,\quad Q_iV,\quad Q_iX,\quad Q_iY\qquad(1\le i\le q),
\]
no edges between distinct $Q_i$, and sizes
\[
\begin{gathered}
|K|=|U|=6\eps+s+1,\quad |V|=2\eps+1,\\ |X|=8\eps+s+1,\quad |Y|=4\eps+1,\quad |Q_i|=s.
\end{gathered}
\]
In terms of $q$ and $s$, $|K|=|U|=(3q-1)s/2+1$, $|V|=(q-1)s/2+1$, $|X|=(2q-1)s+1$ and $|Y|=(q-1)s+1$. Put $c=7\eps+s+1$ and $d=2c=(7q-3)s/2+2$. Writing $s=4m$, $2m$, $4m$, $m$ for $q=2,3,4,5$, the degree is $d=22m+2$, $18m+2$, $50m+2$ and $16m+2$. So the graphs $F(2,s)$, $F(3,s)$, $F(4,s)$ and $F(5,s)$ run over all $d\equiv2$ modulo $22$, $18$, $50$ and $16$ with $d\ge24$, $20$, $52$ and $18$, respectively. In the vertex numbering $K,Q_1,Q_2,U,V,X,Y\mapsto0,\dots,6$, the graph $F(2,4t+4)$ is
\[
G_2(t)=H_2\bigl[(10t+11,\,4t+4,\,4t+4,\,10t+11,\,2t+3,\,12t+13,\,4t+5);\{0,1,2\}\bigr],
\]
where $H_2$ has the edges $03$, $04$, $14$, $15$, $16$, $24$, $25$, $26$, $35$, $46$, $56$; it is $(22t+24)$-regular on $46t+51$ vertices.

\begin{theorem}\label{thm:F}
For $q$ and $s$ as above, $F(q,s)$ is a connected $d$-regular graph on $2d+2\eps+1$ vertices, with $d=(7q-3)s/2+2$, and it has no internal partition. In particular, the graphs $G_2(t)$, $t\ge0$, have no internal partition.
\end{theorem}

\begin{proof}
Using $qs=4\eps+s$, the degrees are
\begin{align*}
K&:\ (6\eps+s)+(6\eps+s+1)+(2\eps+1), & U&:\ (6\eps+s+1)+(8\eps+s+1),\\
V&:\ (6\eps+s+1)+(4\eps+1)+qs, & X&:\ (6\eps+s+1)+(4\eps+1)+qs,\\
Y&:\ (2\eps+1)+(8\eps+s+1)+qs, &&\\
Q_i&:\ \rlap{$(s-1)+(2\eps+1)+(8\eps+s+1)+(4\eps+1),$} &&
\end{align*}
each equal to $14\eps+2s+2=2c$, and there are $2(6\eps+s+1)+(2\eps+1)+(8\eps+s+1)+(4\eps+1)+qs=30\eps+4s+5=2d+2\eps+1$ vertices. The base graph is connected, since $K\,U\,X\,Y\,V\,K$ is a cycle and every $Q_i$ is adjacent to $V$.

Suppose that $F(q,s)$ has an internal partition, and call one class red. Exchanging the colours if necessary, we may assume that $K$ is full. Let $f$ be the number of full blobs $Q_i$ and $S=fs$, and put $\Phi=r_V+r_X+r_Y$, the number of red neighbours of a vertex of $Q_i$ outside $Q_i$. Note that $c-|K|=\eps$ and $c+1-s=7\eps+2$. Lemma~\ref{lem:blob}(1) gives:
\begin{itemize}
\item[$(K)$] $r_U+r_V\ge\eps+1$;
\item[$(U)$] $F_U=|K|+r_X$: if $r_U\ge1$ then $r_X\ge\eps$; if $r_U\le|U|-1$ then $r_X\le\eps$;
\item[$(V)$] $F_V=|K|+r_Y+S$: if $r_V\ge1$ then $r_Y+S\ge\eps$; if $r_V\le2\eps$ then $r_Y+S\le\eps$;
\item[$(X)$, $(Y)$] $F_X=r_U+r_Y+S$ and $F_Y=r_V+r_X+S$, compared with $c$;
\item[$(Q)$] if some $Q_i$ is full then $\Phi\ge7\eps+2$; if some $Q_i$ is empty then $\Phi\le c$.
\end{itemize}

First we treat a configuration that occurs twice.

\emph{Claim. It is impossible that $U$ is full and $r_Y+S=\eps$.} Suppose so. As $S=fs\le\eps=(q-1)s/4<2s$, we have $f\le1$, and $f=1$ only if $s\le\eps$, that is, $q=5$. If $f=0$, then $r_Y=\eps$ and $1\le\eps\le|Y|-1$, so $Y$ is mixed and $F_Y=c$, that is, $r_V+r_X=c$; every $Q_i$ is empty, and $(Q)$ requires $\Phi=c+\eps\le c$, a contradiction. If $f=1$, then $q=5$, $\eps=s$ and $r_Y=0$; then $Y$ has a blue vertex, so $r_V+r_X+s\le c$, while the full $Q_i$ requires $\Phi=r_V+r_X\ge7\eps+2=c+1-s$, a contradiction.

\emph{Case I: $U$ is empty.} Then $(K)$ gives $r_V\ge\eps+1\ge1$, so $(V)$ gives $r_Y+S\ge\eps$, and $(U)$, applied to a blue vertex of $U$, gives $r_X\le\eps$. If $S=0$, then $r_Y\ge\eps\ge1$, so $Y$ has a red vertex and needs $F_Y=r_V+r_X\ge c$; but $r_V+r_X\le(2\eps+1)+\eps<c$. If $S>0$, then some $Q_i$ is full, and $\Phi\ge7\eps+2$; as $r_V\le2\eps+1$, $r_X\le\eps$ and $r_Y\le4\eps+1$, this forces $r_V=2\eps+1$, $r_X=\eps$ and $r_Y=4\eps+1$. Now $X$ is mixed, so $F_X=c$, that is, $S=c-4\eps-1=3\eps+s$. Then $F_Y=(2\eps+1)+\eps+(3\eps+s)=c-\eps<c$, although $Y$ is full; a contradiction.

\emph{Case II: $U$ has a red vertex.} Then $(U)$ gives $r_X\ge\eps\ge1$, so $X$ has a red vertex and
\begin{equation}\label{eq:FX}
r_U+r_Y+S\ge c.
\end{equation}
\begin{itemize}
\item \emph{$V$ is not full.} Then $(V)$ gives $r_Y+S\le\eps$, so~\eqref{eq:FX} gives $r_U\ge c-\eps=|U|$. Hence $U$ is full and $r_Y+S=\eps$, which is impossible by the Claim.
\item \emph{$V$ and $X$ are full.} Then $F_U=|K|+|X|>c$, so $U$ is full; $F_Y\ge|V|+|X|>c$, so $Y$ is full; and $\Phi=|V|+|X|+|Y|>c$, so every $Q_i$ is full. Now every blob is full, so the blue class is empty, a contradiction.
\item \emph{$V$ is full, $X$ is not full, and $U$ is mixed.} Then $(U)$ gives $r_X=\eps$, and since $X$ has vertices of both colours, $F_X=c$, that is, $r_U+r_Y+S=c$. If $r_Y\ge1$, then $(Y)$ requires $F_Y=(2\eps+1)+\eps+S\ge c$, so $S\ge c-3\eps-1=4\eps+s=qs$; as $S\le qs$, every $Q_i$ is full, $S=qs$, and $(Q)$ gives $r_Y\ge7\eps+2-(2\eps+1)-\eps=4\eps+1$. Then $r_U=c-r_Y-S\le(7\eps+s+1)-(4\eps+1)-(4\eps+s)=-\eps<1$, contrary to $U$ being mixed. If $r_Y=0$, then $\Phi=3\eps+1<7\eps+2$, so no $Q_i$ is full and $S=0$; but the full blob $V$ requires $r_Y+S\ge\eps\ge1$ by $(V)$, a contradiction.
\item \emph{$V$ is full, $X$ is not full, and $U$ is full.} Then $X$ has vertices of both colours, so $F_X=c$, that is, $|U|+r_Y+S=c$ and $r_Y+S=\eps$; this is impossible by the Claim.
\end{itemize}
Every case leads to a contradiction. The graph $G_2(t)$ is $F(2,4t+4)$.
\end{proof}

The hypothesis $q\le5$ is used only in the Claim, through $f\le1$, and through $r_Y=\eps-s=(q-5)s/4=0$ when $f=1$. For $q=6$ the same construction has internal partitions (computed; Appendix~\ref{app:comp}).

\subsection{Clique blow-ups and the covering}\label{subsec:cover}
For a graph $G$ and $s\ge1$, let $G[K_s]$ be the graph obtained by replacing every vertex of $G$ by a copy of $K_s$ and every edge by a copy of $K_{s,s}$; in the notation of Definition~\ref{def:blowup}, $G[K_s]=G[(s,\dots,s);V(G)]$.

\begin{lemma}[clique blow-up]\label{lem:blowup}
Let $G$ be a $d$-regular graph on $n$ vertices without an internal partition, with $d$ even, and let $s\ge1$ be odd. Then $G[K_s]$ is a $d'$-regular graph on $n'=sn$ vertices without an internal partition, where $d'=s(d+1)-1$ is even, and $n'-2d'-2=s(n-2d-2)$. If $G$ is connected, so is $G[K_s]$.
\end{lemma}

\begin{proof}
A vertex of $G[K_s]$ has $s-1$ neighbours in its own copy of $K_s$ and $sd$ others, so $G[K_s]$ is $d'$-regular with $d'=s(d+1)-1$, which is even since $s$ and $d+1$ are odd. The identity $n'-2d'-2=sn-2s(d+1)=s(n-2d-2)$ is immediate, and connectivity is clear. By Corollary~\ref{cor:clique}, every copy of $K_s$ is monochromatic in an internal partition of $G[K_s]$, so such a partition comes from a partition $(A,B)$ of $V(G)$ with $A,B\ne\emptyset$. Let $v\in A$ have $a$ neighbours in $A$ and $b$ in $B$, so $a+b=d$. A copy of $v$ has $(s-1)+sa$ neighbours in its own class and $sb$ in the other, so $(s-1)+sa\ge sb$, that is, $b-a\le(s-1)/s<1$, and $a\ge b$. The same holds for the vertices of $B$. So $(A,B)$ would be an internal partition of $G$, a contradiction.
\end{proof}

If $n\ge2d+2$, then $n'-2d'=s(n-2d-2)+2\ge2$, so $G[K_s]$ is again a counterexample to Conjecture~\ref{conj:BL4}, and its complement is connected. The lemma also applies to $G_{28}$, but since $G_{28}$ has $n=2d$, its blow-ups $G_{28}[K_s]$ with $s\ge3$ have $n'-2d'=2-2s<0$, so they are not counterexamples.

We prove Theorem~\ref{thm:main1}(5) by combining the arithmetic families~(a)--(d), their clique blow-ups and the four graphs of Theorem~\ref{thm:C5}.

Call an even $d$ a \emph{seed} if there is a connected $d$-regular graph on at least $2d+2$ vertices without an internal partition. By Theorem~\ref{thm:J}, every even $d\ge12$ is a seed. By Lemma~\ref{lem:blowup} and the remark after it, if $d$ is a seed then so is $s(d+1)-1$ for every odd $s\ge3$, since $n'-2d'=s(n-2d-2)+2\ge2$. Each of the graphs $G(q,r,u)$ with $q\nmid u$, $W(q,T)$, $D_{30}(t)$, $D_{12}(t)$ and $F(q,s)$ has $n-2d\ge3$, so its degree is a seed; $G_{28}$, $G_{10}$ and $T(c)$ are not seeds. Let $\mathcal D_0\subseteq\mathcal D$ be the smallest set of integers that contains the sets~(a)--(d) of Theorem~\ref{thm:main1} and contains $s(d+1)-1$ whenever it contains $d$ and $s\ge3$ is odd.

\begin{theorem}[covering]\label{thm:cover}
Every even $d\ge14$ other than $14$, $26$, $32$, $44$ and $80$ is a degree of one of the graphs of Theorems~\ref{thm:Gqru}, \ref{thm:W}, \ref{thm:D30}, \ref{thm:D12} and~\ref{thm:F}, or a clique blow-up of one of them, and lies in $\mathcal D_0$. In particular every such $d$ is a seed.
\end{theorem}

\begin{proof}
We use the following progressions, all contained in $\mathcal D_0$; in each, the hypotheses of the cited theorem are checked directly.
\begin{itemize}
\item[(P1)] $W(3,T)$, $T\ge3$: every $d\equiv4\pmod6$ with $d\ge16$.
\item[(P2)] $W(2,T)$, $T\ge3$: every $d\equiv6\pmod8$ with $d\ge22$.
\item[(P3)] $G(2,r,1)$, $r\ge1$: here $q=2\nmid1=u$ and $d=3(8r-1)-3=24r-6$, so every $d\equiv18\pmod{24}$ with $d\ge18$.
\item[(P4)] $F(5,s)$, $s\ge1$: every $d=16s+2$, that is, $d\equiv2\pmod{16}$ with $d\ge18$.
\item[(P5)] $F(3,2m)$, $m\ge1$: every $d=18m+2$, that is, $d\equiv2\pmod{18}$ with $d\ge20$.
\item[(P6)] $G(q,1,2)$, $q\ge3$: here $q\nmid2$ and $d=5(4q-1)-(2q-1)=18q-4$, so every $d\equiv14\pmod{18}$ with $d\ge50$.
\item[(P7)] $F(5,s)[K_9]$, $s\ge1$: by Lemma~\ref{lem:blowup}, $d=9(16s+3)-1=144s+26$, so every $d\equiv26\pmod{144}$ with $d\ge170$.
\item[(P8)] $D_{12}(t)$, $t\ge0$: every $d\equiv0\pmod{12}$ with $d\ge36$; and $F(2,4)$ has $d=24$.
\end{itemize}
Let $d\ge14$ be even, $d\notin\{14,26,32,44,80\}$. We split according to $d$ modulo $12$.

\emph{$d\equiv2\pmod4$.} If $d\equiv6\pmod8$, then $d\ge22$ and (P2) applies. Otherwise $d\equiv2\pmod8$, so $d\equiv2$, $10$ or $18\pmod{24}$. If $d\equiv10\pmod{24}$, then $d\equiv4\pmod6$ and $d\ge34$, and (P1) applies; if $d\equiv18\pmod{24}$, (P3) applies. If $d\equiv2\pmod{24}$, then $d\equiv2$ or $26\pmod{48}$; in the first case $d\equiv2\pmod{16}$ and $d\ge50$, and (P4) applies. In the second case $d\equiv26$, $74$ or $122\pmod{144}$. If $d\equiv74\pmod{144}$, then $d\equiv2\pmod{18}$ and $d\ge74$, and (P5) applies; if $d\equiv122\pmod{144}$, then $d\equiv14\pmod{18}$ and $d\ge122$, and (P6) applies; and if $d\equiv26\pmod{144}$, then $d\ge170$ because $d\ne26$, and (P7) applies.

\emph{$d\equiv0\pmod{12}$.} Then $d\ge24$, and (P8) applies.

\emph{$d\equiv4\pmod{12}$.} Then $d\equiv4\pmod6$ and $d\ge16$, and (P1) applies.

\emph{$d\equiv8\pmod{12}$.} If $d\in\{20,56\}$, then $d\equiv2\pmod{18}$ and (P5) applies, with the graphs $F(3,2)$ and $F(3,6)$. If $d=68$, then $d\equiv14\pmod{18}$ and (P6) applies with $q=4$. (Alternatively, $56$ and $68$ are $3(d_0+1)-1$ with the seeds $d_0=18$ and $22$.) The remaining $d\equiv8\pmod{12}$ with $d\ge14$ and $d\notin\{32,44,80\}$ satisfy $d\ge92$. Put $d_0=(d-2)/3$. Then $d_0\ge30$, $d=3(d_0+1)-1$, and $d_0\equiv2\pmod4$ because $d-2\equiv6\pmod{12}$. By the first case, $d_0$ is a seed, and so is $d$.

In every case $d$ is a seed and lies in $\mathcal D_0$; the clique blow-ups are covered by the closure of $\mathcal D_0$ under $d\mapsto s(d+1)-1$.
\end{proof}

\begin{remark}[the exceptions]\label{rem:exceptions}
This remark explains why the families~(a)--(d) and their clique blow-ups miss the degrees $26$, $32$, $44$ and $80$, which Theorem~\ref{thm:C5} below supplies separately: these numbers are not in $\mathcal D_0$. None of them satisfies one of the congruences in~(b), (c) or~(d): modulo $6$, $8$, $12$, $16$, $18$, $22$, $30$ and $50$ their residues are $(2,2,2,10,8,4,26,26)$, $(2,0,8,0,14,10,2,32)$, $(2,4,8,12,8,0,14,44)$ and $(2,0,8,0,8,14,20,30)$. For the set~(a), expand $d=(4qr-1)(2u+1)-(2q-1)$ to get the identity
\[
d+2u=2q\bigl(2r(2u+1)-1\bigr).
\]
So $d/2+u=qm$, where $q\ge2$, $q\nmid u$, and $m=2r(2u+1)-1\equiv-1\pmod{2(2u+1)}$ with $m\ge4u+1$; in particular $d/2+u\ge2(4u+1)$, that is, $u\le(d-4)/14$. For $d=26$ this leaves $u=1$, and $14$ has no divisor $m\equiv5\pmod6$ with $m\ge5$. For $d=32$: $17$ is prime, and $18=2\cdot9$ with $m=9$ forces $q=2\mid u=2$. For $d=44$: $23$ is prime, and $24$ has no divisor $\equiv9\pmod{10}$. For $d=80$: $41$ and $43$ are prime, and $42$, $44$ and $45$ have no divisor $\equiv9\pmod{10}$, $\equiv17\pmod{18}$ and $\equiv21\pmod{22}$, respectively. Finally, a clique blow-up of degree $d$ comes from degree $d_0=(d+1)/s-1$ with $s\ge3$ an odd divisor of $d+1$. For $d=26$ this gives $d_0\in\{8,2,0\}$, and for $32$, $44$ and $80$ the only candidates $d_0>8$ are $10$, $14$ and $26$, respectively ($33=3\cdot11$, $45=3\cdot15$, $81=3\cdot27$; the other odd divisors give $d_0\le8$). Every element of $\mathcal D_0$ is at least $16$, and $26\notin\mathcal D_0$ as just shown, so none of these $d_0$ lies in $\mathcal D_0$. The graphs $G_{10}$, $T(5)$, $T(7)$ and $G_{28}$ of degrees $10$ and $14$ are not seeds, since they have at most $2d+1$ vertices; for instance $G_{28}[K_3]$ is $44$-regular on $84<88$ vertices. So the four exceptions are the one $d\equiv2\pmod4$ above $14$ that the families miss, namely $26$, and the three degrees $d\equiv8\pmod{12}$ whose only possible seeds $(d-2)/3\in\{10,14,26\}$ are not provided by~(a)--(d). Once Theorem~\ref{thm:C5} gives a seed of degree $26$, the degree $80=3\cdot27-1$ also follows by a clique blow-up.
\end{remark}

\begin{remark}[a uniform certificate; computer checks]\label{rem:certificate}
Theorem~\ref{thm:cover} can also be proved without the separate argument for $d\equiv8\pmod{12}$. A single list of $14$ arithmetic progressions, each a subfamily of~(a)--(d) or a clique blow-up of one, covers every even residue modulo $720$ from $d=170$ on (Table~\ref{tab:cert} in Appendix~\ref{app:cert}). The validity of each row is checked by hand as in (P1)--(P8). The list was found by an integer program over an explicitly enumerated pool of $181$ candidate progressions, namely the subfamilies of~(a)--(d) and of their clique blow-ups with modulus dividing $720$ and starting point at most $170$ (supplementary material); within this pool no $13$ progressions suffice (computed). This minimality refers to the pool only: a single progression such as $170,172,174,\dots$ covers the same degrees but is not a family of our constructions. Independently, two programs mark the degrees $d\le10^8$ of the constructions and close them under $d\mapsto s(d+1)-1$. One enumerates the families; the other tests each $d$ separately and returns explicit parameters. They also mark $d=14$, which is settled separately by $G_{28}$ (Theorem~\ref{prop:d14}) and is not used to seed the closure. Up to $10^8$ the remaining even degrees $d\ge4$ are exactly $4$, $6$, $8$, $10$, $12$, $26$, $32$, $44$ and $80$; of these, Theorems~\ref{thm:Tc} and~\ref{thm:C5} settle $10$, $26$, $32$, $44$ and $80$. Without the family $D_{12}(t)$, the same computation leaves $28$ even degrees up to $10^8$ uncovered. The largest is $41016$, and all of them above $26$ are divisible by $4$. So Theorem~\ref{thm:D12} is what closes the residue class $0$ modulo $12$.
\end{remark}

\begin{remark}[density from one family]\label{rem:density}
The set~(a) alone already contains all even $d$ outside a set of density $0$. For $r=1$ the degrees in~(a) satisfy $2d-1=(4q-1)(4u+1)$. If $2d-1$ has a divisor $\ell\equiv1\pmod4$ with $5\le\ell\le\sqrt{2d-1}$, then $u=(\ell-1)/4$ and $q=((2d-1)/\ell+1)/4$ are integers with $q>u\ge1$, so $q\nmid u$ and $d$ lies in~(a). Let $\mathcal P$ be a finite set of primes $\ell\equiv1\pmod4$. Once $2d-1\ge(\max\mathcal P)^2$, every even $d$ such that some $\ell\in\mathcal P$ divides $2d-1$ lies in~(a). By the Chinese remainder theorem, the even $d$ with $\ell\nmid2d-1$ for all $\ell\in\mathcal P$ have density $\prod_{\ell\in\mathcal P}(1-1/\ell)$. This tends to $0$ by Dirichlet's theorem in the form $\sum_{\ell\equiv1\,(4)}1/\ell=\infty$~\cite[Chapter~7]{apostol-1976-analytic-number-theory}. Theorems~\ref{thm:J} and~\ref{thm:cover} supersede this.
\end{remark}

\subsection{Blow-ups of the \texorpdfstring{$5$}{5}-cycle and the degrees \texorpdfstring{$26$, $32$, $44$ and $80$}{26, 32, 44 and 80}}\label{subsec:C5}
The four degrees left out by the families~(a)--(d) are reached by one more construction. In it each vertex of the $5$-cycle is replaced by a class of blobs.

\begin{definition}\label{def:C5}
Let $m_A,m_B,m_K,m_X\ge1$ and $a,b,\kappa,x,y\ge1$ be integers. Let $H_5$ be the graph with the vertices $A_1,\dots,A_{m_A}$, $K_1,\dots,K_{m_K}$, $X_1,\dots,X_{m_X}$, $B_1,\dots,B_{m_B}$ and $Y$, and the edges
\[
A_iK_k,\quad K_kX_j,\quad X_jX_{j'}\ (j<j'),\quad X_jB_l,\quad B_lY,\quad YA_i
\]
for all admissible indices. Let $\Gamma=\Gamma(m_A,m_B,m_K,m_X;a,b,\kappa,x,y)$ be the blow-up of $H_5$ in which $A_i$, $K_k$ and $B_l$ are complete blobs of sizes $a$, $\kappa$ and $b$, and $X_j$ and $Y$ are independent blobs of sizes $x$ and $y$; we use the names of the vertices of $H_5$ for the blobs.
\end{definition}

So the class $A$ consists of $m_A$ disjoint copies of $K_a$, the class $K$ of $m_K$ disjoint copies of $K_\kappa$, the class $B$ of $m_B$ disjoint copies of $K_b$, the class $X$ induces a complete multipartite graph with $m_X$ parts of size $x$, and $Y$ is an independent set of size $y$; the classes are completely joined along the $5$-cycle $A\,K\,X\,B\,Y$, and there are no other edges. A vertex of $A_i$, $B_l$, $K_k$, $X_j$ and $Y$ has degree
\begin{equation}\label{eq:C5reg}
\begin{gathered}
a-1+m_K\kappa+y,\quad b-1+m_Xx+y,\quad \kappa-1+m_Aa+m_Xx,\\ m_Bb+m_K\kappa+(m_X-1)x,\quad m_Aa+m_Bb,
\end{gathered}
\end{equation}
respectively.

\begin{theorem}\label{thm:C5}
Let $d=2c$ be even, and let $m_A,m_B,m_K,m_X\ge1$ and $a,b,\kappa,x,y\ge1$ be integers such that each of the five expressions~\eqref{eq:C5reg} equals $d$ and the following hold:
\begin{itemize}
\item[(N)] $\alpha a+\beta b\ne c$ for all integers $0\le\alpha\le m_A$ and $0\le\beta\le m_B$;
\item[(Y)] $y\ge c+1$;
\item[(K0)] $\kappa\le c$;
\item[(XF)] there is no integer $\gamma$ with $0\le\gamma\le m_K$ such that $\gamma\kappa+(m_X-1)x\ge c$, and $\gamma=0$ or $m_Xx+\kappa\ge c+1$, and $\gamma=m_K$ or $m_Xx\le c$;
\item[(XM)] there are no integers $\gamma$ and $\xi$ with $0\le\gamma\le m_K$ and $1\le\xi\le x-1$ such that $(m_X-1)\xi=c-\gamma\kappa$, and $\gamma=0$ or $m_X\xi+\kappa\ge c+1$, and $\gamma=m_K$ or $m_X\xi\le c$.
\end{itemize}
Then $\Gamma$ is a connected $d$-regular graph on $n=m_Aa+m_Bb+m_K\kappa+m_Xx+y$ vertices without an internal partition. If $n>2d$, its complement is connected.
\end{theorem}

\begin{proof}
By hypothesis every vertex has degree $d$. The graph $H_5$ is connected, since every class is non-empty and consecutive classes of the $5$-cycle are completely joined; so $\Gamma$ is connected. If $n>2d$, the complement is connected, as in the proof of Theorem~\ref{thm:Gqru}.

Suppose that $\Gamma$ has an internal partition, and call one class red. Let $\alpha$, $\beta$ and $\gamma$ be the numbers of red blobs among the $A_i$, the $B_l$ and the $K_k$; by Corollary~\ref{cor:clique} the complete blobs $A_i$, $B_l$ and $K_k$ are monochromatic, so this describes their colouring. We use Lemma~\ref{lem:blob}(1).

\emph{Step 1: $Y$ is monochromatic.} A vertex of $Y$ has exactly $F_Y=\alpha a+\beta b$ red neighbours. If $Y$ had vertices of both colours, then $F_Y=c$, contrary to~(N). Exchanging the colours if necessary, we may assume that $Y$ is blue.

\emph{Step 2: the $A_i$ are blue.} The red neighbours of a vertex of $A_i$ outside $A_i$ lie in the class $K$, so a red blob $A_i$ needs $F_{A_i}+a\ge c+1$ with $F_{A_i}\le m_K\kappa$. But $m_K\kappa+a=d+1-y\le c$ by the first expression in~\eqref{eq:C5reg} and~(Y). So $\alpha=0$.

\emph{Step 3: the $B_l$ are blue.} Likewise a red blob $B_l$ needs $F_{B_l}+b\ge c+1$, where $F_{B_l}\le m_Xx$, while $m_Xx+b=d+1-y\le c$ by the second expression and~(Y). So $\beta=0$.

\emph{Step 4: the blobs $X_j$ carry a common count.} Let $r_j$ be the number of red vertices of $X_j$ and $\Sigma=\sum_jr_j$. Since the classes $B$ and $A$ are blue, a vertex of $X_j$ has $F_{X_j}=\gamma\kappa+\Sigma-r_j$ red neighbours, so a red vertex of $X_j$ needs $\gamma\kappa+\Sigma-r_j\ge c$ and a blue one needs $\gamma\kappa+\Sigma-r_j\le c$. Compare two blobs $X_j$ and $X_l$. If both are mixed, both conditions hold for each, so $r_j=\gamma\kappa+\Sigma-c=r_l$. If $X_j$ is full and $X_l$ is empty, then $\gamma\kappa+\Sigma-x\ge c\ge\gamma\kappa+\Sigma$, which is impossible since $x\ge1$. If $X_j$ is full and $X_l$ is mixed, then $r_l=\gamma\kappa+\Sigma-c\ge x$, contrary to $X_l$ being mixed. If $X_j$ is empty and $X_l$ is mixed, then $r_l=\gamma\kappa+\Sigma-c\le0$, again a contradiction. Hence the $X_j$ are all empty, or all full, or all mixed with a common count $\xi$, $1\le\xi\le x-1$. Write $\xi=0$ in the first case and $\xi=x$ in the second, so that $\Sigma=m_X\xi$ in all cases. Then:
\begin{itemize}
\item a red blob $K_k$ needs $m_X\xi+\kappa\ge c+1$, and a blue one needs $m_X\xi\le c$, since its red neighbours outside $K_k$ are the red vertices of the class $X$;
\item a red vertex of $X_j$ needs $\gamma\kappa+(m_X-1)\xi\ge c$, and a blue one needs $\gamma\kappa+(m_X-1)\xi\le c$.
\end{itemize}
Red blobs $K_k$ exist if and only if $\gamma\ge1$, and blue ones if and only if $\gamma\le m_K-1$.

\emph{Case $\xi=0$.} The classes $A$, $B$, $X$ and $Y$ are blue, so the red class lies in $K$, and $\gamma\ge1$. A red blob $K_k$ then needs $\kappa\ge c+1$, contrary to~(K0).

\emph{Case $\xi=x$.} The vertices of $X$ are red, so $\gamma\kappa+(m_X-1)x\ge c$; and $\gamma=0$ or $m_Xx+\kappa\ge c+1$; and $\gamma=m_K$ or $m_Xx\le c$. This is excluded by~(XF).

\emph{Case $1\le\xi\le x-1$.} Each $X_j$ has vertices of both colours, so $\gamma\kappa+(m_X-1)\xi=c$; together with the conditions on the blobs $K_k$ this is excluded by~(XM).

Every case leads to a contradiction, so $\Gamma$ has no internal partition.
\end{proof}

The argument of Step~4 is that of Lemma~\ref{lem:class}, with $\beta=c-\gamma\kappa$. The conditions (K0), (XF) and (XM) all follow from the simpler condition
\begin{equation}\label{eq:C5simple}
m_K\kappa+(m_X-1)x\le c-1.
\end{equation}
Indeed $\kappa\le m_K\kappa\le c-1$; for $0\le\gamma\le m_K$ we have $\gamma\kappa+(m_X-1)x\le c-1$, which excludes the first condition of~(XF); and for $1\le\xi\le x-1$ we have $\gamma\kappa+(m_X-1)\xi\le c-1<c$, which excludes the equation in~(XM).

\begin{corollary}\label{cor:C5}
For each row of Table~\ref{tab:C5}, the graph $\Gamma$ is a connected $d$-regular graph on $n\ge2d+3$ vertices, with connected complement, without an internal partition. In particular Conjecture~\ref{conj:BL4} fails for $d=26$, $32$, $44$ and $80$.
\end{corollary}

\begin{table}[ht]
\centering\small
\caption{Four graphs $\Gamma$ of Theorem~\ref{thm:C5}.}\label{tab:C5}
\begin{tabular}{@{}rccrr@{}}
\toprule
$d$ & $(m_A,m_B,m_K,m_X)$ & $(a,b,\kappa,x,y)$ & $n$ & $n-2d$\\
\midrule
$26$ & $(3,2,1,2)$ & $(4,7,9,3,14)$ & $55$ & $3$\\
$32$ & $(2,3,1,2)$ & $(7,6,9,5,17)$ & $68$ & $4$\\
$44$ & $(3,4,2,5)$ & $(8,5,6,3,25)$ & $96$ & $8$\\
$80$ & $(5,5,1,2)$ & $(7,9,24,11,50)$ & $176$ & $16$\\
\bottomrule
\end{tabular}
\end{table}

\begin{proof}
We check the hypotheses of Theorem~\ref{thm:C5} row by row. The five expressions~\eqref{eq:C5reg} are, in this order,
\begin{align*}
d=26:&\ 3+9+14,\ 6+6+14,\ 8+12+6,\ 14+9+3,\ 12+14;\\
d=32:&\ 6+9+17,\ 5+10+17,\ 8+14+10,\ 18+9+5,\ 14+18;\\
d=44:&\ 7+12+25,\ 4+15+25,\ 5+24+15,\ 20+12+12,\ 24+20;\\
d=80:&\ 6+24+50,\ 8+22+50,\ 23+35+22,\ 45+24+11,\ 35+45;
\end{align*}
each equals $d$, and the sizes add up to the given $n$. Condition~(Y) reads $14\ge14$, $17\ge17$, $25\ge23$ and $50\ge41$.

Condition~(N). For $d=26$, $c=13$: $4\alpha+7\beta=13$ forces $\beta\le1$ and then $4\alpha\in\{13,6\}$. For $d=32$, $c=16$: $7\alpha+6\beta=16$ with $\alpha\le2$ would need $6\beta\in\{16,9,2\}$. For $d=44$, $c=22$: $8\alpha+5\beta=22$ forces $\beta$ even, $\beta\in\{0,2,4\}$, and then $8\alpha\in\{22,12,2\}$. For $d=80$, $c=40$: $7\alpha+9\beta=40$ forces $\beta\le4$ and then $7\alpha\in\{40,31,22,13,4\}$. None of these is possible.

For $d=26$, $32$ and $80$, condition~\eqref{eq:C5simple} holds: $m_K\kappa+(m_X-1)x$ equals $9+3=12\le12$, $9+5=14\le15$ and $24+11=35\le39$. For $d=44$ we check (K0), (XF) and (XM) directly, with $c=22$, $m_K=2$, $\kappa=6$, $m_X=5$ and $x=3$. (K0): $\kappa=6\le22$. (XF): here $m_Xx+\kappa=21<23$, so the condition ``$\gamma=0$ or $m_Xx+\kappa\ge c+1$'' forces $\gamma=0$; then $\gamma\kappa+(m_X-1)x=12<22$. (XM): $(m_X-1)\xi=4\xi\in\{4,8\}$ for $\xi\in\{1,2\}$, while $c-\gamma\kappa\in\{22,16,10\}$ for $\gamma\in\{0,1,2\}$.

So Theorem~\ref{thm:C5} applies to all four rows, and $n-2d\ge3$ gives a connected complement.
\end{proof}

Each of the four graphs has $n\ge2d+2$, so its degree is a seed. In particular the clique blow-up of the graph of degree $26$ with $K_3$ is an $80$-regular graph on $165$ vertices without an internal partition, a second example of degree $80$. For fixed $(m_A,m_B,m_K,m_X)$ the sizes can be varied along affine rays through these four members, of degrees $d\equiv26$ and $32\pmod{94}$, $d\equiv44\pmod{438}$ and $d\equiv80\pmod{370}$; the hypotheses of Theorem~\ref{thm:C5} hold at every integral member of these rays with $d\le3000$ (computed). The members of degrees $26$, $32$ and $80$ satisfy~\eqref{eq:C5simple}; for degree $44$ the full conditions are needed, since there $m_K\kappa+(m_X-1)x=24>21$.

\subsection{Proof of Theorem~\ref{thm:main1}}\label{subsec:proofmain1}

\begin{proof}[Proof of Theorem~\ref{thm:main1}]
Parts~(1) and~(2) are Theorem~\ref{thm:boundary}, except for $d=12$ in part~(1), which is Proposition~\ref{prop:Z}. Part~(3) is Theorem~\ref{thm:J}, with $R$ given by Lemma~\ref{lem:Rexists}. Part~(4) follows for $d=10$ from Theorem~\ref{thm:boundary} since $\beta(10)=21$, and otherwise from Theorem~\ref{thm:allorders}.

For part~(5), Theorems~\ref{thm:Gqru}, \ref{thm:W}, \ref{thm:D30}, \ref{thm:D12} and~\ref{thm:F} give, for every $d$ in the sets~(a)--(d), a connected $d$-regular graph without an internal partition on $n=2d+\nu$ vertices. Here $\nu=r(2u+1)\ge3$, $T+1\ge4$, $2t+1\ge3$, $t+4\ge4$ and $2\eps+1\ge3$, respectively. For~(b), $W(3,T)$ gives $d=6T-2$, $W(2,T)$ gives $d=8T-2$ and $D_{30}(t)$ gives $d=30t$; the degrees of $F(q,s)$ in~(c) are computed above, and $D_{12}(t)$ gives~(d). As $q=2$, $r=1$ and $u$ odd give $d=14u+4$, the set~(a) contains every $d\equiv18\pmod{28}$. For the set~(e), Corollary~\ref{cor:C5} gives graphs with $\nu=n-2d\in\{3,4,8,16\}$. By Lemma~\ref{lem:blowup} and the remark after it, if $d$ has such a graph with $n\ge2d+3$, then so has $s(d+1)-1$ for every odd $s\ge3$, with $n'-2d'=s(n-2d-2)+2\ge s+2$. By induction over the construction of $\mathcal D$, every $d\in\mathcal D$ has such a graph, with at least $2d+3$ vertices. Its complement is connected because $n>2d$ (proof of Theorem~\ref{thm:Gqru}). Finally, let $d\ge16$ be even. If $d\notin\{26,32,44,80\}$, then $d\in\mathcal D_0\subseteq\mathcal D$ by Theorem~\ref{thm:cover}; otherwise $d\in\mathcal D$ by~(e).

\end{proof}

\subsection{Why the construction works}\label{subsec:why}
The family $G(q,r,u)$ illustrates how the local conditions of Lemmas~\ref{lem:blob} and~\ref{lem:class} and Corollary~\ref{cor:clique} force the colour counts.

\emph{Clique blobs are monochromatic.} For even $d$ the two conditions in~(C) of Lemma~\ref{lem:blob} are incompatible, so in an internal partition every complete blob lies in one class (Corollary~\ref{cor:clique}). The complete blob $K$ of $G(q,r,u)$ therefore acts as a single heavy vertex of weight $\kappa=c-\mu$: once its colour is fixed, it contributes $\kappa$ to the counts $F$ of its neighbours $Z_i$ and $P$. This shifts their thresholds: $P$ can contain red vertices only if $r_Y\ge\mu$, and $Z_i$ only if $X-x_i\ge\mu-S$. The sizes are chosen so that the remaining blobs cannot absorb such a shift by being full or empty: in each such case of the proof some count is pushed outside $[0,p_i]$, or one class becomes empty.

\emph{Mixed blobs give equations, and twins give equal counts.} By Lemma~\ref{lem:blob}(1), an independent blob that meets both classes must have exactly $c$ red neighbours, $F_i=c$. So every mixed independent blob turns an inequality into a linear equation in the counts. The blobs $T_1,\dots,T_q$ are pairwise adjacent and have the same other neighbours, $Z_1,\dots,Z_r$ and $Y$; by Lemma~\ref{lem:class} they are all empty, all full, or all mixed with one common count $w$, and in the last case they contribute $S=qw$ to every common neighbour.

\emph{Divisibility blocks the balance.} The blob $Y$ is adjacent to $P$ and to all the $T_j$, so it sees $F_Y=r_P+qw$. In the surviving cases $P$ is full, so $F_Y=\pi+qw$, and $Y$ is mixed, so $F_Y=c$. By (I1) this is the balancing equation $qw=u$, which has no integer solution when $q\nmid u$. So the local counts cannot all be equalised at $c$: the blob $Y$, which must be exactly balanced, receives from the class $T_1,\dots,T_q$ a multiple of $q$ where $u$ is needed. For $q\mid u$ the equation is solvable, and the internal partition of Remark~\ref{rem:evenu} is exactly this configuration: after exchanging the colours its counts are $(5,10,14,1,14,1)$ in the order $Z_1,Y,K,T_1,P,T_2$, with $Z_1$, $K$ and $P$ full and $w=1=u/q$.

\emph{Granularity instead of divisibility.} In $W(q,T)$ and $F(q,s)$ the twins $Q_1,\dots,Q_q$ are complete and pairwise non-adjacent, so each is monochromatic and their contribution $S$ to a common neighbour is a multiple of their size $s$. The balance then requires $S$ to take a value that is not such a multiple ($fT=2T+1$ or $2fT=3T+1$ in $W(q,T)$), or to lie strictly between $0$ and $s$ (the Claim in the proof of Theorem~\ref{thm:F}). This is why these families need no hypothesis on the parameter. In $D_{30}(t)$ and $D_{12}(t)$ the contradictions are comparisons of linear forms in $t$. These families have several heavy complete blobs. Once the colour of one of them is fixed ($B_2$ in $D_{30}(t)$, $B_7$ in $D_{12}(t)$), the others behave like switches: in $D_{12}(t)$, fixing whether $B_1$, $B_6$ and $B_5$ are full or empty fixes the colour of most independent blobs. Each remaining alternative is excluded by comparing a linear form in $t$ with $c$ or with a blob size. The smallest margin is $1$ ($F_3=6t+17$ against $c=6t+18$).

\emph{Blow-ups multiply degrees.} Replacing every vertex by an odd clique keeps the obstruction (Lemma~\ref{lem:blowup}) and maps $d$ to $s(d+1)-1$. With $s=3$ this sends the class $d_0\equiv2\pmod4$ onto the class $d\equiv8\pmod{12}$, which is how Theorem~\ref{thm:cover} fills that class; with $s=9$ it sends $F(5,s)$ onto the residue $26$ modulo $144$. The direct families leave out mainly the degrees divisible by $4$: those $\equiv4\pmod{12}$ are filled by $W(3,T)$, those $\equiv0\pmod{12}$ by $D_{12}(t)$, and those $\equiv8\pmod{12}$ by blow-ups. The degrees $32$, $44$ and $80$ are the ones in the last class whose only possible seeds, $10$, $14$ and $26$, are not provided by~(a)--(d) (Remark~\ref{rem:exceptions}); this is why, within part~(5) of Theorem~\ref{thm:main1}, they and $26$ need the separate construction of Theorem~\ref{thm:C5}. Theorem~\ref{thm:J} covers them directly.

\emph{Parity and a forbidden balance.} Two other constructions use the same effects in a simpler form. In an $(S,M,R)$-graph the set $S$ sees exactly the $2c$ vertices of $M$, so it can be mixed only if exactly $c$ of them are red; as $M$ is a union of complete blobs of size $2$, this number is even, and $c$ is odd. Once $S$ is monochromatic, the other layers are too light to carry the other colour. In the graphs $\Gamma$ of Theorem~\ref{thm:C5} the blob $Y$ plays the role of $S$: it sees the complete blobs of the classes $A$ and $B$, so it can be balanced only if some sum $\alpha a+\beta b$ equals $c$, and condition~(N) forbids this. The large size of $Y$, condition~(Y), then makes the classes $A$ and $B$ too light to be red, and the remaining classes $K$ and $X$ are handled as the twins $T_j$ of $G(q,r,u)$.

\emph{Connectivity instead of arithmetic.} In $J(d,R)$ the heavy complete blob is $Q$, of size $a=c-1$. Once $Q$ is red, the blobs $P$ and $T$ see $Q$ and one more class each, $U$ and $R$, with a margin of exactly one vertex: a mixed $P$ forces $r_U=1$, and a blue vertex of $T$ forces $r_R\le1$. These two switches decide everything. If $R$ has at least two red vertices, $T$ is red; if moreover exactly one vertex of $U$ is red, a red vertex of $R$ needs all its $k=c-4$ neighbours in $R$ to be red, so the red part of $R$ is closed under taking neighbours, and connectivity forces it to be empty or all of $R$. The other alternatives overshoot by a margin that does not depend on $d$. No divisibility condition enters, and the only role of $d\ge12$ is to make a connected $R$ possible.

Read in reverse, this is a recipe: take a heavy complete blob that leaves a deficit at its neighbours, a symmetric class of independent blobs whose counts must be equal when they are mixed, and a blob that sees the whole class and must be balanced exactly; then choose the sizes so that every non-mixed alternative overshoots. The proofs of Theorems~\ref{thm:famA} and~\ref{thm:famC} use the same bookkeeping with conditions~(I$'$) and~(C$'$), the size of a bisection adding one more linear equation; there a complete blob need not be monochromatic, since the two conditions in~(C$'$) are compatible.

\section{Regular graphs without weakly external bisections}\label{sec:ext}

In this section a colouring is \emph{weakly external} if every vertex $v$ has at most $\lceil d(v)/2\rceil$ like neighbours, that is, at least $(d(v)-1)/2$ unlike ones; for a $d$-regular graph with $d=2c$ even this means at most $c$ like neighbours, and Lemma~\ref{lem:blob}(2) applies. For even $d$, weakly external and external bisections of a $d$-regular graph coincide. For even order, every bisection satisfies $|A|=|B|$.

\subsection{Family A: odd order}
Let $H_A$ be the graph with vertex set $\{0,1,\dots,5\}$ and edges $02$, $04$, $05$, $13$, $14$, $15$, $24$, $25$, $35$.

\begin{theorem}\label{thm:famA}
Let $a\ge3$ be odd, and let
\[
G_A(a)=H_A\bigl[(a,\,2a+1,\,a,\,a,\,a+1,\,3a);\{4\}\bigr];
\]
so $B_4$ induces a complete graph $K_{a+1}$, and every other set $B_i$ is independent. Then $G_A(a)$ is a connected $(5a+1)$-regular graph with $9a+2$ vertices, and it has no weakly external bisection: in every partition of $V(G_A(a))$ into two classes of sizes $(9a+1)/2$ and $(9a+3)/2$, some vertex has more than $(5a+1)/2$ neighbours in its own class. Consequently, for every $d\equiv6\pmod{10}$ with $d\ge16$ there is a connected $d$-regular graph of odd order without a weakly external bisection. More precisely,

the possible absolute differences of class sizes in external colourings are
\[
 \begin{cases}
 \{a\} & a\equiv3\pmod4,\\
 \{(a+1)/2,a\} & a\equiv1\pmod4.
 \end{cases}
\]
\end{theorem}
\begin{proof}
The base contains the spanning path $0,2,4,1,3,5$. Summing the adjacent block sizes and adding the internal degree gives $5a+1$ throughout. This degree is even, so the weak and ordinary external conditions agree. Since $a\ge3$, the displayed differences are greater than one. This proves the bisection and progression assertions once the spectrum is established.
Put $c=(5a+1)/2$, $h=(a-1)/2$, and write $r_i$ for the red counts, $F_i$ for the red counts in neighbouring blocks. In an independent block red requires $F_i\le c$ and blue requires $F_i\ge c$. In block 4 red requires $F_4+r_4\le c+1$ and blue requires $F_4+r_4\ge c$.

If block 5 is red, then $3a>c$ forces blocks 0 to 3 blue and then block 4 red. This works and gives difference $a$. The colour reversal covers a blue block 5.

Otherwise orient red as the larger class. Write $s=r_0+r_2$ and $m=c-r_4-r_5$. Then $s+r_1+r_3=c$ by mixing in block 5. The difference is $a-2m$, whence $m\le h$. If $m<0$, blocks 0, 1 and 2 must be blue, giving $r_3=c>a$. If $m=0$ we are done. Thus $1\le m\le h$. Since $F_0=c-m+r_2$ and $F_2=c-m+r_0$, the pair $(r_0,r_2)$ is $(a,0),(0,a)$ or $(m,m)$. Indeed an empty block forces its opposite full and a full block forces its opposite empty, while mixing forces equality in the other count. Hence $s\in\{a,2m\}$.

Now $r_1>0$ since $s+r_3\le2a<c$. If block 1 is mixed, then $r_3=m$, so block 3 is mixed too. This gives $r_1=c-s-m$, $r_5=s+m$ and $r_4=c-s-2m\ge h+2$. But $F_4+r_4=2c-s-3m\ge c+2$, impossible for red. Thus $r_1=2a+1$ and $r_3\le m$. If $r_3>0$, mixing in block 3 gives $r_5=h$ and $r_4\ge c-2h>a+1$. Consequently $r_3=0$, so $s=h=2m$. This requires $a=4m+1$ and gives difference $(a+1)/2$. Conversely $(m,2a+1,m,0,0,c-m)$ works in this case. Indeed $F_0=F_2=F_4=F_5=c$, $F_1=c-m$ and $F_3>c$.
\end{proof}

\begin{remark}[the hypotheses on $a$]\label{rem:famAhyp}
For $a=3$ the sizes are $(3,7,3,3,4,9)$, and $G_A(3)$ is a $16$-regular graph on $29$ vertices. In agreement with the exact formula, all its weakly external partitions have classes of sizes $13$ and $16$ (Appendix~\ref{app:comp}). The hypotheses on $a$ cannot simply be dropped. For even $a$ the degree $5a+1$ is odd, and $G_A(2)$ and $G_A(4)$ do have weakly external bisections (computed). The graph $G_A(1)$ is a connected $6$-regular graph on $11$ vertices, and it has a weakly external bisection (computed).
\end{remark}

\subsection{Family C: even order}
The graphs $G_A(a)$ have odd order, and Ban and Linial state the regular case with $|A|=|B|$. The second family has even order. Let $H_C$ be the graph with vertex set $\{0,1,\dots,7\}$ and edges $03$, $04$, $06$, $07$, $14$, $15$, $16$, $25$, $26$, $27$, $35$, $36$, $47$, $57$.

\begin{theorem}\label{thm:famC}
Let $j\ge1$ be odd and $1\le f\le j$, and let $G_C(j,f)=H_C[p;\{1\}]$, where
\[
p=(3j+2,\,2j+2,\,f,\,3j+2-f,\,j+1,\,4j+3-f,\,f+j+1,\,3j+2);
\]
so that $B_1$ induces a complete graph $K_{2j+2}$ and every other set $B_i$ is independent. Then $G_C(j,f)$ is a connected $(8j+6)$-regular graph with $17j+13$ vertices, an even number, and it has no weakly external bisection, that is, no external bisection: in every partition of $V(G_C(j,f))$ into two classes of $(17j+13)/2$ vertices, some vertex has more than $4j+3$ neighbours in its own class. Consequently, for every $d\equiv14\pmod{16}$ there is a connected $d$-regular graph of even order without an external bisection.
\end{theorem}

In the proof, (I) is Lemma~\ref{lem:blob}(2)(I$'$), and (C) is~(C$'$) rewritten with $\gamma=c-F_1$.

\begin{proof}
Put $d=8j+6$, $c=d/2=4j+3$ and $h=(j+1)/2$. Since $j$ is odd, $h$ is an integer, $h\ge1$ and $p_4=2h$. A vertex of $B_i$ is adjacent to every vertex of the sets $B_{i'}$ with $ii'\in E(H_C)$ and, if $i=1$, to the $2j+1$ other vertices of $B_1$. So the vertices of $B_0$ have degree $p_3+p_4+p_6+p_7=(3j+2-f)+(j+1)+(f+j+1)+(3j+2)$, those of $B_1$ have degree $p_4+p_5+p_6+2j+1=(j+1)+(4j+3-f)+(f+j+1)+(2j+1)$, those of $B_2$ have degree $p_5+p_6+p_7=(4j+3-f)+(f+j+1)+(3j+2)$, those of $B_3$ have degree $p_0+p_5+p_6=(3j+2)+(4j+3-f)+(f+j+1)$, those of $B_4$ have degree $p_0+p_1+p_7=(3j+2)+(2j+2)+(3j+2)$, those of $B_5$ have degree $p_1+p_2+p_3+p_7=(2j+2)+f+(3j+2-f)+(3j+2)$, those of $B_6$ have degree $p_0+p_1+p_2+p_3=(3j+2)+(2j+2)+f+(3j+2-f)$, and those of $B_7$ have degree $p_0+p_2+p_4+p_5=(3j+2)+f+(j+1)+(4j+3-f)$; each of these numbers is $8j+6$. There are $\sum_ip_i=17j+13$ vertices, an even number since $j$ is odd. Every $p_i$ is positive, since $1\le f\le j$. The graph $H_C$ is connected, since it contains the path $2\,5\,1\,4\,0\,3\,6$ and the edge $07$; as in the proof of Theorem~\ref{thm:famA}, $G_C(j,f)$ is connected. Since $d$ is even, a colouring is weakly external if and only if every vertex has at most $c$ like neighbours, and since $n$ is even, a weakly external bisection is an external bisection. As $j$ runs over the odd positive integers, $d=8j+6$ runs over the positive integers $d\equiv14\pmod{16}$; so the last statement follows from the others.

Suppose that $G_C(j,f)$ has a weakly external bisection. Colour its classes red and blue; each has $n/2=(17j+13)/2=2c+h$ vertices. Let $r_i$ be the number of red vertices in $B_i$, so that $\sum_ir_i=2c+h$, and let $F_i$ be the number of red neighbours outside $B_i$ of a vertex of $B_i$:
\begin{align*}
F_0&=r_3+r_4+r_6+r_7, & F_1&=r_4+r_5+r_6, & F_2&=r_5+r_6+r_7,\\
F_3&=r_0+r_5+r_6, & F_4&=r_0+r_1+r_7, & F_5&=r_1+r_2+r_3+r_7,\\
F_6&=r_0+r_1+r_2+r_3, & F_7&=r_0+r_2+r_4+r_5.
\end{align*}
Put $e_i=F_i-c$ for $i\ne1$, and $\gamma=c-F_1$. For $i\ne1$ the set $B_i$ is independent, so a red vertex of $B_i$ has $F_i$ red neighbours and a blue vertex of $B_i$ has $d-F_i$ blue neighbours. A red vertex of $B_1$ has $F_1+r_1-1$ red neighbours, and a blue vertex of $B_1$ has $d-F_1-r_1$ blue neighbours. Hence:
\begin{itemize}
\item[(I)] Let $i\ne1$. If $r_i\ge1$, then $e_i\le0$; if $r_i\le p_i-1$, then $e_i\ge0$. So $e_i>0$ implies $r_i=0$, $e_i<0$ implies $r_i=p_i$, and $1\le r_i\le p_i-1$ implies $e_i=0$.
\item[(C)] If $r_1\ge1$, then $r_1\le\gamma+1$; if $r_1\le2j+1$, then $r_1\ge\gamma$.
\end{itemize}
Write $\Sigma=\sum_ir_i=2c+h$. Expanding the sums $F_i$ gives the following identities, which hold for every vector $(r_0,\dots,r_7)$ with this sum; each is followed by the expansion or definition it comes from.
\begin{alignat*}{2}
&\text{(E1)}\quad r_0=h+\gamma-e_5, &\quad& F_1+F_5=\Sigma-r_0;\\
&\text{(E2)}\quad r_7=h+\gamma-e_6, && F_1+F_6=\Sigma-r_7;\\
&\text{(E3)}\quad r_2+r_3=h+\gamma-e_4, && F_1+F_4=\Sigma-r_2-r_3;\\
&\text{(E4)}\quad e_3+e_5=h-r_4, && F_3+F_5=\Sigma-r_4;\\
&\text{(E5)}\quad e_0+e_7=h+r_4-r_1, && F_0+F_7=\Sigma-r_1+r_4;\\
&\text{(E6)}\quad e_4+e_5+e_6=2\gamma+r_1-3j-2, && F_4+F_5+F_6=2\bigl(\Sigma-F_1\bigr)+r_1;\\
&\text{(E7)}\quad r_5+r_6=c-\gamma-r_4, && \text{definition of }\gamma;\\
&\text{(E8)}\quad e_0=r_3+r_7-r_5-\gamma, && \text{definition of }F_0\text{, and (E7)};\\
&\text{(E9)}\quad e_7=r_0+r_2+r_4+r_5-c, && \text{definition of }F_7.
\end{alignat*}
We also use the equalities $c-2h=3j+2=p_0=p_7$, $4h=2j+2=p_1$ and $p_6=f+2h$, and the inequalities $h+j=(3j+1)/2<3j+2$ and $3h-1=(3j+1)/2>j\ge f$.

\emph{Normalisation.} Exchanging the colours gives another weakly external bisection, since $n$ is even. It replaces $F_1$ by $p_4+p_5+p_6-F_1=6j+5-F_1$, and hence $\gamma$ by $2j+1-\gamma$. One of $\gamma$ and $2j+1-\gamma$ is at most $j$, so we may assume that $\gamma\le j$, that is, $F_1\ge3j+3$.

\emph{Step 0.} If $r_1=2j+2$, then~(C) gives $2j+2\le\gamma+1\le j+1$, which is false. So $r_1\le2j+1$, and~(C) gives $r_1\ge\gamma$.

\emph{Step 1: $r_5\ge1$, and hence $e_5\le0$.} If $r_5=0$, then $F_1=r_4+r_6\le(j+1)+(f+j+1)\le3j+2$, since $f\le j$, contrary to $F_1\ge3j+3$. So $r_5\ge1$, and~(I) gives $e_5\le0$.

\emph{Case I: $1\le r_1\le2j+1$.} By~(C), $\gamma\le r_1\le\gamma+1$. So $\gamma\ge0$ and $r_1\le j+1$, and (E6) gives $e_4+e_5+e_6\le3\gamma+1-3j-2\le-1$.

\emph{I.1: $e_0=0$.} If $e_0>0$, then $r_0=0$, and (E1) gives $e_5=h+\gamma\ge1$, contrary to Step~1. Suppose that $e_0<0$, so that $r_0=3j+2$. Then (E1) gives $e_5=h+\gamma-3j-2\le h+j-3j-2<0$, so $r_5=p_5=4j+3-f$. Now (E4) gives $e_3=h-r_4-e_5\ge h-2h-(h-2j-2)=j+1>0$, so $r_3=0$. Next, (E9) gives $e_7=3j+2+r_2+r_4-f>0$, so $r_7=0$, and (E2) gives $e_6=h+\gamma$. Then (E6) gives $e_4=r_1-2h$, and (E3) gives $r_2=3h+\gamma-r_1\ge3h-1>f=p_2$, a contradiction. Hence $e_0=0$, and (E5) gives $e_7=h+r_4-r_1$.

\emph{I.2: $e_7>0$.} Then $r_7=0$, so (E2) gives $e_6=h+\gamma>0$ and $r_6=0$. By (E7), $r_5=c-\gamma-r_4$, and (E8) with $e_0=0$ gives $r_3=r_5+\gamma=c-r_4\ge c-2h=3j+2>p_3$, since $f\ge1$. A contradiction.

\emph{I.3: $e_7<0$.} Then $r_7=3j+2$, so (E2) gives $e_6=h+\gamma-3j-2<0$ and $r_6=p_6=f+j+1$. Also $r_1\ge h+r_4+1$, since $e_7<0$, and $\gamma\ge r_1-1$. So (E6) gives $e_4+e_5=\gamma+r_1-h\ge2r_1-1-h\ge h+2r_4+1>0$. Since $e_5\le0$, we get $e_4>0$ and $r_4=0$. Then (E7) gives $r_5=c-\gamma-(f+j+1)=3j+2-f-\gamma$, and (E8) with $e_0=0$ gives $0=r_3+(3j+2)-r_5-\gamma=r_3+f$. So $r_3=-f<0$, a contradiction.

\emph{I.4: $e_7=0$.} Then $r_1=h+r_4$. If $r_4=2h$, then $r_1=3h$ and $\gamma\ge r_1-1=3h-1>j$, a contradiction. Suppose that $r_4=0$. Then $r_1=h$ and $\gamma\in\{h-1,h\}$. By (E4), $e_3=h-e_5\ge h>0$, so $r_3=0$. Since $r_6\le f+j+1$, (E7) gives $r_5\ge c-h-f-j-1\ge2j+2-h=3h$, and (E8) gives $r_7=r_5+\gamma$. Then (E2) gives $e_6=h-r_5\le-2h<0$, so $r_6=f+j+1$, and (E7) gives $r_5=3j+2-f-\gamma\le p_5-1$. So $B_5$ has a blue vertex, and with Step~1 we get $e_5=0$. Now (E1) gives $r_0=h+\gamma$, and (E9) gives $0=e_7=(h+\gamma)+r_2+(3j+2-f-\gamma)-c=r_2-f-h$, so $r_2=f+h>p_2$, a contradiction. Finally, suppose that $1\le r_4\le2h-1$. Then $e_4=0$ by~(I), so $e_5+e_6\le-1$.
\begin{itemize}
\item If $e_5<0$, then $r_5=4j+3-f$, and (E9) with $e_7=0$ gives $r_0+r_2+r_4=f$. But (E1) and $\gamma\ge r_1-1=h+r_4-1$ give $r_0\ge h+\gamma+1\ge2h+r_4$, so $r_0+r_2+r_4\ge2h>f$, a contradiction.
\item Otherwise $e_5=0$. Then (E1) gives $r_0=h+\gamma$, and $e_6\le-1$ gives $r_6=f+j+1$. Now (E9) gives $r_5=c-h-\gamma-r_2-r_4$, and (E7) gives $r_6=c-\gamma-r_4-r_5=h+r_2$. So $r_2=f+j+1-h=f+h>p_2$, a contradiction.
\end{itemize}

\emph{Case II: $r_1=0$.} By~(C), $\gamma\le0$. Since $F_1\le p_4+p_5+p_6=6j+5$, also $\gamma\ge-2j-2=-4h$. By (E5), $e_0+e_7=h+r_4>0$.

\emph{II.1: $e_7>0$.} Then $r_7=0$, so $F_4=r_0\le3j+2<c$, and $B_4$ is all red: $r_4=2h$ and $e_4=r_0-c$. By (E3), $r_2+r_3=h+\gamma+c-r_0$, and $r_2+r_3\le p_2+p_3=3j+2=c-2h$; so $r_0\ge3h+\gamma$. Then (E1) gives $e_5\le-2h<0$, so $r_5=4j+3-f$, and (E4) gives $e_3=-h-e_5\ge h>0$, so $r_3=0$. Now (E8) gives $e_0=-(4j+3-f)-\gamma\le f-2j-1<0$, so $r_0=3j+2$ and $r_2=r_2+r_3=3h+\gamma$. By (E7), $r_6=f-\gamma-2h$, and by (E2), $e_6=h+\gamma$. If $B_6$ has a blue vertex, then $e_6\ge0$ by~(I), so $\gamma\ge-h$ and $r_2\ge2h=j+1>f=p_2$, a contradiction. If $B_6$ is all red, then $f-\gamma-2h=f+2h$, so $\gamma=-4h$ and $r_2=-h<0$, a contradiction.

\emph{II.2: $e_7\le0$.} Then $e_0>0$, so $r_0=0$; (E1) gives $e_5=h+\gamma$, and Step~1 gives $\gamma\le-h$. Now $F_4=r_7\le3j+2<c$, so $r_4=2h$ and $e_4=r_7-c$. By (E3), $r_2+r_3=h+\gamma+c-r_7\le3j+2=c-2h$, so $r_7\ge3h+\gamma$, and (E2) gives $e_6\le-2h<0$, so $r_6=f+2h$. Then (E7) gives $r_5=2j+1-f-\gamma$, and (E9) gives $e_7=r_2-f-\gamma-2h$. If $\gamma<-h$, then $e_5<0$, so $r_5=4j+3-f$; hence $\gamma=-4h$ and $e_7=r_2-f+2h>0$, a contradiction. If $\gamma=-h$, then (E4) gives $e_3=-h<0$, so $r_3=3j+2-f$, and (E3) gives $r_2=c-r_7-r_3=2h+f-r_7$. Then $e_7=r_2-f-h=h-r_7\le-h<0$, since $r_7\ge3h+\gamma=2h$; so $r_7=3j+2$ and $r_2=f-2j-1<0$, a contradiction.

By Step~0 and Cases~I and~II every value of $r_1$ is covered, and each case leads to a contradiction. So $G_C(j,f)$ has no weakly external bisection.
\end{proof}

\begin{remark}[the hypotheses on $j$ and $f$]\label{rem:famChyp}
For $j=f=1$ the sizes are $(5,4,1,4,2,6,3,5)$, and $G_C(1,1)$ is a $14$-regular graph on $30$ vertices; with $f=1$ the graphs $G_C(j,1)$ have degrees $14,30,46,\dots$ and orders $30,64,98,\dots$. The proof does not use condition~(I) at $B_2$. Besides making $B_2$ non-empty, the hypothesis $f\ge1$ is used in Cases~I.2 and~I.3, and $f\le j$ is used in Step~1, in Cases~I.1 and~I.4 and in Case~II. The bound $f\le j$ is sharp at $j=3$: the construction makes sense whenever $1\le f\le3j+1$, and for $j=3$ and $f=4,5,6,7$ the graph it gives has a weakly external bisection (computed). The hypothesis that $j$ is odd is used through $h$ being an integer and through the exchange of colours in the normalisation, which needs $n$ to be even.
\end{remark}

\begin{proof}[Proof of Theorem~\ref{thm:main2}]
Part~(1) is Theorem~\ref{thm:famA} and part~(2) is Theorem~\ref{thm:famC}.
\end{proof}

\subsection{Discussion}\label{subsec:discussion}
Theorem~\ref{thm:famA} disproves the regular case of the Bollob\'as--Scott conjecture, in the formulation with $\bigl||A|-|B|\bigr|\le1$ used by Scott~\cite[Conjecture~3.24]{scott-2005-judicious-partitions}, by Ji, Ma, Yan and Yu~\cite{ji-2019-judicious-bipartitions} and by Ma and Wu~\cite{ma-2026-bisections-degree-constraints}, for every $d\equiv6\pmod{10}$ with $d\ge16$. Theorem~\ref{thm:famC} disproves it for connected graphs of even order for every $d\equiv14\pmod{16}$, and therefore also the statement of Ban and Linial that every $2d$-regular graph has an external bisection with $|A|=|B|$~\cite[p.~3]{ban-2016-internal-partitions}. The counterexamples of~\cite[Proposition~1.2]{ji-2019-judicious-bipartitions} are complete $3$-partite graphs with parts of pairwise distinct sizes. Yan and Chen~\cite{yan-2024-weak-external-bisections} observe that ``none of the counterexamples are regular graphs'' and are ``inclined to believe that Conjecture 1.1 is true for all regular graphs'', and Ma and Wu, discussing the conjecture in~\cite{ma-2026-bisections-degree-constraints}, cite the counterexamples of Ji, Ma, Yan and Yu and no regular one. Every cubic graph has a bisection with $|A|=|B|$ in which every monochromatic component is a tree on at most three vertices, by a theorem of Esperet, Mazzuoccolo and Tarsi~\cite[Theorem~11]{esperet-2017-flows-bisections}, and such a bisection is weakly external; every cubic or $4$-regular graph of class~$1$ has an external bisection~\cite[Proposition~7]{ban-2016-internal-partitions}; and Yan and Chen~\cite{yan-2024-weak-external-bisections} give sufficient conditions for $4$- and $5$-regular graphs.

\begin{remark}[smaller degrees; computer-verified]\label{rem:d12}
Blow-ups of graphs on at most $9$ vertices give connected $12$-regular graphs on $40$ vertices without an external bisection. For one of them, all $\binom{39}{19}=68{,}923{,}264{,}410$ sets of $20$ vertices containing a fixed vertex were enumerated (Appendix~\ref{app:comp}). We also found two non-isomorphic connected $10$-regular graphs on $38$ vertices, with connected complement, without a weakly external bisection. One of them is the blow-up $H[p;C]$ of the graph $H$ with the vertex set $\{0,\dots,10\}$ and the edges
\[
04,\ 05,\ 09,\ 15,\ 16,\ 18,\ 26,\ 27,\ 2\text{-}10,\ 37,\ 38,\ 3\text{-}10,\ 48,\ 68,\ 7\text{-}10,\ 89,
\]
with $p=(7,3,5,1,2,6,2,4,2,2,4)$ and $C=\{4,9\}$. It has vertex-connectivity $3$ and contains no $K_4$. Its weakly external partitions have $|A|\in\{16,17,18,20,21,22\}$; there is none with $|A|=19$. Four independent programs confirm that it has no weakly external bisection; one of them enumerates all $\binom{37}{18}=17{,}672{,}631{,}900$ sets of $19$ vertices containing a fixed vertex (Appendix~\ref{app:comp}). So the least degree of a regular graph without a weakly external bisection is at most $10$.
\end{remark}

\begin{remark}[the bound of Ji, Ma, Yan and Yu]\label{rem:floor}
Ji, Ma, Yan and Yu suggest that the lower bound in the conjecture was perhaps meant to be $\lfloor(d(v)-1)/2\rfloor$ external neighbours~\cite[p.~3]{ji-2019-judicious-bipartitions}. For $d=16$ this asks for at most $9=d/2+1$ like neighbours. With this capacity the graph $G_A(3)$ has $26{,}049{,}756$ admissible partitions with classes of sizes $14$ and $15$ (computed). So $G_A(3)$ does not refute this corrected bound, and we know no regular graph that does; nor do our graphs bear on the weakening with an additive constant that Ma and Wu describe as ``widely open''~\cite{ma-2026-bisections-degree-constraints}.
\end{remark}

\section{Ban--Linial Conjecture 2}\label{sec:BL2}

\subsection{Valid colourings and duality}
Let $H$ be a graph of maximum degree at most $3$. A colouring of $V(H)$ in black and white (also written $+1$ and $-1$) is \emph{valid} if every vertex has at most one like neighbour. For cubic $H$ the valid colourings are exactly the external partitions, and an \emph{external bisection} (EB) of a cubic graph on $n$ vertices is a valid colouring with $n/2$ black vertices. The \emph{black spectrum} $\SB(H)$ is the set of the numbers of black vertices of the valid colourings of $H$. It is symmetric under $b\mapsto n-b$, and $\SB(H_1\sqcup H_2)=\SB(H_1)+\SB(H_2)$ (sumset). The \emph{charge} of a colouring $\sigma$ on a set $X$ is $\sum_{v\in X}\sigma(v)$.

\begin{lemma}[counting]\label{lem:count}
Let $H$ be cubic on $n$ vertices, and let a colouring have $b$ black vertices, $m_B$ black monochromatic edges and $m_W$ white ones. Then $m_B-m_W=\tfrac32(2b-n)$.
\end{lemma}

\begin{proof}
Counting edge ends at black vertices gives $3b=2m_B+e(B,W)$, and at white vertices $3(n-b)=2m_W+e(B,W)$. Subtract.
\end{proof}

\begin{lemma}[independence]\label{lem:bip}
Let $H$ be a cubic graph on $n$ vertices.
\begin{enumerate}
\item If $H$ has $t$ pairwise vertex-disjoint odd cycles, then $\alpha(H)\le n/2-\lceil t/3\rceil$. In particular $\alpha(H)\le n/2-1$ if $H$ is not bipartite.
\item If $\alpha(H)\ge n/2$, then $H$ is bipartite, $\alpha(H)=n/2$, and $H$ has an EB.
\end{enumerate}
\end{lemma}

\begin{proof}
(1) Let $I$ be independent with $|I|=n/2-j$. Exactly $3|I|$ edges meet $I$, so exactly $3n/2-3|I|=3j$ edges have both ends outside $I$. Every odd cycle contains such an edge, and vertex-disjoint cycles contain different ones. Hence $t\le3j$. (2) If $|I|\ge n/2$, then $j\le0$, so $j=0$ and every edge has exactly one end in $I$; thus $I$ and $V\setminus I$ are independent sets of size $n/2$, and colouring them black and white gives an EB.
\end{proof}

\begin{lemma}[duality]\label{lem:duality}
Let $H$ be a cubic graph on $n$ vertices and $G=\co H$, which is $(n-4)$-regular. Let $(A,B)$ be a partition of $V$ with $A,B\ne\emptyset$, put $\theta=|A|-|B|$, and let $\ell(v)$ be the number of $H$-neighbours of $v$ in its own part. Then $(A,B)$ is internal in $G$ if and only if $\ell(x)\le(\theta+2)/2$ for all $x\in A$ and $\ell(y)\le(2-\theta)/2$ for all $y\in B$. Consequently $\theta\in\{-2,0,2\}$ for every internal partition of $G$, and $G$ has an internal partition if and only if $H$ has an EB or $\alpha(H)\ge n/2-1$.
\end{lemma}

\begin{proof}
For $x\in A$, the vertex $x$ has $|A|-1-\ell(x)$ neighbours in $A$ and $|B|-(3-\ell(x))$ neighbours in $B$ in the graph $G$, so the condition at $x$ is $2\ell(x)\le\theta+2$; the computation for $y\in B$ is symmetric and gives $2\ell(y)\le2-\theta$. As $\ell\ge0$, this forces $-2\le\theta\le2$, and $\theta=n-2|B|$ is even. If $\theta=0$, the condition reads $\ell\le1$ everywhere, so $(A,B)$ is internal in $G$ if and only if it is an EB of $H$. If $\theta=2$, it reads $\ell(y)=0$ for $y\in B$ and $\ell(x)\le2$ for $x\in A$, that is, $B$ is independent and every vertex of $A$ has a neighbour in $B$; then $|B|=n/2-1$. The case $\theta=-2$ is symmetric. So an internal partition of $G$ gives an EB of $H$ or an independent set of size $n/2-1$. Conversely, an EB of $H$ is internal in $G$. If $H$ has no EB, then $\alpha(H)\le n/2-1$ by Lemma~\ref{lem:bip}(2); so if $\alpha(H)\ge n/2-1$, a maximum independent set $B$ has size $n/2-1$, it is maximal, hence every vertex outside it has a neighbour in it, and $(V\setminus B,B)$ is internal in $G$.
\end{proof}

The direction from an internal partition of $G$ to $H$ is~\cite[Proposition~6]{ban-2016-internal-partitions}. So an $(n-4)$-regular graph $G$ without an internal partition whose complement is connected, that is, a counterexample to~(A1), is the same as a connected cubic graph without an EB whose independence number is at most $n/2-2$.

\subsection{Forcing gadgets and cores}
Let $L_0$ be $K_{3,3}$ with parts $\{a_1,a_2,a_3\}$ and $\{b_1,b_2,b_3\}$ minus the edge $a_1b_1$, and put $u_0=a_1$, $v_0=b_1$. For $k\ge1$, let $L_k$ be obtained from $L_{k-1}$ by adding two adjacent vertices $u_k,v_k$ with $u_k\sim u_{k-1}$ and $v_k\sim v_{k-1}$. So $L_k$ has $6+2k$ vertices, and $u_k,v_k$ are its only vertices of degree $2$. Let $L'_k$ be $L_k$ together with a \emph{root} $r$ adjacent to $u_k$ and $v_k$; it has $7+2k$ vertices. These are the graphs $L_k$ and $L'_k$ of Esperet, Mazzuoccolo and Tarsi~\cite[Figure~1 and before Proposition~8]{esperet-2017-flows-bisections}; we call $L'_k$ a \emph{module}.

\begin{lemma}[{Esperet--Mazzuoccolo--Tarsi~\cite[Lemma~7]{esperet-2017-flows-bisections}}]\label{lem:EMT7}
``For any $k\ge0$, any 2-coloring of $L_k$ with no monochromatic component on more than 2 vertices is balanced and the two vertices of degree 2 are of distinct colors.''
\end{lemma}

A colouring has no monochromatic component on more than two vertices if and only if it is valid. For completeness we check Lemma~\ref{lem:EMT7} for the graphs defined above. Among any three vertices of a $4$-cycle, one is adjacent on the cycle to the other two; so in a valid colouring every $4$-cycle has two vertices of each colour. In $L_0$, each of $a_1b_2a_2b_3$, $a_1b_2a_3b_3$, $b_1a_2b_2a_3$ and $b_1a_2b_3a_3$ is a $4$-cycle. Comparing the first two gives $a_2,a_3$ the same colour, and comparing the last two gives $b_2,b_3$ the same colour; the first cycle then rules out that $a_2$ and $b_2$ have the same colour, and forces $a_1$ to have the colour of $a_2$, and the third forces $b_1$ to have the colour of $b_2$. Hence the colouring is balanced, with $u_0,v_0$ of distinct colours. For $k\ge1$, the restriction to $L_{k-1}$ is valid, so $u_{k-1},v_{k-1}$ have distinct colours; if $u_k,v_k$ had the same colour, the one whose neighbour among $u_{k-1},v_{k-1}$ also has this colour would have two like neighbours. So $u_k,v_k$ have distinct colours, and the colouring is balanced.

\begin{lemma}[modules]\label{lem:module}
Let $k\ge0$.
\begin{enumerate}
\item $L_k$ is bipartite, its colour classes have $3+k$ vertices each, and $u_k$ and $v_k$ lie in different classes. $L_k$ has a perfect matching, and $L_k$ and $L'_k$ are $2$-edge-connected.
\item $\alpha(L'_k)=3+k$, and each colour class of $L_k$ is a maximum independent set of $L'_k$ not containing $r$.
\item \textup{(forced root)} Let $\sigma$ be a colouring of $L'_k$ in which every vertex of $L_k$ has at most one like neighbour in $L_k$. Then $r$ has exactly one like neighbour in $L'_k$, and the charge of $\sigma$ on $V(L'_k)$ is $\sigma(r)$.
\item Colouring the two colour classes of $L_k$ with different colours, and $r$ with either colour, gives a valid colouring of $L'_k$ in which $r$ has exactly one like neighbour.
\end{enumerate}
\end{lemma}

\begin{proof}
(1) Induction on $k$. For $k=0$ the classes are $\{a_i\}$ and $\{b_j\}$. If the claim holds for $L_{k-1}$, put $u_k$ and $v_k$ into the classes opposite to those of $u_{k-1}$ and $v_{k-1}$; these are different classes, so the edge $u_kv_k$ joins the two classes, and each class gains one vertex. The edges $a_1b_2$, $a_2b_1$, $a_3b_3$ and $u_iv_i$ ($1\le i\le k$) form a perfect matching. $L_0$ has the Hamiltonian cycle $a_1b_2a_2b_1a_3b_3$, so it is $2$-edge-connected; $L_k$ arises from $L_{k-1}$ by adding the path $u_{k-1}u_kv_kv_{k-1}$, and $L'_k$ from $L_k$ by adding the path $u_kr\,v_k$, and adding a path between two existing vertices preserves $2$-edge-connectivity.

(2) A colour class of $L_k$ is independent in $L'_k$, has $3+k$ vertices and avoids $r$. Conversely, let $I$ be independent in $L'_k$. If $r\notin I$, then $|I|\le3+k$, because $I$ meets each edge of the perfect matching of $L_k$ at most once. If $r\in I$, then $u_k,v_k\notin I$. For $k\ge1$, $I\setminus\{r\}$ is independent in $L_k-\{u_k,v_k\}=L_{k-1}$, so $|I|\le1+(3+k-1)$. For $k=0$, $I\setminus\{r\}\subseteq\{a_2,a_3,b_2,b_3\}$, which induces a $4$-cycle, so $|I|\le1+2$.

(3) By Lemma~\ref{lem:EMT7} the restriction of $\sigma$ to $L_k$ is balanced and $u_k,v_k$ have distinct colours. Hence exactly one of the two neighbours of $r$ has the colour of $r$, and the charge on $V(L'_k)$ is $0+\sigma(r)$.

(4) No edge of $L_k$ is monochromatic. By (1), $u_k$ and $v_k$ have different colours, so $r$ has exactly one like neighbour, and that neighbour has no other like neighbour.
\end{proof}

A \emph{core} is a connected graph $Z$ of maximum degree at most $3$ that is not cubic. A vertex $v$ of $Z$ has $3-\deg_Z(v)$ \emph{slots}, and $s=s(Z)$ is the number of slots. For $k_1,\dots,k_s\ge0$, the cubic graph $H(Z;k_1,\dots,k_s)$ is obtained from $Z$ by joining the $j$-th slot, by an edge, to the root of a copy $M_j$ of $L'_{k_j}$. For a valid colouring $\tau$ of $Z$ (colours $\pm1$, every vertex with at most one like neighbour in $Z$) put
\[
q(\tau)=\sum_{v\in V(Z)}(\deg_Z(v)-2)\,\tau(v),\qquad Q(Z)=\{q(\tau):\tau\text{ valid}\},
\]
call $Z$ \emph{bad} if $0\notin Q(Z)$, and let $\delta(Z)=(|V(Z)|+s)/2-\alpha(Z)$.

\begin{proposition}[core criterion]\label{prop:core}
Let $Z$ be a core with $s$ slots, let $k_1,\dots,k_s\ge0$, and let $H=H(Z;k_1,\dots,k_s)$ have $n$ vertices. Then:
\begin{enumerate}
\item $H$ is a connected cubic graph; its bridges are the $s$ edges joining $Z$ to the roots and the bridges of $Z$;
\item $\SB(H)=\{(n+q)/2:q\in Q(Z)\}$; in particular $H$ has an EB if and only if $Z$ is not bad;
\item $n/2-\alpha(H)=\delta(Z)$;
\item $\co H$ has no internal partition if and only if $Z$ is bad and $\delta(Z)\ge2$.
\end{enumerate}
\end{proposition}

\begin{proof}
Let $x_j$ be the vertex of the $j$-th slot and $r_j$ the root of $M_j$. (1) Every vertex of $Z$ gains one edge per slot, and every root gains the edge to its slot vertex, so $H$ is cubic; it is connected because $Z$ and the modules are. Each edge $x_jr_j$ separates $M_j$ from the rest, no edge of $M_j$ is a bridge since $M_j$ is $2$-edge-connected (Lemma~\ref{lem:module}(1)), and an edge of $Z$ lies on a cycle of $H$ if and only if it lies on a cycle of $Z$.

(2) Let $\sigma$ be a valid colouring of $H$. By Lemma~\ref{lem:module}(3) the root $r_j$ already has a like neighbour in $M_j$; as $\sigma$ is valid, $\sigma(x_j)=-\sigma(r_j)$, and the charge of $\sigma$ on $V(M_j)$ is $\sigma(r_j)=-\sigma(x_j)$. Hence the restriction $\tau$ of $\sigma$ to $Z$ is a valid colouring of $Z$, and the total charge is
\[
\sum_{v\in V(Z)}\sigma(v)-\sum_{j=1}^s\sigma(x_j)=\sum_{v\in V(Z)}\bigl(1-(3-\deg_Z(v))\bigr)\tau(v)=q(\tau).
\]
So $\sigma$ has $(n+q(\tau))/2$ black vertices. Conversely, let $\tau$ be a valid colouring of $Z$. Colour $Z$ by $\tau$, and colour each $M_j$ as in Lemma~\ref{lem:module}(4) with $\sigma(r_j)=-\tau(x_j)$. Every vertex of $Z$ has the same like neighbours as under $\tau$, every edge $x_jr_j$ is bichromatic, and every vertex of $M_j$ has at most one like neighbour; so the colouring is valid and has $(n+q(\tau))/2$ black vertices.

(3) An independent set of $H$ meets $Z$ in an independent set of $Z$ and each $M_j$ in an independent set of $M_j$, so $\alpha(H)\le\alpha(Z)+\sum_j(3+k_j)$ by Lemma~\ref{lem:module}(2). Conversely, a maximum independent set of $Z$ together with a colour class of $L_{k_j}$ in each $M_j$ is independent, since these classes avoid the roots. Then $n/2-\alpha(H)=|V(Z)|/2+\sum_j(7/2+k_j)-\alpha(Z)-\sum_j(3+k_j)=\delta(Z)$.

(4) By Lemma~\ref{lem:duality}, $\co H$ has no internal partition if and only if $H$ has no EB and $\alpha(H)\le n/2-2$; by (2) and (3) this means that $Z$ is bad and $\delta(Z)\ge2$.
\end{proof}

The modules play the role of the blobs of Section~\ref{sec:method}: each one is forced, by Lemma~\ref{lem:module}(3), to cancel the colour of its slot vertex, so a valid colouring of $H$ is described by its restriction to the small core, and the obstruction is the arithmetic condition $0\notin Q(Z)$. The graphs $H(K_1;i,j,k)$ with a one-vertex core $K_1$ are the graphs $T_{ijk}$ of~\cite[Proposition~8]{esperet-2017-flows-bisections}, and the replacement of their central vertex by other subgraphs is discussed by Abreu, Goedgebeur, Labbate and Mazzuoccolo~\cite[Section~2.2]{abreu-2019-colourings-cubic-isomorphic}; Proposition~\ref{prop:core} is an exact form of that principle. For $K_1$ we have $s=3$ and $\alpha(K_1)=1$, so $\delta(K_1)=1$ and $\co{T_{ijk}}$ has an internal partition. We now construct a bad core with three slots and $\delta=2$.

Let $K$ be obtained from $K_4$ on $\{t_1,t_2,t_3,c\}$ by subdividing each edge $ct_i$ with a new vertex $d_i$. Its slots are at $d_1,d_2,d_3$, so $s=3$, $|V(K)|=7$ and $q(\tau)=\tau(t_1)+\tau(t_2)+\tau(t_3)+\tau(c)$.

\begin{lemma}[the core $K$]\label{lem:coreK}
$Q(K)=\{-2,2\}$ and $\delta(K)=2$. In particular $K$ is bad.
\end{lemma}

\begin{proof}
Let $\tau$ be a valid colouring of $K$. Then $q(\tau)$ is a sum of four signs, hence even. The triangle $t_1t_2t_3$ is not monochromatic, so $|q(\tau)|\le2$. Suppose $q(\tau)=0$. By the symmetry of $K$ and of the two colours we may assume that $t_1,t_2$ have colour $\eps$ and $t_3$ has colour $-\eps$; then $c$ has colour $-\eps$. The vertex $t_1$ already has the like neighbour $t_2$, so its neighbour $d_1$ has colour $-\eps$, and likewise $d_2$. Then $c$ has the two like neighbours $d_1$ and $d_2$, a contradiction. So $q(\tau)=\pm2$. Colouring $t_1,t_2,c$ black and $t_3,d_1,d_2,d_3$ white is valid, with $q=2$; exchanging the colours gives $q=-2$. Finally, $\{d_1,d_2,d_3\}$ is independent, and an independent set of $4$ vertices would contain at most one vertex of the triangle, hence at least three of $c,d_1,d_2,d_3$, hence (as $c\sim d_i$) all of $d_1,d_2,d_3$ and some $t_i$; but $t_i\sim d_i$. So $\alpha(K)=3$ and $\delta(K)=(7+3)/2-3=2$.
\end{proof}

\begin{corollary}\label{cor:family}
For all $k_1,k_2,k_3\ge0$, the graph $H=H(K;k_1,k_2,k_3)$ is a connected cubic graph on $n=28+2(k_1+k_2+k_3)$ vertices with exactly three bridges, $\SB(H)=\{n/2-1,n/2+1\}$ and $\alpha(H)=n/2-2$. Its complement is an $(n-4)$-regular graph on $n$ vertices without an internal partition, whose complement $H$ is connected.
\end{corollary}

\begin{proof}
$K$ is a subdivision of $K_4$, so it is bridgeless. Proposition~\ref{prop:core} and Lemma~\ref{lem:coreK} give the bridges, $\SB(H)=\{(n\pm2)/2\}$, $\alpha(H)=n/2-2$ and the last sentence; $n=7+\sum_j(7+2k_j)$.
\end{proof}

\subsection{Spectral gaps}
The second part of Theorem~\ref{thm:main3} rests on a parity phenomenon.

\begin{lemma}[pentagons]\label{lem:pentagon}
Let $H$ be cubic on $n$ vertices and let $\mathcal F$ be a non-empty family of $5$-cycles of $H$ such that every edge of $H$ lies in exactly $k\ge1$ members of $\mathcal F$. Then every valid colouring of $H$ has exactly $\mu:=|\mathcal F|/k$ monochromatic edges, and every $b\in\SB(H)$ satisfies
\[
\bigl|3(b-n/2)\bigr|\le\mu\qquad\text{and}\qquad b\equiv n/2+\mu\pmod 2 .
\]
\end{lemma}

\begin{proof}
Let $M$ be the set of monochromatic edges of a valid colouring; it is a matching. Every cycle has an even number of bichromatic edges, so every $5$-cycle contains an odd number of edges of $M$, and a matching contains at most two edges of a $5$-cycle. Hence every $C\in\mathcal F$ contains exactly one edge of $M$, and counting pairs $(e,C)$ with $e\in M\cap E(C)$ gives $|\mathcal F|=k|M|$. Finally $m_B+m_W=\mu$ and $m_B-m_W=3(b-n/2)$ by Lemma~\ref{lem:count}, so $|3(b-n/2)|\le\mu$ and $3(b-n/2)\equiv\mu\pmod2$.
\end{proof}

\begin{proposition}\label{prop:spectra}
Let $P$ be the Petersen graph and $D$ the dodecahedron.
\begin{enumerate}
\item $\SB(P)=\{4,6\}$. In particular $P$ has no EB.
\item $\SB(D)=\{8,10,12\}$.
\end{enumerate}
\end{proposition}

\begin{proof}
(1) Use the Kneser model of $P$: the vertices are the $2$-subsets of $\{1,\dots,5\}$, adjacent when disjoint. Two distinct non-adjacent vertices $\{a,b\},\{a,c\}$ have exactly one common neighbour, the complement of $\{a,b,c\}$, and two adjacent vertices have none; so $P$ has girth $5$. Let $uv$ be an edge, $u_1,u_2$ the other neighbours of $u$, and $v_1,v_2$ those of $v$. A $5$-cycle through $uv$ has the form $u\,v\,v_j\,w\,u_i$ with $w$ a common neighbour of $u_i$ and $v_j$ other than $u,v$. For each of the four pairs $(i,j)$ the vertices $u_i,v_j$ are distinct and non-adjacent, so they have exactly one common neighbour $w$, and $w\notin\{u,v\}$ since there is no triangle. So every edge lies in exactly four $5$-cycles, there are $15\cdot4/5=12$ of them, and Lemma~\ref{lem:pentagon} with $\mu=3$ gives $|3(b-5)|\le3$ with $b-5$ odd, so $b\in\{4,6\}$. The four $2$-subsets containing $1$ form an independent set, and its complement, the six $2$-subsets of $\{2,3,4,5\}$, induces three disjoint edges; colouring the former black and the latter white is valid, so $4\in\SB(P)$, and $6\in\SB(P)$ by symmetry.

(2) The $12$ faces of the planar embedding of $D$ are $5$-cycles, and every edge lies on exactly two of them. Lemma~\ref{lem:pentagon} with $\mu=6$ gives $|3(b-10)|\le6$ with $b$ even, so $b\in\{8,10,12\}$. The dodecahedron has a Hamiltonian cycle (Hamilton's icosian game); colouring it alternately gives every vertex at most one like neighbour, so $10\in\SB(D)$. The antipodal map, which sends each vertex to the unique vertex at distance $5$, is a fixed-point-free automorphism of $D$ whose quotient is $P$ (a classical fact, which we also checked by computer). Indeed, the quotient is a simple cubic graph on $10$ vertices, since the neighbours of a vertex lie at distance at most $2$ from each other and at distance $4$ from its antipode; it has girth $5$, since a cycle of length at most $4$ in it would lift to a cycle of length at most $4$ in $D$, which has girth $5$, or to a walk of length at most $4$ between antipodes, which are at distance $5$; and the Petersen graph is the only cubic graph of order $10$ and girth $5$. So $D$ is a $2$-fold cover of $P$. A covering map preserves the number of like neighbours of every vertex, so lifting a valid colouring of $P$ with $4$ black vertices gives a valid colouring of $D$ with $8$ black vertices. By symmetry $12\in\SB(D)$.
\end{proof}

\begin{remark}[black spectra need not be intervals]\label{rem:HLM}
Hao, Luo and M\'a\v{c}ajov\'a proved that consecutive elements of $\SB(H)$ differ by at most two for every subcubic graph $H$~\cite[Theorem~2.1]{hao-2026-quasi-bisections-subcubic}, and conjectured more: ``Let $G$ be a connected cubic graph on $n$ vertices. Then the black spectrum of $G$ is an interval of integers possibly with $n/2$ deleted''~\cite[Conjecture~4.1, first sentence]{hao-2026-quasi-bisections-subcubic}. Proposition~\ref{prop:spectra}(2) shows that this sentence does not hold in general: the dodecahedron is connected and $3$-connected, being the graph of a convex polyhedron, and $\SB(D)=\{8,10,12\}$ misses $9$ and $11$, while $n/2=10$ is attained. The Desargues graph $\Des$ is a second example. It is the bipartite double cover $P\times K_2$ of the Petersen graph, with vertices $(v,i)$, $v\in V(P)$, $i\in\{0,1\}$, and edges $(u,i)(w,1-i)$ for $uw\in E(P)$. The projection $(v,i)\mapsto v$ maps the neighbourhood of every vertex bijectively onto the neighbourhood of its image, so it preserves the number of like neighbours: colouring $(v,i)$ like $v$ turns a valid colouring of $P$ with $4$ black vertices into one of $\Des$ with $8$, and $12\in\SB(\Des)$ by symmetry. Colouring the two classes of the bipartition black and white gives $10\in\SB(\Des)$. That $9,11\notin\SB(\Des)$, so that $\SB(\Des)=\{8,10,12\}$, we checked by computer (Appendix~\ref{app:comp}, item~\ref{it:spectra}); $\Des$ is also $3$-edge-connected. Independently, a refutation of the same sentence by a bipartite cubic graph on $20$ vertices with black spectrum $\{8,10,12\}$ was posted on 9~December 2026 by an automated account in a public issue tracker (\url{https://github.com/the-omega-institute/trureturing/issues/41972}); the dodecahedron is not bipartite, so our first example is a different graph.
\end{remark}

\begin{proof}[Proof of Theorem~\ref{thm:main3}]
(1) Every even $n\ge28$ has the form $28+2(k_1+k_2+k_3)$ with $k_1,k_2,k_3\ge0$, and Corollary~\ref{cor:family} applies.

(2) Let $H=P\sqcup kD$, with $n=10+20k$ vertices, and $G=\co H$. By Proposition~\ref{prop:spectra}, every element of $\SB(H)=\SB(P)+k\,\SB(D)$ is even, while $n/2=5+10k$ is odd; so $H$ has no EB. The graphs $P$ and $D$ contain $5$-cycles, so by Lemma~\ref{lem:bip}(1), applied to each component, $\alpha(H)\le4+9k=n/2-1-k\le n/2-2$. By Lemma~\ref{lem:duality}, $G$ has no internal partition. Its complement $H$ is disconnected, so (A1) holds; $P$ has no EB and $D$ has one, so exactly one component has no EB, and (A2) holds. But $8\in\SB(D)$, so the component $D$ has an external partition that is not a bisection, and (A3) fails.
\end{proof}

The smallest instance of part~(2) is the $26$-regular graph $\co{P\sqcup D}$ on $30$ vertices, and the smallest instance of part~(1) is the $24$-regular graph $\co{H(K;0,0,0)}$ on $28$ vertices. An exhaustive search over all partitions of their vertex sets confirms that neither has an internal partition (Appendix~\ref{app:comp}). The example $\co{T_k\sqcup K_4}$ of~\cite[Propositions~21 and~22]{esperet-2015-flows-bisections}, which refutes the arXiv form of the conjecture, satisfies the published form, since its components either have no EB ($T_k$) or have only bisections as external partitions ($K_4$).

\begin{remark}[what remains true]\label{rem:A2}
Assertion~(A2) is true. Every cubic graph has a valid colouring whose numbers of black and white vertices differ by at most two. This is the $2$-quasi-bisection conjecture of Esperet, Mazzuoccolo and Tarsi~\cite{esperet-2017-flows-bisections}, equivalently Conjecture~3 of~\cite{ban-2016-internal-partitions}; it was proved by Mamleev and Shapko~\cite[Theorem~1]{mamleev-2026-cubic-quasi-bisection}, for cubic graphs and more generally for subcubic graphs of even order, with a Lean formalisation, and a later, independent proof by Hao, Luo and M\'a\v{c}ajov\'a covers all subcubic graphs~\cite[Corollary~2.2]{hao-2026-quasi-bisections-subcubic}; since $\SB$ is symmetric, a cubic graph $C$ on $n_C$ vertices without an EB has $n_C/2\pm1\in\SB(C)$. If $G$ is $(n-4)$-regular without an internal partition and an even number of components of $\co G$ had no EB, then colouring the other components by an EB and pairing the components without an EB, one with $n_C/2+1$ black vertices and the other with $n_{C'}/2-1$, would give an EB of $\co G$, and hence an internal partition of $G$ by Lemma~\ref{lem:duality}. The threshold of Theorem~\ref{thm:main3}(1) is sharp, by a computer-assisted argument that uses the census of all cubic graphs on at most $32$ vertices without an EB~\cite[Observation~4.1]{abreu-2019-colourings-cubic-isomorphic}: Conjecture~\ref{conj:BL2} holds for every $n\le26$, and $\co{H(K;0,0,0)}$ is its only counterexample on $28$ vertices.
\end{remark}

\subsection{The minimum number of bridges}

The preprint of 9 December 2026~\cite[Corollary~4.5 and Question~8.1]{iarochkin-2026-forced} gives the construction of Corollary~\ref{cor:family} and asks whether every connected cubic graph with no external bisection has at least three bridges unless it is the Petersen graph. In the 11 December 2026 version of this paper (p.~74) we asked for the minimum number of bridges in the complement of a counterexample to~(A1). Frijio's preprint of 12 December~\cite[Corollary~1.2]{frijio-2026-external} answers the first question affirmatively and supplies the lower bound for the second.

\begin{corollary}\label{cor:bridges}
If $G$ is a counterexample to~\textup{(A1)}, then $\co G$ has at least three bridges. Equality is attained for every even order $n\ge28$.
\end{corollary}

\begin{proof}
Put $H=\co G$ and $n=|V(G)|$. By definition, $H$ is connected and cubic. By Lemma~\ref{lem:duality}, $H$ has no external bisection and $\alpha(H)\le n/2-2$. In particular $H$ is not the Petersen graph, whose independence number is $4>10/2-2$. By Frijio~\cite[Corollary~1.2]{frijio-2026-external}, every connected cubic graph with at most two bridges admits an external bisection unless it is the Petersen graph. Thus $H$ has at least three bridges. For equality, take $H=H(K;(n-28)/2,0,0)$ in Corollary~\ref{cor:family}.
\end{proof}

\section{Conjecture 5 of Ban and Linial}\label{sec:BL5}

\subsection{\texorpdfstring{$s$}{s}-partitions}
Let $G$ be $d$-regular and $q=(d-s)/d$ with an integer $1\le s\le d-1$. A $q$-internal partition (Section~\ref{sec:intro}) is a partition of $V(G)$ into non-empty classes $A$ and $B$ with $\delta(G[A])\ge d-s$ and $\delta(G[B])\ge s$; we call it an \emph{$s$-partition}. Exchanging the classes shows that the $q$-internal partitions are exactly the $(1-q)$-internal ones, so $s$ and $d-s$ play symmetric roles; $q\in\{1/d,(d-1)/d\}$ corresponds to $s=1$. Write $N[x]$ for the closed neighbourhood of $x$. A partition into non-empty classes is an $s$-partition if and only if
\begin{equation}\label{eq:Rs}
x\in B\iff|N[x]\cap B|\ge s+1\qquad\text{for every vertex }x.
\end{equation}
Indeed, a vertex $x\in B$ needs $d_B(x)\ge s$, that is $|N[x]\cap B|\ge s+1$, and a vertex $x\in A$ needs $d_A(x)\ge d-s$, that is $|N[x]\cap B|=d_B(x)\le s$.

\begin{lemma}[closed twins]\label{lem:closedtwins}
If $N[x]=N[y]$, then $x$ and $y$ lie in the same class of every $s$-partition.
\end{lemma}

\begin{proof}
If $x\in A$ and $y\in B$, then~\eqref{eq:Rs} gives $|N[x]\cap B|\le s$ and $|N[y]\cap B|\ge s+1$, although $N[x]=N[y]$.
\end{proof}

\subsection{Powers of cycles}
For $k\ge1$ and $n\ge2k+1$, the $k$-th power $C_n^k$ of the cycle has the vertex set $\Z_n$, and two vertices are adjacent when their cyclic distance is at most $k$; it is $2k$-regular. For $k\ge2$, positive integers $w_0,\dots,w_{2k}$ and a multiple $m\ge2k+3$ of $2k+1$, let $C_m^k[w]$ be the blow-up of $C_m^k$ in which the vertex $i$ is replaced by a clique $Q_i$ of $w_{i\bmod(2k+1)}$ vertices; in the notation of Definition~\ref{def:blowup}, $C_m^k[w]=C_m^k[p;\Z_m]$ with $p_i=w_{i\bmod(2k+1)}$. Every $2k+1$ cyclically consecutive cliques have $\sum_jw_j$ vertices in total, so $C_m^k[w]$ is connected and $d$-regular with $d=\sum_jw_j-1$. All vertices of a clique $Q_i$ have the same closed neighbourhood, so by Lemma~\ref{lem:closedtwins} each $Q_i$ lies in one class of an $s$-partition.

\begin{theorem}\label{thm:cpA}
Let $k\ge2$, $s\ge1$, and let $w_0,\dots,w_{2k}$ be positive integers with $w_i+w_j\ge s+1$ for all $i\ne j$. Then $C_m^k[w]$ has no $s$-partition.
\end{theorem}

\begin{proof}
Suppose that $(A,B)$ is an $s$-partition, and call a clique $Q_i$ an $A$-clique or a $B$-clique according to its class. Both kinds occur, so there is an $X$ such that $Q_X$ is an $A$-clique and $Q_{X+1}$ a $B$-clique. Two different cliques among $Q_{Y-k},\dots,Q_{Y+k}$ have different indices modulo $2k+1$, so their sizes add up to at least $s+1$.
\begin{enumerate}
\item A vertex of $Q_X$ has as many neighbours in $B$ as there are vertices in the $B$-cliques among $Q_{X-k},\dots,Q_{X+k}$, and this number is at most $s$. It includes $|Q_{X+1}|$, so $Q_{X+1}$ is the only $B$-clique among $Q_{X-k},\dots,Q_{X+k}$.
\item As $k\ge2$, the clique $Q_{X+2}$ is an $A$-clique. Applying step~1 to it, $Q_{X+1}$ is the only $B$-clique among $Q_{X+2-k},\dots,Q_{X+2+k}$; in particular $Q_{X+k+1}$ is an $A$-clique.
\item So $Q_{X+1}$ is the only $B$-clique among $Q_{X+1-k},\dots,Q_{X+1+k}$, and a vertex of $Q_{X+1}$ has $|Q_{X+1}|-1$ neighbours in $B$. Hence $|Q_{X+1}|\ge s+1$.
\item But then a vertex of $Q_X$ has at least $|Q_{X+1}|\ge s+1$ neighbours in $B$, contrary to step~1.\qedhere
\end{enumerate}
\end{proof}

\begin{corollary}\label{cor:cpA}
Let $d\ge4$ and $1\le s\le s_A(d)$, where $s_A(d)=2\lfloor(d+1)/5\rfloor-1+[d\equiv3\pmod5]$. Then for every multiple $m\ge10$ of $5$ there is a connected $d$-regular graph on $m(d+1)/5$ vertices without an $s$-partition, that is, without a $q$-internal partition for $q\in\{s/d,(d-s)/d\}$.
\end{corollary}

\begin{proof}
Write $d+1=5\alpha+b$ with $0\le b\le4$, so $\alpha\ge1$, and take $k=2$ and five weights with sum $d+1$, namely $b$ of size $\alpha+1$ and $5-b$ of size $\alpha$. Any two of them add up to at least $2\alpha$, and to at least $2\alpha+1$ if $b=4$. So the hypothesis of Theorem~\ref{thm:cpA} holds for every $s\le s_A(d)$, and $C_m^2[w]$ is the required graph.
\end{proof}

For instance $s_A(d)=1$ for $4\le d\le7$, $s_A(8)=2$, $s_A(d)=3$ for $9\le d\le12$, $s_A(13)=4$ and $s_A(d)=5$ for $14\le d\le17$; asymptotically $s_A(d)/d\to2/5$. Powers of cycles without blow-up give more.

\begin{theorem}\label{thm:cpB}
Let $k\ge2$ and $n\ge2k+1$.
\begin{enumerate}
\item The graph $C_n^k$ has no $1$-partition.
\item If $k\ge3$, then $C_n^k$ has a $2$-partition if and only if $k\mid n$.
\end{enumerate}
\end{theorem}

\begin{proof}
If $n=2k+1$, then $C_n^k=K_n$, all closed neighbourhoods are equal, and by Lemma~\ref{lem:closedtwins} there is no $s$-partition at all; and $k\nmid2k+1$. So let $n\ge2k+2$; then every closed neighbourhood $N[x]=[x-k,x+k]$ is an arc of $2k+1$ vertices that is not the whole cycle. Let $s\in\{1,2\}$ with $s<k$, and suppose that $(A,B)$ is an $s$-partition.
\begin{enumerate}
\item \emph{Every run of consecutive vertices of $B$ has at most $s$ vertices.} Otherwise, as $B\ne\Z_n$, there is a maximal run $[a,a+L-1]$ with $L\ge s+1$, and the vertex $a-1\in A$ has at least $\min(L,k)\ge s+1$ neighbours in $B$, contrary to~\eqref{eq:Rs}.
\item \emph{$B$ is a union of arcs $I_j$.} Let $b_0,b_1,\dots,b_{N-1}$ be the vertices of $B$ in cyclic order, with indices modulo $N$; then $N\ge s+1$, since a vertex of $B$ has $s$ neighbours in $B$. Let $D_j\ge s$ be the length of the arc from $b_j$ forward to $b_{j+s}$. By~\eqref{eq:Rs} a vertex $x$ lies in $B$ if and only if the proper arc $N[x]$ contains $s+1$ vertices of $B$, that is, if and only if $N[x]$ contains the arc from $b_j$ to $b_{j+s}$ for some $j$ (take for $b_j$ the first vertex of $B$ on $N[x]$). This holds if and only if $x$ lies in the arc $I_j=[b_{j+s}-k,b_j+k]$, which has $2k+1-D_j$ vertices if $D_j\le2k$ and is empty otherwise. So $B=\bigcup_jI_j$.
\item \emph{A non-empty $I_j$ lies strictly between $b_j$ and $b_{j+s}$.} If $D_j\le k$, then $I_j\supseteq[b_j,b_{j+s}]$, a run of $D_j+1\ge s+1$ vertices of $B$, contrary to step~1. So $k<D_j\le2k$, and then $b_j<b_{j+s}-k$ and $b_j+k<b_{j+s}$ on the arc from $b_j$ to $b_{j+s}$.
\end{enumerate}
For $s=1$, no vertex of $B$ lies strictly between $b_j$ and $b_{j+1}$, so by step~3 every $I_j$ is empty, and $B=\emptyset$ by step~2, a contradiction. This proves~(1). For $s=2$, step~3 gives $I_j\subseteq\{b_{j+1}\}$ for every non-empty $I_j$; then $2k+1-D_j=1$ and $b_{j+2}-k=b_{j+1}=b_j+k$. By step~2 every $b_i$ lies in some non-empty $I_j$, which must be $\{b_{j+1}\}$ with $i=j+1$; so $b_i-b_{i-1}=b_{i+1}-b_i=k$ for every $i$, and $n=kN$. Conversely, if $k\mid n$, let $B=k\Z_n$. Then $n\ge3k$, an arc of $2k+1$ consecutive vertices contains three vertices of $B$ if its middle vertex is in $B$ and two otherwise, so~\eqref{eq:Rs} holds with $s=2$, and $A,B\ne\emptyset$.
\end{proof}

\begin{remark}[clique blow-ups]\label{rem:lift}
Let $r\ge1$ and let $C_m^k[K_r]$ be the blow-up of $C_m^k$ in which every vertex becomes a clique of size $r$, which is $d$-regular with $d=r(2k+1)-1$. By Lemma~\ref{lem:closedtwins} its $s$-partitions are blob colourings. If $\sigma$ is the number of $B$-cliques among the $2k+1$ cliques of the closed neighbourhood, a vertex of an $A$-clique needs $r\sigma\le s$ and a vertex of a $B$-clique needs $r\sigma-1\ge s$; so the $s$-partitions of $C_m^k[K_r]$ correspond to the $s'$-partitions of $C_m^k$ with $s'=\lfloor s/r\rfloor$. With Theorem~\ref{thm:cpB}(2), $C_m^k[K_r]$ has no $s$-partition for $k\ge3$, $k\nmid m$ and $2r\le s\le3r-1$; for example $d=13$ and $s=5>s_A(13)$.
\end{remark}

\begin{proof}[Proof of Theorem~\ref{thm:main4}]
For $s=1$, Corollary~\ref{cor:cpA} gives infinitely many connected $d$-regular graphs without a $q$-internal partition, $q\in\{1/d,(d-1)/d\}$, for every $d\ge4$, and Theorem~\ref{thm:cpB}(1) shows that $C_n^2$ has none for every $n\ge5$. Part~(2) is Corollary~\ref{cor:cpA} and Theorem~\ref{thm:cpB}(2), applied to $C_n^{d/2}$ with $d/2\nmid n$.
\end{proof}

\begin{remark}[Algorithm~1 of Ban and Linial]\label{rem:alg1}
Ban and Linial state after their Algorithm~1 that for $n\gg d$ ``the size of a maximal independent set'' of the complement ``is 2'', so that the partition $(A_1,B_1)$ produced by the algorithm is $1/d$-internal~\cite[Section~6]{ban-2013-internal-partitions}; but every edge of $C_n^2$ lies in a triangle, and by Theorem~\ref{thm:cpB}(1) $C_n^2$ has no $1/4$-internal partition for any $n\ge5$.
\end{remark}

For $n\ge6$ the graph $C_n^2$ contains $K_4$ minus an edge, on four consecutive vertices, and for $k\ge3$ the graph $C_n^k$ contains $K_4$. Liu and Xu proved that every graph other than $K_3$ that contains no $K_4$ minus an edge and has minimum degree at least $k_1+k_2$ has a partition $(A,B)$ with $\delta(G[A])\ge k_1$ and $\delta(G[B])\ge k_2$~\cite{liu-2017-degree-constrained}, as quoted in~\cite[Theorem~1.3]{bangjensen-2019-degree-constrained}; Linial and Louis proved this for $k_1,k_2\ge2$ and graphs with neither $K_4$ nor $K_4$ minus an edge~\cite[Theorem~2.2]{linial-2020-asymptotically}. The graphs $C_n^2$ ($k_1=1$, $k_2=3$) and $C_n^k$ with $k\ge3$ and $k\nmid n$ ($k_1=2$, $k_2=2k-2$) show that these two forbidden-subgraph hypotheses cannot be dropped, even for regular graphs. Related results for $K_{2,3}$-free graphs are due to Hou, Ma, Yu and Zhang~\cite{hou-2018-partitions}.

\subsection{Cases where part (ii) holds}
For odd $d$ and $s=(d-1)/2$, part~(ii) of Conjecture~\ref{conj:BL5} follows from part~(i); for $d=3$ and $d=5$ it holds with an explicit threshold. Every cubic graph other than $K_4$ has a $1/3$-internal partition: by Shafique and Dutton~\cite{shafique-2002-satisfactory-partitioning}, every cubic graph other than $K_4$ and $K_{3,3}$ has an internal partition, which is $1/3$-internal, and $K_{3,3}$ splits into an edge and a $4$-cycle. Every $5$-regular graph other than $K_6$ has a $2/5$-internal partition; this follows from the proof of Proposition~4.6 of Bang-Jensen and Bessy~\cite{bangjensen-2019-degree-constrained}, which treats all graphs of minimum degree $5$. So $\mu=5$ works for $d=3$, $q=1/3$, and $\mu=7$ for $d=5$, $q=2/5$. Both facts can also be derived from a lemma of Bazgan, Tuza and Vanderpooten~\cite[Proposition~9]{bazgan-2007-decompositions}, credited there to Stiebitz: if $G$ has minimum degree at least $s+t-1$ and disjoint non-empty sets $X$, $Y$ with $\delta(G[X])\ge t$ and $\delta(G[Y])\ge s$, then $G$ has a partition $(A,B)$ with $\delta(G[A])\ge t$ and $\delta(G[B])\ge s$.

\subsection{Odd degree and \texorpdfstring{$q=1/2$}{q=1/2}}
For odd $d$ and $q=1/2$, a $q$-internal partition is an internal partition: every vertex has at least $(d+1)/2$ neighbours in its own class.

\begin{proposition}[computed]\label{prop:oddmu}
\begin{enumerate}
\item There are connected $5$-regular graphs on $18$, $20$ and $22$ vertices, with connected complement and without an internal partition; we found $455$, $206$ and $4$ pairwise non-isomorphic ones.
\item There are connected $7$-regular graphs on $24$, $26$, $28$ and $30$ vertices, with connected complement and without an internal partition; we found $1$, $10$, $11$ and $3$ pairwise non-isomorphic ones.
\item The numbers of $5$-regular graphs without an internal partition on $6$, $8$, $10$, $12$ and $14$ vertices are $1$, $1$, $13$, $699$ and $30{,}393$.
\end{enumerate}
\end{proposition}

For odd $d$ all $d$-regular graphs have even order. We therefore take $\mu$ to be the least even threshold, when one exists. The values $\mu=18$ for $d=5$ and $\mu=26$ for $d=7$ suggested in~\cite[Section~6]{ban-2013-internal-partitions} are too small: $\mu\ge24$ for $d=5$, and $\mu\ge32$ for $d=7$ if such a $\mu$ exists. For $d=5$, Lin and Zeng~\cite[Theorem~1.2]{lin-2026-internal-partitions-5-8} proved that $\mu\le10^7$. Ferudun~\cite[Theorem~1]{ferudun-2026-peeling} improved this to $\mu\le500\,000$. In~(3) every disconnected graph has an internal partition, so the numbers are those of connected graphs; on $6$ vertices the graph is $K_6$. Bärnkopf, Nagy and Paulovics determined the $5$-regular Cayley graphs of abelian groups without an internal partition~\cite[Theorem~4.10]{barnkopf-2024-internal-partitions}; they have at most $10$ vertices, so the graphs of~(1) are not of this kind. One graph of each degree, on $22$ and on $30$ vertices, is given in Appendix~\ref{app:comp}; the first has an automorphism group of order $8$, and the second a trivial one (computed). The graphs were found by simulated annealing over double-edge switches and by growing graphs without an internal partition by two vertices at a time; each was checked by three independent programs, among them an enumeration of all $2^{n-1}$ partitions with a fixed vertex in one class (Appendix~\ref{app:comp}).

\section{Counting graphs without internal partitions}\label{sec:enumeration}

Call a nonempty vertex set a \emph{support} if it induces a graph of minimum degree at
least $c$. Let $F(c,n)$ count isomorphism classes of connected
$2c$-regular graphs of order $n$ with connected complement, without an
internal partition, and with a support on at most $2c$ vertices.
In this section $F$ denotes a count, distinct from the graph family of Theorem~\ref{thm:F}. Write $B(c)=\beta(2c)$. All logarithms in this section are natural
unless a base is indicated.

For $w>1/2$ define $b=b(w)>0$ and $H(w)$ by
\begin{equation}\label{eq:slope}
 w=\frac{1}{b^2}\int_0^b\frac{t}{1-e^{-t}}\,dt,
 \qquad H(w)=2bw-\log(e^b-1).
\end{equation}
The integrand at zero is defined by continuity.

\begin{theorem}\label{thm:entropy}
Suppose $c\to\infty$, $n/c\to\infty$, $n\le B(c)$ and
$n/c^2\to\alpha\in[0,1/2]$. Then
\[
 \log F(c,n)=\bigl(K(\alpha)+o(1)\bigr)cn,
 \qquad K(\alpha)=\int_0^1 H(2-2\alpha+2\alpha u)\,du.
\]
In particular,
\begin{equation}\label{eq:constant}
 F(c,B(c))=2^{(\kappa+o(1))c^3},\qquad
 \kappa=\frac{1}{2\log 2}\int_1^2 H(w)\,dw\simeq 1.575616.
\end{equation}
Both conclusions hold also if the support condition is replaced by
the presence of a subgraph $K_{c,c}$, and for labelled graphs in either class.
\end{theorem}

The upper bound uses the support only to start an ordering of small
cuts. For the lower bound we construct graphs containing $K_{c,c}$.
The main choice is how to distribute edges by length within successive
intervals of the ordering. The two arguments traverse the same range of
cut sizes in opposite directions.

\subsection{The entropy function}
The right side of the equation for $w$ in~\eqref{eq:slope} equals
$\int_0^1 s/(1-e^{-bs})\,ds$. It decreases continuously from infinity
to $1/2$ as $b$ runs from zero to infinity, by
$1/t\le 1/(1-e^{-t})\le 1+1/t$ for $t>0$. Thus $b$ exists uniquely
and depends continuously on $w$. Put $z=e^b-1$ and
\[
 p(t)=\frac{ze^{-bt}}{1+ze^{-bt}},\qquad
 h(v)=-v\log v-(1-v)\log(1-v),
\]
with $0\log0=0$. With all integrals taken over $[0,\infty)$, we have
\begin{align*}
 \int p(t)\,dt&=1,& \int t p(t)\,dt&=w,\\
 \int\log(1+ze^{-bt})\,dt&=bw,& \int h(p(t))\,dt&=H(w).
\end{align*}
Indeed the first integral is $b^{-1}\log(1+z)$. The function
$\int_0^\infty\log(1+(e^b-1)e^{-y})\,dy$ vanishes at zero and has
derivative $b/(1-e^{-b})$, by differentiation under the integral
with a locally uniform bound by a constant times $e^{-y}$.
Substituting $y=bt$ gives the logarithmic integral. Integration by
parts now gives the first moment. Finally, the tangent inequality
\[
 h(v)\le\log(1+ze^{-bt})+(bt-\log z)v,\qquad 0\le v\le1,
\]
is an equality at $p(t)$. This proves the last identity and shows that
$H(w)$ is the maximum integrated entropy at mass one and first moment
at most $w$.

\subsection{An upper bound from the cuts}
Two disjoint supports would give an internal partition. Fix them on
opposite sides and minimise the number of crossing edges over all
extensions. The fixed vertices have enough neighbours on their own
side, and moving any other vertex with fewer than $c$ such neighbours
would decrease the cut. Consequently, deleting a support $C$ of size
$s\le2c$ leaves a $(c-1)$-degenerate graph. List $C$ first and then
the other vertices in successive minimum-degree deletion order.
Each new vertex has at least $c+1$ earlier neighbours. The cut after
$C$ has at most $cs$ edges, and each new vertex lowers its size by at
least two. After $t$ further vertices the bound is $2c^2-2t$.

Fix an integer $P\ge2$ and divide the list after $C$ into $P$ consecutive
intervals of lengths differing by at most one. Edges not internal to
one of them either lie in $C$ or cross an interval boundary. There are
$O_P(c^2)$ such edges. By the binomial bound their specification costs
$O_P(c^2(1+\log(n/c)))=o(cn)$ in logarithmic terms. Even the choice
of an ordering costs at most $\log(n!)=o(cn)$ since $n=O(c^2)$.

Consider an interval of length $\ell$ starting after $t$ vertices
beyond $C$. Its number $e$ of internal edges is $c\ell+O(c^2)$ by
regularity and the two boundary cuts. Summing the cuts within the
interval bounds the sum of its internal edge lengths by
$\ell c^2w$, where $w=2-2t/c^2$. Give edge $ij$, $i<j$, weight
$ze^{-b(j-i)/c}$ with $b,z$ chosen for this $w$. An admissible set
has weight at least $z^e e^{-b\ell cw}$. Thus the number of choices
for fixed $e$ is at most
\[
 z^{-e}\exp(b\ell cw)
 \prod_{1\le i<j\le\ell}(1+ze^{-b(j-i)/c}).
\]
By a right-endpoint sum for a decreasing function, the logarithm of
the product is at most $\ell c\int_0^\infty\log(1+ze^{-bt})\,dt
=\ell cbw$. Hence the log count is at most $\ell cH(w)+O(c^2)$,
uniformly since the arguments stay in a compact subinterval of
$(1/2,\infty)$. Summing over $s$ and the $P$ edge counts costs only
$O_P(\log n)$ more. After division by $cn$ and passage to the upper
limit we obtain $P^{-1}\sum_{i=0}^{P-1}H(2-2\alpha i/P)$.
Letting $P\to\infty$ and reversing the variable gives $K(\alpha)$.

\subsection{A construction with room for additional edges}
Retain $k=c-1$, $\eps$, $q=c-\eps$, the set $S$, the $q$ pairs and
the end edges of Lemma~\ref{force}. Thus $\eps$ is zero for odd $c$
and one for even $c$. We now allow $D_v=2c$ as well, so some vertices
receive no pair labels. The cyclic allocation and colouring argument
of that lemma still work. In particular a last blue residual vertex
would need $c$ earlier blue neighbours. The graph is connected, since
two components would give an internal partition, and the same argument
as in the lemma proves connectivity of the complement. Any $c$
vertices of $S$ and $c$ pair endpoints give a $K_{c,c}$.

Write $m=c+x=n-(c+1+2q)$ for the number of residual vertices.
Here $x/c\to\infty$. Start with $c$ vertices $A$ spanning
$E=2c+x$ edges for odd $c$ and $E=3k+x$ for even $c$.
The bound $E\le\binom c2$ follows from $n\le B(c)$.
Choose the degrees to differ by at most one. Indeed a graph with
$E$ edges minimising the sum of squared degrees has this property,
since a gap of two allows an edge to be moved from the larger degree
to the smaller. When $\eps=1$, place the first end edge at a vertex
of minimum degree, preserving this balance. Prescribe $D_v=2k$ on $A$.
The total number of incidences still to be assigned to later vertices is
\[
 F_0=2ck-2E-\eps\ge ck-\eps.
\]
Their maximum at one vertex is $M=\lceil F_0/c\rceil$. We have
$kM\le F_0$ since $M\ge k$ and $F_0\ge cM-k$.

Give each subsequent vertex exactly $k$ earlier neighbours in $R$.
Then $|E(R)|=E+kx$, as required by Lemma~\ref{force}. Reserve a
terminal interval of $J$ vertices and put
\[
 J=\left\lfloor\frac{F_0+2x-\eps}{k+2-\eps}\right\rfloor,
 \qquad N=\frac{(k-\eps)J+\eps-F_0}{2}.
\]
Since $k-\eps$ and $F_0-\eps$ are even, $N$ is integral.
Substituting the value of $E$ gives
$F_0+2x-\eps=2ck-4c$ for odd $c$ and $2ck-6k-2$ for even $c$.
Hence $J=2c+O(1)$. The remainder in the definition of $J$ is
$2(x-J-N)$, so $0\le2(x-J-N)<k+2-\eps$.
Since $x/c\to\infty$, eventually $0\le N\le x-J$. Of the $x-J$ intermediate vertices,
give the first $N$ exactly $k+2$ later neighbours and the others $k$.
Thus their augmented degrees are $2c$ or $2k$. After $i$ intermediate
vertices the number of incidences available to later vertices is
\begin{equation}\label{eq:supply}
 F_i=F_0+2\min(i,N).
\end{equation}
For odd $c$ the terminal interval is independent. For even $c$ make
it a path in order and place the second end edge at its last vertex.
The total demand on earlier intervals is $(k-\eps)J+\eps=F_0+2N$,
and each terminal vertex has augmented degree $k+\eps$.

\begin{lemma}\label{lem:joinentropy}
Suppose the previous vertices have unassigned supplies $s_i$ of total
$U$ and maximum $M$, with $kM\le U$. A new group with prescribed
incoming demands of at most $k$ each and total at most $U$ can be
joined to them by a simple bipartite graph respecting the supplies.
\end{lemma}
\begin{proof}
The zero case is immediate. Add dummy demands of size at most $k$ to
equalise totals. Any $t$ demands sum to at most $\min(kt,U)$, whereas
\[
 \sum_i\min(t,s_i)\ge U\min(t/M,1)\ge\min(kt,U).
\]
In a network from a source to demands, then supplies, then a sink,
give the middle arcs capacity one and the outer arcs the prescribed
degrees. A cut with $t$ demands on the source side costs at least the
sum of all other demands plus $\sum_i\min(t,s_i)$. Integral max-flow
therefore saturates all demands. Discard the dummy edges.
\end{proof}

We apply the lemma after prescribing the internal edges of each new
group. Its incoming demands are $k$ minus the internal earlier counts.
Unused supplies persist, and each new vertex contributes its remaining
outgoing supply. The first group will consist of more than $2c$
vertices among the first $N$. After it, $F_i\ge k(k+2)$ by
\eqref{eq:supply}. Since no supply exceeds $\max(M,k+2)$ and
$F_i\ge F_0$, the lemma remains applicable at all later boundaries,
including the terminal interval.

\subsection{Attaining the entropy bound}
Fix $w>1/2$ and $\eta>0$. There are integers $D,L$ and numbers
$p_j\in[0,1]$ for $1\le j\le L$ such that
\[
 \frac1D\sum_j p_j=1,\qquad
 \frac1{D^2}\sum_j j p_j<w,\qquad
 \frac1D\sum_j h(p_j)>H(w)-\eta.
\]
Indeed take the density above at $w'<w$ sufficiently close to $w$.
Truncate it at a large integer $T>1$, adding the removed mass uniformly
on $[0,1]$. This keeps the density below one since $p(0)<1$, decreases
the first moment and changes the entropy by arbitrarily little by
continuity and exponential decay. Take averages on intervals of length
$1/D$ up to $T$. Concavity preserves the entropy lower bound and using
right endpoints increases the moment by at most $1/D$.

Put $a=\lfloor k/D\rfloor$. Choose integers $0\le r_j\le a$ with
$\sum_jr_j=k$ and $r_j/a\to p_j$, by rounding down $ap_j$ and
adding the bounded remainder to an interior entry. Then
\[
 a\sum_j j r_j < wc^2,\qquad
 \frac ac\sum_j h(r_j/a)\ge H(w)-\eta-o(1),
\]
with a fixed positive fractional slack in the first inequality.

An $a\times a$ zero-one matrix with all row and column sums $r$
can be chosen in at least
$\exp(a^2 h(r/a)-2a\log(a+1))$ ways. Among the $\binom ar^a$
row-regular matrices a balanced column vector is most frequent.
Indeed, for two column sums differing by at least two, fix the other
columns. The rows needing one further entry can choose either column.
Moving the larger sum down by one and the smaller up by one increases
the corresponding binomial coefficient. Sum over the other columns and
iterate. There are at most $(a+1)^a$ column vectors, and
$\binom ar\ge\exp(a h(r/a))/(a+1)$ by the mode of the binomial
distribution with parameter $r/a$, including its deterministic cases.

Split the intermediate vertices into $P\ge2$ consecutive intervals of
nearly equal lengths. At the start of interval $i$, numbered from one,
the available supply divided by $c^2$ tends by~\eqref{eq:supply} to
$w_i=2-2\alpha+2\alpha(i-1)/P$, since $x/n\to1$ and $x-N=O(c)$.
Use the discretisation for $w_i$. In an interval of length $\ell$ take
$g=\lfloor\ell/a\rfloor$ consecutive blocks of $a$ vertices as a
single group. For each $j$ and each block with a block $j$ places
later, choose independently an $r_j$-regular bipartite graph between
them. Use no other internal edges. Both earlier and later counts are
at most $k$. Eventually $g>L$. At distance $j$ just the first $j$
blocks lack their incoming contribution. Thus the demand on old
vertices is $a\sum_j j r_j$, strictly below the supply. The first
group has size $\ell-O(c)$ with $\ell/c\to\infty$, and lies
among the first $N$. Attach each leftover vertex separately, then
proceed to the next interval. Lemma~\ref{lem:joinentropy} permits all
these joins for every choice of matrices.

The logarithm of the number of choices in interval $i$ is at least
\[
 \sum_{j=1}^L (g-j)\bigl(a^2h(r_j/a)-2a\log(a+1)\bigr)
 \ge \ell c\bigl(H(w_i)-\eta-o(1)\bigr).
\]
Later joins do not change these edges. Choose one completion for each
set of matrices and divide by at most $n!$ to pass to isomorphism
classes. Summing over the intervals, letting $c\to\infty$, and then
letting $\eta\downarrow0$ and $P\to\infty$ gives the lower bound.
Since $B(c)/c^2\to1/2$, this proves~\eqref{eq:constant} and completes
the proof of Theorem~\ref{thm:entropy}.

\begin{corollary}\label{cor:uniform}
For every fixed $\delta>0$, uniformly for $(4+\delta)c\le n\le B(c)$,
we have $\log F(c,n)=\Theta_\delta(cn)$.
\end{corollary}
\begin{proof}
If $n/c\to\infty$, pass to a subsequence on which $n/c^2$ converges
and use positivity and continuity of $H$ on $[1,2]$. For bounded
$n/c$ the trivial upper bound $2^{\binom n2}$ suffices. For the lower
bound use the short and long tails of Section~\ref{subsec:fullinterval}.
The last $t=\min(x,k)$ residual vertices have augmented degree
$k+\eps$, unchanged by the matching insertions. Each receives
$(q+1)/2$ pair labels. Group consecutive such vertices into
$\lfloor t/2\rfloor$ couples in the cyclic allocation. Each couple
receives every label once and one twice. Keep the repeated label at
both vertices and divide the remaining $q-1$ labels arbitrarily into
equal halves. This preserves all degrees and the colouring argument.
The number of classes is at least
\[
 \frac1{n!}\binom{q-1}{(q-1)/2}^{\lfloor t/2\rfloor}.
\]
As $t\ge\min(\delta c-1,c-1)$, its logarithm is
$\Omega_\delta(c^2)$ for bounded $n/c$. Any sequence violating either
uniform bound has a subsequence with bounded or diverging $n/c$,
contradicting the corresponding estimate.
\end{proof}

\section{Open problems}\label{sec:open}

\subsection*{Conjecture~\ref{conj:BL4}: the degree \texorpdfstring{$8$}{8}}
Degree $8$ is the only remaining case of Conjecture~\ref{conj:BL4}. The conjecture holds for $d=2$ (Section~\ref{sec:BL4}), $d=4$ (Shafique and Dutton~\cite{shafique-2002-satisfactory-partitioning}) and $d=6$ (Ban and Linial~\cite[Theorem~1]{ban-2016-internal-partitions}). Theorem~\ref{thm:main1} gives counterexamples for every even $d\ge10$.

\begin{proposition}\label{prop:d8n16}
Every $8$-regular graph on $16$ vertices has an internal partition. Hence $16\notin N(8)$.
\end{proposition}

\begin{proof}[Outline of the proof]
The proof is in Appendix~\ref{app:d8n16}. Call a non-empty set $S$ a \emph{$4$-core} if every vertex of $S$ has at least $4$ neighbours in $S$. Two disjoint $4$-cores can be grown into an internal partition (Lemma~\ref{lem:d8C}), and a partition whose smaller side has $a\ge5$ vertices and at most $2a+11$ cut edges can be pushed into one by moving bad vertices (Lemma~\ref{lem:d8D}). Let $G$ be a counterexample. Then every set $X$ with $3\le|X|\le8$ spans at most $3|X|-6$ edges, and a bisection $(A,B)$ of minimum cut has a rigid structure (Theorem~\ref{thm:d8T}): its cut is $28$, $G[A]$ has $18$ edges, no $4$-core and minimum degree $3$, and every vertex of $A$ with $3$ neighbours in $A$ is adjacent to every vertex of $B$ with $4$ neighbours in $B$. Deleting from $A$ a vertex with $3$ neighbours in $A$ leaves a \emph{tight} $7$-set $T$, with $15=3\cdot7-6$ edges. In the complement of $G[V\setminus T]$, a graph on $9$ vertices, every vertex has degree $3$ except one of degree $2$. Each vertex of $V\setminus T$ with $3$ neighbours in $T$ gives another bisection of minimum cut, and applying Theorem~\ref{thm:d8T} to these bisections, and to those of a second tight $7$-set obtained by exchanging two vertices, leaves two possible graphs on $V\setminus T$ (Theorem~\ref{thm:d8class}). It follows that $G[T]$ has exactly one vertex of degree $3$, and that $G$ is determined on $10$ of the $16$ vertices (Lemma~\ref{lem:d8skel}). The remaining $6$ vertices induce one of three graphs (Lemma~\ref{lem:d8P}), and each is ruled out by an $8$-set with $19$ edges or by a bisection of minimum cut that violates Theorem~\ref{thm:d8T} (Lemmas~\ref{lem:d8nI}--\ref{lem:d8one}).
\end{proof}

\begin{remark}[smaller orders; computed]\label{rem:d8small}
An exhaustive computation over all $8$-regular graphs on $n\le14$ vertices, generated with nauty, shows that every one of them has an internal partition except exactly one graph for each $n\in\{9,11,13,14\}$: $K_9$, and the graphs whose complements are $C_3+C_3+C_5$, $K_{2,2,2}+\co{C_7}$ and $K_6+\co{C_3+C_5}$. All four exceptions have a disconnected complement. Every internal partition found is re-verified from the definition, and a second, independently written program that tries all $2^{n-1}$ partitions agrees on every graph with $n\le13$ and on $3{,}000$ graphs with $n=14$ (supplementary directory \texttt{experiments/d8-exhaustive}). The order $15$ lies below the threshold $2d=16$ of Conjecture~\ref{conj:BL4} and was only sampled.
\end{remark}

\begin{problem}\label{prob:small}
Does every $8$-regular graph on $n$ vertices with $17\le n<500\,000$ have an internal partition?
\end{problem}

Proposition~\ref{prop:d8n16} covers $n=16$, and Ferudun~\cite[Theorem~1]{ferudun-2026-peeling} covers $n\ge500\,000$. Three computational searches found no counterexample of degree $8$.

\smallskip\noindent (i) Among the regular blow-ups $H[p;C]$ with $n\ge2d$ of all connected graphs $H$ with at most $9$ vertices, for every choice of $C$ and every positive integer solution $p$ of the regularity equations, every graph of degree $8$, $10$ or $12$ (about $1.5\cdot10^4$, $3.0\cdot10^4$ and $4.7\cdot10^4$ graphs) has an internal partition, while the same search finds examples of degree $14$ without one. The counterexamples of degrees $10$ and $12$ lie outside this range: $G_{10}$ is a blow-up of a graph with $10$ vertices, $J(12,C_7)$ of one with $11$, and the examples of Proposition~\ref{prop:d12n24} have twin quotients of orders $12$ to $16$ for the ten graphs on $24$ vertices, $18$ to $21$ for the seventeen on $25$ vertices, and $20$ for $G_{26}$. Further searches over blow-ups of selected graphs with $11$ and $12$ vertices, and the local search that found the graphs of Proposition~\ref{prop:d12n24}, found no example of degree $8$; but the same local search, started from blow-ups of degree $10$ with few internal partitions, does not find an example of degree $10$ either, so this is weak evidence.

\smallskip\noindent (ii) We also tested class blow-ups of connected graphs on at most seven vertices, as in Theorem~\ref{thm:C5}, with a bounded number of blobs in each class. Among the graphs tested with $n\ge 2d$ and $d\in\{8,10,12\}$ we found none without an internal partition.

\smallskip\noindent (iii) Every connected Cayley graph tested had an internal partition. The table counts entries in the search, which may represent isomorphic graphs.
\begin{center}
\begin{tabular}{crr}
\toprule
Degree & Orders & Entries tested\\
\midrule
$8$ & $16$--$48$ & $435\,307$\\
$8$ & $49$--$64$ & $520\,267$\\
$10$ & $20$--$60$ & $409\,848$\\
$12$ & $24$--$60$ & $628\,158$\\
\bottomrule
\end{tabular}
\end{center}
For cyclic groups we enumerated all cases up to multipliers. For other groups we combined enumeration and random sampling. Even for degrees $10$ and $12$, where counterexamples exist, every Cayley graph tested had an internal partition. At degree $8$ the construction $J(d,R)$ would require a connected $0$-regular graph on five vertices. Taking $R=\overline{K_5}$ gives a graph with an internal partition.

\subsection*{Orders of counterexamples}
DeVos~\cite{devos-2009-friendly-partitions} asked whether, for each fixed $d$, only finitely many $d$-regular graphs lack an internal partition. Linial and Louis~\cite[Conjecture~2.1]{linial-2020-asymptotically} conjectured that the answer is yes. This holds for $d\in\{3,4,5,6,8\}$, with the cases $5$ and $8$ due to Lin and Zeng~\cite[Theorem~1.2]{lin-2026-internal-partitions-5-8}. Both Bryan's construction and ours give only finitely many orders for each fixed degree. Corollary~\ref{cor:manyJ} and Theorem~\ref{thm:entropy} quantify how the number of examples grows with the degree.

\begin{remark}[the ratio is unbounded]\label{rem:ratio}
Bryan's examples~\cite[Theorem~1.1]{bryan-2026-quadratically} have $n/d=\beta(d)/d\sim d/8$. Thus no constant $\lambda$ guarantees an internal partition for every $d$-regular graph of order at least $\lambda d$. Theorem~\ref{thm:main1}(4) gives every order from $2d$ to $\beta(d)$ for $d=10$ and every even $d\ge14$.
\end{remark}

For comparison, the largest ratio among the families in parts~(1)--(3) and~(5) of Theorem~\ref{thm:main1} is $9/4$, attained by $W(3,3)$ and $J(12,C_7)$. Along $G(q,r,u)$ with $q,r$ fixed, the ratio tends to $2+r/(4qr-1)\le15/7$. The limits for $W(3,T)$, $W(2,T)$, $D_{30}(t)$, $D_{12}(t)$ and $F(q,s)$ are respectively $13/6$, $17/8$, $31/15$, $25/12$ and $2+(q-1)/(7q-3)$. A nontrivial clique blow-up lowers the ratio.

\begin{problem}\label{prob:order}
Let $N(d)$ denote the set of orders $n\ge2d$ of connected $d$-regular graphs without an internal partition.
\begin{enumerate}
\item We have $[24,27]\cap\mathbb Z\subseteq N(12)$ by Proposition~\ref{prop:d12n24} and Theorem~\ref{thm:J}. Does $28$ belong to $N(12)$?
\item For $d=10$ or even $d\ge14$, can an element of $N(d)$ exceed $\beta(d)$?
\item Is $N(d)$ finite for every fixed even $d\ge8$?
\end{enumerate}
\end{problem}

Which orders can be attained if the first layer is independent and the middle cliques satisfy~\eqref{eq:A}? In several cases Proposition~\ref{prop:ceiling} gives an upper bound below $\beta(d)$ (Remark~\ref{rem:ceiling}).

\begin{remark}[small orders for $d=24$; computed]\label{rem:d24orders}
For $d=24$ and $0\le h\le16$, a search over $L_h(a,O,\Gamma)$ with $\Gamma$ $11$-degenerate produced orders $48$, $49$ and $51$ through $57$. We checked regularity and connectivity of each graph and connectivity of its complement. Z3 confirmed the absence of an internal partition, which also follows from Lemmas~\ref{lem:Lbasic} and~\ref{lem:cascade}. The search missed order $50$ and orders $58$ through $64$. The path construction in Theorem~\ref{thm:allorders} attains all of them. The programs and outputs are in \texttt{experiments/five-ext-audit}.
\end{remark}

\subsection*{External bisections}
Can a regular graph of degree less than $10$ lack a weakly external bisection? Our smallest examples by degree have $d=10$ (Remark~\ref{rem:d12}). We found none of odd degree. For $d=6,\ldots,11$ the computation in Appendix~\ref{app:comp} rules out all orders up to $12,12,14,14,15,14$, respectively, as well as regular blow-ups of graphs on at most eight vertices in this degree range. Remark~\ref{rem:coverage} gives computational examples for every even $d\ge12$ outside $S$, and examples of even order for all such degrees outside $S_{\rm e}$.

Ji, Ma, Yan and Yu suggested the weaker bound below. The graph $G_A(3)$ satisfies it (Remark~\ref{rem:floor}).

\begin{question}\label{q:floor}
Is there a regular graph without a bisection in which every vertex $v$ has at least $\lfloor(d(v)-1)/2\rfloor$ neighbours in the other class?
\end{question}

\subsection*{Conjecture~\ref{conj:BL5}}
For part~(i), is there a $5$-regular graph without an internal partition on $n$ vertices with $24\le n<500\,000$? Is there a $7$-regular graph without an internal partition on more than $30$ vertices? The largest examples we found have orders $22$ and $30$, respectively (Proposition~\ref{prop:oddmu}).

For part~(ii), consider the pairs $(d,q)$ with $qd\in\Z$ outside Theorem~\ref{thm:main4} and Remark~\ref{rem:lift} that do not reduce to part~(i). The first remaining case is $d=7$. Does every sufficiently large $7$-regular graph have a $2/7$-internal partition? Interchanging the classes gives the equivalent question for $q=5/7$.

\appendix
\section{Computations}\label{app:comp}

\subsection*{Graph certificates and verification}
The directory \texttt{anc/graphs} contains the witnesses for Propositions~\ref{prop:d12n24} and~\ref{prop:oddmu}, the examples of Remark~\ref{rem:d12} and the individual counterexamples encoded below. Run \texttt{python3 anc/check.py} from the source directory with Python~3.10 or later and a C++17 compiler. The script checks orders, degrees and connectivity, and tests for isomorphism within each list. For the $28$-vertex graph in Corollary~\ref{cor:family}, it also verifies the three bridges by deleting each edge in turn and testing connectivity. The checker fixes the colour of vertex~$0$ and branches on the number of red vertices in each set of uncoloured twins. Permuting these twins preserves every adjacency, so one choice for each count suffices.

For an internal partition, a vertex may have at most $\lfloor d/2\rfloor$ neighbours of the opposite colour. For a weakly external bisection of the even degrees considered here, it may have at most $d/2$ neighbours of its own colour. Once a vertex reaches its bound, the colours of all its remaining neighbours are forced. We also impose the class sizes, requiring at least $\lceil d/2\rceil+1$ vertices on each side in the internal case and exactly $n/2$ in the bisection case. A branch ends when a bound fails or the colouring is complete.

The script also reproduces the order-$25$ count vectors and the black spectra of the Petersen, dodecahedral and Desargues graphs. These checks certify individual witnesses. The exhaustive counts in Proposition~\ref{prop:oddmu}(3) also use the generation procedure described below. Paths beginning with \texttt{experiments/} are relative to the top-level directory of \texttt{anc/PaperA-supplement-v7.zip}. This archive contains the original programs, data and run logs released with the 11 December 2026 manuscript under \href{https://creativecommons.org/licenses/by/4.0/}{CC BY 4.0}. The file \texttt{anc/README.txt} documents their provenance. The present paper adds the uniform interval construction and the enumeration in Section~\ref{sec:enumeration}.

\subsection*{Graph6 codes}
The base graphs, in the vertex numbering used in the text, are
$H_0=$ \texttt{GCpdno}, $H_1=$ \texttt{EUZO}, $H_2=$ \texttt{FCxrW}, $H_3=$ \texttt{GCpduw}, $H_4=$ \texttt{HCQUfO\}}, $H_{10}=$ \texttt{I?BcznwZo}, $H_{12}=$ \texttt{KImuJ\textasciicircum QsF?xO}, $H_A=$ \texttt{EQzo} and $H_C=$ \texttt{GCpvdW}.
In the following codes of blow-ups, the vertices of $B_0,B_1,\dots$ are numbered consecutively from $0$.
The graph $G_{28}$ of Theorem~\ref{prop:d14}:
\begin{center}\footnotesize
\verb![@Kw????????o?~?F~`~wo~nB}}F|}F|~~~?~~oF~}?^~w?~~o?~~o?^~w?F~}??!
\end{center}
The graph $Z$ of Proposition~\ref{prop:d12n24} ($d=12$, $n=24$):
\begin{center}\footnotesize
\verb!W~????NBw^`wBpBp}F~`}{Nro~F}?G^p~~FA~poF~o?~wFO!
\end{center}
The graph $G_{10}$ of Theorem~\ref{thm:Tc}:
\begin{center}\footnotesize
\verb!T`?G?C??NwW^o~Nr~}F~_~{B~oF~_F~_?{~?!
\end{center}
The graph $G(1)=G(2,1,1)$ of Theorem~\ref{thm:Gqru} ($d=18$, $n=39$), in two lines to be concatenated:
\begin{center}\footnotesize
\verb!f?????????????w?[?N?Bw?^_@~?B~?B~_@~~~_F~{?^~o?~~_?~~_?B~~{?~~~?F~~w?!\\
\verb!^~~_?~~~??~~~??^~~_?F~~w?F~{?}?^~oBw?~~_Fo?~~_Fo?^~oBw??!
\end{center}
The cubic graph $H(K;0,0,0)$ of Corollary~\ref{cor:family}, in a labelling where the core is $\{0,\dots,6\}$ with triangle $\{0,2,3\}$, $c=5$, slot vertices $1,4,6$, and bridges $1$--$24$, $4$--$10$, $6$--$17$:
\begin{center}\footnotesize
\verb![tHGg?@?OQ?E?B?K_???@??GA?_??o??K??X???????_??AO??C???B????W???X!
\end{center}
The graph $G_{26}$ of Proposition~\ref{prop:d12n24}(3) ($d=12$, $n=26$), and the first of the $17$ graphs of Proposition~\ref{prop:d12n24}(2) ($d=12$, $n=25$) in the supplementary file:
\begin{center}\footnotesize
\verb!YsaCKI?_KDOI~~]?N?JoB]?\w@wNzwNzwF|{^~OB~x?N~a?^~A?^~@??!\\
\verb!Xtm|}B?oUAOC_HN~b~p}{V}@`}B@{IB{o]eFFh`rA{TnoCfWU]p!
\end{center}
The $10$-regular graph on $38$ vertices of Remark~\ref{rem:d12}, in two lines to be concatenated:
\begin{center}\footnotesize
\verb!e????????????????????~_B}?F{?V{?J~o?~{?F~_?^}??~{??~{???N{??!\\
\verb!B~???B{???No???^_???^_???No?N?B{?Bo?^_?]?@}?@w?[FoK??[FoK??!
\end{center}
A $5$-regular graph on $22$ vertices and a $7$-regular graph on $30$ vertices without an internal partition (Proposition~\ref{prop:oddmu}):
\begin{center}\footnotesize
\verb!Usa?????W_AP@P@P@OWToAm?SRBAOBO@De_?[W??!\\
\verb!]{iSm[?????C?C?D_Ax@oCI?OCGGp?DP?@wCA@wi?UG@AggI?AaOiCQECBCPGK[?U?_P@F?OAG!
\end{center}

\subsection*{Theorem~\ref{thm:main1}}
\begin{enumerate}
\item\label{it:J} \emph{Theorem~\ref{thm:J}.} For $d=8,10,\dots,20$, a program generates every $k$-regular graph $R$ on $m$ vertices with nauty, builds $J(d,R)$ and decides it with a branching search over single vertices. For every connected $R$ with $12\le d\le20$ ($1$, $5$, $16$, $60$ and $266$ graphs) there is no internal partition; the disconnected $C_3+C_4$ ($d=12$) and $2K_4$ ($d=14$), and the graphs with the edgeless $R$ ($d=8$) and with $R=3K_2$ ($d=10$), have internal partitions. For each even $d$ from $12$ to $26$, the circulant of Lemma~\ref{lem:Rexists} and further random connected $R$ give no internal partition, and Z3 at the level of vertices finds none for two members each of degree $14$, $16$, $18$ and $20$. The graph $J(12,C_7)$ was found by a search over blow-ups of graphs with $11$ vertices, obtained by adding a vertex and flipping an edge in those graphs with $10$ vertices that have a regular blow-up without an internal partition. For it, an enumeration of all $2^{26}$ partitions with a fixed vertex in one class (control: $189$ internal partitions of the circulant $C_{27}(1,\dots,6)$), two branching searches, Z3 and a mixed-integer program all find no internal partition; and a program enumerates all $2\cdot6\cdot4\cdot8\cdot2^7$ vectors of class counts and colourings of $R$, and checks that the conditions $(Q)$, $(P)$, $(T)$, $(U)$, $(R)$ of the proof agree with the vertex rule on each and that none is internal.
\item\label{it:d12n24} \emph{Proposition~\ref{prop:d12n24}.} The ten graphs were found by a local search: from $12$-regular blow-ups with at most two internal partitions, a beam search over double-edge switches (width $10$, depth $3$) that minimises the number of internal partitions. For each of the ten graphs: a program without pruning enumerates all $2^{23}$ partitions with vertex $0$ in one class, from an explicit edge list; a second, independently written program does the same from the graph6 code; two independently written branching searches over single vertices, Z3 with one Boolean variable per vertex in two separate encodings, and a mixed-integer program with one binary variable per vertex, find no internal partition. The twin classes were computed, the blow-up $H[p;C]$ was rebuilt from them and checked isomorphic to the graph, and an enumeration of all count vectors finds no internal partition. For $Z$ a separate enumeration of all $204{,}800$ count vectors, without Corollary~\ref{cor:clique}, finds none; the twelve formulas for $F_i$ in the proof of Proposition~\ref{prop:Z} agree with the graph on all $10{,}240$ count vectors with $B_0$ red, and the edge list of Proposition~\ref{prop:d12n24}(1) gives, as a labelled graph, the graph6 code of $Z$ above (supplementary directory \texttt{experiments/five-ext-audit}). Automorphism groups (nauty), vertex-connectivity and connectivity of the complement were computed directly. The graphs on $25$ and $26$ vertices are in the supplementary directory \texttt{experiments/d12-n25}, with explicit edge lists. For each of these $18$ graphs, six programs find no internal partition: a branching search with pruning; an enumeration of all $2^{n-1}$ subsets containing a fixed vertex without pruning; a second, independently written enumeration from an edge list produced with networkx; Z3 with one Boolean variable per vertex; a pseudo-Boolean encoding in Z3; and a mixed-integer program (HiGHS). Controls: the circulants $C_{25}(1,\dots,6)$ and $C_{26}(1,\dots,6)$ have $150$ and $170$ internal partitions under two of the programs. A program enumerates every deletion of one vertex of $J(12,C_7)$ followed by every re-regularising perfect matching: all $2{,}520$ choices that delete a vertex of $P$ give graphs without an internal partition, all isomorphic to $G_{26}$, while deleting a vertex of $R$, $T$ or $U$ leaves at least $25$ internal partitions, and after deleting a vertex of $Q$ no perfect matching exists. For $d\in\{12,14,16,18\}$ the same construction was tested with every connected $R$.

\item\label{it:d14} \emph{Theorem~\ref{prop:d14}.} Five procedures confirm that $G_{28}$ has no internal partition: (i)~an enumeration of all count vectors $(r_0,\dots,r_7)$ with $0\le r_i\le p_i$ against the conditions of Lemma~\ref{lem:blob}(1), which is exact because the vertices of a blob are twins; (ii)~Z3 with one Boolean variable per vertex; (iii)~a mixed-integer linear program with one binary variable per vertex; (iv)~an exhaustive branching search over single vertices that uses no twin reduction ($361{,}506$ nodes, no internal partition); (v)~a second, independently written Z3 encoding with one Boolean variable per vertex. The vertex-connectivity $11$ and the connectivity of the complement were computed directly. A program enumerates all $56{,}700$ count vectors without using Corollary~\ref{cor:clique}, confirms that Lemma~\ref{lem:blob}(1) agrees with the definition on each of them, and checks that each case of the hand proof, using only the conditions it cites, leaves no vector. The graph was found by a search over regular blow-ups $H[p;C]$ of connected graphs with at most $8$ vertices, of even degree $d\le40$ and with $n\ge2d$.
\item\label{it:Gu} \emph{The family $G(q,r,u)$.} For $q\le8$ and $r\le6$, Z3 decides each residue class of $u$ modulo $q$ for all $u$ at once: there is an internal partition when $u\equiv0\pmod q$ and none otherwise; an independently written blob-level encoding agrees on $300$ instances with $q\le6$, $r\le5$, $u\le12$. For $u=2t+1$ and $u=2t+2$ and $q=2$, $r=1$, our implementation of the Omega test agrees with Z3. A program checks every step of the proof of Theorem~\ref{thm:Gqru}, each with only its cited conditions, for $q\le7$, $r\le5$, $u\le15$ with $q\nmid u$ ($2{,}040$ checks). Count-vector enumeration finds no internal partition of $G(2,1,1)$ and $G(3,1,1)$, and finds one for $G(2,1,2)$; Z3 at the level of vertices finds none for $G(2,1,1)$, $G(3,1,1)$ and $G(2,2,1)$ ($n=39$, $59$, $90$).
\item\label{it:second} \emph{The families $W$, $D_{30}$ and $F$.} For each family, Z3 decides all values of the parameter at once (for $F$, each $q\le5$ separately) and finds no internal partition; count-vector enumeration finds none for $76$ members of $W$ ($d\le318$), for $D_{30}(t)$ with $t\le30$, and for $100$ members of $F$; programs check every case of the three proofs with only its cited conditions ($304$, $210$ and $500$ checks); and Z3 at the level of vertices finds no internal partition of $W(3,3)$, $W(2,3)$, $D_{30}(1)$, $F(5,1)$ and $F(3,2)$. For $q=6$ the construction $F(6,s)$ has internal partitions, for instance at $d=80$.
\item\label{it:d12fam} \emph{The family $D_{12}(t)$.} The family was found by a search for blow-ups whose degrees are $\equiv0\pmod{12}$. Z3 and the Omega test both decide all $t\ge0$ at once and find no internal partition. An exact count-vector solver finds none for $d=36,48,\dots,192$. Z3 at the level of vertices finds none for $d=36$, $48$ and $60$, and a mixed-integer program finds none for $d=36$ and $48$. An enumeration of all count vectors for $t\le2$ ($6.85\cdot10^7$, $7.75\cdot10^8$ and $5.14\cdot10^9$ vectors) uses the vertex-wise rule without Lemma~\ref{lem:blob} or Corollary~\ref{cor:clique}, and finds no internal partition. A program checks each of the $30$ steps of the proof of Theorem~\ref{thm:D12} over the integers for all $t\ge0$, each with only its cited conditions. Controls: $G(2,1,2)$ has an internal partition and $G_{28}$ has none. Changing one blob size of $D_{12}(0)$ by $\pm1$, which makes the graph irregular, does not create an internal partition: an exact count-vector search finds none in any of the $17$ cases that keep all sizes positive. Changing one blob size by $\pm4$ does create one, in $9$ of the $15$ cases that keep all sizes positive.
\item\label{it:cov} \emph{Theorem~\ref{thm:cover} and Remark~\ref{rem:certificate}.} Two programs mark the degrees up to $10^8$. One enumerates all parameters of the constructions and propagates the closure under $d\mapsto s(d+1)-1$. The other tests each $d$ separately: it solves for the family parameters, uses the odd divisors $s$ of $d+1$ for the closure, and re-evaluates the explicit witness it returns. Marking $d=14$ separately by $G_{28}$, the first leaves exactly $4$, $6$, $8$, $10$, $12$, $26$, $32$, $44$ and $80$ unmarked up to $10^8$, and the second agrees on $[4,10^5]$. Dropping $D_{12}(t)$ gives $28$ uncovered numbers up to $10^8$. Dropping the closure leaves, for instance, $260$, $296$ and $476$ uncovered. Letting $G_{28}$, wrongly, seed the closure would cover $44=3\cdot15-1$. A third program checks that each row of Table~\ref{tab:cert} is a valid subfamily for every value of its parameter and that the rows cover every even residue modulo $720$. An integer program shows that no $13$ progressions from the pool of $181$ candidates of Remark~\ref{rem:certificate} suffice.
\item\label{it:interval} \emph{Theorem~\ref{thm:interval} and Remarks~\ref{rem:ceiling}, \ref{rem:intervalsmall} and~\ref{rem:evenc}.} The files are in the directory \texttt{experiments/order-interval} of the supplementary material. The program \texttt{slots.py} follows the proof of Theorem~\ref{thm:interval}: for each odd $c$ and each $h\le h_{\max}$ it builds the slot graph $\Gamma$, checks (H1)--(H3) and that $\Gamma$ is $(c-1)$-degenerate, builds $L_h(a,O,\Gamma)$ with the sets of Lemma~\ref{lem:fill}, and checks that it is $2c$-regular and that it and its complement are connected. It succeeds for every $h\in[0,h_{\max}]$ and every odd $c$ with $11\le c\le41$, and for $c=7$, $h\in\{7,8\}$ and $c=9$, $5\le h\le19$. For $c=7$, $h\le6$, and $c=9$, $h\le4$, the graphs $\Gamma$ were found by a local search and are listed in \texttt{smallH}; the same checks pass. An independent exhaustive branching search over single vertices, which uses neither Lemma~\ref{lem:cascade} nor the twin structure, finds no internal partition for $c=5$, $h=1$, for $c=7$ and every $h\le8$, and for $c=9$ and every $h\le6$; as a control, it finds an internal partition when $\Gamma$ is replaced by a graph with a subgraph of minimum degree $c$. For even $c$, a search over ordered $(c-1)$-degenerate graphs with the sizes $(3,\dots,3,\rho)$ produced the graphs of Remark~\ref{rem:evenc} ($75$ graphs for $c\in\{8,10,14\}$), each checked by a separate program for regularity, condition~\eqref{eq:A}, degeneracy and the connectivity of the graph and its complement; for $c=8$ the branching search also finds no internal partition. The minimisation of $\sigma(a)$ in Remark~\ref{rem:ceiling}, which for $6\mid c$ was run for $c\le30$, and the enumeration of sizes for $c=8$ in Remark~\ref{rem:evenc} are exhaustive over all partitions of $2c$.
\item\label{it:intervaleven} \emph{Theorem~\ref{thm:intervaleven}.} See \path{experiments/order-interval-even}. The programs \texttt{blob2.py} and \texttt{band2.py} follow the two constructions of Appendix~\ref{app:even} without any search; \texttt{band2.py} asserts every move, drop, capacity and distinctness condition of the proof of Lemma~\ref{lem:band}; \texttt{blob.py} and \texttt{band.py} are earlier variants with some parameters found by search. The checker \texttt{common.py}, which shares no code with them, tests (R1)--(R4) of Lemma~\ref{lem:redeven}. The program \texttt{sweep2.py} builds and checks a graph $H$ for every $h\in[0,h_{\max}]$ for $c\in\{46,50,52,58,64,70\}$ and, as a validation of the hand range, for $c\in\{56,76\}$; \texttt{sweep.py} does the same with the earlier variants for every even $c\le56$ with $3\nmid c$, which leaves only $c\in\{10,14,16\}$ and $c=22$, $h\in\{32,35,37,38\}$. These were filled by the random search of the previous item (\texttt{smallH} and \texttt{../order-interval/evenH}), and the resulting full graphs $L_h(a,O,H)$ were checked for regularity, condition~\eqref{eq:A}, degeneracy and the connectivity of the graph and its complement by the program of the previous item. The program \texttt{handbound.py} confirms, for every even $c\le200$ with $3\nmid c$, that the inequalities of Lemma~\ref{lem:blob3} hold exactly from $c=56$ ($\rho=1$) and $c=76$ ($\rho=2$) on, and that the exact feasibility tests of the two programs agree with Lemmas~\ref{lem:blob3} and~\ref{lem:band}. Samples were rebuilt as full graphs and checked directly (\texttt{Gcheck}).
\item\label{it:Tc} \emph{Theorem~\ref{thm:Tc}.} The graph $G_{10}$ was found by a search over the regular blow-ups of connected graphs with $10$ vertices. Eight procedures find no internal partition of $G_{10}$: count-vector enumeration; Z3 and a mixed-integer program, each with one variable per vertex, run once from the blow-up description and once from an explicit edge list; an exhaustive branching search over single vertices ($35{,}661$ nodes); and two independently written enumerations of all $2^{20}$ partitions with a fixed vertex in the red class. As controls, the two exhaustive programs both find no internal partition of $K_{11}$ and $105$ internal partitions of the circulant $C_{21}(1,\dots,5)$. For $T(5)$, $T(7)$ and $T(9)$, Z3 and a mixed-integer program at the level of vertices find no internal partition, and for $T(5)$ so does an enumeration of all partitions. A program checks the four facts used in Steps~1--4 for $G_{10}$, $T(5)$, $T(7)$ and $T(9)$. The non-isomorphism of $G_{10}$ and $T(5)$ was checked with nauty.
\item\label{it:C5} \emph{Theorem~\ref{thm:C5} and Corollary~\ref{cor:C5}.} For each of the four graphs of Table~\ref{tab:C5}, a count-vector solver, Z3 and a mixed-integer program at the level of vertices from the blow-up description, and Z3 and a separately written mixed-integer program from an explicit edge list, all find no internal partition. Controls: $G_{28}$ has none, and $G(2,1,2)$ has one, found by both programs on its edge list. A program checks the hypotheses of Theorem~\ref{thm:C5} against a count-vector solver on the plain blow-ups for all multiplicities at most $4$ and $d\le100$: in all $10$ members where the hypotheses hold there is no internal partition. The graph of degree $32$ is the first example of this degree that we found, by a search over the regular blow-ups of connected graphs with $9$ vertices. The search over class blow-ups of connected graphs on $5$ vertices in degree $44$ considered nonsingular systems with positive sizes and $n\ge88$. Among $2{,}327$ representations it found $20$ failures, all on the $5$-cycle and of order $96$. These are counts of representations, without identification up to isomorphism. The member in Table~\ref{tab:C5} is the one with the smallest search tree. The rays mentioned after Corollary~\ref{cor:C5} were checked for all $d\le3000$, and the ray $d\equiv32\pmod{94}$ was also decided for all its members by Z3 and by the Omega test.
\setcounter{appitem}{\value{enumi}}\end{enumerate}

\subsection*{Theorem~\ref{thm:main2}}
\begin{enumerate}\setcounter{enumi}{\value{appitem}}
\item\label{it:famA} \emph{Family A.} For $G_A(3)$, a program enumerates all $t$-subsets $A$ of the $29$ vertices for every $t$ and tests every vertex; it finds $13{,}771$ weakly external partitions with $|A|=13$, as many with $|A|=16$, and none for any other $t$. Three further programs confirm that $G_A(3)$ has no weakly external bisection. Count-vector enumeration finds weakly external bisections of $G_A(1)$, $G_A(2)$ and $G_A(4)$, and none of $G_A(a)$ for $a=5,7,9,11$. With capacity $9$ at every vertex, the first program finds $26{,}049{,}756$ admissible partitions of $G_A(3)$ with $|A|=14$ (Remark~\ref{rem:floor}).
\item\label{it:famC} \emph{Family C.} For $j\in\{1,3\}$ and all $f\le j$, every step of the proof of Theorem~\ref{thm:famC} was checked by a program on every count vector with sum $n/2$, and count-vector enumeration finds no weakly external bisection. For $j=3$ and $f\in\{4,5,6,7\}$ it finds weakly external bisections. For $G_C(1,1)$, a program that reads only its graph6 code enumerates all $\binom{30}{15}=155{,}117{,}520$ sets of $15$ vertices and finds no external bisection.
\item\label{it:d12} \emph{Remark~\ref{rem:d12}.} The second graph in \texttt{anc/graphs/d12n40.g6} is $H[p;C]$ with $H=$ \verb!H?`adHw!, $C=\{2,3,6\}$ and $p=(9,3,2,2,5,1,8,7,3)$. A program enumerates the $\binom{39}{19}$ sets of $20$ vertices that contain vertex $0$ and finds no external bisection; a branch-and-bound solver and two count-vector solvers agree. The first graph in the file is another witness, with $238$ triangles compared with $232$ in the second. The $10$-regular graphs on $38$ vertices are in \texttt{experiments/wext-lowdeg}. They were found by a scan over \emph{generalised blow-ups}, in which each blob induces a regular graph on at most $12$ vertices and adjacent blobs are completely joined ($1{,}292{,}553$ configurations with $9$ blobs, whose only failures give the first graph), and among the one-vertex extensions of its base graph, which give the second. For the first graph, a search over single vertices with and without symmetry breaking, an enumeration of all $\binom{37}{18}$ sets of $19$ vertices containing vertex $0$, Z3 with a pseudo-Boolean model, and an enumeration of the count vectors of the blow-up find no weakly external bisection; the second graph was checked by the same four programs. Controls: $K_{3,5,7}$, which has a weakly external bisection, and three of our earlier regular graphs without one; one random double-edge switch of the first graph produces a weakly external bisection. The regular blow-ups of all connected graphs with at most $8$ vertices, of every degree $6\le d\le11$ ($93{,}104$ graphs), and all $d$-regular graphs on the orders listed in Section~\ref{sec:open}, generated with geng as complements of regular graphs, have weakly external bisections.
\setcounter{appitem}{\value{enumi}}\end{enumerate}

\subsection*{Theorem~\ref{thm:main3}}
\begin{enumerate}\setcounter{enumi}{\value{appitem}}
\item\label{it:internal} An exhaustive search over all $2^{27}-1$ partitions of the vertex set of $\co{H(K;0,0,0)}$ with both parts non-empty finds no internal partition, and so does one over all $2^{29}-1$ partitions of $\co{P\sqcup D}$. The same program finds $25$ internal partitions of $\co{P\sqcup P}$ and none of $\co{P\sqcup K_4}$, as Lemma~\ref{lem:duality} predicts.
\item\label{it:spectra} A program confirms that the antipodal map of $D$ is a fixed-point-free automorphism with quotient $P$, and enumerates all colourings of $P$ and of $D$: $P$ has $5$ valid colourings with $4$ black vertices and $5$ with $6$, and $D$ has $5$, $240$ and $5$ with $8$, $10$ and $12$. The same enumeration for the Desargues graph (\texttt{networkx.desargues\_graph}, checked to be isomorphic to $P\times K_2$) finds $5$, $114$ and $5$ valid colourings with $8$, $10$ and $12$ black vertices and none with any other number; its edge connectivity, like that of $D$, is $3$.
\setcounter{appitem}{\value{enumi}}\end{enumerate}

\subsection*{Section~\ref{sec:BL5}}
\begin{enumerate}\setcounter{enumi}{\value{appitem}}
\item\label{it:oddmu} \emph{Proposition~\ref{prop:oddmu}.} The files are in \texttt{experiments/bl-odd-mu}. The graphs were found by simulated annealing over double-edge switches, minimising the number of internal partitions, and by an extension step that deletes a matching of $d-1$ edges and joins two new adjacent vertices $x$ and $y$, $x$ to both ends of $(d-1)/2$ of these edges and $y$ to both ends of the others. Every graph was checked by three programs that share no code: a branching search with core propagation, an enumeration of all $2^{n-1}$ sets containing a fixed vertex, and Z3 with its own graph6 parser; networkx confirms that each graph is regular, connected and has a connected complement. Controls: $K_4$, $K_{3,3}$, $K_6$, $K_{5,5}$, $K_8$ and $K_{7,7}$ have no internal partition, and the Petersen graph, the cube and the circulants $C_{12}(1,2,6)$ and $C_{20}(1,2,10)$ have one. The counts in~(3) come from all connected $5$-regular graphs generated by geng ($1$, $3$, $60$, $7{,}848$ and $3{,}459{,}383$ graphs for $n=6,\dots,14$); the first program decides each graph, every internal partition it reports is checked against the definition, and the enumeration program confirms all graphs for $n\le12$ and all $30{,}393$ exceptions for $n=14$. The same program finds, among all connected cubic graphs on at most $18$ vertices, only $K_4$ and $K_{3,3}$ without an internal partition.
\setcounter{appitem}{\value{enumi}}\end{enumerate}

\subsection*{Remark~\ref{rem:coverage}}
\begin{enumerate}\setcounter{enumi}{\value{appitem}}
\item\label{it:coverage} The $1{,}406$ entries describe blow-ups of connected graphs with $6$ to $9$ vertices, with sizes affine in a parameter. Each was decided for all values of the parameter by the Omega test and, separately, by a single Z3 query; Z3 also confirms, identically in the parameter, that the sizes are positive and the graph is regular. Controls: the member just below the range of each family has a weakly external bisection whenever it exists, and for each of $42$ families tested, raising the capacity $d/2$ by one gives a bisection of some member.
The file \texttt{experiments/regfam-infinite/classes.tsv} gives, for each family, a starting degree $d_0$, a period $P$ and blob sizes $p_i(t)=a_i t+b_i$ at degree $d_0+Pt$, for integers $t\ge0$. Since $\sum_i a_i$ is even in every row, the order is even exactly when $\sum_i b_i$ is even. This selects $509$ of the $1{,}406$ rows. The lists of all rows and of even-order rows have maximum starting degrees $164$ and $156$, respectively.

For each list we test the even degrees from $12$ up to its maximum starting degree directly. All are covered. Beyond that point membership in a progression depends only on the residue modulo $P$. The least common multiple of the periods is $L=2M=10{,}708{,}457{,}760$ for both lists. Two independent programs check the even residues modulo $L$, one by the Chinese remainder theorem and one by enumeration. The numbers missed are $73{,}440$ and $1{,}419{,}264$, respectively. A further sieve checks the coverage up to $10^8$.

Here is a short way to verify the residue sets in Remark~\ref{rem:coverage}. Fix an even residue modulo $10{,}080$. Each $P$ divides $10{,}080$ or divides $10{,}080q$ for a single $q\in\{11,13,17,19,23\}$. In the first case a matching progression covers the entire residue. In the second case, if the residue agrees with $d_0$ modulo $P/q$, the progression covers exactly the choices with $d\equiv d_0\pmod q$. Removing all covered choices independently for the five primes gives precisely the two columns of the table, with each residue modulo $5040$ lifted twice. The script \texttt{anc/check\_coverage.py} checks these sets and the finite initial ranges directly from the archived rows. Its optional Z3 test rules out a bisection for each family with $t$ left as a variable.
\setcounter{appitem}{\value{enumi}}\end{enumerate}

\section{Proof of Proposition~\ref{prop:Hexists}}\label{app:even}

Let $c$, $\rho$ and $q$ be as in Section~\ref{subsec:intervaleven}, and put $k=c-1$, $m=k+h$, $h_{\max}=(k^2-5k-2)/2$ and
\[
e=c(h+2)-1=(k+1)(h+2)-1 .
\]
If $\rho=1$ then $c\equiv2\pmod6$ and $k\equiv1\pmod3$; if $\rho=2$ then $c\equiv4\pmod6$ and $k\equiv0\pmod3$. In both cases $2k\equiv\rho+1\pmod3$. We call a vertex of $H$ a \emph{$0$-vertex} or a \emph{$\rho$-vertex} if its degree is $\equiv0$ or $\equiv\rho\pmod3$; so (R3) asks that every vertex is one of the two, with exactly $c-\rho$ $0$-vertices.

\begin{lemma}\label{lem:ordered}
If the vertices of $H$ can be ordered so that every vertex has at most $k$ earlier neighbours and every edge joins two vertices at distance at most $k+2$ in the order, then $H$ satisfies~\textup{(R1)} and~\textup{(R2)}.
\end{lemma}

\begin{proof}
The last vertex of a non-empty subgraph has at most $k$ neighbours in it, and a vertex has at most $k$ earlier and $k+2$ later neighbours, in total at most $2k+2=2c$.
\end{proof}

\subsection*{Small \texorpdfstring{$h$}{h}: blocks of three twins}

\begin{lemma}\label{lem:blob3}
Let $c\ge56$ if $\rho=1$, and $c\ge76$ if $\rho=2$. Then for every integer $h$ with $0\le h\le5k/2$ there is a graph $H$ on $m$ vertices satisfying~\textup{(R1)}--\textup{(R4)}.
\end{lemma}

\begin{proof}
Put $\theta=(k-3)/3$ if $\rho=2$ and $\theta=(k-1)/3$ if $\rho=1$. The graph $H$ consists of \emph{blocks}, which are sets of three vertices arranged in a sequence, and of some further components. Each block induces one of the graphs listed below. Two blocks may be \emph{joined}, which means that all nine edges between them are present; only blocks at distance at most $\theta$ in the sequence are joined. A joined pair of blocks adds $3$ to the degree of each of its six vertices, so it does not change the residues of the degrees modulo $3$.

\emph{The pieces.} If $\rho=2$, write $h+1=3\alpha+\omega$ with $\omega\in\{0,1,2\}$; take $\alpha$ blocks that induce triangles, and $\omega$ components isomorphic to the wheel $W_5$ (a $5$-cycle and a hub adjacent to it). If $\rho=1$, write $h=6\phi+2\psi+\omega$ with $\psi\in\{0,1,2\}$ and $\omega\in\{0,1\}$; take $\phi$ \emph{matched pairs}, which are two consecutive blocks with a perfect matching between them that are not joined to each other, $\psi$ blocks that induce $K_2+K_1$, and $\omega$ components isomorphic to the wheel $W_4$. In both cases add $\kappa\in\{0,1,2\}$ components isomorphic to $K_4$, chosen below, then $o$ blocks without internal edges and $\iota\in\{0,1,2\}$ isolated vertices, where $o$ and $\iota$ are determined by
\[
5\omega+4\kappa+3o+\iota=c-2\ \ (\rho=2),\qquad \psi+4\omega+4\kappa+3o+\iota=c-1\ \ (\rho=1);
\]
this is possible since $5\omega+4\kappa\le18$ and $\psi+4\omega+4\kappa\le14$. The blocks without internal edges come first in the sequence.

\emph{\textup{(R3)}.} Apart from joins, the vertices of the triangles and of the matched pairs, the hubs of $W_5$ and $W_4$, of degrees $5$ and $4$, and the two vertices of the $K_2$ in a block $K_2+K_1$ have degree $\equiv\rho$; the other vertex of such a block, the vertices of degree $3$ of the wheels and of $K_4$, the vertices of the empty blocks and the isolated vertices have degree $\equiv0$. So there are $3\alpha+\omega=h+1$, respectively $6\phi+2\psi+\omega=h$, $\rho$-vertices, that is $h+\rho-1$, and $c-\rho$ $0$-vertices; together these are $m$ vertices.

\emph{\textup{(R1)} and \textup{(R2)}.} Order the vertices block by block along the sequence, and then the components. A vertex of a block has at most $3\theta$ earlier neighbours in joined blocks, and at most $2$ (if $\rho=2$) or $1$ (if $\rho=1$) earlier neighbours inside its block or matched pair, so at most $3\theta+2=k-1$ or $3\theta+1=k$. The components have orders in which every vertex has at most $3$ earlier neighbours. So $H$ is $k$-degenerate. A vertex of a block has degree at most $6\theta+2\le2k$, and a vertex of a component at most $5$.

\emph{\textup{(R4)}.} Let $I$ be the number of edges inside blocks, in matchings and in components, and $\gamma$ the number of joined pairs; then $e(H)=I+9\gamma$. Let $\gamma_{\max}$ be the number of pairs of blocks at distance at most $\theta$ in the sequence, other than the $\phi$ matched pairs. We need $9\gamma=e-I$ with $0\le\gamma\le\gamma_{\max}$; then any $\gamma$ of these pairs may be joined. Write $I=I_0+6\kappa$, where $I_0=3\alpha+10\omega$ if $\rho=2$ and $I_0=3\phi+\psi+8\omega$ if $\rho=1$. If $\rho=2$ then $k\equiv0$ and $e\equiv h+1\equiv\omega\equiv I_0\pmod3$; if $\rho=1$ then $k\equiv1$ and $e\equiv2h\equiv\psi+2\omega\equiv I_0\pmod3$. As $6\kappa\equiv0$, $6$, $3\pmod9$ for $\kappa=0,1,2$, there is a $\kappa$ with $9\mid e-I$. Moreover $I\le h+33<e$, so $\gamma\ge0$. For the upper bound,
\[
\gamma_{\max}=\sum_{i=0}^{\nu-1}\min(i,\theta)-\phi\ge\nu\theta-\frac{\theta(\theta+1)}{2}-\phi,
\]
where $\nu$ is the number of blocks; at most $22$ (if $\rho=2$) or $15$ (if $\rho=1$) vertices lie outside blocks, so $\nu\ge(m-22)/3$ or $\nu\ge(m-15)/3$, and $\phi\le h/6$. Substituting $m=k+h$, $e=(k+1)(h+2)-1$ and $3\theta=k-3$ or $k-1$, the inequality $e\le9\gamma_{\max}$, which implies $\gamma\le\gamma_{\max}$, follows from
\begin{gather*}
4h\le\frac{(k-3)(k-44)}{2}-2k-1\quad\text{if }\rho=2,\\
\frac{7h}{2}\le\frac{(k-1)(k-32)}{2}-2k-1\quad\text{if }\rho=1.
\end{gather*}
For $h\le5k/2$ these follow from $k^2-71k+130\ge0$ and $2k^2-109k+60\ge0$, respectively, which hold for $k\ge70$ and $k\ge54$; with $c\equiv4$ or $2\pmod6$ this is $c\ge76$ or $c\ge56$.
\end{proof}

\subsection*{Large \texorpdfstring{$h$}{h}: a modified power of a path}

\begin{lemma}\label{lem:band}
Let $c\ge56$. Then for every integer $h$ with $5k/2-13/(k-5)\le h\le h_{\max}$ there is a graph $H$ on $m$ vertices satisfying~\textup{(R1)}--\textup{(R4)}.
\end{lemma}

\begin{proof}
The vertices are $0,1,\dots,m-1$, and $H$ is given by the sets $B_j\subseteq\{0,\dots,j-1\}$ of earlier neighbours of the vertices $j$. We start from $B_j=[\max(0,j-k),j-1]$, the $k$-th power of the path, which has $km-\binom{k+1}{2}=e+s$ edges, where $s=h_{\max}-h$. We change it by two operations at a step $j$:
\begin{itemize}
\item a \emph{move} $x\leftarrow y$ at step $j$, where $y\in B_j$ and $x\in\{j-k-2,j-k-1\}\setminus B_j$, replaces $y$ by $x$ in $B_j$; it raises the degree of $x$ by one and lowers that of $y$ by one;
\item a \emph{drop} of $y$ at step $j$ removes $y$ from $B_j$; it lowers the degrees of $j$ and of $y$ by one and removes one edge.
\end{itemize}
We shall check that every $B_j$ keeps at most $k$ elements, all in $[j-k-2,j-1]$; then~(R1) and~(R2) hold by Lemma~\ref{lem:ordered}. Before the changes, a vertex $p\le k-1$ has degree $k+p$, a vertex $p$ with $k\le p\le m-k-2$ has degree $2k\equiv\rho+1$, and the vertex $p=m-1-\ell$ with $0\le\ell\le k$ has degree $k+\ell$. So a vertex of degree $2k$ becomes a $\rho$-vertex when its degree changes by $-1$ or $+2$.

Let $r\in\{0,1,2\}$ with $r\equiv s\pmod3$, and let $L=k,\ k-4,\ k-5$ for $r=0,1,2$ if $\rho=2$, and $L=k-1,\ k-2,\ k-3$ for $r=0,1,2$ if $\rho=1$. Then $L\equiv-s\pmod3$; since $h_{\max}\equiv k+2\pmod3$, we have $m=k+h_{\max}-s\equiv2k+2-s$, and $X=m-k-2-L\equiv k\pmod3$. The vertices are split into the \emph{start} $[0,k-1]$, the \emph{groups} $[k,X-1]$, the \emph{stretch} $[X,m-k-3]$, which has $L$ vertices, and the \emph{end} $[m-k-2,m-1]$. This needs
\[
\text{(F)}\qquad X\ge k\quad\text{and}\quad s-r\le(X-k)(k-6),
\]
which we verify at the end. Put $g=(X-k)/3$.

\emph{Step 1: the start.} If $\rho=2$, make the moves $1\leftarrow3$ at step $k+2$ and $p\leftarrow p+2$ at step $p+k+1$ for every $p\equiv2\pmod3$ with $2\le p\le k-4$. If $\rho=1$, make the moves $p\leftarrow p+2$ at step $p+k+1$ for every $p\equiv1\pmod3$ with $1\le p\le k-3$. As $k+p\equiv p$ or $p+1\pmod3$, afterwards every start vertex is a $0$-vertex except $1$, $3$ and $k-1$ if $\rho=2$, and except $0$ if $\rho=1$, which are $\rho$-vertices. So the start contains $k-3$ or $k-1$ $0$-vertices.

\emph{Step 2: the groups.} The groups are $\{z_i,z_i+1,z_i+2\}$ with $z_i=k+3i$ for $0\le i<g$. Choose integers $t_i\in[0,k-6]$ with $\sum_it_i=(s-r)/3$, which is possible by~(F). Each of the three vertices of group $i$ drops the $t_i$ vertices of $S_i=[z_i-k+6,z_i-k+5+t_i]$; this removes $3t_i$ edges, lowers the degrees of the group by $t_i$, and lowers the degree of each vertex of $S_i$ by $3$. Then, with $z=z_i$: if $t_i\equiv1\pmod3$ nothing more is done; if $t_i\equiv0$ make the moves $z\leftarrow z+1$ at step $z+k+1$ and $z\leftarrow z+2$ at step $z+k+2$; if $t_i\equiv2$ make the moves $z\leftarrow z+2$ at step $z+k+1$ and $z+1\leftarrow z+2$ at step $z+k+2$. The degrees of $z$, $z+1$, $z+2$ change by $-t_i$ plus $(0,0,0)$, $(2,-1,-1)$ or $(1,1,-2)$, respectively, so all three become $\rho$-vertices.

\emph{Step 3: the stretch.} A vertex $v$ \emph{sends} at step $j$ if it is the $x$ of a move $x\leftarrow y$ at step $j$ whose $y$ is an end vertex; this requires $v\in\{j-k-2,j-k-1\}$. The first $L\bmod3$ vertices $v$ of the stretch send at the steps $v+k+1$ and $v+k+2$. The others form triples $(v,v+1,v+2)$: we make the move $v\leftarrow v+1$ at step $v+k+1$, $v$ sends at step $v+k+2$, and $v+2$ sends at steps $v+k+3$ and $v+k+4$. So every vertex of the stretch gains $2$ or loses $1$, and becomes a $\rho$-vertex. Index the steps by $i=m-1-j$. Then there is one sending at every $i\in[0,L-1]$ if $L\equiv0$, at every $i\in[0,L]$ if $L\equiv1$, and at every $i\in[0,L]$, with a second one at $i=L-1$, if $L\equiv2\pmod3$. In addition, if $\rho=1$ and $r=0$, the vertex $m-k-2$ sends at step $m-1$; if $r=1$ there is a drop at step $m-1$; and if $r=2$ there are two drops at step $m-2$. These $r$ drops and those of Step~2 remove $s$ edges in total, so $e(H)=e$, which is~(R4). Let $c_i$ be the number of sendings and drops at index $i$.

\emph{Step 4: the end.} Each end vertex $p=m-1-\ell$ with $1\le\ell\le k+1$ is the $y$ of exactly $\lambda_\ell$ of the sendings and drops of Step~3, at distinct indices $i$ with $i<\ell\le i+k$, so that $p\in B_j$; here $\lambda_\ell=(\ell-2)\bmod3$ if $\rho=2$ and $\lambda_\ell=\ell\bmod3$ if $\rho=1$, for $2\le\ell\le k$, while $\lambda_1=[r\ne2]$, and $\lambda_{k+1}=[r=0]$ if $\rho=2$ and $\lambda_{k+1}=[r\ne0]$ if $\rho=1$. Then every end vertex with $2\le\ell\le k$ has degree $k+\ell-\lambda_\ell\equiv\rho$. The vertices $m-1$, $m-2$ and $m-k-2$ have degrees $k-[r=1]$, $k+1-\lambda_1-2[r=2]$ and $2k+[\rho=1,\,r=0]-\lambda_{k+1}$; the $0$-vertices among them are $\{m-1,m-2\}$, $\{m-2,m-k-2\}$ and $\{m-1,m-k-2\}$ for $\rho=2$ and $r=0,1,2$, and $\{m-k-2\}$, $\{m-1\}$ and $\{m-2\}$ for $\rho=1$ and $r=0,1,2$. Every vertex of $S_i$ loses a multiple of $3$, and $S_i\subseteq[6,X-4]$. Hence $H$ has $(k-3)+2=c-2$ or $(k-1)+1=c-1$ $0$-vertices, and all its other vertices are $\rho$-vertices, which is~(R3).

To realise the demands, let the target $\ell$ use the index $\ell-1$ if $\lambda_\ell\ge1$, and also $\ell-3$ if $\lambda_\ell=2$; but for $\rho=1$ the target $\ell=2$ uses $\{1,0\}$. By the periodic formulas for $\lambda_\ell$, the index $i$ is then used once for $1\le i\le k-3$, $\lambda_1+[\rho=1]$ times for $i=0$, never for $i=k-2$, once for $i=k-1$, and $[\lambda_{k+1}\ge1]$ times for $i=k$. After the changes in Table~\ref{tab:endmoves}, every index $i$ is used exactly $c_i$ times; each change keeps $i<\ell\le i+k$ and keeps the indices of a target distinct. The users of one index are distinct targets, and the sendings and drops at that index are assigned to them arbitrarily; the drops at step $m-2$ serve targets with $\ell\ge2$, so that $p\in B_{m-2}$.

\begin{table}[ht]
\centering\small
\begin{tabular}{@{}ccclll@{}}
\toprule
$\rho$ & $r$ & $L$ & new indices of targets & $c_i=1$ on & except\\
\midrule
$2$ & $0$ & $k$ & $k\colon\{k-2\}$; $k+1\colon\{k-1\}$ & $[0,k-1]$ & ---\\
$2$ & $1$ & $k-4$ & $k\colon\{k-5\}$; $k-2\colon\{0,k-5\}$ & $[0,k-4]$ & $c_0=c_{k-5}=2$\\
$2$ & $2$ & $k-5$ & $k-3\colon\{0\}$; $k-2\colon\{1,k-5\}$; $k\colon\{1\}$ & $[0,k-5]$ & $c_1=3$\\
$1$ & $0$ & $k-1$ & $k\colon\{k-2\}$ & $[0,k-2]$ & $c_0=2$\\
$1$ & $1$ & $k-2$ & $k\colon\{k-3\}$; $k+1\colon\{k-2\}$ & $[0,k-2]$ & $c_0=c_{k-3}=2$\\
$1$ & $2$ & $k-3$ & $k\colon\{1\}$; $k+1\colon\{1\}$ & $[0,k-3]$ & $c_1=3$\\
\bottomrule
\end{tabular}
\caption{The end of the construction in Lemma~\ref{lem:band}. An entry $\ell\colon I$ says that the target $\ell$ uses the set $I$ of indices instead of its default; the last two columns give the capacities $c_i$, which are $0$ outside the given interval.}\label{tab:endmoves}
\end{table}

\emph{The sets $B_j$.} The moves of Step~1 use the steps $k+2,\dots,2k-2$; those of group $i$ use the steps $z_i+k+1$ and $z_i+k+2$, which lie in $[2k+1,X+k-1]$ and differ for different groups; all moves and drops of Steps~3 and~4 use steps $j\ge X+k+1$. At each step $j$ the moves add each of $j-k-2$ and $j-k-1$ at most once. The moves of Steps~1 and~2 remove $j-k$ or $j-k+1$; the drop set of the group that contains $j$ lies in $[j-k+4,j-1]$, since $t_i\le k-6$; the move inside a triple removes $v+1=j-k$; and Step~4 removes end vertices, each at distinct steps. So every removed vertex lies in $B_j$ when it is removed, and every $B_j$ keeps at most $k$ elements, all in $[j-k-2,j-1]$.

\emph{Condition~\textup{(F)}.} Since $L\le k$, we have $X-k\ge m-3k-2=h-2k-2$. So~(F) holds if $h\ge2k+2$ and $(h-2k-2)(k-6)\ge h_{\max}-h$, because $s-r\le s=h_{\max}-h$. The second inequality is equivalent to $h\ge(5k^2-25k-26)/(2(k-5))=5k/2-13/(k-5)$, which also implies the first.
\end{proof}

\begin{proof}[Proof of Proposition~\ref{prop:Hexists}]
Here $k=c-1\ge55$. Every integer $h\in[0,h_{\max}]$ satisfies $h\le5k/2$ or $h\ge5k/2-13/(k-5)$, so Lemma~\ref{lem:blob3} or Lemma~\ref{lem:band} gives the graph $H$.
\end{proof}

\section{A residue certificate for Theorem~\ref{thm:cover}}\label{app:cert}

Table~\ref{tab:cert} lists $14$ arithmetic progressions of degrees. Each row is a subfamily of one of the constructions, or the clique blow-up $G[K_s]$ of every member of such a subfamily, with one free parameter $k\ge0$. Every value of $k$ gives a degree in $\mathcal D$ that is a seed. The hypotheses hold for all $k$: the lower bounds are checked at $k=0$, and in the rows with free $q$ we have $q>u$, so $q\nmid u$. The degree is affine in $k$ (for blow-ups, $d'=s(d+1)-1$). Every even residue modulo $720$ lies in at least one row, so every even $d\ge170$ is covered. Rows~1, 2, 8, 5, 6, 7 and~13 give (P1)--(P7), respectively, in the proof of Theorem~\ref{thm:cover}. Row~4 gives the progression in (P8).

\begin{table}[ht]
\centering\small
\caption{Fourteen progressions covering every even $d\ge170$.}\label{tab:cert}
\begin{tabular}{@{}rllrrr@{}}
\toprule
\# & construction & free parameter & modulus & residue & first $d$\\
\midrule
1 & $W(3,T)$ & $T=3+k$ & $6$ & $4$ & $16$\\
2 & $W(2,T)$ & $T=3+k$ & $8$ & $6$ & $22$\\
3 & $G(q,1,1)$ & $q=2+k$ & $10$ & $8$ & $18$\\
4 & $D_{12}(t)$ & $t=k$ & $12$ & $0$ & $36$\\
5 & $F(5,s)$ & $s=1+k$ & $16$ & $2$ & $18$\\
6 & $F(3,s)$ & $s=2+2k$ & $18$ & $2$ & $20$\\
7 & $G(q,1,2)$ & $q=3+k$ & $18$ & $14$ & $50$\\
8 & $G(2,r,1)$ & $r=1+k$ & $24$ & $18$ & $18$\\
9 & $W(2,T)[K_3]$ & $T=3+k$ & $24$ & $20$ & $68$\\
10 & $G(q,1,1)[K_3]$ & $q=2+k$ & $30$ & $26$ & $56$\\
11 & $G(q,1,1)[K_9]$ & $q=2+k$ & $90$ & $80$ & $170$\\
12 & $G(6,r,2)$ & $r=1+k$ & $120$ & $104$ & $104$\\
13 & $F(5,s)[K_9]$ & $s=1+k$ & $144$ & $26$ & $170$\\
14 & $G(3,r,2)[K_3]$ & $r=1+k$ & $180$ & $152$ & $152$\\
\bottomrule
\end{tabular}
\end{table}

The degrees are as follows: $G(q,1,1)$ has $d=10q-2$; $G(q,1,2)$ has $d=18q-4$; $G(2,r,1)$ has $d=24r-6$; $G(6,r,2)$ has $d=120r-16$; and $G(3,r,2)$ has $d=60r-10$. So the blow-ups in rows~9, 10, 11, 13 and~14 have degrees $24T-4$, $30q-4$, $90q-10$, $144s+26$ and $180r-28$. A program checks the covering of the $360$ even residues modulo $720$ (Appendix~\ref{app:comp}). By an integer program, no $13$ progressions from the pool of $181$ candidates defined in Remark~\ref{rem:certificate} cover all residues. Below $170$, every even $d\ge16$ outside $\{26,32,44,80\}$ is the degree of one of the base constructions; for instance, the degrees $16$, $18$, $20$, $24$, $36$ and $92$ come from $W(3,3)$, $G(2,1,1)$, $F(3,2)$, $F(2,4)$, $D_{12}(0)$ and $F(3,10)$.

\section{Degree \texorpdfstring{$8$}{8} on \texorpdfstring{$16$}{16} vertices}\label{app:d8n16}

We prove Proposition~\ref{prop:d8n16}. Sections~\ref{subsec:d8tools} and~\ref{subsec:d8struct} give general tools and the structure of a bisection of minimum cut in a counterexample. From Section~\ref{subsec:d8tight} on we study \emph{tight} sets, the $3$-degenerate sets with the largest possible number of edges: a bisection of minimum cut yields a tight set of $7$ vertices, and the structure around it is forced step by step until a contradiction is reached.

Throughout, $G$ is an $8$-regular graph on a set $V$ of $16$ vertices. For $X\subseteq V$, $e(X)$ is the number of edges inside $X$, $d_X(v)=|N(v)\cap X|$, and $\mathrm{cut}(X)$ is the number of edges between $X$ and $V\setminus X$. A \emph{$4$-core} is a non-empty set $S\subseteq V$ with $d_S(v)\ge4$ for every $v\in S$; a set \emph{has no $4$-core} if none of its subsets is one. A graph is $3$-degenerate if and only if it has no $4$-core, and a $3$-degenerate graph on $k\ge3$ vertices has at most $3k-6$ edges. A \emph{bisection} here is a partition into two sets of $8$ vertices. In a partition $(X,Y)$ a vertex is \emph{bad} if it has at most $3$ neighbours in its own class. For $O\subseteq V$ we write $\co O$ for the complement of $G[O]$, a graph on the vertex set $O$, and $N_{\co O}(v)$ for the neighbourhood of $v$ in $\co O$. Regularity gives
\[
\mathrm{cut}(X)=8|X|-2e(X)\quad\text{(R1)},\qquad e(V\setminus X)=e(X)+64-8|X|\quad\text{(R2)}.
\]

\subsection{General tools}\label{subsec:d8tools}

\begin{lemma}\label{lem:d8C}
$G$ has an internal partition if and only if it contains two disjoint $4$-cores.
\end{lemma}

\begin{proof}
Both classes of an internal partition are $4$-cores. Conversely, let $S_1$ and $S_2$ be disjoint $4$-cores. Let $B'$ be the largest $4$-core contained in $V\setminus S_1$; it is obtained by deleting repeatedly the vertices with fewer than $4$ neighbours in the current set, and it contains $S_2$. Put $A'=V\setminus B'\supseteq S_1$. As long as some $x\in A'$ has at least $5$ neighbours in $B'$, move $x$ into $B'$; then $B'$ stays a $4$-core. No vertex of $S_1$ is ever moved: when the first one moves, $S_1\subseteq A'$, so it has at least $4$ neighbours in $A'$ and at least $5$ in $B'$, which is impossible. At the end every $x\in A'$ has at most $4$ neighbours in $B'$, hence at least $4$ in $A'$, and both classes are non-empty. So $(A',B')$ is internal.
\end{proof}

\begin{lemma}\label{lem:d8D}
If a partition $(X,Y)$ has $a=\min(|X|,|Y|)\ge5$ and at most $2a+11$ cut edges, then $G$ has an internal partition.
\end{lemma}

\begin{proof}
While some vertex is bad, move one bad vertex to the other class. If it has $k\le3$ neighbours in its class, the cut changes by $2k-8\le-2$, so the process stops. Suppose that some class reaches $4$ vertices, and consider the first such moment. At least $a-4$ moves were made, so the cut is at most $2a+11-2(a-4)=19$. But a set $S$ of $4$ vertices has $e(S)\le6$, so its cut is at least $32-12=20$. Hence both classes keep at least $5$ vertices, and at the end there is no bad vertex.
\end{proof}

\begin{lemma}[swaps]\label{lem:d8S}
Let $(A,B)$ be a bisection of minimum cut, $u\in A$ and $v\in B$, and let $[uv]$ be $1$ if $uv\in E(G)$ and $0$ otherwise.
\begin{enumerate}
\item Exchanging $u$ and $v$ changes the cut by $(2d_A(u)-8)+(2d_B(v)-8)+2[uv]$. Hence $d_A(u)+d_B(v)+[uv]\ge8$.
\item At most one of $A$ and $B$ contains bad vertices.
\end{enumerate}
\end{lemma}

\begin{proof}
The edge $uv$, if present, is cut before and after the exchange, and every other edge at $u$ or at $v$ changes its status; minimality gives~(1). If $u\in A$ and $v\in B$ were both bad, then $d_A(u)+d_B(v)+[uv]\le7$.
\end{proof}

\subsection{Structure of a counterexample}\label{subsec:d8struct}
From now on, \emph{$G$ has no internal partition}.

\begin{lemma}[sparsity]\label{lem:d8sparse}
For every $X\subseteq V$, $e(X)\le3|X|-6$ if $3\le|X|\le8$, and $e(X)\le5|X|-22$ if $8\le|X|\le13$. In particular every bisection has cut at least $28$, and an $8$-set $X$ has $e(X)\le18$, with equality if and only if $(X,V\setminus X)$ is a bisection of cut $28$, which is then of minimum cut.
\end{lemma}

\begin{proof}
For $|X|\in\{3,4\}$ the bound is trivial. If $5\le|X|\le8$ and $e(X)\ge3|X|-5$, then $\mathrm{cut}(X)\le2|X|+10$ by~(R1), and Lemma~\ref{lem:d8D} with $a=|X|$ gives an internal partition. If $8\le|X|\le13$, apply this to $V\setminus X$ and use~(R2). For an $8$-set, (R1) gives $\mathrm{cut}(X)=64-2e(X)\ge28$.
\end{proof}

\begin{theorem}\label{thm:d8T}
Let $(A,B)$ be a bisection of minimum cut. Exactly one class contains bad vertices; name the classes so that $B$ contains none. Let $U=\{u\in A:d_A(u)=3\}$ and $W=\{w\in B:d_B(w)=4\}$, with $s=|U|$ and $t=|W|$. Then:
\begin{enumerate}
\item[\textup{(T1)}] $G[B]$ has minimum degree at least $4$, and $A$ has no $4$-core;
\item[\textup{(T2)}] $G[A]$ has minimum degree $3$, so $U\ne\emptyset$;
\item[\textup{(T3)}] every vertex of $U$ is adjacent to every vertex of $W$, and $d_B(v)\ge5$ for $v\in B\setminus W$;
\item[\textup{(T4)}] $e(A)=e(B)=18$, and the cut is $28$;
\item[\textup{(T5)}] $t\in\{4,5\}$, and the degree sequence of $G[B]$ is $4^45^4$ or $4^55^26$;
\item[\textup{(T6)}] $s\le4$; every $w\in W$ has exactly $4$ neighbours in $A$, and every $u\in U$ has exactly $5$ in $B$.
\end{enumerate}
\end{theorem}

\begin{proof}
By Lemma~\ref{lem:d8S}(2) at most one class has bad vertices, and if neither had, $(A,B)$ would be internal. So $B$ is a $4$-core, and by Lemma~\ref{lem:d8C} $A$ has no $4$-core; this is~(T1). By~(R1), $e(A)=e(B)$, and $e(A)\le18$ since $G[A]$ is $3$-degenerate on $8$ vertices. Let $a$ be the minimum degree of $G[A]$ and $d_A(u)=a\le3$. By Lemma~\ref{lem:d8S}(1), $d_B(v)\ge8-a-[uv]$ for every $v\in B$; as $u$ has $8-a$ neighbours in $B$, summing gives $2e(B)\ge8(8-a)-(8-a)=7(8-a)$. If $a\le2$, then $e(B)\ge21>18$, a contradiction; so $a=3$, which is~(T2). For $u\in U$ and $v\in B$, Lemma~\ref{lem:d8S}(1) gives $d_B(v)\ge5-[uv]$, which gives~(T3). Since $W\subseteq N(u)\cap B$ and $|N(u)\cap B|=5$, $t\le5$; then $2e(B)\ge4t+5(8-t)\ge35$, so $e(B)\ge18$, hence $e(A)=e(B)=18$ and the cut is $28$. From $36=\sum_{v\in B}d_B(v)\ge40-t$ we get $t\ge4$; the remaining degrees are at least $5$ and sum to $20$ or $16$, which gives~(T5). Each $w\in W$ has $4$ neighbours in $A$, among them all of $U$, so $s\le4$; each $u\in U$ has $5$ neighbours in $B$.
\end{proof}

Theorem~\ref{thm:d8T} holds for every bisection of minimum cut. For such a bisection, with its classes named as in the theorem, we call $B$ its \emph{core class} and write $U(A)$ and $W(B)$ for the sets $U$ and $W$. We use (T2) and (T3) in the following form: if $X$ is the core class of a bisection of minimum cut, then $V\setminus X$ contains a vertex with exactly $3$ neighbours in $V\setminus X$, and every such vertex is adjacent to every vertex of $X$ with exactly $4$ neighbours in $X$.

\begin{lemma}\label{lem:d8U}
In Theorem~\ref{thm:d8T}, the set $U$ is independent.
\end{lemma}

\begin{proof}
$e(A\setminus U)=18-3s+e(U)$, and $G[A\setminus U]$ is $3$-degenerate on $8-s\ge4$ vertices, so $e(A\setminus U)\le3(8-s)-6$. Hence $e(U)\le0$.
\end{proof}

\begin{lemma}\label{lem:d8core}
In Theorem~\ref{thm:d8T}, for every $w\in W$ the set $A\cup\{w\}$ is a $4$-core. Hence $B\setminus\{w\}$ has no $4$-core.
\end{lemma}

\begin{proof}
$w$ has $4$ neighbours in $A$ by~(T6). A vertex $a\in A$ has $d_A(a)\ge3$, with equality only for $a\in U$, and then $a$ is adjacent to $w$ by~(T3). The second statement follows from Lemma~\ref{lem:d8C}.
\end{proof}

\begin{lemma}\label{lem:d8sides}
Let $X$ be an $8$-set with $e(X)=18$ such that $G[X]$ has minimum degree at least $4$. Then $X\setminus\{x\}$ has no $4$-core for every $x\in X$ with $d_X(x)=4$.
\end{lemma}

\begin{proof}
By Lemma~\ref{lem:d8sparse}, $(X,V\setminus X)$ is a bisection of minimum cut, and $X$ has no bad vertex, so it is the core class. Apply Lemma~\ref{lem:d8core} with $B=X$ and $w=x$.
\end{proof}

\subsection{Tight sets}\label{subsec:d8tight}
A set $X$ with $4\le|X|\le8$ is \emph{tight} if $e(X)=3|X|-6$, the largest value allowed by Lemma~\ref{lem:d8sparse}.

\begin{lemma}[extension]\label{lem:d8ext}
Let $T$ be tight with $4\le|T|\le7$. Then every $v\notin T$ has $d_T(v)\le3$, and $T\cup\{v\}$ is tight if and only if $d_T(v)=3$.
\end{lemma}

\begin{proof}
$e(T\cup\{v\})=3|T|-6+d_T(v)$, and by Lemma~\ref{lem:d8sparse} for the $(|T|+1)$-set this is at most $3(|T|+1)-6$.
\end{proof}

\begin{lemma}\label{lem:d8degen}
Let $T$ be tight with $5\le|T|\le7$. Then $V\setminus T$ is a $4$-core, $T$ has no $4$-core, $d_T(v)\ge3$ for every $v\in T$, and $d_T(v)=3$ for some $v\in T$.
\end{lemma}

\begin{proof}
By Lemma~\ref{lem:d8ext}, every $v\notin T$ has at least $8-3=5$ neighbours in $V\setminus T$, so $V\setminus T$ is a $4$-core. By Lemma~\ref{lem:d8C}, $T$ contains no $4$-core; in particular some $v\in T$ has $d_T(v)\le3$. For every $v\in T$, if $d_T(v)\le2$, then $e(T\setminus\{v\})\ge3|T|-8>3(|T|-1)-6$, which contradicts Lemma~\ref{lem:d8sparse}, since $4\le|T\setminus\{v\}|\le6$. So $d_T(v)\ge3$ for every $v\in T$, with equality for some $v$.
\end{proof}

\begin{lemma}\label{lem:d8exist}
In Theorem~\ref{thm:d8T}, $A\setminus\{u\}$ is a tight $7$-set for every $u\in U$.
\end{lemma}

\begin{proof}
$e(A)=18$ and $d_A(u)=3$, so $e(A\setminus\{u\})=15=3\cdot7-6$.
\end{proof}

\subsection{The frame of a tight \texorpdfstring{$7$}{7}-set}\label{subsec:d8frame}
In this section and the next two, $T$ is a tight $7$-set, $O=V\setminus T$ (so $|O|=9$), and $Y=\{y\in T:d_T(y)=3\}$, which is non-empty by Lemma~\ref{lem:d8degen}.

\begin{lemma}[frame]\label{lem:d8frame}
\begin{enumerate}
\item Exactly one vertex $z\in O$ has $d_T(z)=2$, and every vertex of $Q:=O\setminus\{z\}$ has $d_T=3$.
\item In $\co O$, every vertex of $Q$ has degree $3$ and $z$ has degree $2$. Put $R=N_{\co O}(z)\subseteq Q$, so $|R|=2$, and $Z=Q\setminus R$, so $|Z|=6$. Then $Z=N(z)\cap Q$.
\end{enumerate}
\end{lemma}

\begin{proof}
(1) The cut of $T$ is $8\cdot7-2\cdot15=26=\sum_{v\in O}d_T(v)$, a sum of $9$ terms, each at most $3$ by Lemma~\ref{lem:d8ext}; so exactly one term is $2$ and the others are $3$. (2) For $v\in O$, $d_O(v)=8-d_T(v)$, so the degree of $v$ in $\co O$ is $8-d_O(v)=d_T(v)$.
\end{proof}

\begin{lemma}[the bisections of a frame]\label{lem:d8eight}
For every $q\in Q$, $(T\cup\{q\},O\setminus\{q\})$ is a bisection of minimum cut with core class $O\setminus\{q\}$. Moreover
\begin{enumerate}
\item $W(O\setminus\{q\})=N(q)\cap Q$;
\item $U(T\cup\{q\})=\{q\}\cup\{y\in Y:yq\notin E(G)\}$.
\end{enumerate}
\end{lemma}

\begin{proof}
$e(T\cup\{q\})=15+3=18$, so this is a bisection of minimum cut by Lemma~\ref{lem:d8sparse}. The vertex $q$ has $3$ neighbours in $T\cup\{q\}$, so it is bad, and $O\setminus\{q\}$ is the core class. (1) For $w\in O\setminus\{q\}$, $d_{O\setminus\{q\}}(w)=d_O(w)-[wq]$, where $d_O=5$ on $Q$ and $d_O(z)=6$; so the vertices with $4$ neighbours in $O\setminus\{q\}$ are the neighbours of $q$ in $Q$. (2) For $v\in T$, $d_{T\cup\{q\}}(v)=d_T(v)+[vq]\ge3$ by Lemma~\ref{lem:d8degen}, with equality if and only if $v\in Y$ and $vq\notin E(G)$.
\end{proof}

\begin{lemma}[common neighbours]\label{lem:d8common}
Let $a,b\in Z$ be distinct and non-adjacent in $\co O$. Then $a$ and $b$ have a common neighbour in $\co O$.
\end{lemma}

\begin{proof}
Here $ab\in E(G)$, so $b\in W(O\setminus\{a\})$ by Lemma~\ref{lem:d8eight}(1), and by Lemma~\ref{lem:d8sides} applied to the core class $O\setminus\{a\}$, the set $O\setminus\{a,b\}$ has no $4$-core. Suppose that $N_{\co O}(a)\cap N_{\co O}(b)=\emptyset$. Since $a,b\in Z$, neither is adjacent to $z$ in $\co O$, and they are not adjacent to each other; so $N_{\co O}(a)$ and $N_{\co O}(b)$ are disjoint $3$-subsets of the $6$-set $Q\setminus\{a,b\}$, and together they cover it. Then every $c\in Q\setminus\{a,b\}$ has a neighbour in $\{a,b\}$ in $\co O$, hence at most $2$ neighbours in $O\setminus\{a,b\}$ in $\co O$, hence $d_{O\setminus\{a,b\}}(c)\ge6-2=4$. Also $d_{O\setminus\{a,b\}}(z)=6-2=4$, since $a,b\in Z=N(z)\cap Q$. So $O\setminus\{a,b\}$ is a $4$-core, a contradiction.
\end{proof}

\begin{lemma}\label{lem:d8Y}
Let $y\in Y$.
\begin{enumerate}
\item For every $q\in Q$ with $yq\notin E(G)$, $N(q)\cap Q\subseteq N(y)$.
\item $yz\notin E(G)$. Consequently $M_y:=N(y)\cap Q$ has $5$ elements, and $N_y:=Q\setminus M_y$ is a triangle of $\co O$.
\end{enumerate}
\end{lemma}

\begin{proof}
(1) By Lemma~\ref{lem:d8eight}(2), $y\in U(T\cup\{q\})$, and by~(T3) $y$ is adjacent to all of $W(O\setminus\{q\})=N(q)\cap Q$.

(2) The vertex $y$ has $8-3=5$ neighbours in $O$. Suppose that $yz\in E(G)$. Then $|M_y|=4$ and $|N_y|=4$. For $q\in N_y$, part~(1) gives $N(q)\cap Q\subseteq M_y$, while $|N(q)\cap Q|=5-[qz]\ge4=|M_y|$; so $N(q)\cap Q=M_y$ and $q\in Z$. Hence $N_{\co O}(q)=N_y\setminus\{q\}$ for each $q\in N_y$, that is, $N_y$ spans a component $K_4$ of $\co O$. Since $|Z|=6$, there are $a\in N_y$ and $b\in Z\setminus N_y$. Then $ab\in E(G)$, since $b\in M_y=N(a)\cap Q$, and $N_{\co O}(a)=N_y\setminus\{a\}$ is disjoint from $N_{\co O}(b)$. This contradicts Lemma~\ref{lem:d8common}. So $yz\notin E(G)$, $|M_y|=5$ and $|N_y|=3$. For $q\in N_y$, part~(1) gives $N(q)\cap Q\subseteq M_y$, so $N_y$ is independent in $G$, that is, a triangle of $\co O$.
\end{proof}

\subsection{Rotation}\label{subsec:d8rot}
Let $y\in Y$. For $n\in N_y$ let $f(n)$ be the unique neighbour of $n$ in $\co O$ outside $N_y$; it exists since $n$ has degree $3$ in $\co O$ and $N_y$ is a triangle. Then $f(n)\in M_y\cup\{z\}$, and $f(n)=z$ if and only if $n\in R$.

\begin{lemma}[rotation]\label{lem:d8rot}
Let $y\in Y$ and $n\in N_y$. Then $T'=(T\setminus\{y\})\cup\{n\}$ is a tight $7$-set, with $O'=V\setminus T'=(O\setminus\{n\})\cup\{y\}$. Identify $y$ with $n$. If $f(n)\ne z$, then $\co{O'}$ is $\co O$ with the edge $nf(n)$ replaced by $nz$, and its vertex of degree $2$ is $z'=f(n)$. If $f(n)=z$, then $\co{O'}=\co O$ and $z'=z$. Sections~\ref{subsec:d8frame} and~\ref{subsec:d8rot} apply to $T'$.
\end{lemma}

\begin{proof}
$e(T')=15-d_T(y)+d_{T\setminus\{y\}}(n)=15-3+3$, since $n\in Q$ has $d_T(n)=3$ and $ny\notin E(G)$. In $G[O']$ the neighbours of $y$ are $N(y)\cap(O\setminus\{n\})=M_y$, because $n\notin M_y$ and $yz\notin E(G)$; so $N_{\co{O'}}(y)=(N_y\setminus\{n\})\cup\{z\}$, and the rest of $\co{O'}$ is $\co O-n$. Since $N_{\co O}(n)=(N_y\setminus\{n\})\cup\{f(n)\}$, the identification gives the formula, and the degree count gives $z'$: $f(n)$ loses $n$ and $z$ gains it.
\end{proof}

\subsection{Classification of the frame}\label{subsec:d8class}

\begin{theorem}\label{thm:d8class}
Let $y\in Y$ and $N=N_y=\{n_1,n_2,n_3\}$. Then $N\subseteq Z$, $f$ is injective with values $m_i:=f(n_i)\in Q$, and $M:=Q\setminus N=\{m_1,m_2,m_3,p,p'\}$, where for some labelling $\{i,j,k\}=\{1,2,3\}$ one of the following holds:
\begin{enumerate}
\item[$(\beta)$] $R=\{p,p'\}$, and $\co O[M]$ is the $5$-cycle $p\,m_i\,p'\,m_j\,m_k\,p$;
\item[$(\rho)$] $R=\{p,m_k\}$, and the edges of $\co O[M]$ are $p'm_1$, $p'm_2$, $p'm_3$, $pm_i$ and $pm_j$.
\end{enumerate}
In both cases:
\begin{enumerate}
\item $N$ is the only triangle of $\co O$ inside $Q$;
\item $\co O[M]$ has $5$ edges;
\item $\co O[M\cup\{z\}]$ is a theta graph $\theta(2,2,3)$: two branch vertices $p$ and $p'$ joined by two paths of length $2$ and one of length $3$, whose four inner vertices are $z,m_1,m_2,m_3$.
\end{enumerate}
\end{theorem}

\begin{proof}
Every $n\in N$ has $N_{\co O}(n)=(N\setminus\{n\})\cup\{f(n)\}$. We use the following rule.

\smallskip\noindent\textup{($\star$)} \emph{Let $n\in N\cap Z$ and $b\in(M\cap Z)\setminus\{f(n)\}$. Then $b=f(n')$ for some $n'\in N\setminus\{n\}$, or $b$ is adjacent to $f(n)$ in $\co O$.} Indeed, $b$ and $n$ are not adjacent in $\co O$, so by Lemma~\ref{lem:d8common} they have a common neighbour in $\co O$, which lies in $N_{\co O}(n)=(N\setminus\{n\})\cup\{f(n)\}$.

\smallskip
Let $a=|N\cap R|$. Then $|M\cap Z|=6-(3-a)=3+a$.

\emph{Case $a=2$.} Say $R=\{n_2,n_3\}$, so $f(n_2)=f(n_3)=z$, and $m_1:=f(n_1)\in M$ since $n_1\in Z$. Then $M\subseteq Z$, and~($\star$) applies to $n_1$ and the $4$ vertices of $M\setminus\{m_1\}$. Its first alternative is impossible, since $f(n_2)=f(n_3)=z\notin M$; so all $4$ vertices are adjacent to $m_1$ in $\co O$. But $m_1$ has only $2$ neighbours in $\co O$ besides $n_1$.

\emph{Case $a=1$.} Say $R=\{n_3,r\}$ with $r\in M$, so $f(n_3)=z$ and $|M\cap Z|=4$.
\begin{itemize}
\item If $f(n_1)=f(n_2)=:m$, then by~($\star$) for $n_1$ each of the at least $3$ vertices of $(M\cap Z)\setminus\{m\}$ is adjacent to $m$ in $\co O$; but $m$ has only one neighbour in $\co O$ besides $n_1$ and $n_2$.
\item If $f(n_1)\ne f(n_2)$ and one of them is $r$, say $f(n_1)=r$, then $f(n_2)\in M\cap Z$, and by~($\star$) for $n_2$ every vertex of the $3$-set $(M\cap Z)\setminus\{f(n_2)\}$ is adjacent to $f(n_2)$ in $\co O$, since the first alternative fails ($f(n_1)=r\notin Z$ and $f(n_3)=z\notin M$). But $f(n_2)$ has only $2$ further neighbours in $\co O$.
\item Otherwise $m_1:=f(n_1)$ and $m_2:=f(n_2)$ are distinct and lie in $M\cap Z$. Let $\{b_1,b_2\}=(M\cap Z)\setminus\{m_1,m_2\}$. By~($\star$) for $n_1$ and for $n_2$, both $b_1$ and $b_2$ are adjacent to $m_1$ and to $m_2$ in $\co O$, so $N_{\co O}(m_1)=\{n_1,b_1,b_2\}$ and $N_{\co O}(m_2)=\{n_2,b_1,b_2\}$. The vertex $r$ is adjacent to $z$ and needs $2$ more neighbours in $\co O$, the vertices $b_1$ and $b_2$ need one more each, and every other vertex is saturated; so $r$ is adjacent to $b_1$ and $b_2$. Now rotate at $n_1$ (Lemma~\ref{lem:d8rot}, $f(n_1)=m_1\ne z$): $\co{O'}$ is $\co O$ with $n_1m_1$ replaced by $n_1z$, $z'=m_1$ and $R'=\{b_1,b_2\}$. Then $m_2,z\in Z'$ are non-adjacent in $\co{O'}$, and $N_{\co{O'}}(m_2)=\{n_2,b_1,b_2\}$ and $N_{\co{O'}}(z)=\{n_3,r,n_1\}$ are disjoint, which contradicts Lemma~\ref{lem:d8common} for $T'$.
\end{itemize}

\emph{Case $a=0$.} Then $N\subseteq Z$, $f(N)\subseteq M$, $R\subseteq M$ and $|M\cap Z|=3$.
\begin{itemize}
\item If $f$ is constant, $f(N)=\{m\}$, then $N_{\co O}(m)=N$, so $m\in Z$. For $b\in(M\cap Z)\setminus\{m\}$, which is non-empty, ($\star$) for $n_1$ forces $b$ to be adjacent to $m$ in $\co O$, which is impossible.
\item If $f(n_1)=f(n_2)=:m_0$ and $m_3:=f(n_3)\ne m_0$, let $w_0$ be the third neighbour of $m_0$ in $\co O$. By~($\star$) for $n_1$, $(M\cap Z)\setminus\{m_0\}\subseteq\{m_3,w_0\}$. As $|M\cap Z|=3$, the vertices $m_0$, $m_3$ and $w_0$ are three distinct elements of $M\cap Z$. By~($\star$) for $n_3$ and $b=w_0$ (note $w_0\ne m_3$ and $w_0\ne m_0=f(n_1)=f(n_2)$), $w_0$ is adjacent to $m_3$ in $\co O$. The two vertices of $R=M\setminus\{m_0,m_3,w_0\}=\{r_1,r_2\}$ are adjacent to $z$. Now $m_3$ and $w_0$ need one more neighbour in $\co O$ each, $r_1$ and $r_2$ need two each, and every other vertex is saturated. If $r_1r_2$ were not an edge of $\co O$, then $r_1$ and $r_2$ would need $4$ edges to $\{m_3,w_0\}$, which can take only $2$; so $r_1r_2$ is an edge and $\{m_3,w_0\}$ is matched to $\{r_1,r_2\}$, say by $m_3r_1$ and $w_0r_2$. Rotate at $n_3$: $z'=m_3$ and $R'=\{w_0,r_1\}$. Then $m_0,z\in Z'$ are non-adjacent in $\co{O'}$, with $N_{\co{O'}}(m_0)=\{n_1,n_2,w_0\}$ and $N_{\co{O'}}(z)=\{r_1,r_2,n_3\}$ disjoint, which contradicts Lemma~\ref{lem:d8common} for $T'$.
\item Otherwise $f$ is injective. We write $m_i=f(n_i)$ for each $i$, and $M=\{m_1,m_2,m_3,p,p'\}$. For each $i$ and each $b\in\{p,p'\}\cap Z$, the first alternative of~($\star$) is impossible, so $b$ is adjacent to $m_i$ in $\co O$. Hence $N_{\co O}(b)=\{m_1,m_2,m_3\}$ for every vertex $b$ of $\{p,p'\}\cap Z$.
\begin{itemize}
\item If $p,p'\in Z$, then $N_{\co O}(m_i)=\{n_i,p,p'\}$, so no $m_i$ lies in $R$, and $R\subseteq M\setminus\{m_1,m_2,m_3,p,p'\}=\emptyset$, which is impossible.
\item If $R=\{p,p'\}$, then every vertex of $M$ has exactly $2$ neighbours in $M$ in $\co O$, so $\co O[M]$ is a $5$-cycle. If $pp'$ is one of its edges, the cycle is $p\,p'\,m_i\,m_j\,m_k\,p$ for some labelling. Rotate at $n_j$: $z'=m_j$ and $R'=\{m_i,m_k\}$. Then $n_i,p\in Z'$ are non-adjacent in $\co{O'}$, with $N_{\co{O'}}(n_i)=\{n_j,n_k,m_i\}$ and $N_{\co{O'}}(p)=\{p',m_k,z\}$ disjoint, which contradicts Lemma~\ref{lem:d8common} for $T'$. Otherwise the cycle is $p\,m_i\,p'\,m_j\,m_k\,p$, which is case~$(\beta)$.
\item Otherwise, up to the names $p$ and $p'$, $R=\{p,m_k\}$ and $p'\in Z$. Then $p'$ is adjacent to $m_1,m_2,m_3$ in $\co O$; $m_k$ has the neighbours $n_k$, $z$ and $p'$ and is saturated; $m_i$ and $m_j$ need one more neighbour each, and $p$ needs two. If $m_im_j$ were an edge of $\co O$, then $p$ could not be completed; so $p$ is adjacent to $m_i$ and $m_j$, which is case~$(\rho)$.
\end{itemize}
\end{itemize}

In particular $N\subseteq Z$ and $f$ is injective. (1) In~$(\beta)$, $\co O[M]$ is a $5$-cycle and has no triangle. An edge $n_im_i$ lies in no triangle, since $N_{\co O}(n_i)\setminus\{m_i\}\subseteq N$ and $N_{\co O}(m_i)\cap N=\{n_i\}$; and every other edge of $\co O[Q]$ lies in $N$ or in $M$. In~$(\rho)$, $\co O[M]$ is bipartite with classes $\{m_1,m_2,m_3\}$ and $\{p,p'\}$, and the same argument applies. (2) is read off. (3) In~$(\beta)$ the three paths are $p\,m_i\,p'$, $p\,z\,p'$ and $p\,m_k\,m_j\,p'$; in~$(\rho)$ they are $p\,m_i\,p'$, $p\,m_j\,p'$ and $p\,z\,m_k\,p'$.
\end{proof}

\subsection{One vertex of degree \texorpdfstring{$3$}{3}, and the skeleton}\label{subsec:d8skel}

\begin{lemma}\label{lem:d8Y1}
Every tight $7$-set $T$ has exactly one vertex with exactly $3$ neighbours in $T$.
\end{lemma}

\begin{proof}
By Lemma~\ref{lem:d8Y}(2) and Theorem~\ref{thm:d8class}(1), all $y\in Y$ have the same triangle $N_y=N$, and hence the same $M_y=M$. Suppose that $y_1\ne y_2$ lie in $Y$, and put $X=\{y_1,y_2\}\cup M\cup\{n_1\}$, an $8$-set. Each $y_i$ is adjacent to all of $M$, which gives $10$ edges; $e(M)=10-5=5$ by Theorem~\ref{thm:d8class}(2); and $n_1$ is adjacent to the $4$ vertices of $M\setminus\{m_1\}$. So $e(X)\ge19>18$, which contradicts Lemma~\ref{lem:d8sparse}.
\end{proof}

From now on $Y=\{y\}$, $N=N_y=\{n_1,n_2,n_3\}$, $M=M_y=\{m_1,m_2,m_3,p,p'\}$ are as in Theorem~\ref{thm:d8class}, and
\[
P=T\setminus\{y\},\qquad \Xi=N\cup\{y\},\qquad \Omega=M\cup\{z\},
\]
so that $|P|=6$, $|\Xi|=4$, $|\Omega|=6$ and $V=P\cup\Xi\cup\Omega$.

\begin{lemma}[skeleton]\label{lem:d8skel}
\begin{enumerate}
\item $P$ is tight: $e(P)=12$.
\item $\Xi$ is independent, and each $\xi\in\Xi$ has exactly $3$ neighbours in $P$.
\item Each $\omega\in\Omega$ has exactly $2$ neighbours in $P$.
\item Every pair in $\Xi\times\Omega$ is an edge, except the pairs of a perfect matching $\pi$ between $\Xi$ and the four inner vertices $z,m_1,m_2,m_3$ of the theta graph of Theorem~\ref{thm:d8class}(3), given by $\pi(y)=z$ and $\pi(n_i)=m_i$. In particular $p$ and $p'$ are adjacent to all of $\Xi$.
\item $G[\Omega]$ is the complement of the theta graph of Theorem~\ref{thm:d8class}(3).
\item For every $\xi\in\Xi$, every $v\in P$ with $d_P(v)=3$ is adjacent to $\xi$.
\end{enumerate}
\end{lemma}

\begin{proof}
(1) $e(P)=e(T)-d_T(y)=15-3$. (2) $N$ is independent by Lemma~\ref{lem:d8Y}(2), and $y$ has no neighbour in $N$. The $3$ neighbours of $y$ in $T$ lie in $P$, and each $n_i\in Q$ has $d_T(n_i)=3$ and is not adjacent to $y$. (3) Each $m\in M$ has $d_T(m)=3$ and is adjacent to $y$; and $d_T(z)=2$ with $yz\notin E(G)$. (4) $y$ is adjacent to all of $M$ and not to $z$. Each $n_i$ lies in $Z$, so it is adjacent to $z$, and its only neighbour in $M$ in $\co O$ is $m_i$. (5) holds since $G[\Omega]$ is the complement of $\co O[\Omega]$. (6) By~(1), (2) and Lemma~\ref{lem:d8ext}, $P\cup\{\xi\}$ is a tight $7$-set, in which $\xi$ has exactly $3$ neighbours. By Lemma~\ref{lem:d8Y1} every other vertex $v$ has $d_P(v)+[v\xi]\ge4$.
\end{proof}

So the four vertices of $\Xi$ play symmetric roles, and $G[\Xi\cup\Omega]$ is determined by parts~(2), (4) and~(5).

\begin{lemma}\label{lem:d8P}
Up to the names of its vertices, $G[P]$ consists of a $K_5$ minus an edge on $\{a,b,c,d,e\}$, with $de$ missing, and a vertex $\kappa$ adjacent to $3$ of these vertices, in one of the following ways:
\[
\text{(i) }\kappa\sim d,e,a;\qquad\text{(ii) }\kappa\sim d,a,b;\qquad\text{(iii) }\kappa\sim a,b,c.
\]
The set $K_3$ of vertices with exactly $3$ neighbours in $P$ is $\{\kappa\}$ in~(i), $\{\kappa,e\}$ in~(ii) and $\{\kappa,d,e\}$ in~(iii). In each case $K_3$ is independent.
\end{lemma}

\begin{proof}
By Lemma~\ref{lem:d8degen}, $G[P]$ has minimum degree $3$. Deleting a vertex $\kappa$ of degree $3$ leaves $5$ vertices with $9$ edges, that is, $K_5$ minus an edge. The three cases are the possible numbers $2$, $1$ and $0$ of neighbours of $\kappa$ in $\{d,e\}$, and the degrees are read off.
\end{proof}

\subsection{The endgame}\label{subsec:d8endgame}
Name the theta graph of Theorem~\ref{thm:d8class}(3) as follows: its branch vertices are $p$ and $p'$, its paths of length $2$ are $p\,\mu_1\,p'$ and $p\,\mu_2\,p'$, and its path of length $3$ is $p\,\nu_1\,\nu_2\,p'$. Put $I=\{\mu_1,\mu_2,\nu_1,\nu_2\}=\{z,m_1,m_2,m_3\}$, and for $\omega\in I$ let $\xi_\omega=\pi^{-1}(\omega)$ be the unique vertex of $\Xi$ not adjacent to $\omega$. By Lemma~\ref{lem:d8skel}(5), the edges of $G[\Omega]$ are
\[
pp',\ p\nu_2,\ p'\nu_1,\ \mu_1\mu_2,\ \mu_1\nu_1,\ \mu_1\nu_2,\ \mu_2\nu_1,\ \mu_2\nu_2;
\]
in particular $G[I]$ is $K_4$ minus the edge $\nu_1\nu_2$. By Lemma~\ref{lem:d8skel}(4), each $\xi\in\Xi$ has exactly $3$ neighbours in $I$ and is adjacent to $p$ and $p'$. A vertex $\kappa'\in K_3$ has $3$ neighbours in $P$, and $4$ in $\Xi$ by Lemma~\ref{lem:d8skel}(6); so it has \emph{exactly one neighbour $\omega_{\kappa'}$ in $\Omega$}.

\begin{lemma}\label{lem:d8nI}
In each of the cases~(i)--(iii) of Lemma~\ref{lem:d8P}, no $\kappa'\in K_3$ has $\omega_{\kappa'}\in I$.
\end{lemma}

\begin{proof}
Suppose that $\omega_{\kappa'}\in I$, and fix $\xi\in\Xi$. Put $X_\xi=(\Xi\setminus\{\xi\})\cup I\cup\{\kappa'\}$, an $8$-set with complement $(P\setminus\{\kappa'\})\cup\{\xi,p,p'\}$. Its edges are: $9$ between $\Xi\setminus\{\xi\}$ and $I$; $5$ in $G[I]$; $3$ from $\kappa'$ to $\Xi\setminus\{\xi\}$; and the edge $\kappa'\omega_{\kappa'}$; so $e(X_\xi)=18$. In $G[X_\xi]$, each vertex of $\Xi\setminus\{\xi\}$ has degree $3+1=4$, $\kappa'$ has degree $3+1=4$, each $\mu_i$ has degree at least $3+2$ and each $\nu_i$ at least $2+2$, since each vertex of $I$ is non-adjacent to only one vertex of $\Xi$. By Lemma~\ref{lem:d8sparse}, $(X_\xi,V\setminus X_\xi)$ is a bisection of minimum cut, $X_\xi$ is its core class, and $(\Xi\setminus\{\xi\})\cup\{\kappa'\}\subseteq W(X_\xi)$.

By~(T2) some $u\in V\setminus X_\xi$ has exactly $3$ neighbours in $V\setminus X_\xi$, and by~(T3) $u$ is adjacent to $\kappa'$ and to all of $\Xi\setminus\{\xi\}$. Since $\Xi$ is independent, $u\ne\xi$; since the only neighbour of $\kappa'$ in $\Omega$ lies in $I$, $u\notin\{p,p'\}$. So $u\in P\setminus\{\kappa'\}$ and $u\sim\kappa'$. If $u$ were adjacent to $\xi$, then $3=d_{V\setminus X_\xi}(u)\ge(d_P(u)-1)+1$, so $d_P(u)=3$ and $u\in K_3$, and $u\sim\kappa'$ would contradict the independence of $K_3$. Hence $N(u)\cap\Xi=\Xi\setminus\{\xi\}$.

Doing this for each of the four choices of $\xi$ gives four neighbours $u_\xi$ of $\kappa'$ in $P$ with pairwise different sets $N(u_\xi)\cap\Xi$; so they are distinct. But $\kappa'$ has only $3$ neighbours in $P$.
\end{proof}

\begin{lemma}\label{lem:d8two}
Cases~(ii) and~(iii) of Lemma~\ref{lem:d8P} are impossible.
\end{lemma}

\begin{proof}
In both cases $K_3$ contains two distinct vertices $\kappa_1$ and $\kappa_2$ ($\kappa$ and $e$ in~(ii), $\kappa$ and $d$ in~(iii)). By Lemma~\ref{lem:d8nI}, $\omega_{\kappa_1},\omega_{\kappa_2}\in\{p,p'\}$. Let $X=\Xi\cup\{\kappa_1,\kappa_2,p,p'\}$, an $8$-set. Its edges are: $8$ from $\kappa_1$ and $\kappa_2$ to $\Xi$ (Lemma~\ref{lem:d8skel}(6)); $8$ from $p$ and $p'$ to $\Xi$; the edge $pp'$; and the two edges $\kappa_1\omega_{\kappa_1}$ and $\kappa_2\omega_{\kappa_2}$. There are no others, since $\Xi$ and $K_3$ are independent and each vertex of $K_3$ has exactly one neighbour in $\Omega$. So $e(X)=19>18$, which contradicts Lemma~\ref{lem:d8sparse}.
\end{proof}

\begin{lemma}\label{lem:d8one}
Case~(i) of Lemma~\ref{lem:d8P} is impossible.
\end{lemma}

\begin{proof}
Here $K_3=\{\kappa\}$, and $F=P\setminus\{\kappa\}=\{a,b,c,d,e\}$ induces $K_5$ minus $de$, with $\kappa\sim a,d,e$; so $d_F=4$ on $a,b,c$ and $d_F=3$ on $d,e$. By Lemma~\ref{lem:d8nI}, $\omega_\kappa\in\{p,p'\}$. The reflection of the theta graph that exchanges $p$ with $p'$ and $\nu_1$ with $\nu_2$, and $\Xi$ along with $I$ by $\pi$, is an automorphism of $G[\Xi\cup\Omega]$; so we may assume that $\omega_\kappa=p$. Recall that $p\nu_2\in E(G)$ and $p\nu_1\notin E(G)$.

For $\xi\in\{\xi_{\mu_1},\xi_{\mu_2},\xi_{\nu_2}\}$ put $Z_\xi=(\Xi\setminus\{\xi\})\cup\{\kappa,p,\mu_1,\mu_2,\nu_2\}$, an $8$-set with complement $F\cup\{\xi,p',\nu_1\}$. Its edges are: $3$ from $\kappa$ to $\Xi\setminus\{\xi\}$; the edge $\kappa p$; $3$ from $p$ to $\Xi\setminus\{\xi\}$; the edge $p\nu_2$; the $3$ edges $\mu_1\mu_2$, $\mu_1\nu_2$, $\mu_2\nu_2$; and $7$ between $\Xi\setminus\{\xi\}$ and $\{\mu_1,\mu_2,\nu_2\}$ (one vertex of $\Xi\setminus\{\xi\}$ sees all three, the other two see two each). So $e(Z_\xi)=18$. The degrees in $G[Z_\xi]$ are as follows.
\begin{itemize}
\item For $\xi=\xi_{\nu_2}$, in the order $\xi_{\mu_1},\xi_{\mu_2},\xi_{\nu_1},\kappa,p,\mu_1,\mu_2,\nu_2$: $4,4,5,4,5,4,4,6$. So $W(Z_\xi)=\{\xi_{\mu_1},\xi_{\mu_2},\kappa,\mu_1,\mu_2\}$.
\item For $\xi=\xi_{\mu_1}$, in the order $\xi_{\mu_2},\xi_{\nu_1},\xi_{\nu_2},\kappa,p,\mu_1,\mu_2,\nu_2$: $4,5,4,4,5,5,4,5$. So $W(Z_\xi)=\{\xi_{\mu_2},\xi_{\nu_2},\kappa,\mu_2\}$.
\item For $\xi=\xi_{\mu_2}$, exchanging $\mu_1$ and $\mu_2$ in the previous case gives $W(Z_\xi)=\{\xi_{\mu_1},\xi_{\nu_2},\kappa,\mu_1\}$.
\end{itemize}
So each $Z_\xi$ is the core class of a bisection of minimum cut (Lemma~\ref{lem:d8sparse}). Let $u$ be a vertex with exactly $3$ neighbours in $F\cup\{\xi,p',\nu_1\}$, which exists by~(T2). By~(T3), $u$ is adjacent to every vertex of $W(Z_\xi)$, in particular to $\kappa$. Since $\Xi$ is independent and $W(Z_\xi)$ contains a vertex of $\Xi$, $u\ne\xi$; since the only neighbour of $\kappa$ in $\Omega$ is $p$, $u\notin\{p',\nu_1\}$. So $u\in F$ and $u\sim\kappa$, that is, $u\in\{a,d,e\}$; and $u\ne a$, since $d_F(a)=4$. So $u\in\{d,e\}$. We apply this to the three choices of $\xi$.
\begin{itemize}
\item For $\xi_{\nu_2}$: some $u_0\in\{d,e\}$ is adjacent to $a,b,c$ (in $F$), to $\kappa$, and to $\xi_{\mu_1},\xi_{\mu_2},\mu_1,\mu_2$. These are $8$ neighbours, so they are all of $N(u_0)$; in particular $u_0\not\sim\xi_{\nu_2}$.
\item For $\xi_{\mu_1}$: some $u_1\in\{d,e\}$ is adjacent to $\xi_{\nu_2}$, so $u_1\ne u_0$; also $u_1\sim\xi_{\mu_2}$ and $u_1\sim\mu_2$.
\item For $\xi_{\mu_2}$: some $u_2\in\{d,e\}$ is adjacent to $\xi_{\nu_2}$, so $u_2\ne u_0$; also $u_2\sim\xi_{\mu_1}$ and $u_2\sim\mu_1$.
\end{itemize}
Hence $u_1=u_2$ is the vertex of $\{d,e\}$ other than $u_0$, and it is adjacent to $a$, $b$, $c$, $\kappa$, $\xi_{\mu_1}$, $\xi_{\mu_2}$, $\xi_{\nu_2}$, $\mu_1$ and $\mu_2$: $9$ neighbours, which is impossible.
\end{proof}

\subsection{End of the proof}\label{subsec:d8end}

\begin{proof}[Proof of Proposition~\ref{prop:d8n16}]
Suppose that $G$ has no internal partition. A bisection of minimum cut exists, and Theorem~\ref{thm:d8T} gives a vertex $u\in U$; by Lemma~\ref{lem:d8exist}, $T=A\setminus\{u\}$ is a tight $7$-set. Sections~\ref{subsec:d8frame}--\ref{subsec:d8skel} apply to $T$ and give $P$, $\Xi$ and $\Omega$ as in Lemma~\ref{lem:d8skel}, and Lemma~\ref{lem:d8P} leaves the cases~(i)--(iii). Lemma~\ref{lem:d8two} rules out~(ii) and~(iii), and Lemma~\ref{lem:d8one} rules out~(i). So $G$ has an internal partition. Finally $16\notin N(8)$ by the definition of $N(8)$.
\end{proof}

The proof gives more about bisections of minimum cut in a hypothetical counterexample than is needed: in Theorem~\ref{thm:d8T}, $s\le2$, and if $s=2$, then no neighbour of a vertex $u\in U$ has exactly $4$ neighbours in $A$. Indeed, for $u\in U$ the tight $7$-set $A\setminus\{u\}$ (Lemma~\ref{lem:d8exist}) has, among its vertices with exactly $3$ neighbours in it, the vertices of $U\setminus\{u\}$ (by Lemma~\ref{lem:d8U}) and every neighbour of $u$ with $d_A=4$; by Lemma~\ref{lem:d8Y1} there is only one such vertex.

\begin{remark}[corroboration; computed]\label{rem:d8corr}
For every pair of possible classes $G[A]$ and $G[B]$ of a bisection of minimum cut allowed by Theorem~\ref{thm:d8T}, two independently written programs that share no code searched exhaustively for the remaining edges between the classes; neither found an $8$-regular graph on $16$ vertices without an internal partition. The programs and their outputs are in the supplementary directory \texttt{experiments/d8-n16-hand}.
\end{remark}

\section*{AI disclosure}\pdfbookmark[1]{AI disclosure}{ai}
We used generative AI assistants, including ChatGPT (OpenAI) and Claude (Anthropic), to explore proof strategies, develop and review mathematical arguments, assist with computational experiments and code, and prepare this manuscript. The authors directed the research by updating the assistants' instructions as the work progressed. Each author takes full responsibility for the content and results of this paper.

\providecommand{\MR}{\relax\ifhmode\unskip\space\fi MR }
\providecommand{\MRhref}[2]{%
  \href{http://www.ams.org/mathscinet-getitem?mr=#1}{#2}
}
\providecommand{\href}[2]{#2}
\pdfbookmark[1]{References}{references}


\begin{thebibliography}{10}

\bibitem{abreu-2019-colourings-cubic-isomorphic}
Mari{\'e}n Abreu, Jan Goedgebeur, Domenico Labbate, and Giuseppe Mazzuoccolo,
  \emph{Colourings of cubic graphs inducing isomorphic monochromatic
  subgraphs}, J. Graph Theory \textbf{92} (2019), no.~4, 415--444,
  \href{https://arxiv.org/abs/1705.06928}{arXiv:1705.06928}; statement, section and table numbers cited here refer to
  \href{https://arxiv.org/abs/1705.06928v2}{arXiv:1705.06928v2}.

\bibitem{apostol-1976-analytic-number-theory}
Tom~M. Apostol, \emph{Introduction to analytic number theory}, Undergraduate
  Texts in Mathematics, Springer-Verlag, New York, 1976.

\bibitem{ban-2013-internal-partitions}
Amir Ban and Nati Linial, \emph{Internal partitions of regular graphs},
  \href{https://arxiv.org/abs/1307.5246v1}{arXiv:1307.5246v1}, 2013.

\bibitem{ban-2016-internal-partitions}
Amir Ban and Nati Linial, \emph{Internal partitions of regular graphs}, J. Graph Theory
  \textbf{83} (2016), no.~1, 5--18, \href{https://doi.org/10.1002/jgt.21909}{doi:10.1002/jgt.21909}; \href{https://arxiv.org/abs/1307.5246}{arXiv:1307.5246}.

\bibitem{bangjensen-2019-degree-constrained}
J{\o}rgen Bang-Jensen and St{\'e}phane Bessy, \emph{Degree-constrained
  2-partitions of graphs}, Theoret. Comput. Sci. \textbf{776} (2019), 64--74,
  \href{https://arxiv.org/abs/1801.06216}{arXiv:1801.06216}.

\bibitem{barnkopf-2024-internal-partitions}
P{\'a}l B{\"a}rnkopf, Zolt{\'a}n~L{\'o}r{\'a}nt Nagy, and Zolt{\'a}n Paulovics,
  \emph{A note on internal partitions: the $5$-regular case and beyond}, Graphs
  Combin. \textbf{40} (2024), 36, \href{https://arxiv.org/abs/2109.14421}{arXiv:2109.14421}.

\bibitem{bazgan-2007-decompositions}
Cristina Bazgan, Zsolt Tuza, and Daniel Vanderpooten, \emph{Efficient
  algorithms for decomposing graphs under degree constraints}, Discrete Appl.
  Math. \textbf{155} (2007), no.~8, 979--988.

\bibitem{bollobas-2002-judicious-partitions}
B{\'e}la Bollob{\'a}s and Alex~D. Scott, \emph{Problems and results on
  judicious partitions}, Random Structures Algorithms \textbf{21} (2002),
  no.~3-4, 414--430, \href{https://doi.org/10.1002/rsa.10062}{doi:10.1002/rsa.10062}.

\bibitem{bryan-2026-quadratically}
C.~Bryan, \emph{Quadratically large regular graphs without internal
  partitions}, Preprint,
  \url{https://chanzobryan.com/papers/Quadratically_Large_Regular_Graphs_Without_Internal_Partitions.pdf},
  2026.

\bibitem{deMoura2008Z3}
Leonardo de~Moura and Nikolaj Bj{\o}rner, \emph{{Z3}: An efficient {SMT}
  solver}, Tools and Algorithms for the Construction and Analysis of Systems
  (TACAS 2008), Lecture Notes in Computer Science, vol. 4963, Springer, 2008,
  pp.~337--340.

\bibitem{devos-2009-friendly-partitions}
Matt DeVos, \emph{Friendly partitions}, Open Problem Garden,
  \url{http://www.openproblemgarden.org/op/friendly_partitions}, 2009.

\bibitem{erdos-1960-graphs-prescribed-degrees}
P.~Erd{\H{o}}s and T.~Gallai, \emph{Gr{\'a}fok el{\H{o}}{\'\i}rt fok{\'u}
  pontokkal}, Mat. Lapok \textbf{11} (1960), 264--274.

\bibitem{esperet-2015-flows-bisections}
Louis Esperet, Giuseppe Mazzuoccolo, and Michael Tarsi, \emph{Flows and
  bisections in cubic graphs}, \href{https://arxiv.org/abs/1504.03500v1}{arXiv:1504.03500v1}, 2015.

\bibitem{esperet-2017-flows-bisections}
Louis Esperet, Giuseppe Mazzuoccolo, and Michael Tarsi, \emph{Flows and bisections in cubic graphs}, J. Graph Theory
  \textbf{86} (2017), no.~2, 149--158, \href{https://doi.org/10.1002/jgt.22118}{doi:10.1002/jgt.22118}; \href{https://arxiv.org/abs/1504.03500}{arXiv:1504.03500}.

\bibitem{ferudun-2026-peeling}
Alper Ferudun, \emph{A three-round peeling bound for internal partitions of $5$- and $8$-regular graphs}, preprint, Zenodo, 25 October 2026,
  \href{https://doi.org/10.5281/zenodo.23634287}{doi:10.5281/zenodo.23634287}.

\bibitem{frijio-2026-external}
Domenico Frijio, \emph{External bisections of cubic graphs with a perfect matching}, preprint,
  \href{https://arxiv.org/abs/2612.19967v1}{arXiv:2612.19967v1}, 12 December 2026.

\bibitem{haeggkvist-1978-problems}
Roland H{\"a}ggkvist, \emph{Problem}, Combinatorics ({P}roc. {F}ifth
  {H}ungarian {C}olloq., {K}eszthely, 1976), {V}ol.~{II} (A.~Hajnal and V.~T.
  S{\'o}s, eds.), Colloq. Math. Soc. J{\'a}nos Bolyai, vol.~18, North-Holland,
  Amsterdam, 1978, In the section ``Problems'', pp.~1189--1220, p.~1203.

\bibitem{hao-2026-quasi-bisections-subcubic}
Rong-Xia Hao, Yilun Luo, and Edita M{\'a}{\v{c}}ajov{\'a},
  \emph{2-quasi-bisections of subcubic graphs}, \href{https://arxiv.org/abs/2612.10042v1}{arXiv:2612.10042v1}, 6 December
  2026.

\bibitem{hou-2018-partitions}
Jianfeng Hou, Huawen Ma, Jiguo Yu, and Xia Zhang, \emph{On partitions of
  {$K_{2,3}$}-free graphs under degree constraints}, Discrete Math.
  \textbf{341} (2018), 3288--3295.

\bibitem{iarochkin-2026-cubic-bridges}
Dmitrii Iarochkin, Aleksandr Mamleev, Daniil Shapko, Artem Solganik, and Egor Yurov,
  \emph{Cubic graphs with bridges and no exact bisection}, preprint, Zenodo, 11 December 2026,
  \href{https://doi.org/10.5281/zenodo.25083881}{doi:10.5281/zenodo.25083881}.

\bibitem{iarochkin-2026-forced}
Dmitrii Iarochkin, Egor Yurov, Aleksandr Mamleev, and Daniil Shapko,
  \emph{Internal partitions of $(n-4)$-regular graphs: forced roots and spectral gaps}, preprint, Zenodo, 9 December 2026,
  \href{https://doi.org/10.5281/zenodo.25009016}{doi:10.5281/zenodo.25009016}.

\bibitem{ji-2019-judicious-bipartitions}
Yuliang Ji, Jie Ma, Juan Yan, and Xingxing Yu, \emph{On problems about
  judicious bipartitions of graphs}, J. Combin. Theory Ser. B \textbf{139}
  (2019), 230--250, \href{https://doi.org/10.1016/j.jctb.2019.03.001}{doi:10.1016/j.jctb.2019.03.001}; \href{https://arxiv.org/abs/1701.07162}{arXiv:1701.07162}.

\bibitem{lin-2026-internal-partitions-5-8}
Siwei Lin and Qinghou Zeng, \emph{Internal partitions of $5$-regular and
  $8$-regular graphs}, \href{https://arxiv.org/abs/2610.19014v1}{arXiv:2610.19014v1}, 13 October 2026.

\bibitem{linial-2020-asymptotically}
Nati Linial and Sria Louis, \emph{Asymptotically almost every {$2r$}-regular
  graph has an internal partition}, Graphs Combin. \textbf{36} (2020), no.~1,
  41--50, \href{https://arxiv.org/abs/1708.04162}{arXiv:1708.04162}.

\bibitem{liu-2026-exact-bisections}
Mingchang Liu, \emph{Exact bisections of bridgeless cubic graphs}, Hexagon
  preprint hexagon:2612.00887v1, 2026.

\bibitem{liu-2017-degree-constrained}
Muhuo Liu and Baogang Xu, \emph{On partitions of graphs under degree
  constraints}, Discrete Appl. Math. \textbf{226} (2017), 87--93.

\bibitem{ma-2026-bisections-degree-constraints}
Jie Ma and Hehui Wu, \emph{Bisections of graphs under degree constraints}, Adv.
  Comb. (2026), Paper No. 5, 30 pp., \href{https://doi.org/10.19086/aic.2026.5}{doi:10.19086/aic.2026.5}; \href{https://arxiv.org/abs/2504.15096}{arXiv:2504.15096}.

\bibitem{mamleev-2026-cubic-quasi-bisection}
Aleksandr Mamleev and Daniil Shapko, \emph{Every cubic graph admits a
  2-quasi-bisection}, \href{https://arxiv.org/abs/2611.41176v1}{arXiv:2611.41176v1}, 30 November 2026.

\bibitem{Pugh1992Omega}
William Pugh, \emph{A practical algorithm for exact array dependence analysis},
  Communications of the ACM \textbf{35} (1992), no.~8, 102--114.

\bibitem{scott-2005-judicious-partitions}
Alex Scott, \emph{Judicious partitions and related problems}, Surveys in
  Combinatorics 2005, London Math. Soc. Lecture Note Ser., vol. 327, Cambridge
  Univ. Press, Cambridge, 2005, pp.~95--117.

\bibitem{shafique-2002-satisfactory-partitioning}
K.~H. Shafique and R.~D. Dutton, \emph{On satisfactory partitioning of graphs},
  Congr. Numer. \textbf{154} (2002), 183--194.

\bibitem{tripathi-2003-erdos-gallai}
Amitabha Tripathi and Sujith Vijay, \emph{A note on a theorem of {E}rd{\H{o}}s
  \& {G}allai}, Discrete Math. \textbf{265} (2003), no.~1--3, 417--420,
  \href{https://doi.org/10.1016/S0012-365X(02)00886-5}{doi:10.1016/S0012-365X(02)00886-5}.

\bibitem{yan-2024-weak-external-bisections}
Juan Yan and Ya-Hong Chen, \emph{Weak external bisections of regular graphs},
  Graphs Combin. \textbf{40} (2024), no.~3, Paper No. 63, 11 pp.,
  \href{https://doi.org/10.1007/s00373-024-02796-3}{doi:10.1007/s00373-024-02796-3}.

\bibitem{zuo-2026-internal-partitions-regular}
Bo-Qian Zuo and Ya-Hong Chen, \emph{On the internal partitions of some regular
  graphs}, Graphs Combin. \textbf{42} (2026), no.~4, Paper No. 58,
  \href{https://doi.org/10.1007/s00373-026-03051-7}{doi:10.1007/s00373-026-03051-7}.

\end{thebibliography}
\end{document}